\documentclass[11pt,a4paper]{article}
\usepackage[left=22mm,right=22mm,top=24mm,bottom=24mm,headheight=16pt,footskip=12mm]{geometry}
\usepackage{amsmath,amssymb,amsthm,mathtools,bm,mathrsfs}
\usepackage{array,enumitem,needspace,booktabs}
\usepackage{fancyhdr,etoolbox}
\usepackage[unicode,bookmarksnumbered,breaklinks,hidelinks]{hyperref}
\usepackage{xurl}
\hypersetup{
  pdftitle={The Lebesgue differentiation theorem in infinite dimensions},
  pdfauthor={Zhouzhe Wang, Jiayang Yu, Feinuo Zhang, Xu Zhang, Shiliang Zhao},
  pdfsubject={Gaussian measures, Lebesgue differentiation, and maximal inequalities},
  bookmarksopen=true,bookmarksopenlevel=1,bookmarksdepth=2}
\usepackage[T1]{fontenc}
\usepackage{lmodern}
\usepackage[final]{microtype}

\theoremstyle{plain}
\newtheorem{theorem}{Theorem}[section]
\newtheorem{lemma}[theorem]{Lemma}
\newtheorem{proposition}[theorem]{Proposition}
\newtheorem{corollary}[theorem]{Corollary}
\newtheorem{maintheorem}{Theorem}

\theoremstyle{remark}
\newtheorem{remark}[theorem]{Remark}
\theoremstyle{plain}
\newcounter{proofstep}
\AtBeginEnvironment{proof}{\setcounter{proofstep}{0}}
\newcommand{\proofstep}{\par\needspace{3\baselineskip}\smallskip
 \stepcounter{proofstep}\noindent\textbf{Step \arabic{proofstep}.}\enspace\ignorespaces}

\newcommand{\R}{\mathbb R}

\newcommand{\ind}{\mathbf 1}
\newcommand{\cB}{\mathcal B}

\newcommand{\cV}{\mathcal V}
\newcommand{\pc}{\mathcal P_P}
\newcommand{\kap}{\kappa_P}
\newcommand{\dist}{\operatorname{dist}}
\newcommand{\diag}{\operatorname{diag}}

\numberwithin{equation}{section}
\allowdisplaybreaks[2]
\setlist{itemsep=3pt,topsep=5pt}
\makeatletter
\renewcommand{\@pnumwidth}{2.8em}
\renewcommand{\@tocrmarg}{4em}
\renewcommand\l@section{\@dottedtocline{1}{0em}{2.2em}}
\renewcommand\l@subsection{\@dottedtocline{2}{1.7em}{3.2em}}
\makeatother
\AtBeginEnvironment{proof}{\needspace{3\baselineskip}}
\title{\LARGE\bfseries The Lebesgue differentiation theorem\\in infinite dimensions}
\author{\normalsize
Zhouzhe Wang\thanks{Beijing International Center for Mathematical Research, Peking University, Beijing 100871, China. E-mail: \texttt{wangzhouzhe@pku.edu.cn}.},\ 
Jiayang Yu\thanks{School of Mathematics, Sichuan University, Chengdu 610064, China. E-mail: \texttt{jiayangyu@scu.edu.cn}.},\ 
Feinuo Zhang\thanks{Max Planck Institute for Mathematics, Vivatsgasse 7, 53111 Bonn, Germany. E-mail: \texttt{zhangf@mpim-bonn.mpg.de}.},\ 
Xu Zhang\thanks{School of Mathematics, Sichuan University, Chengdu 610064, China. E-mail: \texttt{zhang\_xu@scu.edu.cn}.}, and\ 
Shiliang Zhao\thanks{School of Mathematics, Sichuan University, Chengdu 610064, China. E-mail: \texttt{zhaoshiliang@scu.edu.cn}.}}
\date{}
\begin{document}
\maketitle
\vspace{-1.65em}
\begin{abstract}
We give a complete spectral characterization of the nondegenerate centered Gaussian measures on an infinite-dimensional separable Hilbert space for which the Lebesgue differentiation theorem holds. The same spectral condition is necessary and sufficient for a new weighted version of the Vitali covering theorem. To prove the sufficiency of this condition, we establish finite-dimensional estimates that also yield dimension-free weak-type $(1,1)$ estimates for the Euclidean heat maximal operator and the classical centered Hardy--Littlewood maximal operator over Euclidean balls. Using the estimate for the Euclidean heat maximal operator, we obtain a weak-type $(1,1)$ estimate for the infinite-dimensional Ornstein--Uhlenbeck maximal operator.
\end{abstract}
\begingroup
\par
\endgroup
\begingroup
\markboth{Contents}{}
\setlength{\parskip}{0pt}
\linespread{1.02}\fontsize{10pt}{15pt}\selectfont
\tableofcontents
\endgroup
\clearpage

\section{Introduction}

Write $\mathbb N\triangleq\{1,2,\ldots\}$. For $n\in\mathbb N$, let $B(\mathbf x,r)$ denote the open ball in $\mathbb R^n$ with center $\mathbf x$ and radius $r>0$, and let $|\cdot|$ denote Lebesgue measure. By the Lebesgue differentiation theorem \cite[Section 32, pp.~404--405]{Lebesgue1910Differentiation}, \cite[Chapter I, Section 1.3, Corollary 1, p.~5]{SteinSingular1970}, for every $f\in L^1_{\mathrm{loc}}(\mathbb R^n)$,
\[
 \lim\limits_{r\downarrow0}\frac{1}{|B(\mathbf x,r)|}
 \int_{B(\mathbf x,r)}f(\mathbf y)\,\mathrm d\mathbf y
 =f(\mathbf x)\quad\text{almost everywhere.}
\]

For an operator $T$ on a measure space $(X,\mu)$, write
\begin{equation}\label{eq:weaknorm}
 \|T\|_{L^1(\mu)\to L^{1,\infty}(\mu)}
 \triangleq\sup\limits_{\substack{f\in L^1(\mu)\\\|f\|_{L^1(\mu)}>0}}
 \sup\limits_{\lambda>0}
 \frac{\lambda\,\mu\{x\in X:|Tf(x)|>\lambda\}}{\|f\|_{L^1(\mu)}} .
\end{equation}
For $F\in L^1_{\mathrm{loc}}(\mathbb R^n)$, define the centered Hardy--Littlewood maximal operator and its optimal constant by
\begin{equation}\label{intro:euclidean}
 \mathcal M_nF(\mathbf{x})\triangleq\sup\limits_{r>0}\frac{1}{|B(\mathbf{x},r)|}
                  \int_{B(\mathbf{x},r)}|F(\mathbf{y})|\,\mathrm d\mathbf{y},
 \qquad
 \mathsf C_n\triangleq\|\mathcal M_n\|_{L^1(\mathbb R^n)\to L^{1,\infty}(\mathbb R^n)}.
\end{equation}
Stein \cite[Theorem 13, p.~374]{Stein1982SquareFunctions} proved that, for every $1<p<\infty$, there is a constant $C_p$ independent of the dimension such that, for all $n\geqslant1$ and $f\in L^p(\mathbb R^n)$,
\[
 \|\mathcal M_nf\|_{L^p(\mathbb R^n)}\leqslant C_p\|f\|_{L^p(\mathbb R^n)} .
\]

Let $H$ be an infinite-dimensional separable real Hilbert space, let $\mathcal B(H)$ be its Borel $\sigma$-algebra, and let $\mathbf1_E$ denote the indicator function of a set $E$. Let $P\triangleq N(\mathbf0,Q)$ be a nondegenerate centered Gaussian probability measure on $H$ with covariance operator $Q$. By the spectral representation of Gaussian measures on Hilbert spaces \cite[Theorem 2.3.1 and its proof, pp.~48--49]{Bogachev1998}, there are an orthonormal basis $(\mathbf e_k)_{k\in\mathbb N}$ of eigenvectors of $Q$ and a sequence $(a_k)_{k\in\mathbb N}$ of positive numbers such that
\begin{equation}\label{r6:s01:gaussian-setting}
 \ker Q=\{\mathbf{0}\},\qquad Q\mathbf{e}_k=a_k^2\mathbf{e}_k,\quad k\in\mathbb N,\qquad
 a_1^2\geqslant a_2^2\geqslant\cdots>0,\qquad
 \sum\limits_{k=1}^{\infty}a_k^2<\infty.
\end{equation}
For $\mathbf{x}\in H$, $r>0$, and any finite-valued Borel representative of $f\in L^1(H,P)$, write
\begin{align}
 B(\mathbf{x},r)&\triangleq\{\mathbf{y}\in H:\|\mathbf{y}-\mathbf{x}\|_H<r\},\label{r6:s01:balls}\\
 A_rf(\mathbf{x})&\triangleq\frac{1}{P(B(\mathbf{x},r))}\int_{B(\mathbf{x},r)}f(\mathbf{y})\,\mathrm dP(\mathbf{y}),\label{r6:s01:average}\\
 \Omega_rf(\mathbf{x})&\triangleq\frac{1}{P(B(\mathbf{x},r))}
                 \int_{B(\mathbf{x},r)}|f(\mathbf{y})-f(\mathbf{x})|\,\mathrm dP(\mathbf{y}).\label{r6:s01:oscillation}
\end{align}

Preiss and Ti\v{s}er \cite[Theorem 1, p.~196]{PreissTiser1982HilbertDifferentiation} proved that, if $\sup\limits_{k\ge1}\frac{a_{k+1}^2}{a_k^2}<1$, then, for every $f\in L^1(H,P)$, the ball averages $A_rf$ converge to $f$ in $P$-measure as $r\downarrow0$.
Ti\v{s}er \cite[p.~656]{Tiser1988} used the Euclidean maximal inequality to prove that, if there is a $\beta>\frac{5}{2}$ such that $a_{k+1}^2\le k^{-\beta}a_k^2$ for every $k\in\mathbb N$, then, for $1<p<\infty$ and $f\in L^p(H,P)$,
\[
 \lim\limits_{r\downarrow0}\Omega_rf=0\quad P\text{-almost everywhere.}
\]

Preiss \cite[p.~182]{Preiss1981GaussianDensity} constructed a counterexample for indicator functions. In response to the question on uniform convergence posed by Preiss \cite[Section 2.4, p.~1531]{Preiss2003BanachGMT}, Preiss, Riss, and Ti\v{s}er \cite[Theorem 1, p.~2441]{PRT2021} constructed $P$ and $E$ such that
\[
 P(E)>0,\qquad
 \lim\limits_{r\downarrow0}\sup\limits_{\mathbf x\in H}A_r\mathbf1_E(\mathbf x)=0.
\]

By \eqref{eq:weaknorm} and \eqref{intro:euclidean}, for $f\in L^1(\mathbb R^n)$ and $\alpha>0$,
\[
 \bigl|\{\mathbf x\in\mathbb R^n:\mathcal M_nf(\mathbf x)>\alpha\}\bigr|
 \leqslant\frac{\mathsf C_n}{\alpha}\|f\|_{L^1(\mathbb R^n)}.
\]
For every $n\in\mathbb N$, one has $\mathsf C_n<\infty$; see \cite[Chapter I, Theorem 1(b) and Sections 1.5--1.7, pp.~5--10]{SteinSingular1970}. In infinite dimensions, a Vitali cover by balls need not contain a pairwise disjoint subfamily covering almost every point of the original set. Preiss \cite[the theorem on p.~97]{Preiss1979Covering} constructed a counterexample for Gaussian measures. Ti\v{s}er \cite[Theorem 1, p.~3278]{Tiser2003Vitali} proved that every Gaussian measure with infinite-dimensional support on a Hilbert space admits such a cover.

Stein \cite[p.~73, Problem (ii)]{Stein1983HighDimensions} asked whether dimension-free estimates in harmonic analysis admit a natural formulation in infinite dimensions.
For Euclidean balls, Stein and Str\"omberg asked at the beginning of \cite[p.~259, Problem (1)]{SS} whether
\[
 \sup\limits_{n\in\mathbb N}\mathsf C_n<\infty .
\]
Stein raised this question again in his address to the International Congress of Mathematicians; see \cite[Section 5, p.~203, Problem (a)]{Stein1987ICM}.

For the connection between $L^p$ estimates for Euclidean balls and the spherical maximal theorem, see \cite[Theorem 1]{Stein1976Spherical}, \cite[Theorem 13]{Stein1982SquareFunctions}, \cite[Theorems 1 and 2]{Stein1985Variations}, and \cite[Appendix]{SS}. For results on spheres and discrete spheres, see \cite[Section 3, Theorem~A$'$]{SteinWainger1978Curvature} and \cite[p.~190]{MagyarSteinWainger2002}. For maximal, variational, and jump inequalities on $\mathbb R^d$ and $\mathbb Z^d$, see \cite{BourgainMirekSteinWrobel2018,BourgainMirekSteinWrobel2019,BourgainMirekSteinWrobel2020,MirekSteinZorinKranich2020Jumps} and the survey \cite[Sections 1.1--1.2]{BourgainMirekSteinWrobel2021}.

Naor and Tao \cite[Section 1, p.~733]{NaorTao2010}, citing Ti\v{s}er's Gaussian differentiation theorem for $p>1$, discussed the relevance of dimension-free weak-type $(1,1)$ estimates for Euclidean balls to infinite-dimensional problems.

The constant $\mathsf C_n$ in \eqref{intro:euclidean} refers to Lebesgue measure. Let $I_n$ denote the $n\times n$ identity matrix and write
\begin{equation}\label{eq:standard-gauss}
 \gamma_n\triangleq N(\mathbf0,I_n),\qquad n\in\mathbb N.
\end{equation}
If both the ball averages and the measures of their level sets are taken with respect to $\gamma_n$, the optimal weak-type $(1,1)$ constant grows at least exponentially in $n$; see \cite[Theorem 2.3, p.~205]{Aldaz2007GaussianMaximal}.

For Lebesgue measure, Stein and Str\"omberg \cite[Theorem 3, p.~264]{SS} proved that $\mathsf C_n\leqslant Cn$. Men\'arguez and Soria \cite[Theorem 1, p.~343]{MenarguezSoria1992Weak} proved that, for a maximal convolution operator associated with a countable family of nonnegative integrable functions, testing the weak-type $(1,1)$ inequality on finite sums of unit point masses gives the same optimal constant. Melas \cite[equations (1.3)--(1.4), pp.~648--649, and Corollary 1, p.~649]{Melas2003BestConstant} used this discrete characterization to obtain the exact one-dimensional constant
\[
 \mathsf C_1=\frac{11+\sqrt{61}}{12}.
\]
In their preprint \cite[v2, Theorem 1.1, p.~1]{SpectorStockdale2026}, Spector and Stockdale improved the upper bound for Euclidean balls to $\mathsf C_n\leqslant C\sqrt n\log(1+n)$. For cubes with sides parallel to the coordinate axes, the optimal weak-type $(1,1)$ constant tends to infinity with the dimension; see \cite[the theorem on p.~1013]{Aldaz2011Cubes}, \cite[Theorem 1, p.~170]{Aubrun2009Cubes}, and \cite[the theorem in Section 2, p.~908]{IakovlevStromberg2013}.

For $1<p<\infty$, the Ornstein--Uhlenbeck semigroup satisfies an $L^p$ maximal inequality; see \cite[Chapter III, Section 3, maximal theorem, p.~73]{Stein1970}. Sj\"ogren \cite[the theorem on p.~74]{Sjogren1983Mehler} proved the corresponding weak-type $(1,1)$ inequality in every fixed finite dimension. Bogachev \cite[Section 7, equations (7.1), (7.2), and the question following Theorem 7.1, pp.~242--243]{Bogachev2018OU} asked whether, for every $f\in L^1(H,P)$ on an infinite-dimensional Gaussian space, the corresponding semigroup solution converges almost everywhere to its initial value $f$ as $t\downarrow0$, and whether the weak-type $(1,1)$ constants in finite dimensions are uniformly bounded. Theorems \ref{intro:maximal-estimates} and \ref{intro:maximal-equivalence} answer both questions in the affirmative.

Write $\#E$ for the cardinality of a set $E$. Counting eigenvalues with multiplicity, define
\begin{equation}\label{r6:s01:spectral-count}
 M(Q)\triangleq\sup\limits_{t>0}\#\{k\in\mathbb N:t<a_k^2\leqslant2t\}.
\end{equation}

\begin{maintheorem}\label{intro:ae-conditional}
Suppose that the covariance operator $Q$ of $P$ satisfies \eqref{r6:s01:gaussian-setting}. Then the following conditions are equivalent.
\begin{enumerate}[label=\textup{(\roman*)},ref=\textup{(\roman*)}]
 \item\label{main:a:spectral} $M(Q)<\infty$.
 \item\label{main:a:osc} For every $f\in L^1(H,P)$, $\displaystyle\lim\limits_{r\downarrow0}\Omega_rf=0$, $P$-almost everywhere.
 \item\label{main:a:mean} For every $f\in L^1(H,P)$, $\displaystyle\lim\limits_{r\downarrow0}A_rf=f$, $P$-almost everywhere.
 \item\label{main:a:sets} For every $E\in\mathcal B(H)$,
 \[
   \lim\limits_{r\downarrow0}\frac{P(E\cap B(\mathbf x,r))}{P(B(\mathbf x,r))}
    =\mathbf1_E(\mathbf x)\qquad P\text{-almost everywhere}.
 \]
\end{enumerate}
For each fixed $1<p\leqslant\infty$, conditions \ref{main:a:spectral}--\ref{main:a:sets} remain equivalent if $L^1(H,P)$ is replaced by $L^p(H,P)$ in \ref{main:a:osc} and \ref{main:a:mean}.
\end{maintheorem}

For $n\in\mathbb N$, $t>0$, $\mathbf z\in\mathbb R^n$, and $F\in L^1(\mathbb R^n)$, set
\begin{equation}\label{r6:s01:heat-operators}
\begin{gathered}
 h_t(\mathbf{z})\triangleq(2\pi t)^{-\frac{n}{2}}
               \exp\!\left(-\frac{\|\mathbf{z}\|_{\mathbb R^n}^2}{2t}\right),\qquad
 H_tF\triangleq h_t*F,\qquad
 \mathcal H_nF\triangleq\sup\limits_{t>0}H_t|F|,\\
 \mathsf H_n\triangleq\|\mathcal H_n\|_{L^1(\mathbb R^n)\to L^{1,\infty}(\mathbb R^n)},\qquad
 \mathsf K_n\triangleq\left\|\sup\limits_{1\leqslant t\leqslant2}
 H_t|\cdot|\right\|_{L^1(\mathbb R^n)\to L^{1,\infty}(\mathbb R^n)}.
\end{gathered}
\end{equation}
Here the dimension in $h_t$ and $H_t$ is determined by the variable of convolution, and $H_0$ denotes the identity operator.

\begin{maintheorem}\label{intro:maximal-estimates}
There exist absolute constants $C_0,C_1<\infty$ such that, for every $n\in\mathbb N$,
\[
 \mathsf K_n\leqslant\mathsf H_n\leqslant\mathsf C_n
 \leqslant C_0\mathsf K_n\leqslant C_1 .
\]
In particular, for every $F\in L^1(\mathbb R^n)$ and $\alpha>0$,
\[
 \alpha\,|\{\mathbf x\in\mathbb R^n:\mathcal M_nF(\mathbf x)>\alpha\}|
 \leqslant C_1\|F\|_{L^1(\mathbb R^n)}.
\]
\end{maintheorem}

Write $\mathbb Q_+\triangleq\mathbb Q\cap(0,\infty)$. For any finite-valued Borel representative of $f\in L^1(H,P)$, $\mathbf x\in H$, and $t>0$, set
\begin{align}
 \mathcal U_t^Qf(\mathbf x)&\triangleq
 \int_H f(e^{-t}\mathbf x+\sqrt{1-e^{-2t}}\,\mathbf y)\,\mathrm dP(\mathbf y),\label{intro:mehler}\\
 \mathcal U_*^Q f(\mathbf x)&\triangleq\sup\limits_{t\in\mathbb Q_+}\mathcal U_t^Q|f|(\mathbf x).
 \label{r6:s01:ou-maximal}
\end{align}
For nonnegative functions, the integral in \eqref{intro:mehler} is allowed to take the value $+\infty$. For other functions, its value is set to zero at points where the integral is not absolutely convergent. Applying \eqref{intro:mehler} and \eqref{r6:s01:ou-maximal} to the standard Gaussian space $(\mathbb R^n,\gamma_n)$ gives $\mathcal U_t^{I_n}$ and $\mathcal U_*^{I_n}$, respectively.

\begin{maintheorem}\label{intro:maximal-equivalence}
Suppose that the covariance operator $Q$ of $P$ satisfies \eqref{r6:s01:gaussian-setting}. Then
\[
 \|\mathcal U_*^Q\|_{L^1(H,P)\to L^{1,\infty}(H,P)}
 =\sup\limits_{n\geqslant1}
 \|\mathcal U_*^{I_n}\|_{L^1(\gamma_n)\to L^{1,\infty}(\gamma_n)}
 =\sup\limits_{n\geqslant1}\mathsf H_n<\infty .
\]
For any finite-valued Borel representative of $f\in L^1(H,P)$, there is a set $E_f$ of full $P$-measure such that, for every $\mathbf x\in E_f$, the integral in \eqref{intro:mehler} is absolutely convergent for all $t>0$, and
\begin{gather*}
 \sup\limits_{t>0}\mathcal U_t^Q|f|(\mathbf x)=\mathcal U_*^Qf(\mathbf x)<\infty,\\
 \lim\limits_{t\downarrow0}\mathcal U_t^Q\bigl(|f-f(\mathbf x)|\bigr)(\mathbf x)=0,\qquad
 \lim\limits_{t\downarrow0}\mathcal U_t^Qf(\mathbf x)=f(\mathbf x).
\end{gather*}
\end{maintheorem}

Let $\cV$ be a family of open balls in $H$. For $x\in H$, we say that $\cV$ is fine at $x$ if $\inf\limits\{r>0:B(x,r)\in\cV\}=0$.

\begin{maintheorem}\label{intro:covering}
Suppose that the covariance operator $Q$ of $P$ satisfies \eqref{r6:s01:gaussian-setting}. Then $M(Q)<\infty$ if and only if the following assertion holds. If a family $\cV$ of open balls is fine at $P$-almost every point of $H$, then there exist a nonempty set $I\subseteq\mathbb N$, a family $(B_i)_{i\in I}\subseteq\cV$, and weights $(w_i)_{i\in I}\subset(0,\infty)$ such that
\begin{equation}\label{eq:V}
 \sum\limits_{i\in I} w_i\mathbf1_{B_i}=1\quad P\text{-almost everywhere},\qquad
 \sum\limits_{i\in I} w_i\mathbf1_{\overline B_i}\leqslant1\quad\text{everywhere on }H.
\end{equation}
\end{maintheorem}

We briefly explain how the proofs of the four theorems are related. In Sections~\ref{sec:levels} and~\ref{sec:selection} we prove a dimension-free weak-type $(1,1)$ estimate for the heat maximal operator restricted to $1\leqslant t\leqslant2$. In Section~\ref{sec:finite} we compare ball averages with heat averages for products of Lebesgue measure and a Gaussian measure. The case without a Gaussian factor gives Theorem~\ref{intro:maximal-estimates}. In particular, the proof of Theorem~\ref{intro:maximal-estimates} uses only finite-dimensional estimates.
In Section~\ref{sec:balls}, under the condition $M(Q)<\infty$, we use the estimate for product measures to assign weights to finite families of balls. The estimate in Lemma~\ref{lem:finite} gives both the weighted covering in Theorem~\ref{intro:covering} and the local weak-type $(1,1)$ estimates used in the proof of Theorem~\ref{intro:ae-conditional}. We also show that a local weak-type $(1,1)$ estimate for a single Gaussian measure implies a dimension-free weak-type $(1,1)$ estimate for the Euclidean heat maximal operators.
Finally, in Section~\ref{sec:heat-ou} we prove Theorem~\ref{intro:maximal-equivalence} by comparing the Ornstein--Uhlenbeck maximal operator with the Euclidean heat maximal operators.

\section{Notation and preliminaries}\label{sec:pre}

\subsection{Notation and ball averages}
Recall \eqref{r6:s01:gaussian-setting}. Identify $H$ with $\ell^2$ by means of the orthonormal basis $(\mathbf e_i)_{i\in\mathbb N}$. For $x\in H$ and $i,d\in\mathbb N$, write
\begin{equation}\label{eq:coord-base}
 x_i\triangleq\langle x,\mathbf e_i\rangle_H,\qquad
 \pi_d x\triangleq(x_i)_{i=1}^d,\qquad
 P_d\triangleq(\pi_d)_\#P=\bigotimes\limits_{i=1}^d N(0,a_i^2).
\end{equation}
Here $(T_\#\nu)(E)\triangleq\nu(T^{-1}(E))$, where $T$ is a measurable map and $E$ is a measurable subset of its target space. Write $\varphi_d$ for the density of $P_d$ with respect to Lebesgue measure. For $d\in\mathbb N$ and a positive semidefinite $d\times d$ matrix $A$, denote its eigenvalues, counted with multiplicity, by $(\lambda_i(A))_{i=1}^d$. Extending the notation in \eqref{r6:s01:spectral-count}, set
\begin{equation}\label{eq:finite-spectrum}
 M(A)\triangleq\sup\limits_{t>0}\#\{1\le i\le d:t<\lambda_i(A)\le 2t\}.
\end{equation}
Write $\mathbb N_0\triangleq\mathbb N\cup\{0\}$. For $m\in\mathbb N$, set $[m]\triangleq\{1,\ldots,m\}$ and $[0]\triangleq\varnothing$. We use the conventions
\[
 \sum\limits_{i\in\varnothing}u_i\triangleq0,\quad
 \prod\limits_{i\in\varnothing}u_i\triangleq1,\quad
 \inf\limits\varnothing\triangleq+\infty .
\]
The notation $|\cdot|$ denotes the Euclidean norm, the absolute value of a real number, the modulus of a complex number, or Lebesgue measure. For $k\in\mathbb N$ and $R>0$, write $C_R^k\triangleq[-R,R]^k$. For nonempty subsets $E,F$ of a real Hilbert space $X$ and $x\in X$, write
\[
 \dist(E,F)\triangleq\inf\limits_{x\in E,\,y\in F}\|x-y\|_X,\qquad
 \dist(x,F)\triangleq\dist(\{x\},F).
\]
Let $C_b(X)$ and $C_c(X)$ denote the spaces of bounded continuous functions and continuous functions with compact support, respectively. For a positive Borel measure $\nu$, a radius $r>0$ with $0<\nu(B(x,r))<\infty$, and a Borel function $f$ integrable on $B(x,r)$, set
\begin{equation}\label{eq:Dr}
 D_r^\nu f(x)\triangleq\frac{1}{\nu(B(x,r))}
       \int_{B(x,r)} f\,\mathrm d\nu.
\end{equation}
By \eqref{r6:s01:average}, $D_r^P f=A_rf$. For $1\le p\le\infty$, write
\[
 \|T\|_{1\to1,\infty;\nu}\triangleq\|T\|_{L^1(\nu)\to L^{1,\infty}(\nu)},\qquad
 \|f\|_p\triangleq\|f\|_{L^p(\nu)}.
\]
The weak-type constant is defined in \eqref{eq:weaknorm}. We omit $\nu$ when the measure is clear.
All logarithms are natural. Constants $c,C>0$ may change from line to line, and subscripts indicate their dependence. For $u,v\in\mathbb R$, write
\[
 u_+\triangleq\max\limits\{u,0\},\qquad u\wedge v\triangleq\min\limits\{u,v\},\qquad u\vee v\triangleq\max\limits\{u,v\}.
\]
We write $u\lesssim v$ if $u\le Cv$, and $u\asymp v$ if both $u\lesssim v$ and $v\lesssim u$ hold.

For $x\in H$ and $r>0$, \cite[Theorem~3.6.1]{Bogachev1998} and \cite[the discussion following Corollary 9, p.~1074]{BBL2004} give
\begin{equation}\label{eq:gauss-balls}
 \operatorname{supp}P=\overline{Q^{\frac{1}{2}}H}=H,\qquad
 P(B(x,r))>0,\qquad P(\partial B(x,r))=0.
\end{equation}
If $(x_j,r_j)_{j\in\mathbb N}\subset H\times(0,\infty)$ and $(x_j,r_j)\to(x,r)\in H\times(0,\infty)$, then
\[
 |\|y-x_j\|_H-r_j-(\|y-x\|_H-r)|\le\|x_j-x\|_H+|r_j-r|\to0 .
\]
Thus $\ind_{B(x_j,r_j)}(y)\to\ind_{B(x,r)}(y)$ for $y\notin\partial B(x,r)$. By \eqref{eq:gauss-balls} and the dominated convergence theorem, for a real-valued $f\in L^1(P)$ and an open interval $I\subset(0,\infty)$,
\begin{equation}\label{eq:cont-ball}
 \big[(x,r)\mapsto A_r f(x)\big]\in C(H\times(0,\infty)),\qquad
 \sup\limits_{r\in I}A_r f(x)=\sup\limits_{r\in I\cap\mathbb Q}A_r f(x).
\end{equation}

\subsection{The heat and Ornstein--Uhlenbeck semigroups}\label{sub:averages}

Recall \eqref{eq:standard-gauss}. For $0\le\rho\le1$, $z\in\mathbb R^n$, and a nonnegative Borel function or a real-valued Borel function $G\in L^2(\gamma_n)$, set
\begin{equation}\label{eq:vit-Q}
 Q_\rho G(z)\triangleq\int_{\mathbb R^n}
 G\big(\rho z+\sqrt{1-\rho^2}\,w\big)\,\mathrm d\gamma_n(w).
\end{equation}
If $g\in L^2(\mathrm dx)$ and $G\in L^2(\gamma_n)$, then, for every $z\in\mathbb R^n$, the maps $t\mapsto H_tg(z)$ and $t\mapsto Q_{e^{-t}}G(z)$ are continuous on $(0,\infty)$. By \cite[Section 3]{LMP}, in $L^2(\gamma_n)$ one has
\[
 \lim\limits_{t\downarrow0}Q_{e^{-t}}G=G=Q_1G,\qquad
 \lim\limits_{t\to\infty}Q_{e^{-t}}G=\int_{\mathbb R^n}G\,\mathrm d\gamma_n=Q_0G .
\]
By the preceding $L^2(\gamma_n)$ convergence, we may choose sequences of positive rational numbers $t_k\downarrow0$ and $s_k\uparrow\infty$ such that
\[
 Q_{e^{-t_k}}G\to Q_1G,\qquad Q_{e^{-s_k}}G\to Q_0G
 \quad\gamma_n\text{-almost everywhere}.
\]
Together with the continuity of $t\mapsto Q_{e^{-t}}G(z)$ on $(0,\infty)$ and the density of $\mathbb Q_+$ in $(0,\infty)$, this gives
\begin{equation}\label{eq:Q-sup}
 \sup\limits_{0\le\rho\le1}Q_\rho G
 =\sup\limits_{t\in\mathbb Q_+}Q_{e^{-t}}G\quad\gamma_n\text{-almost everywhere}.
\end{equation}

Recall \eqref{eq:vit-Q}. For $0<d<1$ and $x,y\in\mathbb R^n$, the kernel of $Q_d$ with respect to $\gamma_n$ is
\begin{equation}\label{eq:heatkernel}
 \mathcal K_d(x,y)\triangleq \frac{h_{1-d^2}(y-dx)}{h_1(y)}
 =(1-d^2)^{-\frac{n}{2}}\exp\left(\frac{2d\langle x,y\rangle-d^2(|x|^2+|y|^2)}{2(1-d^2)}\right).
\end{equation}

By \eqref{eq:heatkernel}, $\mathcal K_v$ is symmetric. For $0<v,w<1$, we have $w^2(1-v^2)+1-w^2=1-v^2w^2$. Thus, by the convolution identity for Gaussian densities, for $x,y\in\mathbb R^n$ we have
\begin{align}
 \mathcal K_v(x,y)&=\mathcal K_v(y,x),\qquad
 \int_{\mathbb R^n}\mathcal K_v(x,z)\,\mathrm d\gamma_{n}(z)=1,\notag\\
 \int_{\mathbb R^n}\mathcal K_v(x,z)\mathcal K_w(z,y)\,\mathrm d\gamma_{n}(z)
 &=\mathcal K_{vw}(x,y).\label{r7:h-kernel}
\end{align}
In particular, $Q_{e^{-t}}=\mathcal U_t^{I_n}$ is self-adjoint on $L^2(\gamma_n)$ for every $t>0$.

\begin{lemma}\label{lem:monK}
If $j,d\in\mathbb N$ and $1\le j\le d$, then $1\le\mathsf K_j\le\mathsf K_d<\infty$.
\end{lemma}

\begin{proof}
For $k\in[d]$, $R>1$, and $1\le t\le2$, we have
\[
 h_t\le 2^{\frac{d}{2}}h_2\quad\text{on }\mathbb R^d,\qquad
 \inf\limits_{\substack{1\le t\le2\\z\in C_{R-\sqrt R}^k}}
 H_t\ind_{C_R^k}(z)\ge
 b_{R,k}\triangleq\gamma_k(C_{\sqrt{\frac{R}{2}}}^k)\longrightarrow1.
\]
For $0<\lambda<1$ and $b_{R,j}>\lambda$,
\[
 \lambda\left(1-\frac{1}{\sqrt R}\right)^j\le\mathsf K_j,\qquad
 \mathsf K_d\le 2^{\frac{d}{2}}.
\]
Letting $R\to\infty$ and then $\lambda\uparrow1$ gives $\mathsf K_j\ge1$. If $j<d$, then, for $0\le f\in L^1(\mathbb R^j)$, $x\in\mathbb R^j$, and $z\in\mathbb R^{d-j}$, Fubini's theorem gives
\[
 F(x,z)\triangleq f(x)\ind_{C_R^{d-j}}(z),\qquad
 H_tF(x,z)=H_tf(x)H_t\ind_{C_R^{d-j}}(z).
\]
By \eqref{r6:s01:heat-operators}, for every $\lambda>0$,
\[
 \lambda b_{R,d-j}\left(1-\frac{1}{\sqrt R}\right)^{d-j}
 \left|\left\{x:\sup\limits_{1\le t\le2}H_tf(x)>\lambda\right\}\right|
 \le\mathsf K_d\frac{\|F\|_1}{|C_R^{d-j}|}=\mathsf K_d\|f\|_1.
\]
Letting $R\to\infty$ yields $\mathsf K_j\le\mathsf K_d$.
\end{proof}

We shall apply the next lemma twice, first with $I=[1,2]$ and then with $I=(0,\infty)$.

\begin{lemma}\label{lem:mehler-heat}
Let $n\in\mathbb N$, $L>0$, and let $I$ be either $[1,2]$ or $(0,\infty)$. Suppose that for each nonempty finite set $S\subset I\cap\mathbb Q_+$ and all sufficiently small rational $a>0$,
\begin{equation}\label{eq:mehler-test}
 \lambda\gamma_n\left\{x:\max\limits_{s\in S}\mathcal U_{as}^{I_n}g(x)>\lambda\right\}
 \leq L\int_{\mathbb R^n}g\,\mathrm d\gamma_n
\end{equation}
for every $\lambda>0$ and every nonnegative Borel function $g\in L^1(\mathbb R^n,\mathrm dx)$. Then $\mathsf K_n\leq L$ if $I=[1,2]$, and $\mathsf H_n\leq L$ if $I=(0,\infty)$.
\end{lemma}

\begin{proof}
For a nonnegative Borel representative of $F\in L^1(\mathbb R^n,\mathrm dx)$, set $F_a(x)=F(x/\sqrt{2a})$. Fix $s\in S$ and $z\in\mathbb R^n$. By \eqref{intro:mehler},
\[
 \mathcal U_{as}^{I_n}F_a(\sqrt{2a}\,z)
 =\int_{\mathbb R^n}F(y)h_{v_a}(y-e^{-as}z)\,\mathrm dy,
 \qquad v_a=\frac{1-e^{-2as}}{2a}\longrightarrow s .
\]
For small $a$, $v_a\geq s/2$, so the integrand is bounded by $(\pi s)^{-n/2}F(y)$. By dominated convergence, the integral tends to $H_sF(z)$. Take $g=F_a$ in \eqref{eq:mehler-test}, put $x=\sqrt{2a}\,z$, and cancel $(a/\pi)^{n/2}$ to obtain
\[
 \lambda\int_{\mathbb R^n}
 \ind_{\{\max_{s\in S}\mathcal U_{as}^{I_n}F_a(\sqrt{2a}\,z)>\lambda\}}
 e^{-a|z|^2}\,\mathrm dz
 \leq L\int_{\mathbb R^n}F(z)e^{-a|z|^2}\,\mathrm dz .
\]
Where $\max_{s\in S}H_sF(z)>\lambda$, the indicator is $1$ for all sufficiently small $a$. Letting $a\downarrow0$ through rational values and using Fatou's lemma on the left gives
\[
 \lambda\left|\left\{z:\max\limits_{s\in S}H_sF(z)>\lambda\right\}\right|
 \leq L\|F\|_1 .
\]
The same domination on compact subintervals of $(0,\infty)$ gives continuity of $s\mapsto H_sF(z)$. Taking finite sets $S$ increasing to $I\cap\mathbb Q_+$ and using monotone convergence proves the assertion.
\end{proof}

\section{Gaussian level sets}\label{sec:levels}

To obtain a bound for $\mathsf K_d$ independent of $d$, we shall estimate the Gaussian measure of a union of level sets by a sum of integrals of weights.

Let $m\in\mathbb N$. For the Ornstein--Uhlenbeck semigroup on $(\mathbb R^m,\gamma_m)$, write $U_t=\mathcal U_t^{I_m}$. By \eqref{intro:mehler}, for a nonnegative Borel function $g$ on $\mathbb R^m$,
\begin{equation}\label{eq:finite-mehler}
 U_tg(x)=\int_{\mathbb R^m}g(e^{-t}x+\varsigma_t y)\,\mathrm d\gamma_m(y),\qquad
 \varsigma_t\triangleq\sqrt{1-e^{-2t}},\qquad t\geq0.
\end{equation}
In particular, $U_0g=g$. For $N\in\mathbb N$, real-valued Borel functions $V_i$ on $\mathbb R^m$ ($i\in[N]$), and $h\in\mathbb R$, write
\[
 E_i\triangleq\{V_i>0\},\qquad F_h\triangleq\left\{\max\limits_{i\in[N]}V_i>h\right\}.
\]
Given $0<t_1<\cdots<t_N$, let $w_N=S_N=\ind_{E_N}$ and, for $1\leq i<N$, put
\[
 w_i\triangleq\ind_{E_i}(1-U_{t_{i+1}-t_i}S_{i+1}),\qquad
 S_i\triangleq w_i+U_{t_{i+1}-t_i}S_{i+1}.
\]
Thus $S_i=1$ on $E_i$ and $S_i=U_{t_{i+1}-t_i}S_{i+1}$ on $E_i^c$ for $i<N$. Since $U_t$ preserves nonnegativity and $U_t1=1$, induction on $N-i$ gives $0\leq S_i\leq1$ and $0\leq w_i\leq\ind_{E_i}$. The semigroup property \eqref{r7:h-kernel} implies
\begin{equation}\label{eq:ou-weights}
 S_i=\sum\limits_{j=i}^N U_{t_j-t_i}w_j,\qquad
 \sum\limits_{i=1}^N U_{t_i}w_i=U_{t_1}S_1\leq1.
\end{equation}

\begin{theorem}\label{thm:ou-hit}
There are absolute constants $h_0\geq0$ and $C<\infty$ with the following property.
Let $0<a\leq\frac14$ and $a\leq t_1<\cdots<t_N\leq2a$. If
\begin{equation}\label{eq:ou-semiconvex}
x\longmapsto V_i(x)+\frac{|x|^2}{2\varsigma_a^2}
\quad\text{is convex on }\mathbb R^m\quad\text{for every }i\in[N],
\end{equation}
then
\begin{equation}\label{eq:ou-hit}
 \gamma_m(F_{h_0})\leq C\sum\limits_{i=1}^N\int_{\mathbb R^m}w_i\,\mathrm d\gamma_m.
\end{equation}
\end{theorem}

In Section~\ref{sub:boundK} we take $V_i=\log(U_{t_i}g/b)$, where $b>0$ and $g$ is nonnegative with $0<\int_{\mathbb R^m} g\,\mathrm dx<\infty$. Then $E_i=\{U_{t_i}g>b\}$ and $F_{h_0}=\{\max_i U_{t_i}g>be^{h_0}\}$. By \eqref{eq:ou-weights} and the symmetry in \eqref{r7:h-kernel}, $b\sum_i\int_{\mathbb R^m} w_i\,\mathrm d\gamma_m\leq\int_{\mathbb R^m} g\,\mathrm d\gamma_m$.

For the proof of Theorem~\ref{thm:ou-hit} in Section~\ref{sub:proof-hit}, we need a maximal estimate (Lemma~\ref{lem:tube}) and two estimates for intersections of level sets (Lemmas~\ref{lem:rare} and \ref{lem:three}).

\subsection{A maximal estimate on Gaussian product spaces}\label{sub:moments}

The proof of Lemma~\ref{lem:tube} uses the following comparison principle twice.

Let $d\in\mathbb N$ and $A>0$, and write $\mathbf z_i=(z_{i,1},\dots,z_{i,d})\in\mathbb R^d$ for $i=0,1$. For $0\leq t\leq1$, set
\begin{equation}\label{vmod:tube-op}
 R(t)\triangleq A(1-\sqrt t),\qquad
 \mathcal D\triangleq\sum\limits_{j=1}^{d}
 (\partial_{z_{0,j}}+\partial_{z_{1,j}})^2 .
\end{equation}
For vector fields $\mathbf b_0,\mathbf b_1:(0,1)\times\mathbb R^{2d}\to\mathbb R^d$ and a real-valued function $u$ on $(0,1)\times\mathbb R^{2d}$, define
\[
\mathcal L w\triangleq
\partial_t w-\frac{1}{2}\mathcal D w
-\sum\limits_{j=0}^{1}\mathbf b_j\cdot\nabla_{\mathbf z_j}w+uw .
\]

\begin{lemma}\label{lem:tube-comparison}
Let $w\in C_b([0,1]\times\mathbb R^{2d})\cap C^{1,2}((0,1)\times\mathbb R^{2d})$.
Suppose that, for $0<t<1$ and $|\mathbf z_0-\mathbf z_1|<R(t)$,
\[
 \mathcal Lw\geq0,\qquad u\geq0,\qquad |\mathbf b_j|\leq\frac{A}{4\sqrt t}\quad(j=0,1).
\]
If $w(0,\mathbf z_0,\mathbf z_1)\geq0$ whenever $|\mathbf z_0-\mathbf z_1|\leq A$,
then $w(1,\mathbf z,\mathbf z)\geq0$ for every $\mathbf z\in\mathbb R^d$.
\end{lemma}

\begin{proof}
Fix $0<T<1$ and set
\[
 \mathcal O_T\triangleq\{(t,\mathbf z_0,\mathbf z_1)\in[0,T]\times\mathbb R^{2d}:|\mathbf z_0-\mathbf z_1|<R(t)\}.
\]
On $\mathcal O_T$, set
\[
 D_R\triangleq R(t)^2-|\mathbf z_0-\mathbf z_1|^2,\qquad
 B\triangleq e^{(A+4d+2)\sqrt t}(1+|\mathbf z_0|^2+|\mathbf z_1|^2).
\]
Since $\mathcal D(D_R^{-1})=0$, for $0<t\le T$ we obtain
\[
 (\mathcal L-u)(D_R^{-1})
 =\frac{-2RR'-2(\mathbf b_0-\mathbf b_1)\cdot(\mathbf z_0-\mathbf z_1)}{D_R^2}
 \geq\frac{A(R-|\mathbf z_0-\mathbf z_1|)}{\sqrt t\,D_R^2}\geq0 .
\]
For $0<t\le T$, the inequality $|\mathbf z_0|+|\mathbf z_1|\leq1+|\mathbf z_0|^2+|\mathbf z_1|^2$ gives
\[
 (\mathcal L-u)B\geq
 \left(\frac{4d+2}{2\sqrt t}-2d\right)B>0 .
\]
Take $\varepsilon>0$ and write $w_\varepsilon\triangleq w+\varepsilon(B+D_R^{-1})$. Since $w$ is bounded,
\[
 w_\varepsilon(0,\cdot)>0,\qquad
 \lim\limits_{B+D_R^{-1}\to\infty}w_\varepsilon=+\infty.
\]
If $\inf\limits_{\mathcal O_T} w_\varepsilon<0$, then there exists $t_*\in(0,T]$ satisfying
\[
|\mathbf z_0-\mathbf z_1|<R(t_*),\qquad
w_\varepsilon(t_*,\mathbf z_0,\mathbf z_1)=\inf\limits_{\mathcal O_T} w_\varepsilon<0 .
\]
At this minimum point, the following holds, with the left derivative in $t$ when $t_*=T$:
\[
\partial_tw_\varepsilon\le0,\qquad\nabla w_\varepsilon=0,\qquad
\mathcal D w_\varepsilon\ge0,\qquad
0\ge\mathcal Lw_\varepsilon\ge\varepsilon(\mathcal L-u)B>0.
\]
Hence
\[
w(1,\mathbf z,\mathbf z)=\lim\limits_{T\uparrow1}\lim\limits_{\varepsilon\downarrow0}w_\varepsilon(T,\mathbf z,\mathbf z)\ge0,
\]
which completes the proof.
\end{proof}

Let $n,m\in\mathbb N$ and let $\nu=\bigotimes_{j=1}^m\nu_j$ be the product measure on $(\mathbb R^n)^m$, where each $\nu_j$ is a Gaussian measure on $\mathbb R^n$ with $\nu_j(\mathbb R^n)=1$. For $f\in L^1(\nu)$, $z=(z_1,\ldots,z_m)\in(\mathbb R^n)^m$, and $0\leq k\leq m$, put
\begin{equation}\label{eq:coord-avg}
 \mathsf A_k f(z)\triangleq
 \int_{(\mathbb R^n)^{m-k}} f(z_1,\ldots,z_k,y_{k+1},\ldots,y_m)
 \prod\limits_{j=k+1}^m\mathrm d\nu_j(y_j).
\end{equation}
Thus $\mathsf A_0 f=\int_{(\mathbb R^n)^m} f\,\mathrm d\nu$ and $\mathsf A_m f=f$. If $f,g\in L^1(\nu)$ and $g>0$ almost everywhere, then for $b>0$,
\begin{equation}\label{eq:product-max}
 (g\nu)\left\{\max\limits_{0\leq k\leq m}\frac{|\mathsf A_k f|}{\mathsf A_k g}>b\right\}
 \leq\frac{1}{b}\int_{(\mathbb R^n)^m} |f|\,\mathrm d\nu .
\end{equation}
Indeed, let $D_k$ be the set where $|\mathsf A_k f|>b\mathsf A_k g$ and $|\mathsf A_j f|\leq b\mathsf A_j g$ for $0\leq j<k$. Since $D_k$ depends only on the first $k$ coordinates, Fubini's theorem gives
\[
 b\int_{D_k}g\,\mathrm d\nu=b\int_{D_k}\mathsf A_k g\,\mathrm d\nu
 \leq\int_{D_k}|\mathsf A_k f|\,\mathrm d\nu
 \leq\int_{D_k}\mathsf A_k |f|\,\mathrm d\nu=\int_{D_k}|f|\,\mathrm d\nu .
\]
Summing over the disjoint sets $D_k$ proves \eqref{eq:product-max}.

For the next lemma take $\nu_j=\gamma_n$ for all $j$, so that $\nu=\gamma_{nm}$. Fix $\mathbf x\in\mathbb R^n$ and $0\leq\tau_0<\cdots<\tau_m=1$, and set $r\triangleq1-\tau_0$. For $\mathbf z=(\mathbf z_j)_{j=1}^m\in(\mathbb R^n)^m$, put
\begin{equation}\label{vmod:increments}
 \mathbf X_{\tau_k}(\mathbf z)\triangleq\mathbf x+
 \sum\limits_{j=1}^k\sqrt{\tau_j-\tau_{j-1}}\,\mathbf z_j,\qquad 0\leq k\leq m.
\end{equation}
Write $\|f\|_q\triangleq(\int_{(\mathbb R^n)^m} |f|^q\,\mathrm d\gamma_{nm})^{\frac{1}{q}}$ for $q>0$.
For $0<p<e^{-1}$, set
\[
 q_0\triangleq\frac{9}{10},\quad q_1\triangleq\frac{9}{5},\quad
 \theta_0\triangleq\frac{1}{3},\quad\theta_1\triangleq\frac{2}{3},\quad
 s\triangleq\frac{3}{2},\quad L\triangleq\log\frac{1}{p},\quad R\triangleq L^{90}.
\]
Let $\mathcal I$ be a nonempty finite set. For each $v\in\mathcal I$, take $k_v\in\{0,\ldots,m-1\}$, a function $V_v$ on $\mathbb R^n$, and an integrable Borel function $b_v$ on $(\mathbb R^n)^m$. Write
\[
 t_v\triangleq\tau_{k_v},\qquad M\triangleq\max\limits_{v\in\mathcal I}\mathsf A_{k_v}b_v.
\]

\begin{lemma}\label{lem:tube}
Suppose that, for every $v\in\mathcal I$, either $V_v\equiv-\infty$ or $V_v$ is finite on $\mathbb R^n$ and
$V_v+\frac{|\cdot|^2}{2}$ is convex. Let $h,h'\in\mathbb R$, and let $D$ be a Borel function on $(\mathbb R^n)^m$. Assume that
\begin{equation}\label{vmod:tube-gap}
 h-h'\geq256rL,\qquad 0\leq b_v\leq1,\qquad
 0\leq D\leq2,\qquad \int_{(\mathbb R^n)^m} D\,\mathrm d\gamma_{nm}\leq p^{1+\frac{1}{10}}.
\end{equation}
Suppose that, for every $v\in\mathcal I$ and $a\in\{h,h'\}$,
\begin{equation}\label{vmod:tube-close}
 \left|b_v-\mathbf 1_{\{V_v(\mathbf X_1)>a\}}\right|\leq D.
\end{equation}
There exist absolute constants $C<\infty$ and $p_0\in(0,e^{-1})$ such that, whenever $0<p<p_0$ and $\|M\|_{q_1}\leq pR^{\frac{1}{8}}$,
\begin{equation}\label{eq:moment-tube}
 \|M\|_s\leq C\|M\|_{q_0}^{\theta_0}\|M\|_{q_1}^{\theta_1}
       +\frac{Cp}{R}.
\end{equation}
\end{lemma}

\begin{proof}
For $x,a,b,c\in\mathbb R$ with $b\le c$, write
\begin{equation}\label{vnew:phi}
 \varphi(x)\triangleq\frac{e^{-\frac{x^2}{2}}}{\sqrt{2\pi}},\qquad
 \Phi(x)\triangleq\int_{-\infty}^x\varphi(y)\,\mathrm dy,\qquad
 [a]_b^c\triangleq\min\limits\{c,\max\limits\{a,b\}\}.
\end{equation}
Recall \eqref{r6:s01:heat-operators}. For $d\in\mathbb N$, a Borel function $f\colon\mathbb R^d\to(0,1)$, $t>0$, and $\mathbf z,\mathbf h\in\mathbb R^d$, set $U(t,\mathbf z)\triangleq\Phi^{-1}(H_tf(\mathbf z))$. Using
\[
 H_t f(\mathbf z)=\gamma_{d+1}
 \{(\mathbf y,v):v\le\Phi^{-1}(f(\mathbf z+\sqrt t\,\mathbf y))\},
\]
together with the Gaussian shift inequality and $\varphi(U)\le\Phi(U)\sqrt{2\log\frac{1}{\Phi(U)}}$ \cite[Sections 1 and 3]{BCF}, we obtain
\begin{equation}\label{eq:tube-shift}
 |U(t,\mathbf z+\mathbf h)-U(t,\mathbf z)|\le\frac{|\mathbf h|}{\sqrt t},
 \qquad
 \left|\nabla\log H_t f\right|\le\frac{\varphi(U)}{\sqrt t\,\Phi(U)}
 \le\sqrt{\frac{-2\log H_t f}{t}}.
\end{equation}

\proofstep
Fix $v\in\mathcal I$. For $0<\sigma\le r$, $a\in\mathbb R$, and $\mathbf y,\mathbf y_0,\mathbf y_1\in\mathbb R^n$, write
\begin{equation}\label{vmod:tube-Q}
 Q_a(\mathbf y)\triangleq H_\sigma\mathbf1_{\{V_v>a\}}(\mathbf y),\qquad
 \mathbf y_*\triangleq\theta_0\mathbf y_0+\theta_1\mathbf y_1,\qquad \delta\triangleq h-h'.
\end{equation}
If, for $j\in\{0,1\}$,
\[
 |\mathbf y_0-\mathbf y_1|^2\leq rL,\qquad
 Q_{h'}(\mathbf y_j)\leq\beta_j,\qquad
 pR^{-8}\leq\beta_j\leq pR^{40},
\]
then
\begin{equation}\label{eq:tube-pointwise}
 Q_h(\mathbf y_*)\leq C\beta_0^{\theta_0}\beta_1^{\theta_1}.
\end{equation}
If $V_v\equiv-\infty$, then $Q_h=0$. Otherwise, $V_v$ is continuous by \cite[Theorem 10.1]{Rockafellar1970}. Take $M_0\triangleq2\sqrt L$. For $\mathbf z\in\mathbb R^n$ and $j\in\{0,1\}$, set
\begin{align*}
 v_j(\mathbf z)&\triangleq
M_0-6M_0\left[\frac{8(V_v(\mathbf y_j+\sqrt\sigma\,\mathbf z)-h')}{\delta}\right]_0^1
 ,\\
 v_*(\mathbf z)&\triangleq
M_0-2M_0\left[1+\frac{8(V_v(\mathbf y_*+\sqrt\sigma\,\mathbf z)-h)}{\delta}\right]_0^1 .
\end{align*}
Then $v_0,v_1,v_*\in C_b(\mathbb R^n)$. In what follows, for $\mathbf z_0,\mathbf z_1$ in the same Euclidean space, we always write $\mathbf z_*\triangleq\theta_0\mathbf z_0+\theta_1\mathbf z_1$.
If $\mathbf z_0,\mathbf z_1\in\mathbb R^n$ and $|\mathbf z_0-\mathbf z_1|\leq20M_0$, then
\begin{equation}\label{eq:tube-initial}
 v_*(\mathbf z_*)\geq\theta_0v_0(\mathbf z_0)+\theta_1v_1(\mathbf z_1).
\end{equation}
Indeed, if $v_j(\mathbf z_j)=-5M_0$ for some $j\in\{0,1\}$, then
\[
 \sum\limits_{k=0}^1\theta_kv_k(\mathbf z_k)
 \le(1-6\theta_j)M_0\le-M_0\le v_*(\mathbf z_*).
\]
Otherwise, for $j\in\{0,1\}$, set $\mathbf w_j\triangleq\mathbf y_j+\sqrt\sigma\,\mathbf z_j$. Then
$V_v(\mathbf w_j)<h'+\frac{\delta}{8}$. By the convexity of $V_v+\frac{|\cdot|^2}{2}$ and by \eqref{vmod:tube-gap},
\begin{align*}
 V_v(\mathbf y_*+\sqrt\sigma\,\mathbf z_*)
 &\leq\sum\limits_{j=0}^1\theta_j V_v(\mathbf w_j)
       +\frac{\theta_0\theta_1}{2}|\mathbf w_0-\mathbf w_1|^2\\
 &\leq h'+\frac{\delta}{8}+\frac{r}{9}(\sqrt L+20M_0)^2\\
 &=h'+\frac{\delta}{8}+\frac{41^2}{9}rL
 \leq h'+\frac{\delta}{8}+192rL\leq h-\frac{\delta}{8}.
\end{align*}
In this case, $v_*(\mathbf z_*)=M_0$, so \eqref{eq:tube-initial} holds.

For $a\in\{0,1,*\}$, $t\ge0$, and $\mathbf z\in\mathbb R^n$, set
\[
 u_a(t,\mathbf z)\triangleq\Phi^{-1}\!\left(H_t(\Phi\circ v_a)(\mathbf z)\right).
\]
By \cite[p.~664, equation (1)]{Borell2003Ehrhard} and \eqref{eq:tube-shift}, for $t>0$,
\[
 |u_a|\le5M_0,\qquad
 \partial_t u_a=\frac{1}{2}\Delta u_a-\frac{1}{2}u_a|\nabla u_a|^2,\qquad
 |\nabla u_a|\le\frac{1}{\sqrt t}.
\]

Recall $\mathcal D$ from \eqref{vmod:tube-op}, and take $d=n$. For $a\in\{0,1,*\}$, write $\mathbf g_a\triangleq\nabla u_a(t,\mathbf z_a)$ and $w\triangleq u_*(t,\mathbf z_*)-\sum\limits_{j=0}^1\theta_j u_j(t,\mathbf z_j)$.
Since $\theta_0+\theta_1=1$, for $j\in\{0,1\}$ we have
\[
 \mathcal Dw=\Delta u_*-\sum\limits_{j=0}^1\theta_j\Delta u_j,\qquad
 \nabla_{\mathbf z_j}w=\theta_j(\mathbf g_*-\mathbf g_j).
\]
Therefore,
\[
 (\partial_t-\frac{1}{2}\mathcal D)w
 =-\frac{1}{2}|\mathbf g_*|^2 w
 -\frac{1}{2}\sum\limits_{j=0}^1u_j(\mathbf g_*+\mathbf g_j)\cdot\nabla_{\mathbf z_j} w.
\]
For $j\in\{0,1\}$, set
\[
 \mathbf b_j=-\frac{u_j}{2}(\mathbf g_*+\mathbf g_j),\qquad
 |\mathbf b_j|\le\frac{5M_0}{\sqrt t},\qquad u=\frac{|\mathbf g_*|^2}{2}\ge0.
\]
Taking $A=20M_0$, Lemma~\ref{lem:tube-comparison} and \eqref{eq:tube-initial} give
\[
 u_*(1,\mathbf0)\geq\sum\limits_{j=0}^1\theta_j u_j(1,\mathbf0).
\]
For sufficiently small $p$, set $\zeta_j\triangleq\Phi^{-1}(\beta_j+p^2)$ for $j\in\{0,1\}$.
If $V_v(\mathbf y_j+\sqrt\sigma\,\mathbf z)\le h'$, then $v_j(\mathbf z)=M_0$. If $V_v(\mathbf y_*+\sqrt\sigma\,\mathbf z)>h$, then $v_*(\mathbf z)=-M_0$.
Moreover, \cite[Proposition 2.1.2]{Vershynin2018} gives
\[
 \Phi(-M_0)\le e^{-\frac{M_0^2}{2}}=p^2 .
\]
Combining this with \eqref{vmod:tube-Q}, we obtain
\begin{align*}
 \Phi(u_j(1,\mathbf0))&\geq1-\beta_j-p^2=\Phi(-\zeta_j),\\
 1-Q_h(\mathbf y_*)+p^2&\geq\Phi(u_*(1,\mathbf0))
 \geq\Phi(-\theta_0\zeta_0-\theta_1\zeta_1).
\end{align*}
In particular,
\[
 Q_h(\mathbf y_*)\leq p^2+\Phi(\theta_0\zeta_0+\theta_1\zeta_1).
\]
By \cite[Proposition 2.1.2]{Vershynin2018}, when $L\ge2$ and $z\le-\sqrt L$,
\[
 \Phi(-\sqrt L)\ge\frac{\varphi(\sqrt L)}{2\sqrt L},\qquad
 (\log\Phi)'(z)=\frac{\varphi(z)}{\Phi(z)}\ge |z|\ge\sqrt L.
\]
Since $pR^{40}+p^2=o(\frac{e^{-\frac{L}{2}}}{\sqrt L})$, we have $\max\limits_{j=0,1}\zeta_j\le-\sqrt L$ for sufficiently small $p$. Hence
\[
|\zeta_0-\zeta_1|\le \frac{1}{\sqrt L}\log\frac{pR^{40}+p^2}{pR^{-8}+p^2}
 \le\frac{48\log R}{\sqrt L}=o(1).
\]
Moreover,
\[
 e^{\frac{z^2}{2}}\Phi(z)=\frac{1}{\sqrt{2\pi}}\int_0^\infty e^{zu-\frac{u^2}{2}}\,\mathrm du
\]
and H\"older's inequality show that $\log\Phi(z)+\frac{z^2}{2}$ is convex. Thus
\[
 \Phi(\theta_0\zeta_0+\theta_1\zeta_1)
 \leq e^{\theta_0\theta_1\frac{(\zeta_0-\zeta_1)^2}{2}}
 \prod\limits_{j=0}^1(\beta_j+p^2)^{\theta_j}.
\]
Since $p^2=o(pR^{-8})$, this proves \eqref{eq:tube-pointwise}.

\proofstep
For $v\in\mathcal I$, put $T_v\mathbf z\triangleq\mathbf X_{t_v}(\mathbf z)-\mathbf x$. By \eqref{vmod:increments} and the Cauchy--Schwarz inequality,
\[
 |T_v\mathbf z|\leq\sqrt{t_v-\tau_0}\,|\mathbf z|\leq\sqrt r\,|\mathbf z|.
\]
Since $\sum_{j=k_v+1}^m(\tau_j-\tau_{j-1})=1-t_v$, successive integration in \eqref{eq:coord-avg} and the convolution identity for the heat kernels give, for $a\in\{h,h'\}$,
\begin{equation}\label{vmod:tube-Z}
 Z_a(\mathbf z)\triangleq
 \max\limits_{v\in\mathcal I}\mathsf A_{k_v}\ind_{\{V_v(\mathbf X_1)>a\}}(\mathbf z)
 =\max\limits_{v\in\mathcal I} H_{1-t_v}\ind_{\{V_v>a\}}(\mathbf x+T_v\mathbf z).
\end{equation}
On $(\mathbb R^{nm},\gamma_{nm})$, set, as in \eqref{vnew:phi},
\begin{equation}\label{vmod:tube-FG}
 F\triangleq\left[\frac{Z_{h'}}{p}\right]_{R^{-8}}^{R^{40}},\qquad
 G\triangleq\left[\frac{Z_h}{p}\right]_{R^{-8}}^{R^8}.
\end{equation}
For $\mathbf z_0,\mathbf z_1\in\mathbb R^{nm}$ with $|\mathbf z_0-\mathbf z_1|\leq\sqrt L$, we have
\begin{equation}\label{eq:tube-product}
 G(\mathbf z_*)\leq C F(\mathbf z_0)^{\theta_0} F(\mathbf z_1)^{\theta_1}.
\end{equation}
If $F(\mathbf z_j)=R^{40}$ for some $j\in\{0,1\}$, then $\prod\limits_{j=0}^1 F(\mathbf z_j)^{\theta_j}\ge R^{\frac{40}{3}-\frac{16}{3}}=R^8\ge G(\mathbf z_*)$.
Otherwise, for $v\in\mathcal I$ and $j\in\{0,1\}$, take $\mathbf y_j=\mathbf x+T_v\mathbf z_j$ and $\sigma=1-t_v$ in \eqref{vmod:tube-Q},
and take $\beta_j= pF(\mathbf z_j)$. Then
\[
 |\mathbf y_0-\mathbf y_1|\le\sqrt{rL},\qquad
 Q_{h'}(\mathbf y_j)\le Z_{h'}(\mathbf z_j)\le\beta_j .
\]
Taking the constant $C\ge1$ in \eqref{eq:tube-pointwise}, \eqref{vmod:tube-FG} gives
\[
 \begin{aligned}
 G(\mathbf z_*)&\le\max\limits\left\{R^{-8},\frac{Z_h(\mathbf z_*)}{p}\right\}\\
 &\le\max\limits\left\{R^{-8},C\prod\limits_{j=0}^1 F(\mathbf z_j)^{\theta_j}\right\}
 = C\prod\limits_{j=0}^1 F(\mathbf z_j)^{\theta_j}.
 \end{aligned}
\]

For $t\ge0$, $\mathbf z\in\mathbb R^{nm}$, and $j\in\{0,1\}$, set
\[
 W_j(t,\mathbf z)\triangleq\frac{1}{q_j}\log H_t(F^{q_j})(\mathbf z),\qquad
 W_*(t,\mathbf z)\triangleq\frac{1}{s}\log H_t(G^s)(\mathbf z).
\]
For $(W,J,q)\in\{(W_0,F,q_0),(W_1,F,q_1),(W_*,G,s)\}$ and $t>0$, take in \eqref{eq:tube-shift}
$f=(\frac{J}{R^{40}+\delta'})^q$ and let $\delta'\downarrow0$. Using the heat equation and $R^{-8}\le J\le R^{40}$, we obtain
\[
 \partial_t W=\frac{1}{2}\Delta W+\frac{q}{2}|\nabla W|^2,\qquad
 |\nabla W|\le
 \sqrt{\frac{2\log(\frac{R^{40q}}{H_t(J^{q})})}{q^2 t}}
 \le\sqrt{\frac{96\log R}{q t}}.
\]

Take the constant $C\geq1$ in \eqref{eq:tube-product} and, for $a\in\{0,1,*\}$, set
\[
 w\triangleq\log C+\sum\limits_{j=0}^1\theta_jW_j(t,\mathbf z_j)-W_*(t,\mathbf z_*),
 \qquad \mathbf G_a\triangleq\nabla W_a(t,\mathbf z_a).
\]
Take $d=nm$ in \eqref{vmod:tube-op}. Since $s=\theta_0q_0+\theta_1q_1$,
\begin{equation*}
 (\partial_t-\frac{1}{2}\mathcal D)w=\frac{1}{2}\sum\limits_{j=0}^1\theta_jq_j(|\mathbf G_j|^2-|\mathbf G_*|^2)=\frac{1}{2}\sum\limits_{j=0}^1 q_j(\mathbf G_j+\mathbf G_*)\cdot\nabla_{\mathbf z_j}w .
\end{equation*}
Since $\log R=90\log L=o(L)$, for sufficiently small $p$, $j\in\{0,1\}$, and $t>0$,
\[
 \frac{q_j}{2}|\mathbf G_j+\mathbf G_*|\leq
 20\sqrt{\frac{\log R}{t}}\leq\frac{\sqrt L}{4\sqrt t}.
\]
Since $1-t_v>0$, the functions $F,G$ are bounded and continuous. Thus, for $J\in\{F,G\}$ and $q>0$,
\[
 \lim\limits_{\substack{t\downarrow0\\\mathbf y\to\mathbf z}}
 H_t(J^q)(\mathbf y)=J^q(\mathbf z).
\]
It follows that $W_0,W_1,W_*$ extend continuously to $t=0$, with initial values $\log F,\log F,\log G$, respectively.
Applying Lemma~\ref{lem:tube-comparison} with $A=\sqrt L$ and $u=0$, we obtain from \eqref{eq:tube-product}
\[
 0\le w(1,\mathbf0,\mathbf0)=\log C+
 \sum\limits_{j=0}^{1}\theta_j\log\|F\|_{q_j}-\log\|G\|_s,
\]
that is,
\begin{equation}\label{eq:tube-reverse}
 \|G\|_s\leq C\|F\|_{q_0}^{\theta_0}\|F\|_{q_1}^{\theta_1}.
\end{equation}

\proofstep
Set $Y\triangleq M/p$. By \eqref{vmod:tube-close} and \eqref{vmod:tube-Z}, for $a\in\{h,h'\}$,
\[
 \left|\frac{Z_a}{p}-Y\right|
 \leq\frac{1}{p}\max\limits_{v\in\mathcal I}
 \mathsf A_{k_v}\big|\ind_{\{V_v(\mathbf X_1)>a\}}-b_v\big|
 \leq\frac{1}{p}\max\limits_{0\leq k\leq m}\mathsf A_k D .
\]
Taking $f=D$, $g=1$ and $b=pu$ in \eqref{eq:product-max} and using \eqref{vmod:tube-gap}, we obtain, for $u>0$,
\[
 \gamma_{nm}\left\{\left|\frac{Z_a}{p}-Y\right|>u\right\}
 \leq\frac{1}{pu}\int_{(\mathbb R^n)^m} D\,\mathrm d\gamma_{nm}\leq\frac{p^{\frac{1}{10}}}{u}.
\]
For $(J,b,a)\in\{(F,40,h'),(G,8,h)\}$, we have
\[
 \left|J-[Y]_{R^{-8}}^{R^b}\right|
 \le\min\limits\left\{R^b,\left|\frac{Z_a}{p}-Y\right|\right\}
 \le R^{-8}+R^b\mathbf1_{\{|\frac{Z_a}{p}-Y|>R^{-8}\}}.
\]
Consequently,
\[
 \left\|J-[Y]_{R^{-8}}^{R^b}\right\|_{q_1}
 \leq R^{-8}+R^b(p^{\frac{1}{10}}R^8)^{\frac{1}{q_1}}\leq 2R^{-8}.
\]
Moreover, $\|M\|_{q_1}\le p R^{\frac{1}{8}}$ gives
\[
 \|Y\mathbf1_{\{Y>R^8\}}\|_s^s
 \leq R^{-8(q_1-s)}\|Y\|_{q_1}^{q_1}
 \leq R^{-2}\leq R^{-s}.
\]
Since $s<q_1$ and $(a+b)^{q_0}\le a^{q_0}+b^{q_0}$ for $a,b\ge0$,
\begin{align}
 \|Y\|_s&\le\|G\|_s+2R^{-8}+\|Y\mathbf1_{\{Y>R^8\}}\|_s\le\|G\|_s+3R^{-1},\notag\\
 \|F\|_{q_0}^{q_0}&\le\|[Y]_{R^{-8}}^{R^{40}}\|_{q_0}^{q_0}+(2R^{-8})^{q_0}
 \le \|Y\|_{q_0}^{q_0}+C R^{-8q_0},\notag\\
 \|F\|_{q_1}&\le\|[Y]_{R^{-8}}^{R^{40}}\|_{q_1}+2R^{-8}\le \|Y\|_{q_1}+3R^{-8}.\label{vmod:tube-norms}
\end{align}
Substituting \eqref{vmod:tube-norms} into \eqref{eq:tube-reverse} and using $\|Y\|_{q_0}\le\|Y\|_{q_1}\leq R^{\frac{1}{8}}$, we obtain
\begin{align*}
 \|Y\|_s
 &\leq C(\|Y\|_{q_0}+R^{-8})^{\theta_0}(\|Y\|_{q_1}+R^{-8})^{\theta_1}+3R^{-1}\\
 &\leq C \|Y\|_{q_0}^{\theta_0}\|Y\|_{q_1}^{\theta_1}
       +C\sum\limits_{j=0}^1 R^{-8\theta_j+\frac{1}{8}}+C R^{-1}\\
 &\leq C \|Y\|_{q_0}^{\theta_0}\|Y\|_{q_1}^{\theta_1}+C R^{-1}.
\end{align*}
Multiplying both sides by $p$ proves \eqref{eq:moment-tube}.
\end{proof}

\subsection{Triangular changes of variables}\label{sub:triangular}

Let $n,N\in\mathbb N$ and take a partition $\Pi\triangleq\{0=t_0<t_1<\cdots<t_N=1\}$. For $z=(z_j)_{j=1}^N\in(\mathbb R^n)^N$, $1\le j\le N$, and $t\in\Pi$, put
\begin{equation}\label{vnew:partition}
 \Delta_j\triangleq t_j-t_{j-1},\quad
 \nu_j\triangleq N(0,\Delta_j I_n),\quad
 \gamma\triangleq\bigotimes\limits_{j=1}^N\nu_j,\quad
 B_t(z)\triangleq\sum\limits_{1\le j\le N,\ t_j\le t}z_j .
\end{equation}
For $P\in L^1(\gamma)$, use \eqref{eq:coord-avg} with the above measures $\nu_j$, and write
\begin{equation}\label{vmod:prefix}
 P(t_k,z)\triangleq\mathsf A_kP(z),\quad 0\leq k\leq N,\qquad
 z_{<j}\triangleq(z_1,\ldots,z_{j-1}),\quad 1\leq j\leq N.
\end{equation}
Thus $P(t_k,z)$ is obtained by integrating $P$ in $z_{k+1},\ldots,z_N$. A density is a nonnegative function $P$ with $\int_{(\mathbb R^n)^N} P\,\mathrm d\gamma=1$. For densities $P,Q$ with $Q>0$ almost everywhere, take $f=P-\theta Q$ and $g=Q$ in \eqref{eq:product-max}. By \eqref{vmod:prefix}, for $\theta=0,1$ and $b>0$ we obtain
\begin{equation}\label{rare:prefix}
 (Q\gamma)\left\{\max\limits_{t\in\Pi}\left|\frac{P(t,\cdot)}{Q(t,\cdot)}-\theta\right|>b\right\}
 \leq\frac{1}{b}\int_{(\mathbb R^n)^N} |P-\theta Q|\,\mathrm d\gamma .
\end{equation}

We call $u(z)=(u_j(z_{<j}))_{j=1}^N$ a triangular map if each $u_j$ is a bounded Borel function from $(\mathbb R^n)^{j-1}$ to $\mathbb R^n$. Here $z_{<1}$ is the empty tuple and $u_1$ is constant. For $L>0$, $t\in\Pi$, $1\le j\le N$, and $u,v\in(\mathbb R^n)^N$, or for pointwise values of triangular maps $u,v$, write
\begin{equation}\label{rare:ops}
\begin{aligned}
 \langle u,v\rangle&\triangleq\sum\limits_{j=1}^N\Delta_j u_j\cdot v_j,\qquad
 \|u\|^2\triangleq\langle u,u\rangle,\qquad
 u_{\le t}\triangleq(u_j\mathbf 1_{\{t_j\le t\}})_{j=1}^N,\\
 (T_uz)_j&\triangleq z_j+\sqrt{2L}\,\Delta_j u_j,\qquad
 \mathcal D(u)\triangleq\sqrt{2L}\sum\limits_{j=1}^N\Delta_j u_j,\\
 \beta_z(u)&\triangleq\sqrt{\frac{2}{L}}\sum\limits_{j=1}^N u_j\cdot z_j,\qquad
 F_z(u)\triangleq\|u\|^2+\beta_z(u).
\end{aligned}
\end{equation}
A triangular map $u$ determines the map $T_u:z\mapsto T_{u(z)}z$. Write $P_u\triangleq\frac{\mathrm d((T_u)_\#\gamma)}{\mathrm d\gamma}$. We use the strictly positive Borel version of $P_u$ given in the proof of Lemma~\ref{rare:tri}. For a triangular map $u$, $\alpha\in\mathbb R$, and $t\in\Pi$, set
\[
 W_t\triangleq\exp\{L[\alpha\beta_z(u_{\le t})-\alpha^2\|u_{\le t}\|^2]\}.
\]

\begin{lemma}\label{rare:tri}
For a triangular map $u$, the map $T_u$ is a Borel bijection. Its inverse and finite compositions have the same form as in \eqref{rare:ops}. For $t\in\Pi$ and a Borel set $A\subseteq(\mathbb R^n)^N$, we have
\begin{equation}\label{rare:change}
 \log P_u(t,T_uz)=L F_z(u_{\le t}),\qquad
 \gamma(T_u A)=\int_A e^{-L F_z(u)}\,\mathrm d\gamma(z).
\end{equation}
In particular, for $a\in\mathbb R$,
\begin{equation}\label{rare:exclude}
 \int_{(\mathbb R^n)^N} P_u\log P_u\,\mathrm d\gamma=L\int_{(\mathbb R^n)^N}\|u\|^2\,\mathrm d\gamma,\qquad
 \gamma\{T_u z\in A,\ F_z(u)\le a\}\le e^{La}\gamma(A)
 .
\end{equation}
For $\alpha,b\in\mathbb R$ and $d,R>0$, we have
\begin{equation}\label{rare:exp}
 \gamma\{\max\limits_{t\in\Pi} W_t>e^b\}\le e^{-b},\qquad
 \gamma\{|\beta_z(u)|>d,\ \|u\|^2\le R\}
 \le 2e^{-\frac{Ld^2}{4R}}.
\end{equation}
\end{lemma}
\begin{proof}
For $y=T_uz$, the triangular form of \eqref{rare:ops} gives, for $1\le j\le N$,
\[
 z_j=y_j-\sqrt{2L}\,\Delta_j u_j(z_{<j}),\qquad
 T_u^{-1}=T_{-u\circ T_u^{-1}},\qquad
 T_vT_u=T_{u+v\circ T_u}.
\]
Thus $z_{<j}$ is a Borel function of $y_{<j}$. For $z=T_u^{-1}y$, successive translations of the coordinates and the ratios of the Gaussian densities give
\[
 P_u(y)=\prod\limits_{j=1}^N
 \exp\left(\sqrt{2L}\,u_j(z_{<j})\cdot y_j-L\Delta_j|u_j(z_{<j})|^2\right).
\]
For each fixed $y_{<j}$, the $j$th factor has integral one with respect to $\nu_j$. Thus, by \eqref{vmod:prefix}, integrating successively in $y_N,\ldots,y_{k+1}$ gives $P_u(t_k,y)$ as the product of the first $k$ factors, with the empty product equal to one. Taking $t=t_k$ and $y=T_uz$, we obtain
\begin{align*}
 \log P_u(t,T_u z)
 &=\sum\limits_{1\le j\le N,\ t_j\le t}\frac{|z_j+\sqrt{2L}\,\Delta_j u_j|^2-|z_j|^2}{2\Delta_j}
 =L F_z(u_{\le t}),\\
 \gamma(T_u A)&=\int_{T_u A} \frac{1}{P_u}\,\mathrm d((T_u)_\#\gamma)
 =\int_A e^{-L F_z(u)}\,\mathrm d\gamma(z).
\end{align*}
Since $u_j$ depends only on $z_{<j}$ and $\int_{\mathbb R^n} z_j\,\mathrm d\nu_j(z_j)=0$, we have $\int_{(\mathbb R^n)^N}\beta_z(u)\,\mathrm d\gamma(z)=0$. Thus \eqref{rare:change} gives
\begin{align*}
 \int_{(\mathbb R^n)^N} P_u\log P_u\,\mathrm d\gamma&=\int_{(\mathbb R^n)^N}\log P_u(T_uz)\,\mathrm d\gamma(z)=L\int_{(\mathbb R^n)^N}\|u\|^2\,\mathrm d\gamma,\\
 \gamma(A)&=\int_{T_u^{-1}A}e^{-LF_z(u)}\,\mathrm d\gamma
 \ge e^{-La}\gamma\{T_uz\in A,\ F_z(u)\le a\}.
\end{align*}

For fixed $z_{<j}$, completing the square gives
\[
 \int_{\mathbb R^n} W_{t_j}\,\mathrm d\nu_j(z_j)
 =W_{t_{j-1}}e^{-\alpha^2 L\Delta_j|u_j|^2}
 \int_{\mathbb R^n} e^{\alpha\sqrt{2L}\,u_j\cdot z_j}\,\mathrm d\nu_j(z_j)=W_{t_{j-1}}.
\]
Integrating successively in $z_N,\ldots,z_{k+1}$ gives $\mathsf A_k W_1=W_{t_k}$. In particular, $\int_{(\mathbb R^n)^N} W_1\,\mathrm d\gamma=W_0=1$. The first inequality in \eqref{rare:exp} follows from \eqref{eq:product-max} with $f=W_1$ and $g=1$. For the second, take $\alpha=d/(2R)$ and $\alpha=-d/(2R)$ in turn and use
\[
 \{\pm\beta_z(u)>d,\ \|u\|^2\le R\}
 \subseteq\left\{W_1>\exp\left(\frac{Ld^2}{4R}\right)\right\}.\qedhere
\]
\end{proof}

Let $\Pi'\triangleq\{0=t'_0<\cdots<t'_{N'}=1\}$ be a refinement of $\Pi$, and denote the corresponding measure and sums in \eqref{vnew:partition} by $\gamma'$ and $B'_t$. Write $I_j\triangleq(t_{j-1},t_j]$ and $I'_k\triangleq(t'_{k-1},t'_k]$. For $z\in(\mathbb R^n)^{N'}$ and $I'_k\subseteq I_j$, set
\begin{equation}\label{vnew:refine}
 (Sz)_j\triangleq\sum\limits_{l:\,I'_l\subseteq I_j}z_l,\qquad
 \widetilde u_k(z)\triangleq u_j(Sz).
\end{equation}
Since $u_j(Sz)$ depends only on the sums over $I_1,\ldots,I_{j-1}$, $\widetilde u$ is triangular. For $t\in\Pi$ and $P\in L^1(\gamma)$, we have
\begin{equation}\label{vmod:refined}
 \begin{gathered}
 S_\#\gamma'=\gamma,\qquad B'_t=B_t\circ S,\qquad
 (P\circ S)(t,z)=P(t,Sz),\\
 S T_{\widetilde u}=T_u S,\qquad F_z(\widetilde u)=F_{Sz}(u),
 \qquad P_{\widetilde u}=P_u\circ S .
 \end{gathered}
\end{equation}
Indeed, the convolution of the Gaussian measures corresponding to the intervals $I'_l\subseteq I_j$ is $\nu_j$. Applying this to all $I_j$, and then only to those with $t_j>t$, gives the first line by \eqref{vmod:prefix}. The first two identities in the second line follow by summing over $I'_l\subseteq I_j$ in \eqref{rare:ops}. For the last one, \eqref{rare:change} gives
\[
 \log P_{\widetilde u}(T_{\widetilde u}z)=LF_{Sz}(u)
 =\log P_u(T_u Sz)=\log P_u(S T_{\widetilde u}z).
\]

\begin{lemma}\label{rare:approx}
Let $L,\varepsilon>0$ and let $P$ be a density with respect to $\gamma$. There exist a refinement $\Pi'$ and a triangular map $u$ on the refined space such that
\[
 \|P_u-P\circ S\|_{L^1(\gamma')}<\varepsilon ,
\]
where $S$ is as in \eqref{vnew:refine}.
If $P$ is bounded above and bounded away from zero, we may also require
\[
 \left|\int_{(\mathbb R^n)^{N'}} P_u\log P_u\,\mathrm d\gamma'-\int_{(\mathbb R^n)^N} P\log P\,\mathrm d\gamma\right|<\varepsilon.
\]
\end{lemma}

\begin{proof}
Take $\rho\in C_c^\infty(\mathbb R^{nN})$ with $\rho\ge0$ and $\int_{\mathbb R^{nN}}\rho\,\mathrm dx=1$. For $\delta>0$, $m\in\mathbb N$, and $x\in\mathbb R^{nN}$, set $\rho_\delta(x)\triangleq\delta^{-nN}\rho(\frac{x}{\delta})$ and write
\[
 P_m\triangleq(P\vee m^{-1})\wedge m,\qquad
 P_{m,\delta}\triangleq\frac{P_m*\rho_\delta}{\int_{(\mathbb R^n)^N}(P_m*\rho_\delta)\,\mathrm d\gamma}.
\]
By \cite[Chapter I]{SteinSingular1970}, $P_m*\rho_\delta\to P_m$ at every Lebesgue point of $P_m$. Together with $0\le P_m*\rho_\delta\le m$, $\gamma\ll\mathrm dx$, and the dominated convergence theorem, this gives
\[
 \lim\limits_{\delta\downarrow0}\|P_m*\rho_\delta-P_m\|_{L^1(\gamma)}=0,\qquad
 \lim\limits_{m\to\infty}\lim\limits_{\delta\downarrow0}\|P_{m,\delta}-P\|_1
 \le2\lim\limits_{m\to\infty}\|P_m-P\|_1=0.
\]
If $0<c\le P\le C$ and $m\ge\max\limits\{\frac{1}{c},C\}$, then
\[
 \frac{c}{C}\le P_{m,\delta}\le\frac{C}{c},\quad
 \|P_{m,\delta}\log P_{m,\delta}-P\log P\|_1
 \le \left(1+\log\frac{C}{c}\right)\|P_{m,\delta}-P\|_1 .
\]
We may therefore assume that $P\in C_b^2$ and $0<c\le P\le C$.

Refine the partition as in \eqref{vnew:refine}, and continue to denote
$N',\gamma',P\circ S$ by $N,\gamma,P$, respectively. Use $\nu_j$ and $\Delta_j$ from \eqref{vnew:partition} for the refined partition.
Fix $j\in[N]$ and $y_{<j}\in(\mathbb R^n)^{j-1}$.
For $w\in\mathbb R^n$, write
\[
 h_j(w)\triangleq\int_{(\mathbb R^n)^{N-j}} P(y_{<j},w,y_{j+1},\ldots,y_N)\prod\limits_{k=j+1}^N \mathrm d\nu_k(y_k),\qquad
 \bar h_j\triangleq\int_{\mathbb R^n} h_j\,\mathrm d\nu_j,
\]
\[
 \rho_j(w)\triangleq\frac{h_j(w)}{\bar h_j},\qquad
 a_j\triangleq\nabla\log h_j(0),\qquad
 R_j(w)\triangleq e^{a_j\cdot w-\Delta_j\frac{|a_j|^2}{2}}.
\]
Let $P^{\mathrm{old}}$ denote the density before refinement. By \eqref{vnew:refine}, $w$ occurs in only one coordinate of $Sy$. Thus, for $k\in\{1,2\}$,
\[
 \|D_w^k h_j\|_\infty\le\|D^kP^{\mathrm{old}}\|_\infty,\qquad
 c\le h_j,\bar h_j\le C,\qquad |a_j|\le\frac{\|DP^{\mathrm{old}}\|_\infty}{c}.
\]
In what follows, the constants $C_P$ and those implicit in $O_P$ depend only on $n,c,C$ and $\|P^{\mathrm{old}}\|_{C_b^2}$.
By
\[
 h_j(w)-h_j(0)-\nabla h_j(0)\cdot w
 =\int_0^1(1-t)D^2 h_j(tw)[w,w]\,\mathrm dt,
 \qquad \int_{\mathbb R^n} w\,\mathrm d\nu_j(w)=0
\]
and $\int_{\mathbb R^n} |w|^2\,\mathrm d\nu_j(w)=n\Delta_j$, we obtain
\[
 h_j(w)=h_j(0)(1+a_j\cdot w)+O_P(|w|^2),\qquad
 \bar h_j=h_j(0)+O_P(\Delta_j).
\]
Using $\int_{\mathbb R^n}|w|^4\,\mathrm d\nu_j=n(n+2)\Delta_j^2$ and
$\int_{\mathbb R^n} e^{v\cdot w}\,\mathrm d\nu_j=e^{\frac{\Delta_j|v|^2}{2}}$ for $v\in\mathbb R^n$, we obtain
\begin{align*}
 \|\rho_j-1-a_j\cdot w\|_{L^2(\nu_j)}
 &\le C_P\big\||w|^2+\Delta_j(1+|w|)\big\|_{L^2(\nu_j)}
 \le C_P\Delta_j,\\
 \|R_j-1-a_j\cdot w\|_{L^2(\nu_j)}^2
 &=e^{\Delta_j|a_j|^2}-1-\Delta_j|a_j|^2\le C_P\Delta_j^2.
\end{align*}
Put $v_j(y_{<j})=-a_j(y_{<j})/\sqrt{2L}$. By Lemma~\ref{rare:tri}, $T_v^{-1}=T_u$ for a triangular map $u$. Since $z=T_vy$ if and only if $y=T_uz$, we have
\[
 y_j=z_j+\Delta_j a_j(y_{<j}),\qquad u_j(z_{<j})=\frac{a_j(y_{<j})}{\sqrt{2L}},\qquad 1\leq j\leq N .
\]
Since $\rho_j(y_j)=P(t_j,y)/P(t_{j-1},y)$, \eqref{rare:change} and \eqref{vmod:prefix} give
\begin{gather*}
 P_u(y)=\prod\limits_{j=1}^N R_j(y_j),\qquad P(y)=\prod\limits_{j=1}^N\rho_j(y_j),\\
 \int_{\mathbb R^n}\frac{R_j^2}{\rho_j}\,\mathrm d\nu_j
 =1+\int_{\mathbb R^n}\frac{(R_j-\rho_j)^2}{\rho_j}\,\mathrm d\nu_j\le1+C_P\Delta_j^2 ,
\end{gather*}
where $\rho_j\ge\frac{c}{C}$. Integrating successively in $y_N,\ldots,y_1$ gives
\begin{align*}
 D&\triangleq\int_{(\mathbb R^n)^N}\frac{(P_u-P)^2}{P}\,\mathrm d\gamma
 =\int_{(\mathbb R^n)^N}\frac{P_u^2}{P}\,\mathrm d\gamma-1
 \le\prod\limits_{j=1}^N(1+C_P\Delta_j^2)-1
 \le e^{C_P\max\limits_{1\le j\le N}\Delta_j}-1,\\
 \|P_u-P\|_1&\le D^{\frac{1}{2}},\qquad
 0\le\int_{(\mathbb R^n)^N} P_u\log\frac{P_u}{P}\,\mathrm d\gamma\le D .
\end{align*}
Here we used $1-\frac{1}{t}\le\log t\le t-1$ for $t>0$ and the Cauchy--Schwarz inequality. Hence
\begin{align*}
 \left|\int_{(\mathbb R^n)^N} P_u\log P_u\,\mathrm d\gamma-\int_{(\mathbb R^n)^N} P\log P\,\mathrm d\gamma\right|
 &\le\int_{(\mathbb R^n)^N} P_u\log\frac{P_u}{P}\,\mathrm d\gamma
 +\left|\int_{(\mathbb R^n)^N}(P_u-P)\log P\,\mathrm d\gamma\right|\\
 &\le D+D^{\frac{1}{2}}\|\log P\|_\infty\xrightarrow[\max\limits_{1\le j\le N}\Delta_j\to0]{}0.
 \qedhere
\end{align*}
\end{proof}

\subsection{Intersections of level sets}\label{sub:intersections}

Recall $\Pi,\gamma,B_t$ from \eqref{vnew:partition} and $P(t,z)$ from \eqref{vmod:prefix}. For $t\ge0$, adopt the convention $\log^+t\triangleq\log(t\vee1)$.
For $0<p<1$, set
\begin{equation}\label{rare:KL}
 K\triangleq\left\lceil\log\frac1p\right\rceil,\qquad L\triangleq\log\frac Kp,\qquad e^{-L}=\frac pK.
\end{equation}
Take pairwise disjoint nonempty finite sets $(\mathcal L_i)_{i\in[K]}$. For every $\ell\in\bigcup_{i\in[K]}\mathcal L_i$, let $\tau_\ell\in\Pi$ and $U_\ell:\mathbb R^n\to\mathbb R$. For each $i\in[K]$, take a Borel set $A_i$ and a Borel map $\ell_i:A_i\to\mathcal L_i$. Write
\[
 P_i^0\triangleq e^L\mathbf1_{A_i},\qquad
 Q_i\triangleq\{z:\max\limits_{\ell\in\mathcal L_i}U_\ell(B_1(z))>0\}.
\]
For $i<j$, $\ell\in\mathcal L_i$, and $m\in\mathcal L_j$, let $D_{\ell m}=D_{m\ell}$ be a Borel set whose indicator depends only on the coordinates $z_k$ with $t_k\leq\min(\tau_\ell,\tau_m)$. We seek a lower bound for $\gamma(Q)$, where
\begin{equation}\label{vmod:rare-Q}
 Q\triangleq\bigcup\limits_{1\le i<j\le K}\ \bigcup\limits_{\ell\in\mathcal L_i,\ m\in\mathcal L_j}
 \{z\in D_{\ell m}:U_\ell(B_1(z))>0,\ U_m(B_1(z))>0\}.
\end{equation}

\begin{lemma}\label{lem:rare}
For each $C_0\geq1$, there are constants $c,D>0$ and $p_0\in(0,1)$, depending only on $C_0$, with the following property. Suppose that $0<p<p_0$ and that $U_\ell+r|\cdot|^2/2$ is convex for every $\ell$, with $r>0$. Let $a\geq Dr\log(1/p)$ and assume the following.
\begin{enumerate}[label=\textup{(\arabic*)}]
\item\label{hyp:rare1} For each $i\in[K]$, $\gamma(A_i)=e^{-L}$ and $U_{\ell_i(z)}(B_1(z))\geq a$ for all $z\in A_i$. For every $s\geq0$,
\[
 \gamma\{z\in A_i:\log^+P_i^0(\tau_{\ell_i(z)},z)>s\}
 \leq C_0e^{-L}e^{-s/C_0}.
\]
\item\label{hyp:rare2} $\displaystyle\sum\limits_{i\in[K]}\gamma(Q_i)\leq C_0p$.
\item\label{hyp:rare3} $\displaystyle
 \gamma\left(\bigcap\limits_{1\leq i<j\leq K}\ \bigcap\limits_{\ell\in\mathcal L_i,\ m\in\mathcal L_j}D_{\ell m}\right)\geq\frac{9}{10}$.
\end{enumerate}
Then
\begin{equation}\label{rare:goal}
 \gamma(Q)\geq cp^2.
\end{equation}
\end{lemma}

\begin{proof}
If the conclusion fails, then, for each integer $k\ge2$, take $p_0=c=\frac{1}{k}$ and $D=k$, and choose data for which the conclusion fails. By \eqref{rare:KL} and \eqref{vmod:rare-Q},
\begin{equation}\label{rare:contra}
 p\to0,\qquad \frac{K}{L}\to1,\qquad \frac{rL}{a}\to0,\qquad
 \gamma(Q)=o(K^2e^{-2L}).
\end{equation}
We omit the index $k$ below; all limits are taken as $k\to\infty$, and unspecified constants depend only on $C_0$. At each refinement, take $S^{-1}A_i,S^{-1}D_{\ell m},\ell_i\circ S$ as in \eqref{vnew:refine} and \eqref{vmod:refined}, retaining the original notation. We write $N$ and $\gamma$ for the number of increments and the product measure at the current refinement. Recall $T_u,\mathcal D(u),\beta_z(u),F_z(u)$ from \eqref{rare:ops}.

We explain how the six parts of the proof are related. In (i) and (ii) we use triangular changes of variables for each group separately. In (iii) we use convexity to compare the changes for different groups. In (iv) and (v) we average over $(i,j)\in[K]^2$
to obtain \eqref{rare:lower}. Finally, in (vi) we construct pairwise disjoint sets $E_{ij}\subseteq Q$, $1\leq i<j\leq K$, and use \eqref{rare:lower} to estimate the sum of their measures.

\par\noindent\textup{(i)}\enspace
By Lemma~\ref{rare:approx}, \eqref{vnew:refine}, and \eqref{vmod:refined}, choose, on a common refinement, a triangular map $\psi_i$ for each $i\in[K]$ such that $\|P_{\psi_i}-P_i^0\|_1<e^{-10L}$. Fix $i\in[K]$ and set $x\triangleq T_{\psi_i}z$. Since $(T_{\psi_i})_\#\gamma=P_{\psi_i}\gamma$, \eqref{rare:prefix} with $\theta=1$ gives
\begin{equation}\label{vmod:psi}
 \gamma\left\{\max\limits_{t\in\Pi}
 \left|\frac{P_i^0(t,x)}{P_{\psi_i}(t,x)}-1\right|>e^{-L}\right\}
 \le e^L\|P_i^0-P_{\psi_i}\|_1\le e^{-9L}.
\end{equation}
On the complement of the set in \eqref{vmod:psi}, we have $x\in A_i$, and, for $t\in\Pi$,
\[
 |\log P_{\psi_i}(t,x)-\log P_i^0(t,x)|\le2e^{-L}.
\]
Take $b>0$ and $C_1>0$ sufficiently large. By $\|P_{\psi_i}-P_i^0\|_1<e^{-10L}$ and condition \ref{hyp:rare1},
\[
 \gamma\{z:x\in A_i,\ \log^+P_i^0(\tau_{\ell_i(x)},x)>b\}
 \le C_0 e^{-\frac{b}{C_0}}+e^{-10L}.
\]
Take $\alpha=-\frac{1}{2}$ in \eqref{rare:exp}. Since
$4\log W_t=L\|(\psi_i)_{\le t}\|^2-2\log P_{\psi_i}(t,x)$, we obtain
\begin{equation}\label{vmod:psi-sup}
 \gamma\{L\|(\psi_i)_{\le t}\|^2\le 2\log P_{\psi_i}(t,x)+4b
 \text{ for every }t\in\Pi\}\ge1-e^{-b}.
\end{equation}
On the set on the left-hand side of \eqref{vmod:psi-sup}, if $|\log P_{\psi_i}(1,x)-L|\le1$, then $\|\psi_i\|^2\le 2+\frac{2+4b}{L}\le3$.
Furthermore, \eqref{rare:exp} gives
$\gamma\{|\beta_z(\psi_i)|>\frac{C_1}{\sqrt L},\ \|\psi_i\|^2\le3\}\le2e^{-\frac{C_1^2}{12}}$.
Choose first $b$ and then $C_1\ge6b+4$ so that
\[
 e^{-9L}+e^{-10L}+C_0e^{-\frac{b}{C_0}}+e^{-b}+2e^{-\frac{C_1^2}{12}}\le\frac{1}{10}.
\]
Hence there exists a Borel set $G_i^0$ with $\gamma(G_i^0)\ge\frac{9}{10}$ on which
\begin{equation}\label{rare:base}
 \begin{aligned}
 x\in A_i,\quad
 &|L F_z(\psi_i)-L|\le1,\qquad |\beta_z(\psi_i)|\le \frac{C_1}{\sqrt L},\\
 &\log P_{\psi_i}(\tau_{\ell_i(x)},x)\le C_1,\qquad L\|(\psi_i)_{\le\tau_{\ell_i(x)}}\|^2\le C_1.
 \end{aligned}
\end{equation}
Take $H\in\mathbb N$ and set
\begin{equation}\label{vmod:slab-index}\begin{gathered}
 \mathcal J\triangleq\{j\in H\mathbb Z:0\le j\le\sqrt L\},
 \qquad M\triangleq\#\mathcal J,\\
 b_{ij}\triangleq(1+\frac{j}{L})\psi_i,\quad j\in\mathcal J.
\end{gathered}\end{equation}
Write $E_j\triangleq T_{b_{ij}}G_i^0$.
For $j\in\mathcal J$ and $s\in\Pi$, \eqref{rare:change} gives
\[
 \log P_{b_{ij}}(s,T_{b_{ij}}z)
 =(1+\frac{j}{L})\log P_{\psi_i}(s,x)+j(1+\frac{j}{L})\|(\psi_i)_{\le s}\|^2.
\]
By \eqref{rare:base}, on $G_i^0$ we have $\|\psi_i\|^2=F_z(\psi_i)-\beta_z(\psi_i)=1+O(L^{-\frac{1}{2}})$. Hence
\begin{align*}
 \log P_{b_{ij}}(T_{b_{ij}}z)
 &=(1+\frac{j}{L})(L+O(1))+j(1+\frac{j}{L})(1+O(L^{-\frac{1}{2}}))\\
 &=L+2j+O(1).
\end{align*}
Combining this with the estimate for $\tau_{\ell_i(x)}$ in \eqref{rare:base}, we obtain
\begin{equation}\label{rare:slabs}
 |\log P_{b_{ij}}(T_{b_{ij}}z)-L-2j|\le C_2,\qquad
 \log P_{b_{ij}}(\tau_{\ell_i(x)},T_{b_{ij}}z)\le C_2 ,
\end{equation}
where $C_2$ is independent of $H$.
Thus $\gamma(E_j)\le e^{-L-2j+C_2}$ and
\[
 \int_{E_j\cap(\bigcup\limits_{k\in\mathcal J,\ k>j} E_k)}
 P_{b_{ij}}\,\mathrm d\gamma
 \le e^{2C_2}\sum\limits_{m=1}^{\infty}e^{-2Hm}\le \frac{1}{20}
\]
for sufficiently large $H$. Fix such an $H$ and set $\overline P_i\triangleq\frac{1}{M}\sum\limits_{j\in\mathcal J}P_{b_{ij}}$,
\[
 E'_{ij}\triangleq\left(E_j\setminus\bigcup\limits_{k\in\mathcal J,\ k>j}E_k\right)
 \cap\left\{y:\max\limits_{s\in\Pi}
 \frac{\overline P_i(s,y)}{P_{b_{ij}}(s,y)}\le20\right\}.
\]
For $j,k\in\mathcal J$ with $j\ne k$, the definition of $E'_{ij}$ and \eqref{rare:prefix} with $\theta=0$ give
\[
 E'_{ij}\cap E'_{ik}=\varnothing,\qquad
 \int_{E'_{ij}}P_{b_{ij}}\,\mathrm d\gamma\ge\frac{9}{10}-\frac{1}{20}-\frac{1}{20}=\frac{4}{5}.
\]
Set
\begin{gather*}
 \frac{1}{c_i}\triangleq\frac{1}{M}\sum\limits_{j\in\mathcal J}\int_{E'_{ij}}P_{b_{ij}}\,\mathrm d\gamma
 \in\left[\frac{4}{5},1\right],\\
 R_i\triangleq\frac{c_i}{M}\sum\limits_{j\in\mathcal J}\mathbf1_{E'_{ij}}P_{b_{ij}},\qquad
 \int_{(\mathbb R^n)^N} R_i\,\mathrm d\gamma=1.
\end{gather*}
For $y\in E'_{ij}$, take $x=T_{\psi_i}T_{b_{ij}}^{-1}y\in A_i$. By
\[
 R_i(y)=\frac{c_i}{M}P_{b_{ij}}(y),\qquad
 R_i(\tau_{\ell_i(x)},y)\le c_i\overline P_i(\tau_{\ell_i(x)},y)\le20c_i P_{b_{ij}}(\tau_{\ell_i(x)},y),
\]
and \eqref{rare:slabs}, we obtain
\begin{equation}\label{rare:trim}
 \log R_i(y)=L+2j-\log M+O(1),\qquad R_i(\tau_{\ell_i(x)},y)\le e^C .
\end{equation}
Extend $\psi_i,b_{ij}$ to a common refinement as in \eqref{vnew:refine}. For $u\in\{\psi_i,b_{ij}\}$, \eqref{vmod:refined} and the bijectivity of $T_u,T_{\widetilde u}$ give
\[
 S T_{\widetilde u}=T_u S,\qquad S T_{\widetilde u}^{-1}=T_u^{-1} S .
\]
For $j\in\mathcal J$ and $t\in\Pi$, \eqref{vmod:refined} gives, on the refined space,
\[
 (R_i\circ S)(t,y)=R_i(t,Sy),\qquad
 \mathbf1_{S^{-1}E'_{ij}}(y)=\mathbf1_{E'_{ij}}(Sy).
\]
Thus \eqref{rare:trim} remains valid for $R_i\circ S$ and $S^{-1}E'_{ij}$.

\par\noindent\textup{(ii)}\enspace
By Lemma~\ref{rare:approx} and \eqref{vmod:refined}, choose triangular maps $(g_i)_{i\in[K]}$ on a common refinement such that
$\|P_{g_i}-R_i\|_1<e^{-10L}$ for $1\le i\le K$.
Putting $y_i\triangleq T_{g_i}z$ and summing \eqref{rare:prefix} with $\theta=1$ over $i$, we obtain
\begin{equation}\label{vmod:all-g}
 \gamma\left\{\max\limits_{1\le i\le K,\ s\in\Pi}
 \left|\frac{R_i(s,y_i)}{P_{g_i}(s,y_i)}-1\right|>e^{-L}\right\}
 \le K e^{-9L}=o(1).
\end{equation}
Hence, on the complement of the set in \eqref{vmod:all-g}, for each $i\in[K]$ there is a unique $j_i\in\mathcal J$ such that
\begin{gather*}
 R_i(y_i)>0,\quad
 \sum\limits_{j\in\mathcal J}\mathbf1_{E'_{ij}}(y_i)=\mathbf1_{E'_{ij_i}}(y_i)=1,\\
 \max\limits_{s\in\Pi}|\log P_{g_i}(s,y_i)-\log R_i(s,y_i)|\le2e^{-L}.
\end{gather*}
Write
\begin{equation}\label{vmod:records}
 \begin{gathered}
 \omega_i\triangleq\frac{j_i}{L},\qquad z'_i\triangleq T_{b_{ij_i}}^{-1}y_i=T_{e_i}z,\qquad
 e_i\triangleq g_i(z)-(1+\omega_i)\psi_i(z'_i),\\
 T_{v_i}z=T_{\psi_i}z'_i,\qquad
 v_i\triangleq e_i+\psi_i(z'_i)=\frac{g_i+\omega_i e_i}{1+\omega_i},\\
 \lambda_i\triangleq\ell_i(T_{v_i}z).
 \end{gathered}
\end{equation}
For fixed $i\in[K]$ and $j\in\mathcal J$, set
\begin{gather*}
 T_{e_i^{(j)}}\triangleq T_{b_{ij}}^{-1}T_{g_i},\qquad
 T_{v_i^{(j)}}\triangleq T_{\psi_i}T_{e_i^{(j)}},\\
 (e_i,v_i)(z)=(e_i^{(j_i)},v_i^{(j_i)})(z).
\end{gather*}
By Lemma~\ref{rare:tri}, both $e_i^{(j)},v_i^{(j)}$ are triangular maps.
For fixed tuples of vectors $u,w$, \eqref{rare:ops} gives
\[
 F_z(u+w)=F_z(u)+F_{T_uz}(w),\qquad
 \beta_{T_uz}(w)=\beta_z(w)+2\langle u,w\rangle .
\]
Combining this with \eqref{rare:base}, \eqref{rare:slabs}, and \eqref{rare:trim}, we obtain
\begin{equation}\label{rare:records}
 \begin{aligned}
 U_{\lambda_i}(B_1(z)+\mathcal D(v_i))&\ge a,\qquad
 L F_z((g_i)_{\le \tau_{\lambda_i}})\le C,\\
 F_z(g_i)&=1+2\omega_i-\frac{\log M}{L}+O(\frac{1}{L}),\\
 F_z(e_i)&=F_z(g_i)-F_{z'_i}(b_{ij_i})
 =-\frac{\log M}{L}+O(\frac{1}{L}),\\
 |\beta_{z'_i}(\psi_i(z'_i))|&\le \frac{C}{\sqrt L} .
 \end{aligned}
\end{equation}

Take
\begin{equation}\label{vnew:mi}
 m_i\triangleq1+\max\limits_{s\in\Pi}
 \left(L|\beta_z((g_i)_{\le s})|-\frac{1}{4} L\|(g_i)_{\le s}\|^2\right)_+,
 \qquad \overline g\triangleq\frac{1}{K}\sum\limits_{i\in[K]} g_i.
\end{equation}
Take $\alpha=\pm\frac{1}{4}$ in \eqref{rare:exp}.
For $b>0$, $\gamma\{m_i>1+b\}\le 2e^{-\frac{b}{4}}$. Taking $\alpha=-\frac{1}{2}$ gives, for a triangular map $w$,
\[
 \gamma\{L\|w\|^2>2LF_z(w)+4b\}
 =\gamma\{\beta_z(w)<-\frac{\|w\|^2}{2}-\frac{2b}{L}\}\le e^{-b}.
\]
Take $b=\log 50$ for $\overline g$, and take $b=20\log L$ for all $e_i^{(j)}$ and $m_i$.
By \eqref{rare:records}, $KM=O(L^{\frac{3}{2}})$, and
\[
 LF_z((g_i)_{\le s})\ge\frac{3}{4} L\|(g_i)_{\le s}\|^2-m_i,\qquad
 \gamma\{|\beta_z(g_i)|>8\sqrt{\frac{\log L}{L}},\ \|g_i\|\le2\}\le2L^{-4},
\]
we may choose $\mathcal E$ satisfying
\[
 \gamma(\mathcal E)\le Ke^{-9L}+\frac{1}{50}+KM L^{-20}+2KL^{-5}+2KL^{-4}
 =\frac{1}{50}+o(1),
\]
such that, on $\mathcal E^c$, for $i\in[K]$ we have
\begin{equation}\label{rare:m}
 \begin{gathered}
 \max\limits_{i\in[K]} m_i\le C\log L,\qquad
 \beta_z(\overline g)\ge -\frac{\|\overline g\|^2}{2}-\frac{C}{L},\qquad
 \max\limits_{i\in[K]}\|e_i\|^2\le C\frac{\log L}{L},\\
 L\|(g_i)_{\le \tau_{\lambda_i}}\|^2\le C m_i,\qquad
 \|g_i\|\le2,\qquad
 |\beta_z(g_i)|\le C\sqrt{\frac{\log L}{L}}.
 \end{gathered}
\end{equation}
Furthermore, integrating the bounds in \eqref{rare:exp} gives
\[
 \int_{(\mathbb R^n)^N}\left(m_i+L|\beta_z(g_i)|^2\mathbf1_{\{\|g_i\|\le2\}}\right)\,\mathrm d\gamma
 \le1+\int_0^\infty(2e^{-\frac{b}{4}}+2e^{-\frac{b}{16}})\,\mathrm db\le C.
\]
Set $Z\triangleq\frac{1}{K}\sum\limits_{i\in[K]}(m_i+L|\beta_z(g_i)|^2\mathbf1_{\{\|g_i\|\le2\}})$, and take $C\ge20\int_{(\mathbb R^n)^N} Z\,\mathrm d\gamma$. By $C\ind_{\{Z>C\}}\leq Z$ and condition \ref{hyp:rare3},
\begin{align}
 G_0&\triangleq\mathcal E^c\cap\{Z\le C\}\cap
 \bigcap\limits_{1\le i<j\le K}\ \bigcap\limits_{\ell\in\mathcal L_i,\ m\in\mathcal L_j}D_{\ell m},\notag\\
 \gamma(G_0)&\ge\frac{9}{10}-\gamma(\mathcal E)-C^{-1}\int_{(\mathbb R^n)^N} Z\,\mathrm d\gamma
 \ge\frac{9}{10}-\frac{1}{50}-\frac{1}{20}-o(1)\ge\frac{4}{5}.\label{vmod:G0}
\end{align}
Thus, on $G_0$, \eqref{rare:m} holds and
\begin{equation}\label{rare:ave}
 \frac{1}{K}\sum\limits_{i\in[K]}(m_i+L|\beta_z(g_i)|^2)\le C .
\end{equation}
By \eqref{rare:records} and \eqref{rare:m},
$v_i-g_i=\frac{\omega_i(e_i-g_i)}{1+\omega_i}$ and $\|g_i\|^2=F_z(g_i)-\beta_z(g_i)$. Hence
\begin{equation}\label{rare:near}
 \|v_i-g_i\|\le \frac{C}{\sqrt L},\qquad
 |\|v_i\|^2-1|+|\|g_i\|^2-1|\le C\sqrt{\frac{\log L}{L}}.
\end{equation}

\par\noindent\textup{(iii)}\enspace
Set $\varepsilon\triangleq\frac{1}{\log L}$, and take families $\mathcal V,\mathcal W$ of triangular maps with $\#\mathcal V+\#\mathcal W\le CL^C$.
By \eqref{rare:change}, for each $v\in\mathcal V$,
\[
 (B_1\circ T_v)_\#\gamma\ll (B_1)_\#\gamma=\gamma_n .
\]
Thus \cite[Theorem 25.5]{Rockafellar1970} gives
\begin{equation}\label{vmod:deriv}
 \gamma\left(\bigcap\limits_{v\in\mathcal V}\ \bigcap\limits_{i\in[K]}\ 
 \bigcap\limits_{\ell\in\mathcal L_i}
 \{z:\nabla U_\ell(B_1(T_vz))\text{ exists}\}\right)=1.
\end{equation}
The convexity of $U_\ell+r\frac{|\cdot|^2}{2}$ implies that the set of differentiability points of $U_\ell$ is Borel and that the gradient map on this set is Borel measurable. In what follows, we work on the set of full measure on the left-hand side of \eqref{vmod:deriv}.
Let $v\in\mathcal V$, $i\in[K]$, and $\ell\in\mathcal L_i$ satisfy
\begin{equation}\label{rare:witness}
 |\|v\|^2-1|\le\varepsilon^3,\qquad
 U_\ell(B_1(z)+\mathcal D(v))\ge a .
\end{equation}
Since $B_1(T_vz)=B_1(z)+\mathcal D(v)$, for $w\in(\mathbb R^n)^N$ set $T(w)\triangleq\nabla U_\ell(B_1(T_vz))\cdot\mathcal D(w)$.
By the convexity of $U_\ell+r\frac{|\cdot|^2}{2}$ and the bound $|\mathcal D(w)|^2\le2L\|w\|^2$,
\begin{equation}\label{rare:tangent}
 U_\ell(B_1(z)+\mathcal D(w))
 \ge a+T(w-v)-rL\|w-v\|^2 .
\end{equation}
There is a set $G_1'\subseteq G_0$ with $\gamma(G_0\setminus G_1')=o(1)$ such that the following hold on $G_1'$:
\begin{enumerate}[label=\textup{(\arabic*)}]
\item $T(v)>0$, and, for every $w\in\mathcal W$ with $\|w\|\le3$,
\begin{equation}\label{rare:alignment}
 \left|\frac{T(w)}{T(v)}-\langle v,w\rangle\right|\le C\varepsilon .
\end{equation}
\item Let $i,j\in[K]$ with $i\ne j$.
Suppose that $v,w\in\mathcal V$ satisfy \eqref{rare:witness}
for $\ell\in\mathcal L_i$ and $m\in\mathcal L_j$, respectively.
If
\[
 \|v_{\le\tau_\ell}\|\le\varepsilon^2,\qquad
 \|w_{\le\tau_m}\|\le\varepsilon^2,
\]
then
\begin{equation}\label{rare:sep}
 \langle v,w\rangle\le\sqrt{\varepsilon}.
\end{equation}
\end{enumerate}

Condition \ref{hyp:rare2} gives $\gamma(\bigcup\limits_{i\in[K]} Q_i)\le C_0p=o(1)$. For $z\notin\bigcup\limits_{i\in[K]}Q_i$, taking $w= 0$ in \eqref{rare:tangent} gives
$T(v)\ge a-rL\|v\|^2>0$.
By \eqref{rare:exp},
\begin{equation}\label{rare:uniformbeta}
 \gamma\bigg(\bigcup\limits_{w\in\mathcal V\cup\mathcal W}
 \{\|w\|\le4,\ |\beta_z(w)|> L^{-\frac{1}{4}}\}\bigg)
 \le CL^C e^{-\frac{\sqrt L}{64}}=o(1).
\end{equation}
On the complement of the set in \eqref{rare:uniformbeta}, let $w\in\mathcal W$ satisfy $\|w\|\le3$.
Given $\sigma=\pm1$, choose $h\in\varepsilon\mathbb Z\cap[-4,4]$ with
$|h-\sigma\langle v,w\rangle|\le\varepsilon$, and set
\begin{equation}\label{vmod:perturb}
 d\triangleq(1-\varepsilon h-8\varepsilon^2)v+\sigma\varepsilon w .
\end{equation}
Set $q\triangleq\sigma w-hv$. By \eqref{rare:witness},
\[
 |\langle q,v\rangle|\le\varepsilon+4\varepsilon^3,\qquad
 \|q\|^2=\|w\|^2-\langle v,w\rangle^2+
 (h-\sigma\langle v,w\rangle)^2+h^2(\|v\|^2-1)\le9+O(\varepsilon^2).
\]
Consequently,
\begin{align*}
 F_z(d)&=(1-8\varepsilon^2)^2\|v\|^2+
 2\varepsilon(1-8\varepsilon^2)\langle q,v\rangle+\varepsilon^2\|q\|^2+\beta_z(d)\\
 &\le 1-16\varepsilon^2+2\varepsilon^2+9\varepsilon^2+O(\varepsilon^3)+O(L^{-\frac{1}{4}})
 \le1-\varepsilon^2 .
\end{align*}
Let $D_1$ be the family of all $d$ obtained in \eqref{vmod:perturb} with $v\in\mathcal V$, $w\in\mathcal W$, $\sigma\in\{-1,1\}$, and $h\in\varepsilon\mathbb Z\cap[-4,4]$. By \eqref{rare:exclude},
\begin{equation}\label{vmod:exclude1}
 \gamma\bigg(\bigcup\limits_{d\in D_1}\big\{F_z(d)\le1-\varepsilon^2,\
 T_dz\in\bigcup\limits_{i\in[K]}Q_i\big\}\bigg)
 \le CL^C e^{(1-\varepsilon^2)L}C_0 K e^{-L}=o(1).
\end{equation}
On the complement of the set in \eqref{vmod:exclude1}, \eqref{rare:tangent} and $rL=o(a)$ give
\[
 0\ge U_\ell(B_1(T_dz))\ge a+T(d)-T(v)-rL\|d-v\|^2>T(d)-T(v).
\]
Hence $\sigma \frac{T(w)}{T(v)}<h+8\varepsilon\le\sigma\langle v,w\rangle+9\varepsilon$.
Taking $\sigma=1$ and $\sigma=-1$ in turn proves \eqref{rare:alignment}.

For $v,w\in\mathcal V$, set
\begin{equation}\label{vmod:UV}
 s\triangleq\max\limits\{t\in\Pi:\|v_{\le t}\|^2+\|w_{\le t}\|^2\le\varepsilon^2\},\qquad
 P(v,w)\triangleq(v+w)_{\le s}.
\end{equation}
Set $\mathcal W^+\triangleq\mathcal W\cup\mathcal V\cup\{P(v,w):v,w\in\mathcal V\}$. The estimates \eqref{rare:alignment} and \eqref{rare:uniformbeta} remain valid for $\mathcal W^+$. Indeed, for $1\le j\le N$,
\[
 \{s\ge t_j\}=\{\|v_{\le t_j}\|^2+\|w_{\le t_j}\|^2\le\varepsilon^2\}.
\]
The right-hand side depends only on $z_{<j}$, since $v,w$ are triangular. Thus $P(v,w)$ is again a triangular map, and $\#\mathcal W^+\leq CL^C$. Under the assumptions of \eqref{rare:sep},
\[
 \|v_{\le\tau_\ell}\|^2+\|w_{\le\tau_m}\|^2\le2\varepsilon^4\le\varepsilon^2.
\]
\eqref{vmod:UV} gives $s\ge\min\limits(\tau_\ell,\tau_m)$ and $\|P(v,w)\|\le\sqrt2\varepsilon$.
If $\langle v,w\rangle>\sqrt{\varepsilon}$, choose
$\alpha\in L^{-1}\mathbb Z\cap[0,2]$ and define $d$ so that
\[
 \left|\alpha-\frac{1+\frac{\sqrt\varepsilon}{8}}{1+\langle v,w\rangle}\right|\le L^{-1},
 \qquad d\triangleq\alpha(v+w-P(v,w)).
\]
Let $T_v^\circ,T_w^\circ$ denote the linear functionals in \eqref{rare:tangent} associated with $v,w$, respectively.
By \eqref{rare:alignment}, for $h=v,w$,
\[
 \frac{T_h^\circ(d)}{T_h^\circ(h)}
 =\alpha\big(\langle h,v+w-P(v,w)\rangle+O(\varepsilon)\big)
 =1+\frac{\sqrt\varepsilon}{8}+O(\varepsilon)>1.
\]
Since $d_{\le\min(\tau_\ell,\tau_m)}=0$, $T_dz$ and $z$ agree in all the coordinates on which $\ind_{D_{\ell m}}$ depends. Thus $z\in D_{\ell m}$ and \eqref{rare:tangent} give
\[
 T_dz\in D_{\ell m},\qquad
 \min\limits_{q\in\{\ell,m\}}U_q(B_1(T_dz))\ge a-CrL>0.
\]
\eqref{vmod:rare-Q} gives $T_dz\in Q$. Moreover, by \eqref{rare:uniformbeta} and $\|v+w-P(v,w)\|^2=\|v+w\|^2-\|P(v,w)\|^2$,
\[
 F_z(d)\le\frac{2(1+\frac{\sqrt\varepsilon}{8})^2}{1+\langle v,w\rangle}+O(\varepsilon)
 \le2-\frac{\sqrt\varepsilon}{2}.
\]
Set $D_2\triangleq\{\alpha(v+w-P(v,w)):v,w\in\mathcal V,\ \alpha\in L^{-1}\mathbb Z\cap[0,2]\}$. By \eqref{rare:exclude} and \eqref{rare:contra},
\begin{equation}\label{vmod:exclude2}
 \gamma\bigg(\bigcup\limits_{d\in D_2}\big\{F_z(d)\le2-\frac{\sqrt\varepsilon}{2},\ T_d z\in Q\big\}\bigg)
 \le CL^C e^{(2-\frac{\sqrt\varepsilon}{2})L}\gamma(Q)=o(1).
\end{equation}
Thus \eqref{rare:sep} holds after removing the set on the left-hand side of \eqref{vmod:exclude2}.

For $i,j\in[K]$, recall $m_i$ and $m_j$ from \eqref{vnew:mi}. By \eqref{rare:m}, we may choose $C_3\ge1$ such that
\begin{equation}\label{vmod:mij}
 m_{ij}\triangleq\lceil C_3(m_i+m_j)\rceil,\qquad
 L\big(\|(g_i)_{\le \tau_{\lambda_i}}\|^2+\|(g_j)_{\le\tau_{\lambda_j}}\|^2\big)\le m_{ij}.
\end{equation}
Take an integer $m_*\le C\log L$ that bounds all $m_{ij}$ from above on $G_0$.
For $m\in[m_*]$ and $h\in\{i,j\}$, set
\begin{equation}\label{vnew:prefix}\begin{gathered}
 s_{ijm}\triangleq\max\limits\{s\in\Pi:L(\|(g_i)_{\le s}\|^2+\|(g_j)_{\le s}\|^2)\le m\},\\
 p_h^{ijm}\triangleq(g_h)_{\le s_{ijm}},\quad a_h\triangleq g_h-p_h^{ijm}.
\end{gathered}\end{equation}
We omit the superscript in $p_h^{ijm}$ below when $i,j,m$ are clear. For fixed $i,j,m$ and $1\le k\le N$,
\[
 \{s_{ijm}\ge t_k\}=
 \{L(\|(g_i)_{\le t_k}\|^2+\|(g_j)_{\le t_k}\|^2)\le m\}.
\]
Again the set on the right depends only on $z_{<k}$, so both $p_h$ and $a_h$ are triangular maps.
When $m=m_{ij}$, we have $s_{ijm}\ge\min\limits(\tau_{\lambda_i},\tau_{\lambda_j})$, and \eqref{vnew:mi} gives
\begin{equation}\label{rare:smallpref}
 \|p_i\|^2+\|p_j\|^2+|\beta_z(p_i)|+|\beta_z(p_j)|
 \le C \frac{m_{ij}}{L} .
\end{equation}
Take $\Lambda_d\triangleq[-1,1]\cap L^{-\frac{1}{d}}\mathbb Z$ for $d=1,2$.
Set
\[
 \mathcal A\triangleq\left\{\xi=(i,j,m,\sigma_i,\sigma_j):
 1\le i<j\le K,\ m\in[m_*],\ \sigma_i,\sigma_j\in\Lambda_1\right\},
\]
and, for $\xi\in\mathcal A$, set
\begin{equation}\label{rare:candidates}
 d_\xi\triangleq(1+\sigma_i)a_i+(1+\sigma_j)a_j.
\end{equation}
For all $\xi,\xi'\in\mathcal A$, define a triangular map $b_{\xi,\xi'}$ so that
$T_{b_{\xi,\xi'}}\triangleq T_{d_{\xi'}}^{-1}T_{d_\xi}$.
Set $\mathcal B\triangleq\{b_{\xi,\xi'}:\xi,\xi'\in\mathcal A\}$. Take
\begin{equation}\label{vmod:families}
 \begin{aligned}
 \mathcal V&\triangleq\{b+v_i^{(j)}\circ T_b:i\in[K],\ j\in\mathcal J,\ b\in\mathcal B\cup\{0\}\},\\
 \mathcal W&\triangleq\mathcal B\cup\{g_i:i\in[K]\}
 \cup\{p_h^{ijm}:i,j\in[K],\ m\in[m_*],\ h\in\{i,j\}\}\\
 &\quad\cup\left\{\frac{e_i^{(j)}}{C_4\sqrt{\frac{\log L}{L}}}:i\in[K],\ j\in\mathcal J\right\},
 \end{aligned}
\end{equation}
where $C_4>0$ is chosen using \eqref{rare:m} so that $\|e_i^{(j_i)}\|\le C_4\sqrt{\frac{\log L}{L}}$. We have
\[
 \#\mathcal A\le K^2m_*(2L+1)^2=O(L^4\log L),\qquad
 \#\mathcal V+\#\mathcal W\le C(KM+K^2m_*)(1+(\#\mathcal A)^2)\le CL^C.
\]
Let $\mathcal W^+$ be as in \eqref{vmod:UV}. By \eqref{vmod:G0}, \eqref{vmod:deriv}, \eqref{rare:uniformbeta}, \eqref{vmod:exclude1}, and \eqref{vmod:exclude2}, together with condition \ref{hyp:rare2}, we may choose a Borel set $G\subseteq G_0\setminus\bigcup\limits_{i\in[K]}Q_i$ such that $\gamma(G)\ge\gamma(G_0)-o(1)\ge\frac{1}{2}$ and, on $G$, all the derivatives in \eqref{vmod:deriv} exist, \eqref{rare:alignment} and \eqref{rare:sep} hold, and $|\beta_z(w)|\le L^{-\frac{1}{4}}$ for every $w\in\mathcal V\cup\mathcal W^+$ with $\|w\|\le4$.

For $i\in[K]$ and $w\in(\mathbb R^n)^N$, write $T_i(w)\triangleq\nabla U_{\lambda_i}(B_1(z)+\mathcal D(v_i))\cdot\mathcal D(w)$.
By \eqref{rare:near} and \eqref{rare:alignment},
$\frac{T_i(g_i)}{T_i(v_i)}=1+O(\varepsilon)>0$. For $i\in[K]$, set
\begin{equation}\label{vmod:linear}\begin{gathered}
 l_i(w)\triangleq\frac{T_i(w)}{T_i(g_i)},\qquad
 C_i(w)\triangleq l_i(w)-\langle g_i,w\rangle.
\end{gathered}\end{equation}
Then, for $i,j\in[K]$ and $m\in[m_*]$,
\begin{equation}\label{rare:rough}
 \begin{aligned}
 |C_i(g_j)|+|C_i(p_i)|+|C_i(p_j)|&\le C\varepsilon,\qquad
 |C_i(e_i)|\le C\varepsilon\sqrt{\frac{\log L}{L}},\\
 \langle g_i,g_j\rangle&\le2\sqrt\varepsilon,\qquad i\ne j.
 \end{aligned}
\end{equation}
Indeed, when $i\ne j$, \eqref{rare:m}, \eqref{rare:near}, and \eqref{rare:sep} give
\begin{align*}
 \|(v_i)_{\le\tau_{\lambda_i}}\|&\le\|(g_i)_{\le\tau_{\lambda_i}}\|+\|v_i-g_i\|
 \le C\sqrt{\frac{\log L}{L}}\le\varepsilon^2,\\
 \langle g_i,g_j\rangle&\le\langle v_i,v_j\rangle+\|v_i-g_i\|\|g_j\|+\|v_i\|\|g_j-v_j\|
 \le\sqrt\varepsilon+\frac{C}{\sqrt L}\le2\sqrt\varepsilon.
\end{align*}

\par\noindent\textup{(iv)}\enspace
For a nonnegative or integrable Borel function $f:G\times[K]^2\to\mathbb R$, denote its average over $G\times[K]^2$ by
\begin{equation}\label{vnew:average}
 \operatorname{Av} f\triangleq\frac{1}{K^2\gamma(G)}\sum\limits_{i,j=1}^K\int_G f(z,i,j)\,\mathrm d\gamma(z).
\end{equation}
Recall $v_i,e_i,\omega_i$ from \eqref{vmod:records} and $l_i$ from \eqref{vmod:linear}. For $i\in[K]$, set
\begin{equation}\label{vmod:slack}
 \delta_i\triangleq1-l_i(v_i)=\frac{\omega_i}{1+\omega_i}(1-l_i(e_i)),\qquad
 \xi_i\triangleq F_z(g_i)-1-2\delta_i+\frac{\log M}{L}.
\end{equation}
By \eqref{rare:records}, \eqref{rare:m}, \eqref{rare:rough}, and the polarization identity,
\[
 \begin{aligned}
 2\langle g_i,e_i\rangle
 &=\|g_i\|^2-(1+\omega_i)^2\|\psi_i(z'_i)\|^2+\|e_i\|^2\\
 &=O(L^{-\frac{1}{2}}+|\beta_z(g_i)|+\frac{\log L}{L}).
 \end{aligned}
\]
Here \eqref{rare:base} gives $\|\psi_i(z'_i)\|^2=1+O(L^{-\frac{1}{2}})$.
Since $0\le \omega_i\le\frac{1}{\sqrt L}$, combining this with \eqref{rare:ave} gives
\begin{equation}\label{rare:slack}
 |\delta_i|\le \frac{C}{\sqrt L},\qquad
 \operatorname{Av}\big[|\xi_i|+\delta_i^2+(F_z(g_i)-1)^2+\beta_z(g_i)^2\big]\le \frac{C}{L}.
\end{equation}
Indeed, by \eqref{rare:rough} and $\operatorname{Av}|\beta_z(g_i)|\le(\operatorname{Av}\beta_z(g_i)^2)^{\frac{1}{2}}\le \frac{C}{\sqrt L}$,
\begin{align*}
 \operatorname{Av}|l_i(e_i)|&\le\operatorname{Av}|\langle g_i,e_i\rangle|+\operatorname{Av}|C_i(e_i)|\le \frac{C}{\sqrt L},\\
 \operatorname{Av}|\omega_i-\delta_i|&\le L^{-1}+L^{-\frac{1}{2}}\operatorname{Av}|l_i(e_i)|\le \frac{C}{L} .
\end{align*}
By \eqref{rare:records} and \eqref{vmod:slack}, $\operatorname{Av}|\xi_i|\le2\operatorname{Av}|\omega_i-\delta_i|+\frac{C}{L}$.

Recall \eqref{vmod:mij} and \eqref{vnew:prefix}. Unless stated otherwise, take $m=m_{ij}$ below. Then
\begin{equation}\label{rare:moment}
 \begin{aligned}
 \operatorname{Av}[C_i(g_j)^2+|C_i(p_i)|+|C_i(p_j)|]&\le \frac{C}{L},\\
 \operatorname{Av} C_i(g_j)&\ge-\frac{3}{8}\operatorname{Av}\|\overline g\|^2-\frac{C}{L}.
 \end{aligned}
\end{equation}
For $m\in[m_*]$, $d\in\{1,2\}$, and $x\in\Lambda_d$, set
\begin{equation}\label{vmod:weights}
 \pi_m^0\triangleq\frac{e^{-m}}{\sum\limits_{k=1}^{m_*}e^{-k}},\qquad
 \vartheta_d(\{x\})\triangleq\frac{e^{-Lx^2}}{\sum\limits_{y\in\Lambda_d} e^{-Ly^2}}.
\end{equation}
Since
\[
 \sum\limits_{y\in\Lambda_d}e^{-Ly^2}\le1+2L^{\frac{1}{d}}\int_0^\infty e^{-Ly^2}\,\mathrm dy
 =1+\sqrt{\pi}L^{\frac{1}{d}-\frac{1}{2}},
\]
we obtain
\begin{equation}\label{vmod:pointweights}
 \vartheta_1(\{x\})\ge c L^{-\frac{1}{2}}e^{-Lx^2},\quad x\in\Lambda_1,\qquad
 \vartheta_2(\{x\})\ge c e^{-Lx^2},\quad x\in\Lambda_2.
\end{equation}
For $t>0$ and $\nu\in\{0,1\}$, let $\delta_x$ denote the unit point mass at $x\in\mathbb R$, and set
\begin{equation}\label{vnew:zeta}\begin{gathered}
 \kappa_0\triangleq\frac{\delta_{-t}+\delta_t}{2},\qquad\kappa_1\triangleq\vartheta_2,\qquad
 \mathcal Z_\nu\triangleq[m_*]\times\Lambda_1\times\operatorname{supp}\kappa_\nu,\\
 \zeta=(m,\sigma,\alpha)\in\mathcal Z_\nu,\qquad
 \pi_\zeta\triangleq\pi_m^0\vartheta_1(\{\sigma\})\kappa_\nu(\{\alpha\}).
\end{gathered}\end{equation}
Fix $i,j\in[K]$ and take
\[
 (w_m)_{m=1}^{m_*}\in
 \left\{(g_j)_{m=1}^{m_*},(p_i^{ijm})_{m=1}^{m_*},
 (p_j^{ijm})_{m=1}^{m_*},(\overline g)_{m=1}^{m_*}\right\}.
\]
For each $\zeta\in\mathcal Z_\nu$, the map $d_\zeta\triangleq(1+\sigma)g_i+\alpha w_m$ is triangular. By \eqref{rare:rough}, choose $B\ge1$ so that $|l_i(w_m)|\le B$, and restrict $0<t\le\frac{1}{4B}$. On $G$, let $\alpha$ be any Borel function with values in $\operatorname{supp}\kappa_\nu$ and $|\alpha|\le\frac{1}{4B}$. By \eqref{rare:slack},
\begin{equation}\label{vmod:sig}
 \sigma\triangleq L^{-1}\lceil L(-\delta_i-\alpha l_i(w_{m_{ij}}))\rceil\in\Lambda_1,\qquad
 0\le\sigma+\alpha l_i(w_{m_{ij}})+\delta_i<L^{-1}.
\end{equation}
Take $\zeta(z)\triangleq(m_{ij},\sigma,\alpha)$, where $\sigma$ is given by \eqref{vmod:sig}. By \eqref{vmod:weights}, \eqref{vmod:pointweights}, and \eqref{vnew:zeta},
\[
 l_i(d_{\zeta(z)})\ge1-\delta_i=l_i(v_i),\qquad \|d_{\zeta(z)}\|\le C,\qquad
 \pi_{\zeta(z)}\ge cL^{-\frac{1}{2}}e^{-L(\sigma^2+\nu\alpha^2)-m_{ij}} .
\]
\eqref{rare:tangent} gives
\[
 U_{\lambda_i}(B_1(T_{d_{\zeta(z)}}z))\ge a+T_i(g_i)(l_i(d_{\zeta(z)})-l_i(v_i))-rL\|d_{\zeta(z)}-v_i\|^2
 \ge a-CrL>0,
\]
that is, $T_{d_{\zeta(z)}}z\in Q_i$. Set $G_1\triangleq F_z(d_{\zeta(z)})+\sigma^2+\nu\alpha^2+\frac{m_{ij}}{L}$. Then
\begin{align*}
 \sum\limits_{\zeta\in\mathcal Z_\nu}\pi_\zeta\mathbf1_{\{T_{d_\zeta}z\in Q_i\}}e^{-L F_z(d_\zeta)}
 &\ge\pi_{\zeta(z)}e^{-L F_z(d_{\zeta(z)})}\ge \frac{c}{\sqrt L}e^{-L G_1}.
\end{align*}
By condition \ref{hyp:rare2}, \eqref{rare:change}, \eqref{vnew:average}, and $\gamma(G)\ge\frac{1}{2}$,
\begin{align*}
 C_0e^{-L}&\ge\frac{1}{K}\sum\limits_{i\in[K]}\gamma(Q_i)\\
 &\ge\frac{1}{K^2}\sum\limits_{i,j\in[K]}\sum\limits_{\zeta\in\mathcal Z_\nu}\pi_\zeta
 \int_G\mathbf1_{\{T_{d_\zeta}z\in Q_i\}}e^{-L F_z(d_\zeta)}\,\mathrm d\gamma(z)
 \\ &\ge \frac{c}{\sqrt L}\operatorname{Av} e^{-L G_1}.
\end{align*}
By Jensen's inequality and $M=1+\lfloor\frac{\sqrt L}{H}\rfloor$ from \eqref{vmod:slab-index},
\[
 e^{-L\operatorname{Av} G_1}\le \operatorname{Av} e^{-L G_1}\le C\sqrt L e^{-L},
 \qquad \operatorname{Av} G_1\ge 1-\frac{\log M+C}{L}.
\]
On the other hand, direct expansion gives
\[
 \begin{aligned}
 F_z(d_{\zeta(z)})&=F_z(g_i)+2(\sigma+\alpha l_i(w_{m_{ij}}))-2\alpha C_i(w_{m_{ij}})+\alpha\beta_z(w_{m_{ij}})\\
 &\quad+\sigma(2(F_z(g_i)-1)-\beta_z(g_i))+\|\sigma g_i+\alpha w_{m_{ij}}\|^2,\\
 \sigma^2&\le C\big[\delta_i^2+L^{-2}+\alpha^2(\|w_{m_{ij}}\|^2+C_i(w_{m_{ij}})^2)\big].
 \end{aligned}
\]
By \eqref{vmod:slack} and \eqref{vmod:sig}, $F_z(g_i)=1+2\delta_i-\frac{\log M}{L}+\xi_i$, $\sigma+\alpha l_i(w_{m_{ij}})+\delta_i<L^{-1}$, and
\begin{align*}
 |\sigma(2(F_z(g_i)-1)-\beta_z(g_i))|&\le\sigma^2+2(F_z(g_i)-1)^2+\beta_z(g_i)^2,\\
 \|\sigma g_i+\alpha w_{m_{ij}}\|^2&\le8\sigma^2+2\alpha^2\|w_{m_{ij}}\|^2 .
\end{align*}
Combining this with \eqref{rare:slack} and \eqref{rare:ave}, we obtain
\begin{align*}
 \operatorname{Av} m_{ij}
 &\le 1+2C_3\operatorname{Av} m_i\le C,\\
 \operatorname{Av} G_1
 &\le1-\frac{\log M}{L}+\frac{C}{L}
 -\operatorname{Av}[2\alpha C_i(w_{m_{ij}})-\alpha\beta_z(w_{m_{ij}})]\\
 &\qquad +A\operatorname{Av}[\alpha^2(\nu+\|w_{m_{ij}}\|^2+C_i(w_{m_{ij}})^2)],
\end{align*}
where $A\ge1$ is independent of $\alpha,t$. Hence
\begin{equation}\label{rare:firstvar}
 \operatorname{Av}[2\alpha C_i(w_{m_{ij}})-\alpha\beta_z(w_{m_{ij}})]
 \le \frac{C}{L}+A\operatorname{Av}\big[\alpha^2(\nu+\|w_{m_{ij}}\|^2+C_i(w_{m_{ij}})^2)\big].
\end{equation}

Take $w_m=g_j$ and $\nu=1$ in \eqref{rare:firstvar}. By \eqref{rare:rough}, \eqref{rare:slack}, and $|\alpha\beta_z(g_j)|\le\alpha^2+\beta_z(g_j)^2$, there is a fixed $A'\ge1$ such that
\[
 \operatorname{Av}(2\alpha C_i(g_j)-A'\alpha^2)\le\frac{C}{L}.
\]
Take $\alpha\triangleq\frac{1}{\sqrt L}\lfloor\sqrt L\,\frac{C_i(g_j)}{A'}+\frac{1}{2}\rfloor$. By \eqref{rare:rough}, $|\alpha|\le C\varepsilon+L^{-\frac{1}{2}}=o(1)$, so $\alpha\in\Lambda_2$ and
\[
 2\alpha C_i(g_j)-A'\alpha^2
 = \frac{C_i(g_j)^2}{A'}-A'(\alpha-\frac{C_i(g_j)}{A'})^2\ge \frac{C_i(g_j)^2}{A'}-\frac{A'}{L} .
\]
Thus $\operatorname{Av} C_i(g_j)^2\le \frac{C}{L}$. Next, take $w_m=p_i^{ijm}$ or $w_m=p_j^{ijm}$, and take $\nu=0$.
Choose $\alpha=\pm t$ so that $\alpha C_i(w_{m_{ij}})=t|C_i(w_{m_{ij}})|$.
By \eqref{rare:rough}, we may choose a fixed $t>0$ such that $At|C_i(w_{m_{ij}})|\le1$.
By \eqref{rare:firstvar} and \eqref{rare:smallpref},
\[
 t\operatorname{Av} |C_i(w_{m_{ij}})|\le\operatorname{Av}(2t|C_i(w_{m_{ij}})|-At^2 C_i(w_{m_{ij}})^2)
 \le \frac{C}{L}+\operatorname{Av}(t|\beta_z(w_{m_{ij}})|+At^2\|w_{m_{ij}}\|^2)\le \frac{C}{L}.
\]
Finally, take $w_m=\overline g,\ \nu=0,\ \alpha=-t$ in \eqref{rare:firstvar}, where $At\le\frac{1}{4}$.
By \eqref{vnew:mi}, \eqref{vnew:average}, and Jensen's inequality,
\[
 \begin{gathered}
 C_i(\overline g)=\frac{1}{K}\sum\limits_{j\in[K]}C_i(g_j),\qquad
 \operatorname{Av} C_i(\overline g)=\operatorname{Av} C_i(g_j),\\
 \operatorname{Av} C_i(\overline g)^2\le\operatorname{Av} C_i(g_j)^2\le \frac{C}{L}.
 \end{gathered}
\]
Thus \eqref{rare:m} gives
\[
 2t\operatorname{Av} C_i(g_j)
 \ge t\operatorname{Av}\beta_z(\overline g)-At^2\operatorname{Av}\|\overline g\|^2-\frac{C}{L}
 \ge -(\frac{t}{2}+At^2)\operatorname{Av}\|\overline g\|^2-\frac{C}{L}.
\]
This proves \eqref{rare:moment}.

\par\noindent\textup{(v)}\enspace
Take a sufficiently small fixed constant $\eta>0$ and write
$\chi\triangleq\mathbf1_{\{i\ne j,\ |\langle g_i,g_j\rangle|\le\eta\}}$.
By \eqref{rare:rough}, for sufficiently large $L$ and fixed $i$, if
$S_i\triangleq\{j\in[K]:\langle g_i,g_j\rangle<-\eta\}$ is nonempty, then
\[
 \eta^2\le \|g_i\|^2\left\|\frac{1}{\#S_i}\sum\limits_{j\in S_i}g_j\right\|^2
 \le \frac{16}{\#S_i}+8\sqrt\varepsilon .
\]
Hence $\#S_i\le32\eta^{-2}$ and $\operatorname{Av}(1-\chi)\le\frac{1+32\eta^{-2}}{K}$.

Recall \eqref{vnew:prefix} and \eqref{rare:smallpref}. For $i,j\in[K]$, take $P\triangleq(g_i+g_j)_{\le s_{ijm}}=p_i+p_j$.
On $\{\chi=1\}$, consider the system
\begin{equation}\label{rare:solve}
 \begin{pmatrix} l_i(a_i)&l_i(a_j)\\ l_j(a_i)&l_j(a_j)\end{pmatrix}
 \binom{x_i'}{x_j'}
 =
 \binom{-l_i(g_j)+l_i(P)-\delta_i}{-l_j(g_i)+l_j(P)-\delta_j}.
\end{equation}
Denote the coefficient matrix of \eqref{rare:solve} by $A_{ij}$, with its rows and columns indexed in the order $(i,j)$, and denote the vector on the right-hand side by $b_{ij}'$. By
$l_h(a_h)=1-l_h(p_h)$ and $l_i(a_j)=\langle g_i,g_j\rangle+C_i(g_j)-l_i(p_j)$,
together with \eqref{rare:rough}, \eqref{rare:smallpref}, and \eqref{rare:slack}, we have
\[
 \|A_{ij}-I_2\|_{\infty\to\infty}\le\eta+o(1),\qquad
 \|b_{ij}'\|_\infty\le\eta+o(1).
\]
Thus $A_{ij}$ is invertible and the solution satisfies
\[
 \max\limits(|x_i'|,|x_j'|)\le\frac{\eta+o(1)}{1-\eta-o(1)}.
\]
For $h=i,j$, put $\sigma_h\triangleq(\lceil Lx_h'\rceil+1)/L\in\Lambda_1$. By symmetry in $i,j$, the vector $d=(1+\sigma_i)a_i+(1+\sigma_j)a_j$ belongs to the family in \eqref{rare:candidates}.
Since $\sigma_h-x_h'\in[\frac{1}{L},\frac{2}{L}]$, for $h=i,j$, \eqref{rare:solve} gives
\[
 l_h(d)-(1-\delta_h)=
 \sum\limits_{k\in\{i,j\}}(A_{ij})_{hk}(\sigma_k-x_k')
 \ge\frac{1-2\eta-o(1)}{L}>0.
\]
By \eqref{rare:smallpref} and $\chi=1$,
\[
 \|d-g_i-g_j\|\le\|P\|+|\sigma_i|\|a_i\|+|\sigma_j|\|a_j\|\le C\eta+o(1),\qquad
 \|g_i+g_j\|^2\le2+2\eta+o(1).
\]
Fix $z\in G$ with $\chi(z,i,j)=1$, and take $s=\min\limits\{\tau_{\lambda_i(z)},\tau_{\lambda_j(z)}\}$. By \eqref{vmod:G0}, $z\in D_{\lambda_i(z)\lambda_j(z)}$. By \eqref{vmod:mij} and \eqref{vnew:prefix}, $s\le s_{ijm}$, so $d_{\le s}=0$. Thus $T_dz$ and $z$ have identical coordinates for $t_k\le s$, and hence $T_dz\in D_{\lambda_i(z)\lambda_j(z)}$.
Furthermore, \eqref{rare:tangent} gives, for $h\in\{i,j\}$,
\begin{align*}
 U_{\lambda_h}(B_1(T_dz))
 &\ge a+T_h(g_h)\bigl(l_h(d)-l_h(v_h)\bigr)-rL\|d-v_h\|^2\\
 &\ge a-CrL>0.
\end{align*}
Hence
\begin{equation}\label{rare:pair}
 T_d z\in Q,\qquad \|d-g_i-g_j\|\le C\eta+o(1),\qquad \|d\|\le2 .
\end{equation}

For $i,j\in[K]$ and $h\in\{i,j\}$, set
\[
 \Delta\triangleq2\langle g_i,g_j\rangle+2(C_i(g_j)+C_j(g_i)),\qquad
 B_h\triangleq\beta_z(a_h)-2(C_i+C_j)(a_h).
\]
Set
\[
 G_2\triangleq\begin{cases}
 F_z(d)+\sigma_i^2+\sigma_j^2+\frac{m_{ij}}{L},&\chi=1,\\
 0,&\chi=0 .
 \end{cases}
\]
There exist nonnegative quantities $R_{ij}$ and a constant $A_0$, independent of $\eta$, such that $R_{ij}$ vanishes on $\{\chi=0\}$ and, on $\{\chi=1\}$,
\begin{equation}\label{rare:cost}
 G_2\le2-\frac{2\log M}{L}-\Delta+A_0\Delta^2+R_{ij},
 \qquad \operatorname{Av} R_{ij}\le \frac{C}{L} .
\end{equation}
Indeed, set $b\triangleq x_i'a_i+x_j'a_j$ and $d_0\triangleq g_i+g_j-P+b$.
By $\|d-d_0\|\le \frac{C}{L}$, $\beta_z(a_h)=\beta_z(g_h)-\beta_z(p_h)$, and
\eqref{rare:smallpref} and \eqref{rare:m},
\[
 |F_z(d)-F_z(d_0)|\le(\|d\|+\|d_0\|)\|d-d_0\|
 +\sum\limits_{h\in\{i,j\}}|\sigma_h-x_h'||\beta_z(a_h)|\le \frac{C}{L} .
\]
By \eqref{rare:solve}, $\langle g_i+g_j,P\rangle=\|P\|^2$, and $\langle P,b\rangle=0$,
\begin{align*}
 (l_i+l_j)(b)&=-l_i(g_j)-l_j(g_i)+(l_i+l_j)(P)-\delta_i-\delta_j,\\
 F_z(d_0)&=F_z(g_i)+F_z(g_j)+2\langle g_i,g_j\rangle-\|P\|^2-\beta_z(P)+\|b\|^2\\
 &\quad+2(l_i+l_j)(b)+\sum\limits_{h\in\{i,j\}}x_h' B_h\\
 &=2-\frac{2\log M}{L}+\xi_i+\xi_j-\Delta
  +2(C_i+C_j)(P)+\|P\|^2-\beta_z(P)\\
 &\quad+\|b\|^2+x_i' B_i+x_j' B_j .
\end{align*}
Moreover, since $l_i(g_j)=\frac{\Delta}{2}-C_j(g_i)$, \eqref{rare:solve} gives
\[
 |x_i'|^2+|x_j'|^2\le C\left[\Delta^2+C_i(g_j)^2+C_j(g_i)^2+
 \sum\limits_{h\in\{i,j\}}\big(|l_h(P)|^2+\delta_h^2\big)\right].
\]
For $h,k\in\{i,j\}$, \eqref{rare:moment}, \eqref{rare:smallpref}, \eqref{rare:rough}, and \eqref{rare:slack} give
\begin{align*}
 \operatorname{Av}(\|P\|^2+|\beta_z(P)|)&\le\frac{C}{L}\operatorname{Av} m_{ij}\le\frac{C}{L},\\
 \operatorname{Av} C_h(g_h)^2&=\operatorname{Av}\big[(1-F_z(g_h)+\beta_z(g_h))^2\big]\le\frac{C}{L},\\
 \operatorname{Av} |l_h(P)|^2&\le C\operatorname{Av}(\|P\|^2+|C_h(P)|)\le\frac{C}{L},\\
 \operatorname{Av} C_k(a_h)^2&\le2\operatorname{Av} C_k(g_h)^2+2\operatorname{Av} C_k(p_h)^2\le\frac{C}{L},\\
 \operatorname{Av} B_h^2&\le C\operatorname{Av}\left[\beta_z(g_h)^2+|\beta_z(p_h)|
 +\sum\limits_{k\in\{i,j\}} C_k(a_h)^2\right]\le\frac{C}{L}.
\end{align*}
Hence
\[
 \operatorname{Av}\left[\|P\|^2+|\beta_z(P)|+\frac{m_{ij}}{L}
 +\sum\limits_{h\in\{i,j\}}\left(|C_h(P)|+|l_h(P)|^2+B_h^2\right)\right]\le \frac{C}{L} .
\]

Set
\begin{align*}
 R_{ij}&\triangleq C\chi\left[\frac{1+m_{ij}}{L}+\|P\|^2+|\beta_z(P)|+C_i(g_j)^2+C_j(g_i)^2\right.\\
 &\qquad\left.+\sum\limits_{h\in\{i,j\}}\big(|\xi_h|+|C_h(P)|+|l_h(P)|^2+\delta_h^2+B_h^2\big)\right].
\end{align*}
By $\sigma_h^2\le2|x_h'|^2+\frac{8}{L^2}$, $\|b\|^2\le C(|x_i'|^2+|x_j'|^2)$, and
$2|x_h' B_h|\le |x_h'|^2+B_h^2$, taking $C$ sufficiently large proves \eqref{rare:cost}.

By $\operatorname{Av} \langle g_i,g_j\rangle=\operatorname{Av}\|\overline g\|^2$ and \eqref{rare:moment},
\begin{gather*}
 \operatorname{Av}\Delta=2\operatorname{Av}\|\overline g\|^2+4\operatorname{Av} C_i(g_j)
 \ge\frac{1}{2}\operatorname{Av}\|\overline g\|^2-\frac{C}{L},\\
 \operatorname{Av}(\chi\Delta)\ge-\frac{C_\eta}{L},
\end{gather*}
where $\operatorname{Av}|(1-\chi)\Delta|\le C\operatorname{Av}(1-\chi)\le\frac{C_\eta}{K}\le\frac{C_\eta'}{L}$.
Take $A_1\triangleq2A_0+1$ and $\Lambda\triangleq\chi(1+A_1\Delta)$. Since $\chi|\Delta|\le2\eta+o(1)$, choose $\eta$ sufficiently small so that $\chi A_1|\Delta|\le\frac{1}{2}$. Then
\[
 \frac{\chi}{2}\le\Lambda\le\frac{3\chi}{2},\qquad
 \Lambda(-\Delta+A_0\Delta^2)
 =-\chi\Delta+\chi\Delta^2(A_0-A_1+A_0A_1\Delta)\le-\chi\Delta .
\]
Multiplying both sides of \eqref{rare:cost} by $\Lambda$, taking averages, and using $\operatorname{Av}\Lambda\ge\frac{1}{3}$ and Jensen's inequality, we obtain
\begin{equation}\label{rare:lower}
 \begin{aligned}
 \frac{\operatorname{Av}(\Lambda G_2)}{\operatorname{Av}\Lambda}
 &\le 2-\frac{2\log M}{L}+\frac{C_\eta}{L},\\
 \operatorname{Av}[\chi e^{-L G_2}]
 &\ge \frac{2}{3}\operatorname{Av}\Lambda
       \exp\left\{-L\frac{\operatorname{Av}(\Lambda G_2)}{\operatorname{Av}\Lambda}\right\}
 \ge c_\eta M^2 e^{-2L}.
 \end{aligned}
\end{equation}

\par\noindent\textup{(vi)}\enspace
Recall \eqref{rare:candidates} and \eqref{rare:solve}. For $1\le i<j\le K$, let $\mathcal A_{ij}$ denote the set of elements of $\mathcal A$ whose first two entries are $i,j$. For $\xi=(i,j,m,\sigma_i,\sigma_j)\in\mathcal A_{ij}$, set
\[
 G_\xi\triangleq\{z\in G:\chi=1,\ m=m_{ij},\
 \forall h\in\{i,j\},\ L\sigma_h=\lceil Lx_h'\rceil+1\}.
\]
Set
\[
 E_\xi\triangleq T_{d_\xi}G_\xi,\qquad
 E_{ij}\triangleq\bigcup\limits_{\xi\in\mathcal A_{ij}} E_\xi .
\]
For $z\in G$, \eqref{vmod:mij} and the uniqueness of the solution $(x_i',x_j')$ in \eqref{rare:solve} give
\[
 \sum\limits_{\xi\in\mathcal A_{ij}}\mathbf1_{G_\xi}(z)=\chi(z,i,j).
\]
By \eqref{rare:pair}, $E_{ij}\subseteq Q$.
Let $1\le k<l\le K$, $\xi\in\mathcal A_{ij}$, and $\xi'\in\mathcal A_{kl}$. If
\[
 T_{d_\xi}z=T_{d_{\xi'}}z',\quad z\in G_\xi,\quad z'\in G_{\xi'},
 \qquad \{i,j\}\ne\{k,l\},
\]
take $b=b_{\xi,\xi'}(z)$.
By \eqref{rare:ops}, \eqref{rare:pair}, and $T_{b_{\xi,\xi^\prime}}=T_{d_{\xi^\prime}}^{-1}T_{d_\xi}$,
\[
 z'=T_bz,\qquad b_{\xi',\xi}(z')=-b,\qquad b=d_\xi(z)-d_{\xi'}(z'),\qquad\|b\|\le4 .
\]
By \eqref{vmod:families} and \eqref{rare:uniformbeta}, $|\beta_z(b)|,|\beta_{z'}(-b)|\le L^{-\frac{1}{4}}$.
Moreover, $\beta_z(b)+\beta_{z'}(-b)=-2\|b\|^2$, so $\|b\|\le L^{-\frac{1}{8}}$.
By \eqref{rare:pair},
\[
 \|g_i(z)+g_j(z)-g_k(z')-g_l(z')\|\le C\eta+o(1).
\]
By $|\langle g_i(z),g_j(z)\rangle|\le\eta$, $|\langle g_k(z'),g_l(z')\rangle|\le\eta$, and \eqref{rare:near},
\[
 \sum\limits_{h\in\{i,j\},\ h'\in\{k,l\}}\langle g_h(z),g_{h'}(z')\rangle
 \ge 2-2\eta-C\eta^2-o(1).
\]
Since $\{i,j\}$ and $\{k,l\}$ have at most one common element, \eqref{rare:near} shows that at most one term in the sum has $h=h'$, and that term is at most $1+o(1)$. Thus we may choose $h\in\{i,j\}$ and $h'\in\{k,l\}$ such that $h\ne h'$ and
\[
 \langle g_h(z),g_{h'}(z')\rangle
 \ge\frac{2-2\eta-C\eta^2-1-o(1)}{4}\ge\frac{1}{5}.
\]
Take $v= v_h(z)$ and $w= b+v_{h'}(z')$. Both are values at $z$ of maps in the family $\mathcal V$ of \eqref{vmod:families}. By
\[
 B_1(z)+\mathcal D(w)=B_1(z')+\mathcal D(v_{h'}(z')),
\]
and \eqref{rare:records}, the vectors $v,w$ satisfy the second relation in \eqref{rare:witness} for $\lambda_h(z),\lambda_{h'}(z')$, respectively. Moreover, \eqref{rare:m}, \eqref{rare:near}, and $\|b\|\le L^{-\frac{1}{8}}$ give
\begin{gather*}
 \begin{aligned}
 &|\|v\|^2-1|+|\|w\|^2-1|+\|v_{\le\tau_{\lambda_h(z)}}\|+\|w_{\le\tau_{\lambda_{h'}(z')}}\|\le C\left(\sqrt{\frac{\log L}{L}}+L^{-\frac{1}{8}}\right)=o(\varepsilon^3),
 \end{aligned}\\
 \langle v,w\rangle=\langle g_h(z),g_{h'}(z')\rangle+o(1)\ge\frac{1}{5}-o(1).
\end{gather*}
Then \eqref{rare:sep} implies $\frac{1}{5}-o(1)\le\langle v,w\rangle\le\sqrt\varepsilon=o(1)$, a contradiction.
Hence $E_{ij}\cap E_{kl}=\varnothing$.

Recall \eqref{vmod:weights} and \eqref{vmod:pointweights}. For $1\le i<j\le K$ and $\xi\in\mathcal A_{ij}$, we have
\[
 \pi_\xi\triangleq\pi_m^0\vartheta_1(\{\sigma_i\})\vartheta_1(\{\sigma_j\})
 \ge\frac{c}{L}e^{-m-L(\sigma_i^2+\sigma_j^2)},\qquad
 \sum\limits_{\xi\in\mathcal A_{ij}}\pi_\xi=1 .
\]
By $E_\xi\subseteq E_{ij}$ and \eqref{rare:change},
\begin{align*}
 \gamma(E_{ij})&\ge \sum\limits_{\xi\in\mathcal A_{ij}}\pi_\xi\gamma(E_\xi)
 =\sum\limits_{\xi\in\mathcal A_{ij}}\pi_\xi\int_{G_\xi}e^{-LF_z(d_\xi)}\,\mathrm d\gamma(z)\\
 &\ge\frac{c}{L}\int_G\chi(z,i,j)e^{-LG_2(z,i,j)}\,\mathrm d\gamma(z).
\end{align*}
By $\chi(z,i,j)=\chi(z,j,i)$, $G_2(z,i,j)=G_2(z,j,i)$, $\chi(z,i,i)=0$, and \eqref{vnew:average},
\[
 \sum\limits_{1\le i<j\le K}\int_G\chi e^{-LG_2}\,\mathrm d\gamma=\frac{K^2\gamma(G)}{2}\operatorname{Av}[\chi e^{-LG_2}].
\]
By the pairwise disjointness of $(E_{ij})_{1\le i<j\le K}$ and by \eqref{rare:lower},
\[
 \gamma(Q)\ge\sum\limits_{1\le i<j\le K}\gamma(E_{ij})
 \ge\frac{c K^2}{L}\,\operatorname{Av}[\chi e^{-LG_2}]
 \ge c_\eta K^2 e^{-2L}=c_\eta p^2,
\]
where $\gamma(G)\ge\frac{1}{2}$ and $\frac{M^2}{L}\ge\frac{1}{H^2}$. This contradicts \eqref{rare:contra}.
\end{proof}

We next consider three level sets of Gaussian measure at least $\rho>0$. 

\begin{lemma}\label{lem:three}
Let $\nu=N(x,rI_n)$ with $n\in\mathbb N$, $x\in\mathbb R^n$, and $r>0$. Suppose that $V_1,V_2,V_3:\mathbb R^n\to\mathbb R$ satisfy
\[
 V_j+\frac{|\cdot|^2}{2}\ \text{is convex},\qquad \nu\{V_j>h\}\geq\rho,\qquad j=1,2,3,
\]
for some $h\in\mathbb R$ and $0<\rho\leq1$. Then there are constants $D_\rho,\epsilon_\rho>0$, depending only on $\rho$, and indices $1\leq i<j\leq3$ such that
\[
 \nu\{\min\limits(V_i,V_j)>h-D_\rho r\}\ge\epsilon_\rho .
\]
\end{lemma}
\begin{proof}
Take $L= \frac{1}{2}$. Recall the notation in \eqref{rare:ops}. On the partition $\{0,1\}$, for $1\le j\le3$ set
\[
 y\triangleq x+\sqrt r\,B_1,\qquad E_j\triangleq \{V_j(y)>h\},\qquad
 P_j\triangleq \frac{31}{32}\frac{\mathbf1_{E_j}}{\gamma(E_j)}+\frac{1}{32}.
\]
Apply Lemma~\ref{rare:approx} to the three densities, take a common refinement as in \eqref{vnew:refine}, and continue to denote $P_j\circ S,S^{-1}E_j$ by $P_j,E_j$. Write $N$ for the number of increments in the refined partition and $\gamma$ for its product measure. Choose triangular maps $u_j$ such that
$\|P_{u_j}-P_j\|_1<\frac{1}{32}$. By \eqref{rare:exclude} and $P_j\le 1+\frac{1}{\rho}$, we may also require
\[
 \frac{1}{2}\int_{(\mathbb R^n)^N}\|u_j\|^2\,\mathrm d\gamma=\int_{(\mathbb R^n)^N} P_{u_j}\log P_{u_j}\,\mathrm d\gamma
 \le A_\rho\triangleq 1+\log(1+\frac{1}{\rho}).
\]
Set $d_j\triangleq \sqrt r\,\mathcal D(u_j)$. Then $|d_j|\le\sqrt r\,\|u_j\|$, and
\[
 \gamma\{V_j(y+d_j)>h\}=\int_{E_j}P_{u_j}\,\mathrm d\gamma
 \ge\frac{15}{16}.
\]
Take $C_\rho=\sqrt{20A_\rho}$. Since $\int_{(\mathbb R^n)^N}|d_j|^2\,\mathrm d\gamma\leq 2rA_\rho$, we have $\gamma\{|d_j|>C_\rho\sqrt r\}\leq 2A_\rho/C_\rho^2$. Hence
\[
 \gamma\left(\bigcap\limits_{j=1}^3\{|d_j|\le C_\rho\sqrt r,\ V_j(y+d_j)>h\}\right)
 \ge1-3\left(\frac{2A_\rho}{C_\rho^2}+\frac{1}{16}\right)\ge\frac{1}{2}.
\]
Fix a finite $\frac{1}{4}$-net $\mathcal N$ of $3S^2$ and set $D_\rho\triangleq \frac{(3\sqrt3+1)^2 C_\rho^2}{2}$. For $1\le i<j\le3$ and $w\in\mathcal N$, write
\[
 E_{ij}\triangleq \{\min\limits(V_i,V_j)(y)>h-D_\rho r\},\qquad
 u(w)\triangleq \sum\limits_{a=1}^3w_a u_a,\qquad
 d(w)\triangleq\sum\limits_{a=1}^3w_a d_a.
\]
Fix $z$ in the preceding intersection. For $j=1,2,3$, use \cite[Theorem 23.4]{Rockafellar1970} to choose $b_j+y+d_j\in\partial(V_j+\frac{|\cdot|^2}{2})(y+d_j)$. Then
\[
 V_j(y+d)\ge V_j(y+d_j)+b_j\cdot(d-d_j)-\frac{|d-d_j|^2}{2} .
\]
Set $a_j\triangleq(b_j\cdot d_l)_{l=1}^3$. Choose $e_j\in S^2$ so that $a_j=|a_j|e_j$, with an arbitrary choice of $e_j$ when $a_j=0$. Since
\[
 0\le\left|\sum\limits_{j=1}^3e_j\right|^2=3+2\sum\limits_{1\le i<j\le3}e_i\cdot e_j,
\]
we may choose $1\le i<j\le3$ so that $e_i\cdot e_j\ge-\frac{1}{2}$. For $l=i,j$,
\[
 w_0\triangleq \frac{3(e_i+e_j)}{|e_i+e_j|},\qquad
 e_l\cdot w_0=3\sqrt{\frac{1+e_i\cdot e_j}{2}}\ge\frac{3}{2}.
\]
Choose $w\in\mathcal N$ with $|w-w_0|\le\frac{1}{4}$ and put $d=d(w)$. For $l=i,j$ we have $e_l\cdot w\ge\frac{3}{2}-\frac{1}{4}=\frac{5}{4}$. Hence
\[
 a_l\cdot w\ge(a_l)_l,\qquad
 |d-d_l|\le(3\sqrt3+1)C_\rho\sqrt r .
\]
For the pair $i,j$ and the point $w$ chosen above, we obtain, for $l=i,j$,
\begin{align*}
 y(T_{u(w)}z)&=y(z)+d,\qquad b_l\cdot(d-d_l)=a_l\cdot w-(a_l)_l\ge0,\\
 V_l(y+d)&\ge V_l(y+d_l)+b_l\cdot(d-d_l)-\frac{|d-d_l|^2}{2}>h-D_\rho r.
\end{align*}
Thus $z\in T_{u(w)}^{-1}E_{ij}$. The pair $i,j$ and the point $w$ may depend on $z$. Taking the union over all pairs and all $w\in\mathcal N$, we obtain
\[
 \frac{1}{2}\le \gamma\left(\bigcup\limits_{1\le i<j\le3}\ \bigcup\limits_{w\in\mathcal N}T_{u(w)}^{-1} E_{ij}\right)
 \le3\#\mathcal N\max\limits_{1\le i<j\le3,\ w\in\mathcal N}
 \int_{E_{ij}}P_{u(w)}\,\mathrm d\gamma.
\]
For a choice attaining the maximum, set $m\triangleq\int_{E_{ij}}P_{u(w)}\,\mathrm d\gamma$. Then $m\geq\frac{1}{6\#\mathcal N}$. If $\gamma(E_{ij})<1$, applying Jensen's inequality separately on $E_{ij}$ and $E_{ij}^c$ gives
\[
 \begin{aligned}
 \frac{1}{2}\int_{(\mathbb R^n)^N}\|u(w)\|^2\,\mathrm d\gamma
 &=\int_{(\mathbb R^n)^N} P_{u(w)}\log P_{u(w)}\,\mathrm d\gamma\\
 &\ge m\log\frac{m}{\gamma(E_{ij})}+(1-m)\log\frac{1-m}{1-\gamma(E_{ij})}
 \ge \frac{1}{6\#\mathcal N}\log\frac{1}{\gamma(E_{ij})}-\log2 .
\end{aligned}
\]
Since $|w|=3$, the Cauchy--Schwarz inequality gives $\int_{(\mathbb R^n)^N}\|u(w)\|^2\,\mathrm d\gamma\leq9\sum_{a=1}^3\int_{(\mathbb R^n)^N}\|u_a\|^2\,\mathrm d\gamma\leq54A_\rho$. Taking $\epsilon_\rho\triangleq\exp\big(-6\#\mathcal N(27A_\rho+\log2)\big)$, we obtain in both cases
\[
 \nu\{\min\limits(V_i,V_j)>h-D_\rho r\}
 =\gamma(E_{ij})\ge\epsilon_\rho.
 \qedhere
\]
\end{proof}

\section{A dimension-free estimate for heat averages}\label{sec:selection}\markboth{\thesection\quad Heat averages}{}

To prove Theorem~\ref{thm:ou-hit}, we first construct nonnegative functions $g_i$ on a Gaussian product space. Each $g_i$ vanishes unless $U_i(X_N)>0$. Writing $p$ for the Gaussian measure of $\{\max_i U_i>h_0\}$, we require $\sum_i\int_{(\mathbb R^n)^N} g_i\,\mathrm d\gamma_n^{\otimes N}\geq c'p$ and $\mathcal D_0(g)\leq p$, where $\mathcal D_0$ is defined in \eqref{eq:dc-D}. We prove these estimates in Corollary~\ref{cor:assign} and use them in Section~\ref{sub:proof-hit} to bound $\sum_i\int_{\mathbb R^m} w_i\,\mathrm d\gamma_m$ from below.

\subsection{Quadratic forms and dyadic intervals}\label{sub:forms}

Let $m,N\in\mathbb N$, let $a\in\{0,\ldots,N-1\}$, and let $s_1<\cdots<s_m$ be real numbers. For $a<l\leq N$, let $(\Omega_l,\mu_l)$ be a measure space with $\mu_l(\Omega_l)=1$. Write
\[
 \Omega\triangleq\prod_{l=a+1}^N\Omega_l,\qquad
 \mu\triangleq\bigotimes_{l=a+1}^N\mu_l,\qquad
 \mathsf I f\triangleq\int_\Omega f\,\mathrm d\mu .
\]
For $X=(Z_{a+1},\ldots,Z_N)\in\Omega$ and $a\leq j\leq N$, write $Z_{\leq j}=(Z_{a+1},\ldots,Z_j)$. For $f\in L^1(\mu)$, set
\[
 P_j f(X)\triangleq\int_{\prod_{l=j+1}^N\Omega_l}
 f(Z_{\leq j},y_{j+1},\ldots,y_N)\prod_{l=j+1}^N\mathrm d\mu_l(y_l),
 \qquad \mu\text{-almost everywhere}.
\]
Thus $P_a f=\mathsf I f$ and $P_N f=f$. We say that $B$ depends only on $Z_{\leq j}$ if $\ind_B$ is a measurable function of $Z_{\leq j}$. For such $B$, Fubini's theorem gives $\int_B P_jf\,\mathrm d\mu=\int_B f\,\mathrm d\mu$ and
\begin{equation}\label{eq:proj-int}
 P_j(\ind_B f)=\ind_B P_j f,\qquad
 P_j P_k f=P_{\min(j,k)}f\quad(a\leq k\leq N).
\end{equation}
Each $P_j$ preserves nonnegativity, is a contraction on $L^1(\mu)$, and is the orthogonal projection in $L^2(\mu)$ onto the functions of $Z_{\leq j}$. For vector-valued functions we apply $P_j$ to each component. Set
\begin{equation}\label{snew:proj}
 r_j\triangleq2^{-j}\quad(j\in\mathbb Z),\qquad
 \Delta_j\triangleq P_j-P_{j-1}\quad(a<j\leq N).
\end{equation}
For $i,l\in[m]$, $r>0$, $v\in\mathbb R^m$, and $u\geq0$, set
\begin{equation}\label{snew:kernel}
 k_r(i,l)\triangleq e^{-\frac{|s_i-s_l|}{r}},\qquad
 |v|_r^2\triangleq\sum\limits_{i,l=1}^m k_r(i,l)v_iv_l,
 \quad W(u)\triangleq e^{-\frac{u}{2}}-e^{-u}.
\end{equation}
For $a\leq k\leq N$ and $v\in L^2(\mu;\mathbb R^m)$, set
\begin{align}
 \mathcal P_k(v)&\triangleq\mathsf I|P_kv|_{r_k}^2+
 \sum\limits_{j=k+1}^N\mathsf I|\Delta_jv|_{r_{j-1}}^2,\label{eq:dc-P}\\
 \mathcal D_k(v)&\triangleq 2\mathsf I|P_kv|_{r_k}^2+
 \sum\limits_{j=k+1}^N\left(1+\frac{r_{j-1}}{r_k}\right)
 \mathsf I|\Delta_jv|_{r_{j-1}}^2.\label{eq:dc-D}
\end{align}
Since $P_{j-1}\Delta_j=0$, each component of $\Delta_jv$ is orthogonal to every component of $P_{j-1}v$. Expanding $P_jv=P_{j-1}v+\Delta_jv$ gives
\begin{equation}\label{sel:ortho}
 \mathsf I|\Delta_jv|_{r_{j-1}}^2
 =\mathsf I|P_jv|_{r_{j-1}}^2-\mathsf I|P_{j-1}v|_{r_{j-1}}^2.
\end{equation}
Since $k_{r_{j-1}}(i,l)-k_{r_j}(i,l)=W(\frac{|s_i-s_l|}{r_j})$, summing over $k<j\leq N$ gives
\begin{equation}\label{eq:dc-positive}
 \mathcal P_k(v)=\mathsf I|v|_{r_N}^2+
 \sum\limits_{j=k+1}^N\mathsf I\sum\limits_{i,l=1}^m
 W\left(\frac{|s_i-s_l|}{r_j}\right)P_jv_i\,P_jv_l .
\end{equation}
By \eqref{eq:dc-positive}, $W\geq0$, and the nonnegativity of $|\cdot|_r^2$ established in Lemma~\ref{lem:dc-H} below, for $v\geq0$ we have
\[
 \sum\limits_{i=1}^m\mathsf I v_i^2\leq\mathcal P_k(v)\leq\mathcal D_k(v).
\]
Equip $H^1(\mathbb R)$ with the following norm and denote the resulting space by $\mathcal H_r$:
\[
 \|F\|_{\mathcal H_r}^2\triangleq \frac{1}{2r}\int_{\mathbb R}(|F|^2+r^2|F'|^2)\,\mathrm dt .
\]
For each $F\in\mathcal H_r$, take its continuous representative. For a nondegenerate interval $I$, set
\[
 h_r(F;I)\triangleq
 \frac{1}{2r}\int_I(|F|^2+r^2|F'|^2)\,\mathrm dt
 +\frac{1}{2}\sum\limits_{x\in\partial I\cap\mathbb R}|F(x)|^2 .
\]
Let $b\in\mathbb N$ and let $(I_\nu)_{\nu=1}^b$ be nondegenerate intervals at pairwise positive distances. Set
\[
 h_r\Big(F;\bigcup\limits_{\nu=1}^b I_\nu\Big)\triangleq \sum\limits_{\nu=1}^b h_r(F;I_\nu),\qquad h_r(F;\varnothing)\triangleq 0.
\]
In the partitions below, intervals are closed on the left and open on the right.
\begin{lemma}\label{lem:dc-H}
The function $|\cdot|_r$ is a norm, and
\begin{equation}\label{eq:dc-RK}
 |v|_r=\sup\limits_{\|F\|_{\mathcal H_r}\leq1}
 \sum\limits_{i=1}^m v_i F(s_i).
\end{equation}
For $F\in\mathcal H_r$, if $\{s_i:v_i\ne0\}\subseteq I$, then
\[
 \left|\sum\limits_{i=1}^m v_i F(s_i)\right|^2\leq |v|_r^2 h_r(F;I).
\]
Set $D\triangleq\bigcup\limits_{\nu=1}^b I_\nu$. If $\{s_i:v_i\ne0\}\subseteq D$ and $\operatorname{dist}(I_\mu,I_\nu)\geq8r$ for $1\leq\mu<\nu\leq b$, then
\begin{equation}\label{eq:dc-hole}
 \left|\sum\limits_{i=1}^m v_i F(s_i)\right|^2\leq 2|v|_r^2 h_r(F;D).
\end{equation}
\end{lemma}
\begin{proof}
For $x,t\in\mathbb R$, set $K_x(t)\triangleq \exp\big(-\frac{|t-x|}{r}\big)$ and $G\triangleq \sum\limits_{i=1}^m v_iK_{s_i}$. Integration by parts gives
\[
 \langle F,K_x\rangle_{\mathcal H_r}
 =\frac{r}{2} F(x)\big(K_x'(x-)-K_x'(x+)\big)=F(x),
 \qquad \|G\|_{\mathcal H_r}^2=|v|_r^2 .
\]
Since $G'(s_i+)-G'(s_i-)=-\frac{2v_i}{r}$, the equality $G=0$ implies $v_i=0$ for every $i\in[m]$. Thus $|\cdot|_r$ is a norm, and
\[
 |v|_r=\|G\|_{\mathcal H_r}
 =\sup\limits_{\|F\|_{\mathcal H_r}\leq1}\langle F,G\rangle_{\mathcal H_r}
 =\sup\limits_{\|F\|_{\mathcal H_r}\leq1}\sum\limits_{i=1}^m v_i F(s_i).
\]
Set $F_{\rm ext}(t)\triangleq F(\pi_I(t))K_{\pi_I(t)}(t)$, where $\pi_I(t)$ is the nearest point to $t$ in $\overline I$. Then
\[
 \|F_{\rm ext}\|_{\mathcal H_r}^2
 =\frac{1}{2r}\int_I (|F|^2+r^2|F'|^2)\,\mathrm dt
 +\sum\limits_{x\in\partial I\cap\mathbb R}\frac{|F(x)|^2}{r}\int_0^\infty e^{-\frac{2t}{r}}\,\mathrm dt
 =h_r(F;I).
\]
Hence $\left|\sum\limits_{i=1}^m v_i F(s_i)\right|^2=|\langle F_{\rm ext},G\rangle_{\mathcal H_r}|^2\leq |v|_r^2 h_r(F;I)$. Translate each bounded component of $\mathbb R\setminus\overline D$ to $(0,l)$, where $l\geq8r$. Let the endpoint values be $u_0,u_1$, and set
\[
 F_*(t)\triangleq \frac{u_0\sinh(\frac{l-t}{r})+u_1\sinh(\frac{t}{r})}{\sinh(\frac{l}{r})},\qquad 0\leq t\leq l.
\]
Since $r^2F_*''=F_*$, the integral term over this gap equals $\frac{r}{2}[F_*F_*']_0^l$, that is,
\[
 \frac{(u_0^2+u_1^2)\cosh(\frac{l}{r})-2u_0u_1}{2\sinh(\frac{l}{r})}
 \leq\frac{1}{2}\coth\left(\frac{l}{2r}\right)(u_0^2+u_1^2)
 \leq u_0^2+u_1^2 .
\]
On each remaining interval $(-\infty,x)$ or $(x,\infty)$, put $F_{\rm ext}(t)=F(x)K_x(t)$.
This gives $\|F_{\rm ext}\|_{\mathcal H_r}^2\leq2h_r(F;D)$. Thus \eqref{eq:dc-hole} follows from \eqref{eq:dc-RK}.
\end{proof}

For each $k$, we shall use translates of the dyadic intervals of length $8r_k=2^{3-k}$ and average over the translation. For $\theta=(\theta_k)_{k=a+1}^N\in\Theta\triangleq\prod_{k=a+1}^N[0,8r_k)$, set
\begin{equation}\label{snew:product}
 \mathrm d\lambda(\theta)\triangleq\prod\limits_{k=a+1}^N\frac{\mathrm d\theta_k}{8r_k},\qquad
 \mu_*\triangleq\mu\otimes\lambda,\qquad
 \mathsf I_\theta f\triangleq\int_\Theta f\,\mathrm d\lambda,\qquad
 \mathsf I_* f\triangleq\int_{\Omega\times\Theta} f\,\mathrm d\mu_* .
\end{equation}
A subscript $\theta_k$ or $\theta_{>j}$ on $\mathsf I$ means that we integrate only in the indicated coordinates, with the factors in \eqref{snew:product}. Write $\theta_{\leq j}=(\theta_{a+1},\ldots,\theta_j)$ and $\theta_{>j}=(\theta_{j+1},\ldots,\theta_N)$. On $\Omega\times\Theta$, let $P_j$ integrate in $Z_{j+1},\ldots,Z_N$ and $\theta_{>j}$. Thus, for $f\in L^1(\mu_*)$,
\begin{equation}\label{snew:star}
 (P_j f)(X,\theta)=P_j\big[(\mathsf I_{\theta_{>j}} f)(\,\cdot\,,\theta_{\leq j})\big](X),
 \qquad \mu_*\text{-almost everywhere},
\end{equation}
where $P_j$ on the right acts on $\Omega$. The identities in \eqref{eq:proj-int} hold on the product space for sets $B$ depending only on $(Z_{\leq j},\theta_{\leq j})$. By Fubini's theorem,
\[
 \mathsf I_\theta P_j f=P_j(\mathsf I_\theta f),\qquad
 \mathsf I_\theta\Delta_j f=\Delta_j(\mathsf I_\theta f).
\]
Write $\mathcal P_k^*,\mathcal D_k^*$ for the forms in \eqref{eq:dc-P} and \eqref{eq:dc-D} on $(\Omega\times\Theta,\mu_*)$.

We use the following intervals to partition $[m]$. For $a<k\leq N$, $\ell\in\mathbb Z$ and $i\in[m]$, write
\begin{equation}\label{snew:intervals}
 J_{k,\ell}\triangleq \theta_k+8r_k[\ell,\ell+1),\qquad n_k(i)\triangleq \left\lfloor\frac{s_i-\theta_k}{8r_k}\right\rfloor,\qquad s_i\in J_{k,n_k(i)}.
\end{equation}
Write $\nu(J_{k,\ell})\triangleq\ell$. For each $a<k\leq N$, let $\mathcal J_k$ be a subfamily of the intervals $J_{k,\ell}$ such that $\{J_{k,\ell}\in\mathcal J_k\}$ depends only on $(Z_{\leq k},\theta_{\leq k})$ for every $\ell\in\mathbb Z$. For $a\leq k\leq N$, set
\[
 D_k\triangleq\mathbb R\setminus\bigcup\limits_{a<u\leq k}\bigcup\limits_{J\in\mathcal J_u}J,\qquad
 \mathcal A_k\triangleq\{i\in[m]:s_i\in D_k\}.
\]
In particular, $D_a=\mathbb R$ and $\mathcal A_a=[m]$. For $a<k\leq N$ and any $J=J_{k,\ell}$, put
\begin{equation}\label{snew:partition}
 V(J)\triangleq\{i\in\mathcal A_{k-1}:s_i\in J\},\qquad
 \mathcal V_k\triangleq\{V(J):J\in\mathcal J_k\}.
\end{equation}
We require that $V(J)\ne\varnothing$ for $J\in\mathcal J_k$ and that $\mathcal A_N=\varnothing$. For $J\in\mathcal J_k$, write $I_{V(J)}\triangleq D_{k-1}\cap J$. Then
\[
 \mathcal U_k\triangleq\mathcal A_{k-1}\setminus\mathcal A_k
 =\bigsqcup\limits_{V\in\mathcal V_k}V,\qquad
 [m]=\bigsqcup\limits_{k=a+1}^N\mathcal U_k .
\]
For each $i\in[m]$, the set $\{i\in\mathcal U_k\}$ depends only on $(Z_{\leq k},\theta_{\leq k})$. By \eqref{snew:intervals},
\[
 \{\theta_k:n_k(i)=\ell\}=[0,8r_k)\cap(s_i-8r_k(\ell+1),s_i-8r_k\ell].
\]
In particular, for fixed $k$ the vector $(n_k(i))_{i=1}^m$ takes only finitely many values. If $s_i<s_l$, then $n_k(i)\ne n_k(l)$ precisely when $(s_i,s_l]$ contains a point $\theta_k+8r_k u$ with $u\in\mathbb Z$. Reducing this interval modulo $8r_k$ gives
\begin{equation}\label{eq:length}
 \frac{1}{8r_k}\big|\{\theta_k\in[0,8r_k):n_k(i)\ne n_k(l)\}\big|=\min\left\{1,\frac{|s_i-s_l|}{8r_k}\right\}.
\end{equation}
Since $\mathbb R\setminus D_{k-1}=\bigcup\limits_{a<u<k}\bigcup\limits_{J\in\mathcal J_u}J$, each of its nonempty connected components has length at least $8r_{k-1}>8r_k$. Thus $I_V$ is an interval. By \eqref{snew:partition},
if $i\in\mathcal U_k$ and $l\in\mathcal A_k$, then $n_k(i)\ne n_k(l)$.
For the families in \eqref{snew:partition} and $f=(f_i)_{i=1}^m\in L^1_+(\mu_*;\mathbb R^m)$, apply $P_j$ as in \eqref{snew:star} before integrating in $X$ with $\theta$ fixed. For $a\leq j\leq N$, $i\in[m]$, $a<k\leq N$, and $V=V(J_{k,\ell})$, set
\begin{equation}\label{eq:di-ST}
\begin{aligned}
 q_i^f(j)&\triangleq P_j f_i,\qquad q_V^f\triangleq \sum\limits_{i\in V}q_i^f(k),\\
 S_\theta(f)&\triangleq \mathsf I\sum\limits_{k=a+1}^N\sum\limits_{V\in\mathcal V_k}(q_V^f)^2,\\
 T_\theta(f)&\triangleq \mathsf I\sum\limits_{j=a+1}^N\sum\limits_{i,l\in\mathcal A_{j-1}}
 W\left(\frac{|s_i-s_l|}{r_j}\right)q_i^f(j)q_l^f(j),\\
 S(f)&\triangleq\mathsf I_\theta S_\theta(f),\qquad T(f)\triangleq\mathsf I_\theta T_\theta(f).
\end{aligned}
\end{equation}
When $f=b$, omit the superscript $b$ in $q_i^b(j),q_V^b$. In what follows, we use the convention $0/0=0$.
\begin{lemma}\label{lem:dc-glue}
Let the families $\mathcal J_k$ be as in \eqref{snew:partition}, and let $b=(b_i)_{i=1}^m$, where $0\leq b_i\in L^2(\mu)$.
For $a<k\leq N$ and $\varnothing\ne V\subseteq[m]$, take
\[
 0\leq g^V\in L^2(\mu_*;\mathbb R^m),
 \qquad g_i^V=\mathbf1_{\{V\in\mathcal V_k,\ i\in V\}}g_i^V .
\]
Here $g^V$ depends on $\theta$ only through $\theta_{\leq k}$, and we omit $k$ from the notation. Suppose that $A\geq0$ and that, for every $a<k\leq N$ and $V\in\mathcal V_k$,
\begin{equation}\label{eq:dc-total}
 \sum\limits_{i\in V}P_k g_i^V\leq A q_V .
\end{equation}
Set
\[
 g^*\triangleq\sum\limits_{k=a+1}^N\sum\limits_{\varnothing\ne V\subseteq[m]}g^V,\qquad
 g\triangleq\mathsf I_\theta g^* .
\]
Then there is an absolute constant $C$ such that
\begin{equation}\label{eq:dc-main}
 \mathcal D_a(g)
 \leq\mathsf I_\theta
 \sum\limits_{k=a+1}^N\sum\limits_{\varnothing\ne V\subseteq[m]}\sum\limits_{j=k+1}^N
 \left(1+\frac{r_{j-1}}{r_k}\right)
 \mathsf I|\Delta_j g^V|_{r_{j-1}}^2
 +CA^2(S(b)+T(b)).
\end{equation}
If $B\subseteq\Omega$ is measurable and $\mathbf1_Bg_i^V=0$ for every $a<k\leq N$ and $\varnothing\ne V\subseteq[m]$, then $\mathbf1_Bg_i=0$.
\end{lemma}
\begin{proof}
Fix $a<j\leq N$. Take $F\in\mathcal H_{r_{j-1}}$ which does not depend on the translations. For $a\leq k<j$, set $\lambda_k\triangleq\frac{r_k}{r_k+r_{j-1}}$. Splitting an interval $I$ at $t\in I^\circ$ gives
\[
 h_{r_{j-1}}(F;I\cap(-\infty,t))+h_{r_{j-1}}(F;I\cap[t,\infty))-h_{r_{j-1}}(F;I)=|F(t)|^2 .
\]
For $a<k<j$, fix $X,\theta_{\leq k-1}$ and sum over the endpoints $t=\theta_k+8r_k\ell$ in the interior of $D_{k-1}$. Averaging the increase in $h_{r_{j-1}}$ over $\theta_k$ gives the upper bound
\[
 \frac{1}{8r_k}\int_0^{8r_k}\sum\limits_{\ell\in\mathbb Z}
 \mathbf1_{D_{k-1}}(\theta_k+8r_k\ell)|F(\theta_k+8r_k\ell)|^2\,\mathrm d\theta_k
 =\frac{1}{8r_k}\int_{D_{k-1}}|F|^2\,\mathrm dt .
\]
This gives
\begin{align*}
 &\mathsf I_{\theta_k}
 \left[\sum\limits_{V\in\mathcal V_k}h_{r_{j-1}}(F;I_V)+h_{r_{j-1}}(F;D_k)\right]\\
 &\qquad\leq h_{r_{j-1}}(F;D_{k-1})+
 \frac{1}{8r_k}\int_{D_{k-1}}|F|^2\,\mathrm dt
 \leq\left(1+\frac{r_{j-1}}{4r_k}\right)h_{r_{j-1}}(F;D_{k-1}).
\end{align*}
For $a<k<j$, we have $\frac{r_{j-1}}{r_k}\leq1$, and hence
\[
 \Big(1+\frac{r_{j-1}}{4r_k}\Big)\Big(1+\frac{r_{j-1}}{2r_k}\Big)\leq1+\frac{r_{j-1}}{r_k} .
\]
Since $r_{k-1}=2r_k$, we have $\lambda_k(1+\frac{r_{j-1}}{4r_k})\leq \lambda_{k-1}$. Multiply the estimate for the average over $\theta_k$ by $\lambda_k$, integrate in $\theta_{\leq k-1}$, and sum over $a<k<j$ to obtain
\begin{equation}\label{eq:dc-absorb}
 \mathsf I_\theta\left[
 \sum\limits_{a<k<j}\lambda_k\sum\limits_{V\in\mathcal V_k}h_{r_{j-1}}(F;I_V)
 +\lambda_{j-1}h_{r_{j-1}}(F;D_{j-1})\right]
 \leq \lambda_a\|F\|_{\mathcal H_{r_{j-1}}}^2.
\end{equation}
For $i\in[m]$, set
\[
 m_i\triangleq\sum\limits_{k=a+1}^N\mathbf1_{\{i\in\mathcal U_k\}}P_k g_i^*,\qquad \mathbf m=(m_i)_{i=1}^m .
\]
By \eqref{eq:proj-int}, the $k$th summand equals $P_k(\mathbf1_{\{i\in\mathcal U_k\}}g_i^*)$. Since $\Delta_jP_k=0$ for $k<j$ and $\Delta_jP_k=\Delta_j$ for $k\geq j$, we have
\[
 \Delta_jm_i
 =\sum\limits_{k=j}^N\Delta_j(\mathbf1_{\{i\in\mathcal U_k\}}g_i^*)
 =\Delta_j(\mathbf1_{\{i\in\mathcal A_{j-1}\}}g_i^*)
 =\mathbf1_{\{i\in\mathcal A_{j-1}\}}\Delta_jg_i^* .
\]
The last equality holds since $\mathcal A_{j-1}$ depends only on $(Z_{\leq j-1},\theta_{\leq j-1})$. Consequently,
\[
 \Delta_jg=\mathsf I_\theta\Delta_jg^*
 =\mathsf I_\theta\left(\Delta_j\mathbf m+
 \sum\limits_{a<k<j}\sum\limits_{\varnothing\ne V\subseteq[m]}\Delta_j g^V\right).
\]
For $a<k<j$, the set $\{V\in\mathcal V_k\}$ depends only on $(Z_{\leq k},\theta_{\leq k})$ for every $\varnothing\ne V\subseteq[m]$. Hence, for $V\in\mathcal V_k$,
\[
 \{s_i:\Delta_jg_i^V\ne0\}\subseteq I_V,
 \qquad \{s_i:\Delta_jm_i\ne0\}\subseteq D_{j-1}.
\]
Any two distinct connected components of $D_{j-1}$ are at distance at least $8r_{j-1}$. Lemma~\ref{lem:dc-H}, the Cauchy--Schwarz inequality, and \eqref{eq:dc-absorb} therefore give
\begin{align*}
 &\left|\sum\limits_{i=1}^m (\Delta_j g_i)F(s_i)\right|^2\\
 &\quad\leq \lambda_a\|F\|_{\mathcal H_{r_{j-1}}}^2
 \mathsf I_\theta\left[
 \sum\limits_{a<k<j} \lambda_k^{-1}\sum\limits_{\varnothing\ne V\subseteq[m]}|\Delta_j g^V|_{r_{j-1}}^2
 +2\lambda_{j-1}^{-1}|\Delta_j\mathbf m|_{r_{j-1}}^2\right].
\end{align*}
Using \eqref{eq:dc-RK}, $\lambda_a^{-1}=1+\frac{r_{j-1}}{r_a}$, $\lambda_{j-1}^{-1}=2$, and $P_ag=P_ag^*=P_a\mathbf m$, we integrate and sum over $a<j\leq N$ to obtain
\begin{equation}\label{eq:dc-future}
 \mathcal D_a(g)\leq
 \mathsf I_\theta\sum\limits_{k=a+1}^N\sum\limits_{\varnothing\ne V\subseteq[m]}\sum\limits_{j=k+1}^N
 \left(1+\frac{r_{j-1}}{r_k}\right)
 \mathsf I|\Delta_j g^V|_{r_{j-1}}^2
 +4\mathcal P_a^*(\mathbf m).
\end{equation}
This argument uses only the partition in \eqref{snew:partition} and the measurability, square integrability, and support conditions of $g^V$. Thus \eqref{eq:dc-future} remains valid without assumption \eqref{eq:dc-total}.
For $a<k\leq N$, $V\in\mathcal V_k$, and $i\in V$, set
\[
 \alpha_V\triangleq \frac{\sum\limits_{i\in V}m_i}{q_V},\qquad
 \widetilde m_i\triangleq \alpha_Vq_i(k),\qquad \widetilde{\mathbf m}=(\widetilde m_i)_{i=1}^m .
\]
On $\{V\in\mathcal V_k\}$, we have $m_i=P_k g_i^V$ for every $i\in V$, so \eqref{eq:dc-total} gives $\sum\limits_{i\in V}m_i\leq A q_V$. In particular, when $q_V=0$, the convention gives $\alpha_V=0$; hence $0\leq\alpha_V\leq A$ always holds. Let the coordinates of $e^k$ be $e_i^k\triangleq \mathbf1_{\{i\in\mathcal U_k\}}(m_i-\widetilde m_i)$. This vector depends only on $(Z_{\leq k},\theta_{\leq k})$ and, for every $V\in\mathcal V_k$, satisfies
\[
 \sum\limits_{i\in V}e_i^k=0,\qquad
 \sum\limits_{i\in V}|e_i^k|\leq2Aq_V.
\]
Take $t_V\in I_V$. Since the intervals $I_V$ are pairwise disjoint and $|I_V|\leq8r_k$, we use
\[
 \sum\limits_{i=1}^m e_i^kF(s_i)=\sum\limits_{V\in\mathcal V_k}\sum\limits_{i\in V} e_i^k\int_{t_V}^{s_i}F'(t)\,\mathrm dt
\]
together with the Cauchy--Schwarz inequality to obtain, for $R>0$,
\begin{align*}
 \left|\sum\limits_{i=1}^m e_i^k F(s_i)\right|
 &\leq2A\sum\limits_{V\in\mathcal V_k}q_V\sqrt{8r_k}
 \left(\int_{I_V}|F'|^2\,\mathrm dt\right)^{\frac{1}{2}}\\
 &\leq 8A\sqrt{\frac{r_k}{R}}
 \left(\sum\limits_{V\in\mathcal V_k}q_V^2\right)^{\frac{1}{2}}
 \|F\|_{\mathcal H_R}.
\end{align*}
Write $S_k\triangleq (\mathsf I_*\sum\limits_{V\in\mathcal V_k}q_V^2)^{\frac{1}{2}}$. By \eqref{eq:dc-RK},
\[
 \left(\mathsf I_*|e^k|_R^2\right)^{\frac{1}{2}}\leq8A\sqrt{\frac{r_k}{R}}\, S_k .
\]
Since $\mathbf m-\widetilde{\mathbf m}=\sum\limits_{k=a+1}^Ne^k$, $\Delta_j e^k=0$ when $j>k$, and $P_a$ and the $\Delta_j$ are orthogonal projections on $L^2(\mu_*)$ by \eqref{eq:proj-int},
\begin{align*}
 \mathcal P_a^*(\mathbf m-\widetilde{\mathbf m})
 &\leq 64 A^2\left[
 \left(\sum\limits_{k=a+1}^N2^{-\frac{k-a}{2}}S_k\right)^2+
 \sum\limits_{j=a+1}^N\left(\sum\limits_{k=j}^N2^{-\frac{k-j+1}{2}}S_k\right)^2\right]\\
 &\leq C A^2\sum\limits_{k=a+1}^NS_k^2.
\end{align*}
Here we have used, for every $(x_l)_{l\geq0}\in \ell^2$,
\[
 \left(\sum\limits_{l\geq0}2^{-\frac{l}{2}}x_l\right)^2
 \leq\frac{1}{1-2^{-\frac{1}{2}}}\sum\limits_{l\geq0}2^{-\frac{l}{2}}x_l^2 .
\]
By \eqref{eq:di-ST}, $\sum\limits_{k=a+1}^NS_k^2=S(b)$, so
\begin{equation}\label{eq:dc-relocation}
 \mathcal P_a^*(\mathbf m-\widetilde{\mathbf m})\leq CA^2S(b) .
\end{equation}
For $a<j\leq N$ and $i\in\mathcal A_{j-1}$, we have
\begin{equation}\label{eq:dc-index-bound}
 0\leq P_j\widetilde m_i\leq A q_i(j).
\end{equation}
Indeed, $\alpha_V\leq A$ and \eqref{eq:proj-int} gives
\[
 \sum\limits_{k=j}^NP_j(\mathbf1_{\{i\in\mathcal U_k\}}P_k b_i)
 =P_j(\mathbf1_{\{i\in\mathcal A_{j-1}\}}b_i)
 =\mathbf1_{\{i\in\mathcal A_{j-1}\}}q_i(j).
\]
For $I\subseteq[m]$ and $v\in\mathbb R^m$, write $v_I\triangleq(\mathbf1_{\{i\in I\}}v_i)_{i=1}^m$. On $\{i\in\mathcal U_k\}$ with $k<j$, $\widetilde m_i$ depends only on $(Z_{\leq k},\theta_{\leq k})$. Thus $\Delta_j\widetilde{\mathbf m}=(\Delta_j\widetilde{\mathbf m})_{\mathcal A_{j-1}}$. Since $\mathcal A_{j-1}$ depends only on $(Z_{\leq j-1},\theta_{\leq j-1})$, orthogonality of the ranges of $P_{j-1}$ and $\Delta_j$ gives
\[
 \mathsf I_*|(P_{j-1}\widetilde{\mathbf m})_{\mathcal A_{j-1}}|_{r_{j-1}}^2+
 \mathsf I_*|\Delta_j\widetilde{\mathbf m}|_{r_{j-1}}^2
 =\mathsf I_*|(P_j\widetilde{\mathbf m})_{\mathcal A_{j-1}}|_{r_{j-1}}^2.
\]
Set
\[
 B_j(i,l)\triangleq \left\{(i,l)\in\mathcal A_{j-1}^2
 \setminus\left(\mathcal A_j^2\cup\bigcup\limits_{V\in\mathcal V_j}V^2\right)\right\}.
\]
Since $k_{r_{j-1}}(i,l)=k_{r_j}(i,l)+W\big(\frac{|s_i-s_l|}{r_j}\big)$ and $\mathcal A_N=\varnothing$, summing over $a<j\leq N$ gives
\begin{equation}\label{sel:split}
\begin{aligned}
 \mathcal P_a^*(\widetilde{\mathbf m})
 &=\mathsf I_*\sum\limits_{j=a+1}^N\sum\limits_{V\in\mathcal V_j}|(P_j\widetilde{\mathbf m})_V|_{r_j}^2\\
 &\quad+\mathsf I_*\sum\limits_{j=a+1}^N\sum\limits_{i,l\in \mathcal A_{j-1}}
  W\left(\frac{|s_i-s_l|}{r_j}\right)(P_j\widetilde m_i)(P_j\widetilde m_l)\\
 &\quad+\mathsf I_*\sum\limits_{j=a+1}^N\sum\limits_{i,l=1}^m
 \mathbf1_{B_j(i,l)} k_{r_j}(i,l)(P_j\widetilde m_i)(P_j\widetilde m_l).
\end{aligned}
\end{equation}
By \eqref{eq:dc-index-bound}, the sum of the first two terms on the right-hand side of \eqref{sel:split} is at most $A^2(S(b)+T(b))$. For the last term, on $B_j(i,l)$, \eqref{snew:partition} and \eqref{eq:dc-index-bound} give
\[
 n_j(i)\ne n_j(l),\quad
 (P_j\widetilde m_i)(P_j\widetilde m_l)\leq A^2q_i(j)q_l(j).
\]
Neither $q_i(j)$ nor $q_l(j)$ depends on $\theta_j$. Using \eqref{eq:length}, we obtain
\begin{equation}\label{sel:pair}
\begin{aligned}
 \mathsf I_{\theta_j}\left[\mathbf1_{B_j(i,l)} k_{r_j}(i,l)\right]
 &\leq\mathbf1_{\{i,l\in \mathcal A_{j-1}\}}k_{r_j}(i,l)\min\limits\left\{1,\frac{|s_i-s_l|}{8r_j}\right\}\\
 &\leq\frac{1}{4}\mathbf1_{\{i,l\in \mathcal A_{j-1}\}} W\left(\frac{|s_i-s_l|}{r_j}\right).
\end{aligned}
\end{equation}
The second inequality in \eqref{sel:pair} follows from $e^t-1\geq t$ with $t=\frac{|s_i-s_l|}{2r_j}$. Thus $\mathcal P_a^*(\widetilde{\mathbf m})\leq A^2(S(b)+2T(b))$. Combining \eqref{eq:dc-relocation} and \eqref{eq:dc-future} with
\[
 \mathcal P_a^*(\mathbf m)
 \leq2\mathcal P_a^*(\mathbf m-\widetilde{\mathbf m})+2\mathcal P_a^*(\widetilde{\mathbf m})
\]
yields \eqref{eq:dc-main}.
\end{proof}

\subsection{Estimates for the interval sums}\label{sub:rules}

Recall \eqref{snew:intervals} and \eqref{snew:partition}. Suppose that $0\leq b_i\in L^1(\mu)$ for $1\leq i\leq m$, and that
\[
 \sum\limits_{i=1}^m b_i\leq1,\qquad \sum\limits_{i=1}^m\mathsf I b_i>0,\qquad
 |s_i-s_l|\geq8r_N,\quad 1\leq i<l\leq m .
\]
For $E\subseteq[m]$, write
\begin{equation}\label{snew:mass}
 A_i\triangleq \mathsf I b_i,\qquad A(E)\triangleq \sum\limits_{i\in E}A_i,\qquad
 p\triangleq \sum\limits_{i=1}^m A_i>0 .
\end{equation}
Set $\beta\triangleq \frac{1}{32}$. Recalling \eqref{snew:proj}, for $i\in[m]$, $h\in\mathbb Z$, and $y\in\mathbb R$, set
\begin{equation}\label{eq:charge-local}
\begin{gathered}
 M_i(h)\triangleq \frac{1}{p}\sum\limits_{\substack{l\in[m]\\ |s_l-s_i|\leq r_h}} A_l,\qquad
 \Theta_i^h\triangleq\Theta^h(s_i),\\
 \Theta^h(y)\triangleq \left(\frac{1}{p}\sum\limits_{l=1}^m\frac{A_l}{1+\frac{|s_l-y|}{r_h}}\right)^\beta .
\end{gathered}
\end{equation}
Since $r_{h+1}=\frac{r_h}{2}$, we have $\Theta^{h+1}(y)\leq\Theta^h(y)$. The inequality $1+\frac{|s_l-w|}{r_h}\leq(1+\frac{|s_l-y|}{r_h})(1+\frac{|y-w|}{r_h})$ gives, for $w\in\mathbb R$,
\begin{equation}\label{eq:charge-shift}
 \Theta^h(y)\leq(1+\frac{|y-w|}{r_h})^\beta\Theta^h(w),\qquad
 \Theta_i^{h+1}\geq2^{-\beta}\Theta_i^h,\qquad M_i(h)\leq 2(\Theta_i^h)^{\frac{1}{\beta}}.
\end{equation}
For each $i\in[m]$, set
\[
 \mathcal B_i\triangleq \{h\in\mathbb Z:M_i(h+3)\leq\frac{1}{2} M_i(h-1)\}.
\]
For $i,l\in[m]$ with $i\ne l$, take the unique $h\in\mathbb Z$ such that $r_{h+1}<|s_i-s_l|\leq r_h$. Since $2r_{h+3}<|s_i-s_l|$, the two closed intervals centered at $s_i,s_l$ with radius $r_{h+3}$ are disjoint. Moreover, $|s_i-s_l|+r_{h+3}\leq r_{h-1}$, so their union is contained in the intersection of the two closed intervals centered at $s_i,s_l$ with radius $r_{h-1}$. Hence
\[
 M_i(h+3)+M_l(h+3)\leq\min\limits\{M_i(h-1),M_l(h-1)\}.
\]
Consequently,
\begin{equation}\label{snew:pair}
 r_{h+1}<|s_i-s_l|\leq r_h\quad\Longrightarrow\quad h\in\mathcal B_i\cup\mathcal B_l .
\end{equation}
Indeed, otherwise $M_i(h+3)+M_l(h+3)$ would exceed $\frac12(M_i(h-1)+M_l(h-1))$ and hence also the smaller of the two terms $M_i(h-1),M_l(h-1)$.
\begin{lemma}\label{lem:charge-sum}
For every $i\in[m]$ and $v,\ell\in\mathbb Z$,
\begin{equation}\label{eq:charge-sum}
 \sum\limits_{\substack{j\geq v\\j+\ell\in\mathcal B_i}} \Theta_i^j
 \leq C(1+|\ell|)\Theta_i^v .
\end{equation}
\end{lemma}
\begin{proof}
Fix $j\geq v$ and $l\in[m]$. Decomposing according to the size of $|s_l-s_i|$ gives
\[
 \frac{r_j}{r_j+|s_l-s_i|}\leq
 \begin{cases}
  2^{1+v-j}\frac{r_v}{r_v+|s_l-s_i|}, & |s_l-s_i|>r_v,\\
  2^{1-b}, & r_{j-b+1}<|s_l-s_i|\leq r_{j-b},\quad 1\leq b\leq j-v,\\
  1, & |s_l-s_i|\leq r_j.
 \end{cases}
\]
By \eqref{eq:charge-local} and the subadditivity of $t^\beta$,
\[
 \Theta_i^j\leq C2^{-\beta(j-v)}\Theta_i^v
 +C\sum\limits_{b=0}^{j-v}2^{-\beta b} M_i(j-b)^\beta .
\]
Fix an integer $b\geq0$. Among the integers satisfying $j\geq v+b$ and $j+\ell\in\mathcal B_i$, at most $1+|\ell|$ satisfy $j+\ell-1<v$. Divide the remaining integers into residue classes modulo $b+|\ell|+8$, and list each nonempty class in increasing order as $(j_t)$. Then, for each $t\geq2$ in this sequence,
\[
 M_i(j_t-b)\leq M_i(j_{t-1}+\ell+3)
 \leq\frac{1}{2} M_i(j_{t-1}+\ell-1)\leq 2^{1-t}M_i(v).
\]
Indeed, $j_1+\ell-1\geq v$ and $j_t-j_{t-1}\geq b+|\ell|+8$, so
$M_i(j_t+\ell-1)\leq M_i(j_{t-1}+\ell+3)\leq\frac{1}{2}M_i(j_{t-1}+\ell-1)$. Consequently,
\[
 \sum\limits_{\substack{j\geq v+b\\j+\ell\in\mathcal B_i}}M_i(j-b)^\beta
 \leq C(1+b+|\ell|)M_i(v)^\beta.
\]
Thus \eqref{eq:charge-shift} gives
\[
 \sum\limits_{\substack{j\geq v\\j+\ell\in\mathcal B_i}}\Theta_i^j
 \leq C\Theta_i^v\sum\limits_{b\geq0}2^{-\beta b}(1+b+|\ell|)
 \leq C(1+|\ell|)\Theta_i^v .
\]
\end{proof}
Recall \eqref{snew:mass} and \eqref{snew:intervals}. For $a<j\leq N$, let $J=J_{j,\ell}$ contain at least one $s_i$. Set
\begin{equation}\label{snew:eps}
 i_J\triangleq \min\limits\{i\in[m]:s_i\in J\},\qquad \Theta_J^j\triangleq \Theta_{i_J}^j,\qquad
 R\geq2,\quad \varepsilon_R\triangleq (25R)^{-\beta}.
\end{equation}
Let $\mathcal J_j$ consist of the intervals $J=J_{j,\ell}$ with $V(J)\ne\varnothing$ for which
\begin{equation}\label{eq:charge-static}
 j=N\qquad\text{or}\qquad
 \min\limits_{i\in[m]:\,s_i\in J}\Theta_i^j\leq \varepsilon_R .
\end{equation}
The minima in \eqref{snew:eps} and \eqref{eq:charge-static} are taken over all $i$ with $s_i\in J$, including those outside $\mathcal A_{j-1}$. Thus $\mathcal J_j$ depends only on the translations.
\begin{lemma}\label{lem:cut-line}
Each $V$ obtained from \eqref{eq:charge-static} satisfies $\#V=1$ or $A(V)\leq\frac{p}{R}$. If $f_i\geq0$ and $\sum\limits_{i=1}^m f_i\leq1$, allowing $f_i$ to depend on the translations, then
\begin{equation}\label{eq:cut-line}
 T(f)\leq C R^\beta\,\mathsf I_*\sum\limits_{i=1}^m f_i .
\end{equation}
\end{lemma}
\begin{proof}
When $j=N$, each $J_{N,\ell}$ contains at most one of the points $s_1,\ldots,s_m$. When $j<N$, each $J\in\mathcal J_j$ contains an $s_i$ such that $\Theta_i^j\leq\varepsilon_R$. The inequality
$\max\limits_{l\in[m]:\,s_l\in J}|s_i-s_l|\leq8r_j$ gives
\[
 \sum\limits_{l\in[m]:\,s_l\in J}A_l
 \leq 9p(\Theta_i^j)^{\frac{1}{\beta}}\leq 9p\varepsilon_R^{\frac{1}{\beta}}\leq \frac{p}{R} .
\]
Since $W(0)=0$, consider only pairs with $i\ne l$, and take the unique $\ell\in\mathbb Z$ such that $r_{j+\ell+1}<|s_i-s_l|\leq r_{j+\ell}$. By $W(u)\leq\frac{u}{2}e^{-\frac{u}{2}}$,
\begin{equation}\label{eq:charge-omega}
 W(\frac{|s_i-s_l|}{r_j})\leq \omega_\ell,\qquad
 \omega_\ell\triangleq 2^{-\ell}\exp(-\frac{2^{-\ell}}{4}),\qquad D_\ell\triangleq 2^{-\ell}+16.
\end{equation}
By \eqref{snew:pair}, $j+\ell\in\mathcal B_i\cup\mathcal B_l$. Since the summand in $T(f)$ is nonnegative and symmetric in $i,l$, it suffices to bound twice the sum over $j+\ell\in\mathcal B_i$. We have
\[
 \sum\limits_{l=1}^m P_j f_l\leq1,\quad
 \mathsf I_*\mathbf1_{\{i\in\mathcal A_{j-1}\}}P_jf_i
 =\mathsf I_*\mathbf1_{\{i\in\mathcal A_{j-1}\}}f_i.
\]
Thus the contribution for fixed $\ell$ is at most
\[
 2\omega_\ell\mathsf I_*\sum\limits_{i=1}^m f_i
 \sum\limits_{\substack{a<j\leq N,\,i\in \mathcal A_{j-1}\\j+\ell\in\mathcal B_i}}1 .
\]
When $j>a+1$ and $i\in\mathcal A_{j-1}$, \eqref{eq:charge-static} gives $\Theta_i^{j-1}>\varepsilon_R$, and \eqref{eq:charge-shift} then gives $\Theta_i^j\geq2^{-\beta}\varepsilon_R$. Thus \eqref{eq:charge-sum} bounds the inner sum by
\[
 1+\frac{2^\beta}{\varepsilon_R}
 \sum\limits_{\substack{j\geq a+2\\j+\ell\in\mathcal B_i}}\Theta_i^j
 \leq 1+CR^\beta(1+|\ell|).
\]
Therefore
\[
 T(f)\leq CR^\beta\,\mathsf I_*\left[\sum\limits_{i=1}^m f_i\right]
 \sum\limits_{\ell\in\mathbb Z}(1+|\ell|)\omega_\ell
 \leq C'R^\beta\,\mathsf I_*\sum\limits_{i=1}^m f_i .
\]
\end{proof}

For $0<z<\infty$ we shall also use a partition depending on $z$. Denote the families and sets in \eqref{snew:partition} by $\mathcal J_j(z),\mathcal V_j(z),\mathcal A_j(z)$ and $V_J(z)$. For $a<j\leq N$ and $J=J_{j,\ell}$, put
\[
 q_J(z)\triangleq \sum\limits_{i\in V_J(z)}q_i(j).
\]
Let $\mathcal J_j(z)$ consist of the intervals $J$ with $V_J(z)\ne\varnothing$ which satisfy either \eqref{eq:charge-static} or
\begin{equation}\label{eq:charge-high}
 q_J(z)\geq z\Theta_J^j .
\end{equation}
Let $\mathcal J_j^+(z)$ be the family of intervals $J=J_{j,\ell}$ satisfying $V_J(z)\ne\varnothing$ and \eqref{eq:charge-high}, and set $\mathcal J_j^-(z)\triangleq \{J:V_J(z)\ne\varnothing\}\setminus\mathcal J_j^+(z)$. In what follows, $S_\theta(z),T_\theta(z)$ denote the quantities in \eqref{eq:di-ST} with $f=b$ for the families $\mathcal J_j(z)$. Averaging over the translations gives
\begin{equation}\label{snew:ST}
 S(z)=\mathsf I_\theta S_\theta(z),\qquad T(z)=\mathsf I_\theta T_\theta(z).
\end{equation}
When $z=\infty$, use only \eqref{eq:charge-static}. Since \eqref{snew:intervals}, \eqref{snew:partition}, and \eqref{eq:charge-high} involve finitely many measurable operations, $(\theta,z)\mapsto(S_\theta(z),T_\theta(z))$ is jointly measurable.

\begin{lemma}\label{lem:charge-line}
There is an absolute constant $C$ such that, for every $R\geq2$ and $0<z<\infty$,
\begin{equation}\label{eq:charge-line}
 T(z)\leq C S(z)+C\int_0^z \min\limits\{p,\frac{S(x)}{x}\}\,\mathrm dx .
\end{equation}
For any fixed set of translations, \eqref{eq:charge-line} also holds for $T_\theta,S_\theta$.
\end{lemma}
\begin{proof}
Since $b_i$ does not depend on the translations, \eqref{snew:star} gives $q_i(j)=P_j b_i$ on $\Omega$. Fix $\theta$ and use the same intervals $J_{j,\ell}$ for all values of $z$.

For intervals $J=J_{j,u}$ and $H=J_{j,v}$, if $|\nu(J)-\nu(H)|=n$, $s_i\in J$, and $s_l\in H$, then
\[
 W(\frac{|s_i-s_l|}{r_j})\leq e^{-4(n-1)_+}\leq Ce^{-2n}
 .
\]
If $J\in\mathcal J_j^+(z)$ and $H\in\mathcal J_j^-(z)$, then \eqref{eq:charge-shift} gives
\[
 q_H(z)\leq z\Theta_H^j\leq C(1+n)^\beta z\Theta_J^j
 \leq C(1+n)^\beta q_J(z).
\]
When $J,H\in\mathcal J_j^+(z)$, we have $2q_H(z)q_J(z)\leq q_H(z)^2+q_J(z)^2$. Since $\#\{H:|\nu(H)-\nu(J)|=n\}\leq2$, the contribution of pairs for which at least one of $J,H$ belongs to $\mathcal J_j^+(z)$ is at most
\begin{align*}
 &C\mathsf I\sum\limits_{j=a+1}^N\sum\limits_{J\in\mathcal J_j^+(z)}
 q_J(z)^2\sum\limits_{n\geq0}(1+n)^\beta e^{-4(n-1)_+}
 \leq C' S_\theta(z).
\end{align*}
For $J,H\in\mathcal J_j^-(z)$ and $i\ne l$ with $s_i\in J$ and $s_l\in H$, choose $\ell\in\mathbb Z$ such that
\[
 r_{j+\ell+1}<|s_i-s_l|\leq r_{j+\ell}.
\] 
By symmetry and \eqref{snew:pair}, it suffices to estimate twice the sum over $j+\ell\in\mathcal B_i$. Write
\[
 \mathcal L_{ij}\triangleq \{J\in\mathcal J_j^-(z):\operatorname{dist}(s_i,J)\leq2^{-\ell}r_j\}.
\]
Then $\#\mathcal L_{ij}\leq CD_\ell$. For $J\in\mathcal L_{ij}$, \eqref{eq:charge-shift} gives $\Theta_J^j\leq CD_\ell^\beta\Theta_i^j$, and
\[
 q_J(z)=\int_0^z\Theta_J^j\,\mathbf1_{\{q_J(z)\geq x\Theta_J^j\}}\,\mathrm dx .
\]
Hence
\begin{align*}
 H_{ij}(x,z)&\triangleq \{i\in\mathcal A_{j-1}(z)\}\cap
  \bigcup\limits_{J\in\mathcal L_{ij}}\{q_J(z)\geq x\Theta_J^j\},\\
 \mathbf1_{\{i\in\mathcal A_{j-1}(z)\}}\sum\limits_{J\in\mathcal L_{ij}}q_J(z)
 &\leq CD_\ell^{1+\beta}\Theta_i^j\int_0^z\mathbf1_{H_{ij}(x,z)}\,\mathrm dx.
\end{align*}
Since $H_{ij}(x,z)$ depends only on $Z_{\leq j}$, we have $\int_{H_{ij}(x,z)}q_i(j)\,\mathrm d\mu=\int_{H_{ij}(x,z)}b_i\,\mathrm d\mu$. Thus the contribution for this $\ell$ is at most
\begin{equation}\label{eq:charge-layer}
 C\omega_\ell D_\ell^{1+\beta}\int_0^z U_\ell(x,z)\,\mathrm dx,\qquad
 U_\ell(x,z)\triangleq \mathsf I\sum\limits_{i=1}^m b_i
 \sum\limits_{\substack{a<j\leq N\\j+\ell\in\mathcal B_i}}
 \Theta_i^j\,\mathbf1_{H_{ij}(x,z)} .
\end{equation}
For $0<x<z$ and $a<v\leq N$, set
\[
 C_{iv}(x)\triangleq\{i\in\mathcal A_{v-1}(x),\ \operatorname{dist}(s_i,Q)\leq D_\ell r_v
 \text{ for some }Q\in\mathcal J_v^+(x)\}.
\]
We claim that
\begin{equation}\label{eq:charge-first}
 H_{ij}(x,z)\subseteq\bigcup\limits_{v=a+1}^j C_{iv}(x).
\end{equation}
Fix $X\in H_{ij}(x,z)$. Then $i\in\mathcal A_{j-1}(z)$. If $i\notin\mathcal A_{j-1}(x)$, then $i\in\mathcal A_{u-1}(x)\setminus\mathcal A_u(x)$ for some $u<j$. Since \eqref{eq:charge-static} is the same for $x$ and $z$, $J_{u,n_u(i)}\in\mathcal J_u^+(x)$, so $X\in C_{iu}(x)$.

Suppose now that $i\in\mathcal A_{j-1}(x)$. Take $J\in\mathcal L_{ij}$ such that $q_J(z)\geq x\Theta_J^j$. If $V_J(z)\subseteq V_J(x)$, then $q_J(x)\geq x\Theta_J^j$, so $J\in\mathcal J_j^+(x)$ and $X\in C_{ij}(x)$. Otherwise take $l\in V_J(z)\setminus V_J(x)$. Then $l\in\mathcal A_{j-1}(z)$ and $l\in\mathcal A_{u-1}(x)\setminus\mathcal A_u(x)$ for some $u<j$. As above, $J_{u,n_u(l)}\in\mathcal J_u^+(x)$. Also,
\[
 |s_l-s_i|\leq (2^{-\ell}+8)r_j\leq D_\ell r_u.
\]
Since $i\in\mathcal A_{u-1}(x)$, we have $X\in C_{iu}(x)$. This proves \eqref{eq:charge-first}.

In \eqref{eq:charge-layer}, use \eqref{eq:charge-first} and sum over $j\geq v$ by \eqref{eq:charge-sum}. Since $C_{iv}(x)$ depends only on $Z_{\leq v}$, we may replace $b_i$ by $q_i(v)$ in the integral over this set. Thus
\begin{align}
 U_\ell(x,z)
 &\leq C(1+|\ell|)\sum\limits_{v=a+1}^N
 \mathsf I\sum\limits_{i=1}^m q_i(v)\Theta_i^v\mathbf1_{C_{iv}(x)}\notag\\
 &\leq C(1+|\ell|)\sum\limits_{v=a+1}^N
 \mathsf I\sum\limits_{Q\in\mathcal J_v^+(x)}\ \sum\limits_{\substack{i\in \mathcal A_{v-1}(x)\\
                  \operatorname{dist}(s_i,Q)\leq D_\ell r_v}}
 q_i(v)\Theta_i^v .\label{eq:charge-adjacent}
\end{align}
In \eqref{eq:charge-adjacent}, for given $Q,i$, let $H=J_{v,n_v(i)}$ (recall \eqref{snew:intervals}). Then
\begin{align*}
 \Theta_i^v &\leq CD_\ell^\beta\Theta_Q^v\leq CD_\ell^\beta\frac{q_Q(x)}{x},\\
 2q_H(x)q_Q(x)&\leq
 \begin{cases}
 CD_\ell^\beta q_Q(x)^2,&H\in\mathcal J_v^-(x),\\
 q_H(x)^2+q_Q(x)^2,&H\in\mathcal J_v^+(x).
 \end{cases}
\end{align*}
Each interval is paired with at most $CD_\ell$ intervals, so
\begin{equation}\label{sel:adjacent}
 U_\ell(x,z)\leq C(1+|\ell|)D_\ell^{1+2\beta} \frac{S_\theta(x)}{x} .
\end{equation}
By \eqref{eq:charge-sum}, $U_\ell(x,z)\leq C(1+|\ell|)p$. Combining this with \eqref{sel:adjacent} and \eqref{eq:charge-layer} gives
\[
 T_\theta(z)\leq CS_\theta(z)+
 C\sum\limits_{\ell\in\mathbb Z}
 \omega_\ell(1+|\ell|)D_\ell^{2+3\beta}
 \int_0^z\min\limits\left\{p,\frac{S_\theta(x)}{x}\right\}\,\mathrm dx.
\]
The two assertions follow from $\sum\limits_{\ell\in\mathbb Z}\omega_\ell(1+|\ell|)D_\ell^{2+3\beta}<\infty$ and $\mathsf I_\theta\min\limits\{p,\frac{S_\theta(x)}{x}\}\leq\min\limits\{p,\frac{S(x)}{x}\}$.
\end{proof}

\begin{corollary}\label{cor:charge-line}
Suppose that $\kappa_*>0$ is sufficiently small and that $S(z)\leq2p^2+\kappa_*T(z)$ for every finite $z>0$. Then
\begin{equation}\label{eq:charge-gronwall}
 S(z)+T(z)\leq C p^2\max\limits\{1,\frac{z}{p}\}^{\frac{1}{16}}.
\end{equation}
In particular, for sufficiently small $p>0$, with $L=\log(1/p)$ and $R=L^{90}$,
\begin{equation}\label{eq:charge-static-small}
 S(\infty)+T(\infty)\leq C p^{\frac{15}{8}}.
\end{equation}
\end{corollary}
\begin{proof}
Substitute \eqref{eq:charge-line} into the hypothesis and move $C\kappa_*S(z)$ to the left-hand side. For sufficiently small $\kappa_*$, this gives
\[
 S(z)\leq 4p^2+\frac{1}{16}\int_0^z\min\limits\{p,\frac{S(x)}{x}\}\,\mathrm dx .
\]
When $z\leq p$, we have $S(z)\leq5p^2$. When $z>p$,
\[
 S(z)\leq G(z)\triangleq 5p^2+\frac{1}{16}\int_p^z\frac{S(x)}{x}\,\mathrm dx,\qquad
 \left(z^{-\frac{1}{16}}G(z)\right)'=\frac{S(z)-G(z)}{16z^{\frac{17}{16}}}\leq0
 \quad\text{almost everywhere} .
\]
Thus $S(z)\leq5p^2(\frac{z}{p})^{\frac{1}{16}}$. Substitution into \eqref{eq:charge-line} yields \eqref{eq:charge-gronwall}. Take $z= \frac{2}{\varepsilon_R}$. If \eqref{eq:charge-static} fails, then $q_J(z)\leq1<z\Theta_J^j$. Hence, when $R=L^{90}$,
\[
 S(\infty)+T(\infty)=S(z)+T(z)\leq Cp^{\frac{31}{16}}L^{\frac{90\beta}{16}}\leq C'p^{\frac{15}{8}},
\]
which proves \eqref{eq:charge-static-small}.
\end{proof}
\begin{lemma}\label{lem:charge-any}
Recall \eqref{snew:partition} and \eqref{snew:eps}. Suppose that $f_i\geq0$ on the product space and that $\sum\limits_{i=1}^m f_i\leq1$. For $a<j\leq N$ and $J=J_{j,\ell}$, use the notation $q_{V(J)}^f$ from \eqref{eq:di-ST}.
If every interval $J$ satisfying $V(J)\ne\varnothing$ and $q_{V(J)}^f\geq\Theta_J^j$ belongs to $\mathcal J_j$, then
\begin{equation}\label{eq:charge-any}
 S(f)+T(f)\leq C\,\mathsf I_*\sum\limits_{i=1}^m f_i .
\end{equation}
Here $S(f),T(f)$ are computed as in \eqref{eq:di-ST} for the given choice of intervals, and $C$ is an absolute constant.
\end{lemma}
\begin{proof}
Since $q_{V(J)}^f\leq1$ and $\mathcal U_j$ depends only on $(Z_{\leq j},\theta_{\leq j})$, \eqref{eq:proj-int} gives
\[
 S(f)\leq\mathsf I_*\sum\limits_{j=a+1}^N\sum\limits_{V\in\mathcal V_j}
 \sum\limits_{i\in V}P_j f_i=\mathsf I_*\sum\limits_{i=1}^m f_i .
\]
Divide the intervals $J=J_{j,\ell}$ with $V(J)\ne\varnothing$ into two classes according as $q_{V(J)}^f\geq\Theta_J^j$ or $q_{V(J)}^f<\Theta_J^j$. If $J$ belongs to the first class, take any $H=J_{j,u}$ with $V(H)\ne\varnothing$, and write $|\nu(J)-\nu(H)|=n$. By \eqref{eq:charge-shift},
\[
 q_{V(J)}^fq_{V(H)}^f\leq
 \begin{cases}
 \frac{1}{2}((q_{V(J)}^f)^2+(q_{V(H)}^f)^2),&q_{V(H)}^f\geq\Theta_H^j,\\
 C(1+n)^\beta(q_{V(J)}^f)^2,&q_{V(H)}^f<\Theta_H^j.
 \end{cases}
\]
All intervals in the first class belong to $\mathcal J_j$. Thus the contribution of pairs $(J,H)$ with $J$ or $H$ in the first class is at most $CS(f)\sum\limits_{n\geq0}e^{-2n}(1+n)^\beta$. For $J,H$ both in the second class, fix $\ell$ as in \eqref{eq:charge-omega}. As before, by \eqref{snew:pair} and symmetry it suffices to consider $j+\ell\in\mathcal B_i$, with a factor of two. Let $\mathcal L_{ij}$ be the family of intervals $J=J_{j,u}$ in the second class whose distance from $s_i$ is at most $2^{-\ell}r_j$. For $J\in\mathcal L_{ij}$, we use
\[
 \#\mathcal L_{ij}\leq CD_\ell,\qquad q_{V(J)}^f<\Theta_J^j\leq CD_\ell^\beta\Theta_i^j,
\]
and drop the restriction $i\in\mathcal A_{j-1}$ to obtain the upper bound
\[
 C\sum\limits_{\ell\in\mathbb Z}\omega_\ell D_\ell^{1+\beta}
 \mathsf I_*\sum\limits_{i=1}^m
 \sum\limits_{\substack{a<j\leq N\\j+\ell\in\mathcal B_i}}
 (P_jf_i)\Theta_i^j .
\]
Since $\mathsf I_*P_jf_i=\mathsf I_* f_i$, \eqref{eq:charge-sum} gives
\[
 T(f)\leq CS(f)+C\mathsf I_*\left[\sum\limits_{i=1}^m f_i\right]
 \sum\limits_{\ell\in\mathbb Z}\omega_\ell D_\ell^{1+\beta}(1+|\ell|)
 \leq C'\mathsf I_*\sum\limits_{i=1}^m f_i .
\]
\end{proof}

\subsection{Induction on the number of Gaussian variables}\label{sub:induction}

We need a lower bound for the sum of the integrals of the $g_i$ and an upper bound for $\mathcal D_0(g)$. We shall estimate the difference in \eqref{eq:di-value} by induction on the number of Gaussian variables. Since the first term is linear in $g$ and the second is quadratic, we can obtain both bounds by multiplying $g$ by a suitable constant, as shown in Lemma~\ref{lem:di-scale}.

Recall \eqref{snew:proj}, \eqref{snew:kernel}, and \eqref{eq:dc-D}. Let $n\in\mathbb N$ and $U_i:\mathbb R^n\to\mathbb R$ for $1\leq i\leq m$, and suppose that $U_i+\frac{|\cdot|^2}{2}$ is convex for each $i$. Take $N\in\mathbb N$ such that $|s_i-s_l|>16r_N$ for all $1\leq i<l\leq m$. For $0\leq j<N$, set
\[
 u_j\triangleq 1-r_j,\qquad u_N\triangleq 1.
\]
For $0\leq a<N$, take $\Omega_l=\mathbb R^n$ and $\mu_l=\gamma_n$ for $a<l\leq N$, so that $\mu=\gamma_n^{\otimes(N-a)}$. For $x\in\mathbb R^n$, set
\begin{equation}\label{snew:sum}
 X_a\triangleq x,\qquad X_j\triangleq x+\sum\limits_{l=a+1}^j\sqrt{u_l-u_{l-1}}\,Z_l
 \quad(a<j\leq N).
\end{equation}
On $\Omega$, $P_j$ is the operator $\mathsf A_{j-a}$ in \eqref{eq:coord-avg}.

For $0\leq k\leq N$ and $y\in\mathbb R^n$, replace $a,x$ by $k,y$ in \eqref{snew:sum}. Write $\mu_{>k}=\gamma_n^{\otimes(N-k)}$, and denote integration with respect to $\mu_{>k}$ and the form in \eqref{eq:dc-D} by $\mathsf I_{k,y}$ and $\mathcal D_{k,y}$, respectively. For $k=N$ the product consists of one point of mass one and $X_N=y$. By convolution,
\[
 \nu_{k,y}\triangleq (X_N)_\#\mu_{>k}=
 \begin{cases}
 N(y,(1-u_k)I_n),& k<N,\\
 \delta_y,& k=N .
 \end{cases}
\]
For $I\subseteq[m]$, let $\mathcal C_k(I,y)$ consist of the vectors $g=(g_i)_{i=1}^m$ such that
\[
 g_i\in L^2_+(\mu_{>k}),\qquad g_i=\mathbf1_{\{i\in I,\ U_i(X_N)>0\}}g_i .
\]
Set
\begin{equation}\label{eq:di-value}
 V_k(I,y)\triangleq\sup\limits_{g\in\mathcal C_k(I,y)}
 \left(2\mathsf I_{k,y}\sum\limits_{i\in I}g_i-\mathcal D_{k,y}(g)\right).
\end{equation}
Thus $V_k(\varnothing,y)=0$. For $M_0\geq1$ and $0<c,\delta\leq\frac{1}{16}$, set
\begin{equation}\label{snew:levels}
 h_k\triangleq M_0\sum\limits_{l=k}^\infty(l+1)2^{-l},\qquad
 c_k\triangleq c(1-2^{-k-1}),\qquad
 p_k(I,y)\triangleq \nu_{k,y}\{\max\limits_{i\in I}U_i>h_k\},
\end{equation}
where $\max\limits\varnothing\triangleq -\infty$. We shall show that, for suitable absolute constants $M_0,c,\delta$ and all $k,I,y$,
\begin{equation}\label{eq:di-target}
 V_k(I,y)\geq c_k\big(p_k(I,y)+\delta p_k(I,y)^2\big) .
\end{equation}

The next lemma gives the case $k=N$. If \eqref{eq:di-target} fails, take the largest $a$ for which it fails at some $(a,I,x)$ and put $p=p_a(I,x)$. Lemma~\ref{lem:di-large} rules out $p$ bounded away from zero. For small $p$, Lemmas~\ref{lem:choose-shift} and~\ref{lem:group-exceed} give incompatible bounds for the measure of the same set. We specify the constants in the proof of Theorem~\ref{thm:assign}.

\begin{lemma}\label{lem:di-scale}
For $0\leq k\leq N$ and $I\subseteq[m]$, the function $V_k(I,\cdot)$ is finite and Borel measurable. If $I=\bigsqcup\limits_{\ell=1}^b I_\ell$ with $b\in\mathbb N$, then
\begin{equation}\label{eq:di-sub}
 V_k(I,y)\leq\sum\limits_{\ell=1}^b V_k(I_\ell,y).
\end{equation}
For $0\leq L\leq V_k(I,y)$ and $0<\epsilon<1$, we can choose $g\in\mathcal C_k(I,y)$ measurably in $(y,L)$ so that
\begin{equation}\label{eq:di-scale}
 \mathsf I_{k,y}\sum\limits_{i=1}^m g_i\leq L,\qquad
 \mathcal D_{k,y}(g)\leq L,\qquad
 2\mathsf I_{k,y}\sum\limits_{i=1}^m g_i-\mathcal D_{k,y}(g)\geq(1-\epsilon)L .
\end{equation}
For every singleton, we have
\begin{equation}\label{eq:di-single}
 V_k(\{i\},y)\geq\frac{1}{2}\nu_{k,y}\{U_i>0\}.
\end{equation}
\end{lemma}

\begin{proof}
For fixed $k,y$, write $\mathsf I=\mathsf I_{k,y}$ and $\mathcal D_k=\mathcal D_{k,y}$. When $k<N$, write $a_j\triangleq 1+\frac{r_j}{r_k}$ for $k\leq j<N$. Since $a_k=2$, \eqref{sel:ortho} gives
\begin{align*}
 \mathcal D_k(g)
 &=a_{N-1}\mathsf I|g|_{r_{N-1}}^2\\
 &\quad+\sum\limits_{j=k+1}^{N-1}\mathsf I\sum\limits_{i,l=1}^m
 \big(a_{j-1}k_{r_{j-1}}(i,l)-a_j k_{r_j}(i,l)\big)P_jg_i\,P_jg_l .
\end{align*}
Since $a_{j-1}k_{r_{j-1}}\geq a_jk_{r_j}$ entrywise and $\mathcal D_N(g)=2|g|_{r_N}^2$, for every $g\geq0$ we have
\[
 \mathcal D_k(g)\geq\sum\limits_{\ell=1}^b\mathcal D_k(g_{I_\ell}) .
\]
For $g\in\mathcal C_k(I,y)$, we have $g_{I_\ell}\in\mathcal C_k(I_\ell,y)$. Since the integrals in \eqref{eq:di-value} add over the $I_\ell$, taking suprema gives \eqref{eq:di-sub}. Moreover, \eqref{eq:dc-positive} gives
\[
 V_k(I,y)\leq\sup\limits_g\sum\limits_{i\in I}\mathsf I_{k,y}(2g_i-g_i^2)\leq\#I .
\]
Taking $g_l=\frac{1}{2}\ind_{\{l=i\}}\ind_{\{U_i(X_N)>0\}}$ for $1\leq l\leq m$, we obtain from \eqref{sel:ortho} and \eqref{eq:dc-D} that
\[
 V_k(\{i\},y)\geq 2\mathsf I g_i-\mathcal D_k(g)
 \geq2\mathsf I(g_i-g_i^2)=\frac{1}{2}\nu_{k,y}\{U_i>0\}.
\]

Take a countable dense family $(\phi^{(l)})_{l\in\mathbb N}$ of rational step functions in $L^2_+(\mu_{>k};\mathbb R^m)$. Then
\[
 f_i^{(l)}\triangleq \mathbf1_{\{i\in I,\ U_i(X_N)>0\}}\phi_i^{(l)}
\]
defines a family $(f^{(l)})_{l\in\mathbb N}$ dense in $\mathcal C_k(I,y)$ for every $y$. Set
\[
 A_l\triangleq \mathsf I_{k,y}\sum\limits_{i=1}^m f_i^{(l)},\qquad
 B_l\triangleq \mathcal D_{k,y}(f^{(l)}).
\]
By Fubini's theorem, $A_l,B_l$ are Borel measurable in $y$. By \eqref{eq:dc-D}, $|v|_r^2\leq m\sum\limits_{i=1}^m v_i^2$, and pairwise orthogonality of the ranges of $P_k,\Delta_{k+1},\ldots,\Delta_N$,
\[
 0\leq\mathcal D_{k,y}(g)\leq 2m\sum\limits_{i=1}^m\mathsf I_{k,y}g_i^2 ,
\]
so the quadratic form is continuous. Since the family $(f^{(l)})$ is dense and $tf^{(l)}\in\mathcal C_k(I,y)$ for $t\geq0$, we have
\[
 V_k(I,y)=\sup\limits_{l\in\mathbb N}\sup\limits_{t\geq0}(2tA_l-t^2 B_l)
 =\sup\limits_{l\in\mathbb N}\frac{A_l^2}{B_l}.
\]
Indeed, when $B_l>0$ the maximum is attained at $t=A_l/B_l$. When $B_l=0$, \eqref{eq:dc-positive} gives $f^{(l)}=0$ and we use $0/0=0$.
Thus $V_k(I,\cdot)$ is Borel measurable. Put $d=(1-\epsilon)L$. The Borel sets $E_l=\{(y,L):L>0,\ A_l^2>d B_l\}$ cover $\{(y,L):0<L\leq V_k(I,y)\}$. Take $g=0$ when $L=0$ and put
\begin{equation}\label{sel:choose}
 g=\frac{d}{A_l}f^{(l)}\qquad\text{on }E_l\setminus\bigcup\limits_{u<l}E_u .
\end{equation}
Since $A_l>0$ on $E_l$, the function $g$ is well defined and measurable. On $E_l\setminus\bigcup_{u<l}E_u$ we have
\[
 \mathsf I_{k,y}\sum\limits_{i=1}^m g_i=d,\qquad
 \mathcal D_{k,y}(g)=\frac{d^2 B_l}{A_l^2}\leq d,\qquad
 2d-\mathcal D_{k,y}(g)\geq d ,
\]
which proves \eqref{eq:di-scale}.
\end{proof}

If $p_N(I,y)>0$, then \eqref{eq:di-value} and \eqref{eq:di-single} give
\[
 V_N(I,y)\geq\max\limits_{i\in I}V_N(\{i\},y)\geq\frac{1}{2} .
\]
If $p_N(I,y)=0$, it suffices to use $V_N(I,y)\geq0$. Since $c,\delta\leq\frac{1}{16}$, \eqref{eq:di-target} holds for $k=N$. Suppose that, for some $0\leq a<N$, \eqref{eq:di-target} holds for all $(k,I,y)$ with $a<k\leq N$ but fails at $(a,I,x)$. After relabeling the elements of $I$ in increasing order, we may assume that $I=[m]$. Recalling \eqref{snew:levels}, set
\begin{equation}\label{snew:failure}
 p\triangleq p_a(I,x)>0,\qquad V_a(I,x)< c_a(p+\delta p^2).
\end{equation}
For $i\in[m]$, set
\begin{equation}\label{snew:choice}
 b_i\triangleq \mathbf1_{\{\max\limits_{1\leq l<i}U_l(X_N)\leq h_a<U_i(X_N)\}},
 \qquad \sum\limits_{i=1}^m b_i\leq1,\qquad \mathsf I\sum\limits_{i=1}^m b_i=p.
\end{equation}
For any choice of intervals as in \eqref{snew:partition}, we use the notation in \eqref{eq:di-ST}. For fixed $k,V$, quantities defined on $\{V\in\mathcal V_k\}$ are extended by zero to its complement.
\begin{lemma}\label{lem:di-failure}
Suppose that \eqref{snew:failure} holds. There is an absolute constant $C_*>0$ such that, when $\kappa_*\triangleq \frac{C_*c}{\delta}$ is sufficiently small, $p>2^{-a}$ and every such choice of intervals satisfies
\begin{equation}\label{eq:di-S}
 S(b)\leq 2p^2+\kappa_* T(b).
\end{equation}
Let $(e_i)_{i\in[m]}$ be nonnegative functions on the product space, possibly depending on all the translations, such that, for every $a<k\leq N$ and $V\in\mathcal V_k$,
\[
 \sum\limits_{i=1}^m e_i\leq1,\qquad e_i=0\ \text{on}\,\{U_i(X_N)\leq h_{a+1}\},
 \qquad\sum\limits_{i\in V}(b_i+e_i)\leq1.
\]
Then $d\triangleq \mathsf I_*\sum\limits_{i=1}^m e_i$ satisfies
\begin{equation}\label{eq:di-extra}
 d\leq2\delta p^2+C_*c\big(S(b)+T(b)+S(e)+T(e)\big).
\end{equation}
\end{lemma}
\begin{proof}
Fix $a<k\leq N$ and $\varnothing\ne V\subseteq[m]$. The set $\{V\in\mathcal V_k\}$ depends only on $(Z_{\leq k},\theta_{\leq k})$. Since $h_k\leq h_{a+1}$, on this set we have
\[
 q_V^{b+e}=P_k\sum\limits_{i\in V}(b_i+e_i)
 \leq P_k\ind_{\{\max_{i\in V}U_i(X_N)>h_{a+1}\}}
 \leq P_k\ind_{\{\max_{i\in V}U_i(X_N)>h_k\}}=p_k(V,X_k).
\]
The last equality follows by integrating in $Z_{k+1},\ldots,Z_N$ with $X_k$ fixed. Take a measurable function $L_V$ of $(Z_{\leq k},\theta_{\leq k})$ such that
\[
 0\leq L_V\leq\min\limits\{V_k(V,X_k),2c q_V^{b+e}\}.
\]
Fix $0<\epsilon<1$. On $\{V\in\mathcal V_k\}$, apply Lemma~\ref{lem:di-scale} with $y=X_k$ and $L=L_V$ to obtain $g^V$. Set $L_V=0$ and $g^V=0$ on the complement. Thus $g^V$ depends on $\theta$ only through $\theta_{\leq k}$, and by \eqref{eq:dc-positive},
\[
 \sum\limits_{i=1}^m\mathsf I_*[(g_i^V)^2]\leq \mathsf I_*L_V,\qquad
 g^V\in L^2(\mu_*;\mathbb R^m).
\]
When $k<j\leq N$,
\[
 (P_j g^V)(X,\theta)
 =\int_{(\mathbb R^n)^{N-j}} g^V(Z_{a+1},\ldots,Z_j,z_{j+1},\ldots,z_N,\theta_{\leq k})
 \,\mathrm d\mu_{>j}(z).
\]
Thus \eqref{eq:dc-D} gives
\[
 \sum\limits_{j=k+1}^N\left(1+\frac{r_{j-1}}{r_k}\right)
 \mathsf I_*|\Delta_j g^V|_{r_{j-1}}^2
 \leq \mathsf I_*\mathcal D_{k,X_k}(g^V).
\]
In $\mathcal D_{k,X_k}(g^V)$ we integrate only in $Z_{k+1},\ldots,Z_N$. Let $g^*,g,\mathbf m$ be as in Lemma~\ref{lem:dc-glue} and its proof. Since $g_i^V$ vanishes where $U_i(X_N)\leq0$, so does $g_i$. Thus $g\in\mathcal C_a(I,x)$. By \eqref{eq:dc-future} and \eqref{eq:di-scale},
\begin{align}
 V_a(I,x)
 &\geq \mathsf I_*\sum\limits_{k=a+1}^N\sum\limits_{V\in\mathcal V_k}
 \left(2\sum\limits_{i=1}^m g^V_i-\mathcal D_{k,X_k}(g^V)\right)
 -4\mathcal P_a^*(\mathbf m)\notag\\
 &\geq (1-\epsilon)\mathsf I_*\sum\limits_{k=a+1}^N\sum\limits_{V\in\mathcal V_k}L_V
 -4\mathcal P_a^*(\mathbf m).
 \label{eq:di-pay}
\end{align}
When $e=0$, taking $A=2c$ gives \eqref{eq:dc-total}. Apply \eqref{eq:dc-main} directly and let $\epsilon\downarrow0$ to obtain
\begin{equation}\label{eq:di-pay-b}
 V_a(I,x)\geq \mathsf I_*\sum\limits_{k=a+1}^N\sum\limits_{V\in\mathcal V_k}L_V
 -C c^2(S(b)+T(b)).
\end{equation}
Take $L_V=c_a(q_V+\delta q_V^2)$. Since $q_V\leq p_k(V,X_k)\leq1$ and \eqref{eq:di-target} holds for $k>a$,
\[
 L_V\leq \min\limits\{c_k(p_k(V,X_k)+\delta p_k(V,X_k)^2),\,2c q_V\}
 \leq\min\limits\{V_k(V,X_k),\,2c q_V\}.
\]
By \eqref{snew:partition} and \eqref{eq:proj-int},
\[
 \mathsf I_*\sum\limits_{k=a+1}^N\sum\limits_{V\in\mathcal V_k}q_V
 =\mathsf I_*\sum\limits_{i=1}^m\sum\limits_{k=a+1}^N\mathbf1_{\{i\in\mathcal U_k\}}P_kb_i
 =\mathsf I_*\sum\limits_{i=1}^m b_i=p .
\]
By \eqref{snew:failure} and $c_a\geq\frac{c}{2}$,
\[
 (c_a\delta-Cc^2)S(b)\leq c_a\delta p^2+Cc^2T(b).
\]
Take $C_*\geq4C$ and $\kappa_*\leq1$. Then $Cc^2\leq\frac{1}{2}c_a\delta$, which proves \eqref{eq:di-S}.

Let $\mathcal J_{a+1}$ consist of all $J_{a+1,\ell}$ with $V(J_{a+1,\ell})\ne\varnothing$. By \eqref{snew:intervals} and \eqref{snew:kernel}, for $i,l\in[m]$ we have
\[
 W\Big(\frac{|s_i-s_l|}{r_{a+1}}\Big)\leq
 \exp\big\{-4(|n_{a+1}(i)-n_{a+1}(l)|-1)_+\big\} .
\]
Combining this with $2vw\leq v^2+w^2$ gives
\[
 T(b)\leq S(b)\sum\limits_{l\in\mathbb Z}e^{-4(|l|-1)_+}\leq CS(b).
\]
Taking $L_V=c_{a+1}(q_V+\delta q_V^2)$ in \eqref{eq:di-pay-b} gives
\[
 V_a(I,x)\geq c_{a+1}p+(c_{a+1}\delta-Cc^2)S(b)\geq c_{a+1}p .
\]
Thus $c2^{-a-2}p=(c_{a+1}-c_a)p<c_a\delta p^2\leq\frac{c}{16}p^2$, and hence $p>2^{-a}$.

For general $e$, take $f\in\{b,e\}$. For $a<k\leq N$, $V\in\mathcal V_k$, and $i\in V$, define the components of $\mathbf m^f$ by
\[
 m_i^f\triangleq m_i\frac{q_V^f}{q_V^{b+e}},\qquad
 m_i=m_i^b+m_i^e,\qquad \sum\limits_{i\in V}m_i^f\leq2c q_V^f .
\]
Applying \eqref{eq:dc-relocation}, \eqref{eq:dc-index-bound}, and \eqref{sel:pair} successively to $\mathbf m^b$ gives
\begin{equation}\label{sel:mb}
 \mathcal P_a^*(\mathbf m^b)\leq Cc^2(S(b)+T(b)).
\end{equation}
For $a<k\leq N$, $V\in\mathcal V_k$, and $i\in V$, define the $i$th component of $\widetilde{\mathbf m}^e$ by
\[
 \widetilde m_i^e\triangleq\frac{\sum\limits_{l\in V}m_l^e}{q_V^e}\,q_i^e(k) .
\]
Since $\sum\limits_{i\in V}m_i^e\leq2c q_V^e$, replacing $b$ by $e$ and taking $A=2c$ in the proofs of \eqref{eq:dc-relocation} and \eqref{eq:dc-index-bound} gives
\[
 \mathcal P_a^*(\mathbf m^e-\widetilde{\mathbf m}^e)\leq Cc^2S(e),\qquad
 0\leq P_j\widetilde m_i^e\leq2c q_i^e(j),\quad i\in\mathcal A_{j-1},\quad a<j\leq N .
\]
Here $q_i^e(j)$ may depend on $\theta_j$. By
\[
 \mathbf1_{B_j(i,l)}\leq\mathbf1_{\{i\in\mathcal U_j\}}+\mathbf1_{\{l\in\mathcal U_j\}},\qquad
 \sum\limits_{l=1}^m q_l^e(j)\leq1,
\]
the last term on the right-hand side of \eqref{sel:split}, with $\widetilde{\mathbf m}$ replaced by $\widetilde{\mathbf m}^e$, is at most
\begin{equation}\label{sel:me}
\begin{aligned}
 8c^2\mathsf I_*
 \sum\limits_{j=a+1}^N\sum\limits_{i\in\mathcal U_j}q_i^e(j)\sum\limits_{l=1}^m q_l^e(j)
 &\leq8c^2\mathsf I_*
 \sum\limits_{j=a+1}^N\sum\limits_{i\in\mathcal U_j}P_j e_i
 =8c^2d .
\end{aligned}
\end{equation}
Here we used \eqref{eq:proj-int} on $\{i\in\mathcal U_j\}$ and the partition $[m]=\bigsqcup_{j=a+1}^N\mathcal U_j$. The sum of the first two terms on the right-hand side of \eqref{sel:split} is at most $4c^2(S(e)+T(e))$. Combining this with \eqref{sel:mb} and \eqref{sel:me} gives
\begin{align*}
 \mathcal P_a^*(\mathbf m)&\leq
 2\big(\mathcal P_a^*(\mathbf m^b)+\mathcal P_a^*(\mathbf m^e)\big)\\
 &\leq Cc^2(S(b)+T(b)+S(e)+T(e)+d).
\end{align*}
Taking $L_V=c_a q_V^{b+e}$ in \eqref{eq:di-pay}, we obtain, as in the proof of \eqref{eq:di-S},
\[
 \mathsf I_*\sum\limits_{k=a+1}^N\sum\limits_{V\in\mathcal V_k} q_V^{b+e}
 =\mathsf I_*\sum\limits_{i=1}^m (b_i+e_i)=p+d .
\]
Letting $\epsilon\downarrow0$ therefore gives
\[
 c_a d\leq c_a\delta p^2+Cc^2(S(b)+T(b)+S(e)+T(e)+d).
\]
Since $c_a\geq \frac{c}{2}$, moving $Cc^2d$ to the left-hand side and increasing $C_*$ if necessary proves \eqref{eq:di-extra}.
\end{proof}

\begin{lemma}\label{lem:di-sim}
Under the hypotheses of Lemma~\ref{lem:di-failure}, let the families $\mathcal J_k$ be as in \eqref{snew:partition}. Let $C_{a+1},\ldots,C_N$ be pairwise disjoint subsets of $\Omega\times\Theta$ such that $C_j$ depends only on $(Z_{\leq j},\theta_{\leq j})$. Set
\[
 Q(j)\triangleq\sum\limits_{i\in\mathcal A_{j-1}}q_i(j)\quad(a<j\leq N),\qquad
 Q_C\triangleq\sum\limits_{j=a+1}^N\ind_{C_j}Q(j).
\]
Then
\begin{equation}\label{eq:di-sim}
 \mathsf I_* Q_C^2=\sum\limits_{j=a+1}^N\int_{C_j} Q(j)^2\,\mathrm d\mu_*
 \leq 2p^2+\kappa_*\big(S(b)+T(b)\big).
\end{equation}
\end{lemma}
\begin{proof}
Set $R_a=\Omega\times\Theta$ and $R_j=R_{j-1}\setminus C_j$ for $a<j\leq N$. Write $\mathcal W_j\triangleq \{V(J_{j,\ell}):\ell\in\mathbb Z,\ V(J_{j,\ell})\ne\varnothing\}$. In \eqref{snew:partition} take
\[
 \mathcal V_j'\triangleq
 \begin{cases}
 \mathcal V_j,&\text{on }R_j,\\
 \mathcal W_j,&\text{on }C_j,\\
 \varnothing,&\text{on }R_{j-1}^c.
 \end{cases}
\]
Indeed, on $R_{j-1}$ we have $\mathcal V'_k=\mathcal V_k$ for $a<k<j$, and on $C_j$ the sets in $\mathcal W_j$ partition $\mathcal A_{j-1}$. Take $L_V=c_a q_V$ on $R_j$ for $V\in\mathcal V_j$. On $C_j$, for $V\in\mathcal W_j$, take
\[
 L_V=\min\limits\{V_j(V,X_j),2c_a q_V\}.
\]
Write $\mathcal B\triangleq \{V\in\mathcal W_j:V_j(V,X_j)<2c_a q_V\}$, $B\triangleq \bigcup\limits_{V\in\mathcal B}V$, and $s\triangleq \sum\limits_{V\in\mathcal B}q_V$. The induction hypothesis \eqref{eq:di-target} for $k=j$, \eqref{eq:di-sub}, and $p_j(B,X_j)\geq s$ give
\begin{align*}
 \sum\limits_{V\in\mathcal W_j}L_V
 &\geq V_j(B,X_j)+2c_a(Q(j)-s)\\
 &\geq c_a\big(s+\delta s^2+2(Q(j)-s)\big)
 \geq c_a(Q(j)+\delta Q(j)^2).
\end{align*}
Here $(Q(j)-s)(1-\delta(Q(j)+s))\geq0$. Use primes for the quantities in \eqref{eq:di-ST} defined by $\mathcal V_j^\prime$. Then
\[
 T'(b)\leq T(b),\quad S'(b)\leq S(b)+\mathsf I_* Q_C^2,\quad
 \mathsf I_*\sum\limits_{k=a+1}^N\sum\limits_{V\in\mathcal V'_k}q_V=p .
\]
Thus \eqref{eq:di-pay-b} gives
\[
 c_a\delta\mathsf I_* Q_C^2
 \leq c_a\delta p^2+
 Cc^2\big(S(b)+T(b)+\mathsf I_* Q_C^2\big).
\]
Increasing $C_*$ and taking $\kappa_*$ sufficiently small yields \eqref{eq:di-sim}.
\end{proof}

\begin{lemma}\label{lem:di-large}
For every $0<\eta<1$, there exist $\delta_\eta,c_\eta,\kappa_\eta>0$ and $M_\eta\geq1$, depending only on $\eta$, such that, whenever $0<\delta\leq\delta_\eta$, $0<c\leq c_\eta$, $\kappa_*\leq\kappa_\eta$, and $M_0\geq M_\eta$, \eqref{snew:failure} implies $p<\eta$.
\end{lemma}
\begin{proof}
Suppose that $p\geq\eta$. Take $R=32$ and use \eqref{eq:charge-static} in Lemma~\ref{lem:cut-line}. The families $\mathcal V_k$ depend only on the translations. Each $V$ is either a singleton or satisfies $A(V)\leq \frac{p}{32}$. For $f_i\geq0$ with $\sum\limits_{i=1}^m f_i\leq1$, we have
\[
 S(f)\leq\mathsf I_*\sum\limits_{k=a+1}^N\sum\limits_{V\in\mathcal V_k}q_V^f=\mathsf I_*\sum\limits_{i=1}^m f_i,\qquad
 T(f)\leq C\mathsf I_*\sum\limits_{i=1}^m f_i .
\]
Here we used $(q_V^f)^2\leq q_V^f$, \eqref{eq:proj-int} on $\{i\in\mathcal U_k\}$, and \eqref{eq:cut-line}.

If there exists $i\in[m]$ such that $A_i>\frac{p}{32}$, then Lemma~\ref{lem:cut-line} and \eqref{snew:mass} give
\[
 i\in V\Longrightarrow V=\{i\},\qquad V\in\bigcup\limits_{k=a+1}^N\mathcal V_k.
\]
For $a<k\leq N$ and $V\in\mathcal V_k$, set
\[
 L_V\triangleq
 \begin{cases}
  2c_aq_V,&V=\{i\},\\
  c_aq_V,&V\ne\{i\}.
 \end{cases}
\]
By \eqref{eq:di-single}, \eqref{eq:di-target} and \eqref{snew:levels},
\[
 0\leq L_V\leq\min\limits\{V_k(V,X_k),2cq_V\}.
\]
Combining \eqref{snew:failure} with \eqref{eq:di-pay-b}, we obtain
\[
 c_a(p+\delta p^2)>V_a(I,x)
 \geq c_a(p+A_i)-Cc^2p
 >c_a(p+\frac{p}{32})-Cc^2p.
\]
Hence
\[
 \frac{1}{32}<\delta p+\frac{Cc^2}{c_a}\leq\delta+2Cc<\frac{1}{32},
\]
a contradiction.

Therefore, $A_i\leq\frac{p}{32}$ for every $i\in[m]$. By Lemma~\ref{lem:cut-line},
\[
 A(V)\leq\frac{p}{32},\qquad V\in\bigcup\limits_{k=a+1}^N\mathcal V_k.
\]
Fix $(\theta_k)_{k=a+1}^N$ and write
\[
 \bigcup\limits_{k=a+1}^N\mathcal V_k=\{V_1,\ldots,V_b\},\qquad
 \min V_1<\cdots<\min V_b.
\]
Put $\alpha_t=\sum_{u<t}A(V_u)$ for $1\leq t\leq b+1$. For $l=1,2,3$, set
\[
 J_l\triangleq \bigcup\limits_{(l-1)p/4\leq\alpha_t<lp/4}V_t,\qquad
 F_l\triangleq\max\limits_{i\in J_l} U_i .
\]
The intervals $[\alpha_t,\alpha_{t+1})$ partition $[0,p)$ and have length at most $p/32$. Those with $(l-1)p/4\leq\alpha_t<lp/4$ therefore cover $[(l-1)p/4+p/32,lp/4)$. By \eqref{snew:choice},
\[
 \mu\{F_l(X_N)>h_a\}\geq A(J_l)\geq \frac p4-\frac{p}{32}>\frac p8\geq\frac\eta8 .
\]
Since $F_l+\frac{1}{2}|\cdot|^2$ is convex, $(X_N)_\#\mu=N(x,r_a I_n)$, and $h_a-h_{a+1}=M_0(a+1)r_a\geq D_{\frac{\eta}{8}}r_a$, Lemma~\ref{lem:three} gives
\[
 \mu(B)\geq\epsilon_{\frac{\eta}{8}},\qquad
 B\triangleq \left\{\sum\limits_{l=1}^3\ind_{\{F_l(X_N)>h_{a+1}\}}\geq2\right\}.
\]
On $B$, since $\sum\limits_{i=1}^m b_i\leq1$, we may set
\[
 i_*\triangleq \min\limits\bigcup\limits_{\substack{1\leq l\leq3\\\sum\limits_{j\in J_l} b_j=0}}
 \{i\in J_l:U_i(X_N)>h_{a+1}\},\qquad e_i\triangleq \ind_{\{i=i_*\}}.
\]
Set $e=0$ on $B^c$. Each $V$ meeting $J_l$ is contained in $J_l$. Hence $\sum\limits_{i\in V}(b_i+e_i)\leq1$. By \eqref{eq:di-extra},
\[
 \epsilon_{\frac{\eta}{8}}\leq d\leq 2\delta p^2+Cc(p+d)\leq2\delta+2Cc .
\]
This contradicts $2\delta+2Cc<\epsilon_{\frac{\eta}{8}}$.
\end{proof}

\subsection{The case of small \texorpdfstring{$p$}{p}}\label{sub:small}

Under \eqref{snew:failure}, take $p$ sufficiently small and use $L,R$ from Corollary~\ref{cor:charge-line}. By \eqref{snew:levels} and $p>2^{-a}$, when $M_0\geq256$ we have
\[
 h_a-h_{a+1}=M_0(a+1)r_a\geq256r_a L .
\]
Recall \eqref{snew:ST}. By \eqref{eq:di-S} and Corollary~\ref{cor:charge-line}, both \eqref{eq:charge-gronwall} and \eqref{eq:charge-static-small} hold. For $0<z\leq\frac{1}{2}$, take, according to \eqref{eq:charge-static} and \eqref{eq:charge-high},
\begin{equation}\label{snew:extra}
 \mathcal W_z\triangleq \left\{V\in\bigcup\limits_{j=a+1}^N\mathcal V_j(z):
 \sum\limits_{i\in V}b_i=0,\ \max\limits_{i\in V}U_i(X_N)>h_{a+1}\right\},\qquad
 \mathcal E_z\triangleq \{\mathcal W_z\ne\varnothing\}.
\end{equation}
By \eqref{snew:product} and \eqref{snew:star}, $P_j$ integrates over $\theta_{>j}$ and $Z_{j+1},\ldots,Z_N$.

\begin{lemma}\label{lem:extra}
For sufficiently small $c$, there is an absolute constant $C$ such that
\begin{equation}\label{eq:extrap}
 \mu_*(\mathcal E_z)\leq C\{\delta p^2+c(p^2+S(z)+T(z))\}.
\end{equation}
\end{lemma}
\begin{proof}
On $\mathcal E_z$, take
\[
 i_*\triangleq \min\limits\Big\{i\in\bigcup\limits_{V\in\mathcal W_z}V:U_i(X_N)>h_{a+1}\Big\},\quad
 \zeta_i\triangleq \mathbf1_{\{i=i_*\}},\quad i\in[m].
\]
Set $\zeta=0$ on $\mathcal E_z^c$. Write $d_0\triangleq\mu_*(\mathcal E_z)=\mathsf I_*\sum\limits_{i=1}^m\zeta_i$. We use a second family of intervals in \eqref{snew:partition}, denoting the corresponding sets by $\mathcal A'_j$ and $V'_J$. For $a<j\leq N$, let
\[
 \mathcal J'_j\triangleq \left\{J:V'_J\ne\varnothing,\quad J\in\mathcal J_j(z)\ \text{or}\ \sum\limits_{i\in V'_J}P_j\zeta_i\geq\Theta_J^j\right\}.
\]
Then $\mathcal A'_{j-1}\subseteq\mathcal A_{j-1}(z)$ and $\{J\in\mathcal J'_j\}$ depends only on $(Z_{\leq j},\theta_{\leq j})$. For $J\in\mathcal J'_j$ and $i\in V'_J$, set
\[
 e_i\triangleq \begin{cases}
 \zeta_i\big(1-\sum\limits_{l\in V'_J}b_l\big),&J\notin\mathcal J_j(z),\\
 \zeta_i,&J\in\mathcal J_j(z).
 \end{cases}
\]
If $J\in\mathcal J_j(z)$, then $V'_J\subseteq V_J(z)$. Thus, in both cases, $\sum\limits_{i\in V'_J}(e_i+b_i)\leq1$. If $J\in\mathcal J'_j\setminus\mathcal J_j(z)$, then
\[
 \sum\limits_{i\in V'_J}P_j b_i<z\Theta_J^j\leq z\sum\limits_{i\in V'_J}P_j\zeta_i .
\]
Use $d$ from \eqref{eq:di-extra}. Then
\begin{align*}
 d_0-d&\leq\mathsf I_*\sum\limits_{j=a+1}^N\sum\limits_{J\in\mathcal J'_j\setminus\mathcal J_j(z)}\sum\limits_{i\in V'_J} b_i\\
 &=\mathsf I_*\sum\limits_{j=a+1}^N\sum\limits_{J\in\mathcal J'_j\setminus\mathcal J_j(z)}\sum\limits_{i\in V'_J}P_jb_i\\
 &\leq z\mathsf I_*\sum\limits_{j=a+1}^N\sum\limits_{J\in\mathcal J'_j\setminus\mathcal J_j(z)}\sum\limits_{i\in V'_J}P_j\zeta_i
 \leq z d_0 .
\end{align*}
Here we used \eqref{eq:proj-int} for $b_i$ and $\zeta_i$ on $\{J\in\mathcal J'_j\setminus\mathcal J_j(z),\ i\in V'_J\}$, and the disjointness of the sets $V'_J$ for $J\in\mathcal J'_j$ and $a<j\leq N$. Since $e\leq\zeta$, Lemma~\ref{lem:charge-any}, $\mathcal A'_{j-1}\subseteq\mathcal A_{j-1}(z)$, and \eqref{eq:di-S} give
\[
 S(e)+T(e)\leq S(\zeta)+T(\zeta)\leq C d_0\leq2Cd,\qquad
 T(b)\leq T(z),\qquad S(b)\leq2p^2+\kappa_* T(z).
\]
Substitution into \eqref{eq:di-extra} gives
\[
 \frac{d_0}{2}\leq d\leq 2\delta p^2+Cc(p^2+T(z)+d).
\]
Thus \eqref{eq:extrap} follows when $c$ is sufficiently small.
\end{proof}

Fix the translations and recall \eqref{eq:charge-static}. Define $v_P$ and $v_i$ as follows:
\begin{equation}\label{snew:groups}
\begin{gathered}
 \mathcal P\triangleq \bigcup\limits_{j=a+1}^N\mathcal V_j(\infty),\qquad
 b_Q\triangleq\sum\limits_{i\in Q}b_i,\quad Q\subseteq[m],\\
 v_P=v_i=j,\qquad i\in P\in\mathcal V_j(\infty),\quad a<j\leq N.
\end{gathered}
\end{equation}
Each $P\in\mathcal P$ is an interval of integers. Indeed, if $i<l<k$ with $i,k\in P$ and $l\notin P$, then $s_l\in(s_i,s_k)$ and $v_l<v_P$ by \eqref{snew:partition}. The interval in $\mathcal J_{v_l}(\infty)$ containing $s_l$ contains neither $s_i$ nor $s_k$, so it lies in $(s_i,s_k)$. This is impossible since its length is at least $16r_{v_P}$ and $s_k-s_i<8r_{v_P}$. We also have
\begin{equation}\label{eq:atom}
 \max\limits_{P\in\mathcal P} A(P)\leq \frac{p}{R} .
\end{equation}
Indeed, by Lemma~\ref{lem:cut-line}, it suffices to consider singletons. If $A_i>\frac{p}{R}$, the proof of that lemma gives $v_{\{i\}}=N$ for every choice of translations. Hence
\[
 S(\infty)\geq\mathsf I b_i^2=A_i>\frac{p}{R}.
\]
This contradicts \eqref{eq:charge-static-small} when $p$ is sufficiently small.

For $0<z<\infty$ and $a<j\leq N$, write $E_{1j}(z)\triangleq \{\mathcal J_j^+(z)\setminus\mathcal J_j^{\rm st}(z)\ne\varnothing\}$, where $\mathcal J_j^{\rm st}(z)$ is the family of intervals satisfying \eqref{eq:charge-static} and $V_J(z)\ne\varnothing$, and set $E_1(z)\triangleq \bigcup\limits_{j=a+1}^N E_{1j}(z)$. On $E_{1j}(z)$, some interval $J$ satisfies $q_J(z)\geq z\Theta_J^j>z\varepsilon_R$. By \eqref{eq:charge-gronwall},
\[
 \mu_*(E_1(\frac{1}{2}))
 \leq4\varepsilon_R^{-2} S(\frac{1}{2})
 \leq C R^{2\beta}p^{\frac{31}{16}}\leq Cp^{\frac{15}{8}}.
\]
Set $D_{\rm bad}\triangleq E_1(\frac{1}{2})\cup\mathcal E_{\frac{1}{2}}$. By \eqref{eq:extrap} and \eqref{eq:charge-gronwall}, $\mu_*(D_{\rm bad})\leq C p^{\frac{15}{8}}$. On $D_{\rm bad}^c$, we have $\mathcal V_j(\frac{1}{2})=\mathcal V_j(\infty)$ for $a<j\leq N$. If $i\in P\in\mathcal P$ and $U_i(X_N)>h_{a+1}$, then \eqref{snew:extra} gives $b_P=1$, and hence $\max\limits_{l\in P}U_l(X_N)>h_a$. Thus, on $D_{\rm bad}^c$, for every union $Q$ of members of $\mathcal P$, we have
\begin{equation}\label{eq:quiet}
 b_Q
 =\ind_{\{\max\limits_{i\in Q}U_i(X_N)>h_a\}}
 =\ind_{\{\max\limits_{i\in Q}U_i(X_N)>h_{a+1}\}} .
\end{equation}
For $D\subseteq\Omega\times\Theta$, write $D_\theta=\{X:(X,\theta)\in D\}$. When $\theta$ is fixed we often write $D$ for $D_\theta$. Recall \eqref{snew:sum} and \eqref{snew:groups}. With $\theta$ fixed, let $\widehat P_j$ denote integration in $Z_{j+1},\ldots,Z_N$ only. Thus, for $f(\cdot,\theta)\in L^1(\mu)$,
\begin{equation}\label{snew:fixed}
 (\widehat P_j f)(\,\cdot\,,\theta)\triangleq P_j[f(\,\cdot\,,\theta)]\quad(a\leq j\leq N),\qquad
 d_*\triangleq \lfloor\log_2 R\rfloor,
\end{equation}
where $P_j$ on the right acts on $\Omega$.
For integers $0\leq d\leq d_*$, set $m_d\triangleq 2^{-d}$. For $a<j<N$ and $J=J_{j,u}$ with $V_J(\infty)\ne\varnothing$, define $(j,J)\in\mathcal I_d$ to hold if and only if
\begin{equation}\label{eq:bins}
 \frac{m_d}{2}<\max\limits\{R^{-1},(\Theta_J^j)^{\frac{1}{\beta}}\}\leq m_d .
\end{equation}
Set
\begin{equation}\label{snew:W}
 W_{j,J}\triangleq\bigcup\limits_{\substack{P\in\mathcal P,\ v_P\geq j\\\{s_i:i\in P\}\cap J\ne\varnothing}}P.
\end{equation}
Since $\operatorname{diam}\{s_i:i\in P\}\leq8r_{v_P}\leq8r_j$, the set $\{s_i:i\in W_{j,J}\}$ is contained in $J_{j,u-1}\cup J_{j,u}\cup J_{j,u+1}$. Hence $|s_i-s_{i_J}|\leq16r_j$ for $i\in W_{j,J}$, and \eqref{eq:charge-local} gives
\begin{equation}\label{eq:Wmass}
 A(W_{j,J})\leq17p(\Theta_J^j)^{\frac{1}{\beta}}\leq17 p m_d .
\end{equation}
We claim that $W_{j,J}$ is also an interval of integers. Indeed, let $P,P'\in\mathcal P$ be contained in $W_{j,J}$, and let $P''\in\mathcal P$ satisfy
\[
 \max P<\min P'',\qquad \max P''<\min P'.
\]
Choose $i\in P$ and $i'\in P'$ with $s_i,s_{i'}\in J$. Then $s_l\in(s_i,s_{i'})\subseteq J$ for every $l\in P''$. Suppose that $v_{P''}<j$ and let
$H\in\mathcal J_{v_{P''}}(\infty)$ be the interval corresponding to $P''$. Since $v_i,v_{i'}\geq j>v_{P''}$, \eqref{snew:partition} implies that $H$ contains neither $s_i$ nor $s_{i'}$. Hence $H\subseteq(s_i,s_{i'})$, which gives
\[
 16r_j\leq 8r_{v_{P''}}=|H|\leq s_{i'}-s_i<8r_j,
\]
a contradiction. Thus $v_{P''}\geq j$ and $P''\subseteq W_{j,J}$ by \eqref{snew:W}.

Write $\mathcal P=\{P^{(1)},\ldots,P^{(b)}\}$, where
\[
 \max P^{(t)}<\min P^{(t+1)},\qquad 1\leq t<b.
\] 
As in the proof of Lemma~\ref{lem:di-large}, put $\alpha_t=\sum_{u<t}A(P^{(u)})$ for $1\leq t\leq b+1$. For $0\leq d\leq d_*$, let $h=pm_d$ and set
\[
 Q_l\triangleq\bigcup\limits_{\substack{1\leq t\leq b\\lh\leq\alpha_t<(l+1)h}}P^{(t)},\qquad
 0\leq l\leq 2^d .
\]
Let $\mathcal Q_d$ consist of the nonempty $Q_l$. By \eqref{eq:atom}, $\alpha_{t+1}-\alpha_t\leq p/R\leq h$. Thus, if $P^{(t)}\subseteq Q_l$, then $[\alpha_t,\alpha_{t+1})\subseteq[lh,(l+2)h)$, and hence
\[
 A(Q_l)\leq2p m_d,\qquad \#\mathcal Q_d\leq1+\frac{1}{m_d} .
\]
Since $W_{j,J}$ is an interval of integers, the numbers $\alpha_t$ with $P^{(t)}\subseteq W_{j,J}$ lie in an interval of length $A(W_{j,J})$. An interval of this length meets at most $2+A(W_{j,J})/h$ of the intervals $[lh,(l+1)h)$. Thus \eqref{eq:Wmass} gives
\[
 \#\{Q\in\mathcal Q_d:Q\cap W_{j,J}\ne\varnothing\}\leq2+\frac{A(W_{j,J})}{pm_d}\leq19 .
\]
For $Q\in\mathcal Q_d$, set
\begin{equation}\label{snew:MQ}
 M_{d,Q}\triangleq \max\limits_{(j,J)\in\mathcal I_d}
 \widehat P_j b_{Q\cap W_{j,J}},
\end{equation}
where $M_{d,Q}=0$ if $\mathcal I_d=\varnothing$. For fixed $\theta$, the norms below are taken
with respect to $\mu$.

\begin{lemma}\label{lem:newmoment}
There is an absolute constant $C$ such that
\begin{equation}\label{eq:moment-second}
 \|M_{d,Q}\|_{\frac{9}{10}}\leq C A(Q),\qquad
 \mathsf I_\theta\sum\limits_{Q\in\mathcal Q_d}\mathsf I M_{d,Q}^{\frac{9}{5}}
 \leq C p^{\frac{9}{5}}m_d^{-\frac{\beta}{16}}.
\end{equation}
The first estimate in \eqref{eq:moment-second} holds for every fixed choice of translations. There is a measurable set $\mathcal H$ of translations with $\lambda(\mathcal H)=1-o(1)$ as $p\downarrow0$ such that $\mu((D_{\rm bad})_\theta)\leq p^{\frac{11}{10}}$ for every $\theta\in\mathcal H$. Moreover, for every $d$, integration with respect to $\theta$ over $\mathcal H$ gives
\begin{equation}\label{eq:moment-low}
 \mathsf I_\theta\ind_{\mathcal H}\sum\limits_{Q\in\mathcal Q_d}\mathsf I M_{d,Q}^{\frac{3}{2}}
 \leq C p^{\frac{3}{2}}
 \left(m_d^{\frac{1}{18}-\frac{\beta}{16}}+m_d^{-1} R^{-\frac{3}{2}}\right).
\end{equation}
\end{lemma}
\begin{proof}
Fix the translations and $w>0$. Order $\mathcal I_d$ lexicographically by $(j,\nu(J))$, and denote this order by $\prec$. Set
\[
 F_{Q,j,J}\triangleq
 \{\widehat P_j b_{Q\cap W_{j,J}}\geq w\}\cap
 \bigcap\limits_{\substack{(k,H)\in\mathcal I_d\\(k,H)\prec(j,J)}}
 \{\widehat P_k b_{Q\cap W_{k,H}}<w\} .
\]
Each $F_{Q,j,J}$ depends only on $Z_{\leq j}$. Since $\{M_{d,Q}\geq w\}=\bigsqcup\limits_{(j,J)\in\mathcal I_d}F_{Q,j,J}$,
\[
 w\,\mu\{M_{d,Q}\geq w\}
 \leq\sum\limits_{(j,J)\in\mathcal I_d}\mathsf I\ind_{F_{Q,j,J}}b_{Q\cap W_{j,J}}
 \leq A(Q).
\]
Consequently,
\[
 \mathsf I M_{d,Q}^{\frac{9}{10}}\leq
 \frac{9}{10}\int_0^\infty w^{-\frac{1}{10}}\min\limits\Big\{1,\frac{A(Q)}{w}\Big\}\,\mathrm dw
 =10A(Q)^{\frac{9}{10}}.
\]
For sufficiently small $c_0>0$, take $z=c_0w/m_d^\beta$ and $c_1=\min\{\frac{1}{6},c_0\,50^{-\beta}\}$. For $a<j\leq N$, set
\[
 \mathcal T_j\triangleq\bigsqcup\limits_{k=a+1}^j
 \bigsqcup\limits_{\substack{V\in\mathcal V_k(z)\\q_V\geq c_1w}}V .
\]
We claim that on $F_{Q,j,J}$,
\begin{equation}\label{sel:mass-bound}
 \sum\limits_{i\in Q\cap W_{j,J}\cap\mathcal T_j}q_i(j)\geq\frac{w}{2}.
\end{equation}
Indeed, suppose $i\in Q\cap W_{j,J}$ and $i\in V\in\mathcal V_k(z)$ for some $k<j$. The set $P\in\mathcal P$ containing $i$ satisfies $v_P\geq j$. Thus the interval $J'=J_{k,n_k(i)}$ belongs to $\mathcal J_k^+(z)\setminus\mathcal J_k^{\rm st}(z)$ and satisfies $\Theta_{J'}^k>\varepsilon_R$. If $m_d>\frac{2}{R}$, then $|s_{i_{J'}}-s_{i_J}|\leq8r_k+16r_j\leq24r_k$. Thus \eqref{eq:bins}, \eqref{eq:charge-shift}, and $r_k\geq r_j$ give
\[
 \Theta_{J'}^k\geq25^{-\beta}\Theta_J^j\geq50^{-\beta}m_d^\beta .
\]
If $m_d\leq\frac{2}{R}$, then $\varepsilon_R\geq50^{-\beta}m_d^\beta$. In both cases \eqref{eq:charge-high} gives $q_V\geq c_0\,50^{-\beta}w\geq c_1w$, so $i\in\mathcal T_j$.
Let $\mathcal J$ consist of the intervals $J_{j,n_j(i)}$ with $i\in Q\cap W_{j,J}\cap\mathcal A_{j-1}(z)$. Then $\#\mathcal J\leq3$, and \eqref{eq:charge-shift} gives, for $H\in\mathcal J$,
\[
 z\Theta_H^j\leq Cc_0w\leq\frac{w}{6},\qquad
 \sum\limits_{\substack{H\in\mathcal J\\q_H(z)<\frac{w}{6}}}q_H(z)\leq\frac{w}{2} .
\]
Since $b_i$ does not depend on the translations, $\widehat P_jb_{Q\cap W_{j,J}}=\sum\limits_{i\in Q\cap W_{j,J}}q_i(j)\geq w$. If $H\in\mathcal J$ and $q_H(z)\geq\frac{w}{6}$, then $H\in\mathcal J_j^+(z)$ by \eqref{eq:charge-high} and hence $V_H(z)\subseteq\mathcal T_j$. This proves \eqref{sel:mass-bound}.

For fixed $\theta$, both $F_{Q,j,J}$ and $\{i\in\mathcal T_j\}$ depend only on $Z_{\leq j}$. Thus $q_i(j)$ and $b_i$ have the same integral over their intersection. Since the $Q$ are disjoint and the $F_{Q,j,J}$ are disjoint for fixed $Q$, each $i$ is counted at most once. We may therefore enlarge the sum to all $i\in\mathcal T_N$. For $i\in V$, the set $\{V\in\mathcal V_k(z),\ q_V\geq c_1w\}$ depends only on $Z_{\leq k}$, so we may replace $b_i$ by $q_i(k)$ in the integral over this set. This gives
\begin{align*}
 \frac{w}{2}\sum\limits_{Q\in\mathcal Q_d}\mu\{M_{d,Q}\geq w\}
 &\leq\sum\limits_{\substack{Q\in\mathcal Q_d\\(j,J)\in\mathcal I_d}}\mathsf I\ind_{F_{Q,j,J}}
 \sum\limits_{i\in Q\cap W_{j,J}\cap\mathcal T_j} b_i\\
 &\leq\mathsf I\sum\limits_{k=a+1}^N\sum\limits_{V\in\mathcal V_k(z)} q_V\ind_{\{q_V\geq c_1 w\}}
 \leq\frac{S_\theta(z)}{c_1 w}.
\end{align*}
Now integrate with respect to $\theta$. By \eqref{eq:charge-gronwall} and $\sum\limits_{Q\in\mathcal Q_d} A(Q)=p$,
\[
 \mathsf I_\theta\sum\limits_{Q\in\mathcal Q_d}\mu\{M_{d,Q}\geq w\}
 \leq\begin{cases}
 \frac{p}{w},&0<w\leq p,\\
 C(\frac{p}{w})^{\frac{31}{16}}m_d^{-\frac{\beta}{16}},&w>p .
 \end{cases}
\]
Since $1<\frac{9}{5}<\frac{31}{16}$,
\begin{align*}
 \mathsf I_\theta\sum\limits_{Q\in\mathcal Q_d}\mathsf I M_{d,Q}^{\frac{9}{5}}
 &\leq C p\int_0^p w^{-\frac{1}{5}}\,\mathrm dw
 +Cm_d^{-\frac{\beta}{16}}p^{\frac{31}{16}}\int_p^\infty w^{\frac{4}{5}-\frac{31}{16}}\,\mathrm dw\\
 &\leq C' p^{\frac{9}{5}}m_d^{-\frac{\beta}{16}} .
\end{align*}
This proves \eqref{eq:moment-second}. Set
\begin{equation}\label{snew:H}
 \mathcal H\triangleq \Big\{\theta:\mu((D_{\rm bad})_\theta)\leq p^{\frac{11}{10}},\
 \max\limits_{\substack{0\leq d\leq d_*\\Q\in\mathcal Q_d}}\|M_{d,Q}\|_{\frac{9}{5}}\leq pR^{\frac{1}{8}}\Big\}.
\end{equation}
Using $t\ind_{\{f>t\}}\leq f$ for $f\geq0$ and $t>0$, first with $\mu((D_{\rm bad})_\theta)$ and then with $\|M_{d,Q}\|_{\frac{9}{5}}^{\frac{9}{5}}$, we obtain from \eqref{eq:moment-second}
\[
 \lambda(\mathcal H^c)
 \leq C p^{\frac{15}{8}-\frac{11}{10}}
 + C R^{-\frac{9}{40}}\sum\limits_{d=0}^{d_*}2^{\frac{d\beta}{16}}=o(1).
\]
Fix $\theta\in\mathcal H$. To apply Lemma~\ref{lem:tube}, take $N-a$ Gaussian coordinates and put
\[
 \mathbf x=x,\qquad \tau_{j-a}=u_j\quad(a\leq j\leq N),\qquad
 \mathbf z_{j-a}=Z_j\quad(a<j\leq N).
\]
Then $r=1-u_a=r_a$ and $\mathbf X_{\tau_{j-a}}=X_j$ by \eqref{vmod:increments} and \eqref{snew:sum}. By \eqref{snew:fixed}, $\widehat P_j$ is precisely $\mathsf A_{j-a}$ in \eqref{eq:coord-avg}.
Take $h=h_a$, $h'=h_{a+1}$ and $D=\ind_{D_{\rm bad}}$. For $v=(j,J)\in\mathcal I_d$ such that $Q\cap W_{j,J}\ne\varnothing$, take
\[
 k_v=j-a,\qquad
 V_v=\max\limits_{i\in Q\cap W_{j,J}}U_i,\qquad b_v=b_{Q\cap W_{j,J}} .
\]
If there is no such $v$, then $M_{d,Q}=0$. Otherwise, $M=M_{d,Q}$ by \eqref{snew:MQ}, and $V_v+|\cdot|^2/2$ is convex as the maximum of finitely many convex functions. By \eqref{eq:quiet} and \eqref{snew:H}, for $\lambda\in\{h_a,h_{a+1}\}$ we have
\[
 |b_v-\ind_{\{V_v(X_N)>\lambda\}}|\leq\ind_{D_{\rm bad}},\qquad
 \mathsf I\ind_{D_{\rm bad}}\leq p^{\frac{11}{10}},\quad
 \|M_{d,Q}\|_{\frac{9}{5}}\leq pR^{\frac{1}{8}}.
\]
Since $h_a-h_{a+1}\geq256r_aL$, \eqref{eq:moment-tube} and \eqref{eq:moment-second} give
\[
 \mathsf I M_{d,Q}^{\frac{3}{2}}\leq C A(Q)^{\frac{1}{2}}(\mathsf I M_{d,Q}^{\frac{9}{5}})^{\frac{5}{9}}
       +C(\frac{p}{R})^{\frac{3}{2}}.
\]
Write $A(Q)^{\frac{1}{2}}=A(Q)^{\frac{1}{18}}A(Q)^{\frac{4}{9}}$ and apply H\"older's inequality simultaneously to summation over $Q$ and integration over $\theta$. This gives
\begin{align*}
 &\mathsf I_\theta\ind_{\mathcal H}\sum\limits_{Q\in\mathcal Q_d} A(Q)^{\frac{1}{2}}(\mathsf I M_{d,Q}^{\frac{9}{5}})^{\frac{5}{9}}\\
 &\qquad\leq(2p m_d)^{\frac{1}{18}}p^{\frac{4}{9}}
 \left(Cp^{\frac{9}{5}}m_d^{-\frac{\beta}{16}}\right)^{\frac{5}{9}}.
\end{align*}
Using $m_d^\beta\leq1$ and $\#\mathcal Q_d\leq\frac{2}{m_d}$ now yields \eqref{eq:moment-low}.
\end{proof}

\begin{lemma}\label{lem:choose-shift}
There are absolute constants $T>1$ and $A_*>1$ such that, when $p$ is sufficiently small, a single choice of translations $\theta\in\mathcal H$ can be made for which $\mu((E_1(Tp))_\theta)\leq\frac{1}{10}$ and
\begin{equation}\label{eq:choice-extra}
 \mu((\mathcal E_{Tp})_\theta)\leq C\{\delta+c(1+T)\}p^2 .
\end{equation}
For this choice of $\theta$, there are indicator functions $(Y_P)_{P\in\mathcal P}$ such that $Y_P\leq b_P$ and
\begin{equation}\label{eq:choice-second}
 \begin{aligned}
 \sum\limits_{P\in\mathcal P}\mathsf I Y_P&\geq\frac{3p}{4},\qquad
 \sum\limits_{P\in\mathcal P}\mathsf I[(\widehat P_{v_P}Y_P)^2]\leq p^2 L^{-3},\\
 \sum\limits_{\substack{P\in\mathcal P\\v_P\geq j}}\widehat P_j Y_P&\leq A_*p,\qquad a\leq j\leq N.
 \end{aligned}
\end{equation}
\end{lemma}
\begin{proof}
Fix $T>1$ and take $p$ sufficiently small that $Tp\leq\frac{1}{2}$. For $J\in\mathcal J_j^+(Tp)\setminus\mathcal J_j^{\rm st}(Tp)$, \eqref{eq:bins}, \eqref{snew:W}, \eqref{snew:MQ}, and $\mathcal A_{j-1}(Tp)\subseteq\mathcal A_{j-1}(\infty)$ give
\begin{gather*}
 j<N,\quad \Theta_J^j>\varepsilon_R,\quad (j,J)\in\mathcal I_d\quad\text{for some }0\leq d\leq d_*,\\
 50^{-\beta}Tp m_d^\beta\leq Tp\Theta_J^j\leq q_J(Tp)\leq
 \sum\limits_{\substack{Q\in\mathcal Q_d\\Q\cap W_{j,J}\ne\varnothing}}M_{d,Q}\leq19\max\limits_{Q\in\mathcal Q_d} M_{d,Q} .
\end{gather*}
Thus \eqref{eq:moment-low} gives
\begin{align*}
 \mu_*((\Omega\times\mathcal H)\cap E_1(Tp))
 &\leq C T^{-\frac{3}{2}}\sum\limits_{d=0}^{d_*}
 \big(m_d^{\frac{1}{18}-(\frac{3}{2}+\frac{1}{16})\beta}
      +R^{-\frac{3}{2}}m_d^{-1-\frac{3\beta}{2}}\big)
 \leq C T^{-\frac{3}{2}}.
\end{align*}
Here $\frac{1}{18}-(\frac{3}{2}+\frac{1}{16})\beta>0$ and $1+\frac{3\beta}{2}<\frac{3}{2}$. If $v_P=j<N$ and $P=V_J(\infty)$, then \eqref{eq:charge-static} and \eqref{eq:charge-shift} give
\[
 \Theta_J^j\leq9^\beta\varepsilon_R,\quad
 (\Theta_J^j)^{\frac{1}{\beta}}\leq\frac{9}{25R}<\frac{1}{R}.
\]
Thus \eqref{eq:bins} gives $(j,J)\in\mathcal I_{d_*}$.
Take $P\subseteq Q\in\mathcal Q_{d_*}$. Then $P\subseteq Q\cap W_{j,J}$, so $\widehat P_{v_P}b_P\leq M_{d_*,Q}$. By \eqref{eq:moment-low},
\begin{align*}
 &\mu_*\left\{(X,\theta):\theta\in\mathcal H,\
        \max\limits_{\substack{P\in\mathcal P\\ v_P<N}}\widehat P_{v_P}b_P>p L^{-3}\right\}\\
 &\qquad\leq C L^{\frac{9}{2}}\left(R^{-\frac{1}{18}+\frac{\beta}{16}}+R^{-\frac{1}{2}}\right)=o(1).
\end{align*}
Here a maximum over the empty set is again taken to be zero, and $R=L^{90}$, $90(\frac{1}{18}-\frac{\beta}{16})>\frac{9}{2}$. For $a<j\leq N$, set
\[
 E_{2j}\triangleq \{\max\limits_{\substack{P\in\mathcal P\\v_P=j}}\widehat P_j b_P>pL^{-3}\},\qquad
 E_2\triangleq \bigcup\limits_{j=a+1}^N E_{2j}.
\]
Since $\mu_*(E_{2N})\leq\mathsf I_*\sum\limits_{P\in\mathcal P} b_P=p$, we have $\mu_*((\Omega\times\mathcal H)\cap E_2)=o(1)$. For the families $\mathcal J_j(Tp)$, use $Q(j)$ from Lemma~\ref{lem:di-sim}. Take $A_*>1$, set $R_a=\Omega\times\Theta$ and, for $a<j\leq N$, put
\[
 R_j\triangleq R_{j-1}\setminus\big(E_{1j}(Tp)\cup E_{2j}\cup\{Q(j)>A_*p\}\big),
 \qquad C_j\triangleq R_{j-1}\setminus R_j .
\]
The sets $P$ with $v_P=j$ are determined by $\theta_{\leq j}$, and $\widehat P_j b_P=\sum_{i\in P}q_i(j)$. Thus the $C_j$ are pairwise disjoint and each $C_j$ depends only on $(Z_{\leq j},\theta_{\leq j})$. By Lemma~\ref{lem:di-sim} and \eqref{eq:charge-gronwall},
\[
 \mathsf I_* Q_C^2\leq C(1+T)p^2 .
\]
By \eqref{eq:extrap} and \eqref{eq:charge-gronwall}, $\mu_*(\mathcal E_{Tp})\leq C\{\delta+c(1+T)\}p^2$. We can therefore choose $\theta\in\mathcal H$ satisfying \eqref{eq:choice-extra} such that, with these translations fixed,
\[
 \mathsf I Q_C^2\leq C(1+T)p^2,\qquad
 \mu(E_1(Tp)\cup E_2)\leq C T^{-\frac{3}{2}}+o(1).
\]
Indeed, consider the three functions of $\theta$
\[
 \mu((\mathcal E_{Tp})_\theta),\qquad
 \int_\Omega Q_C^2\,\mathrm d\mu,\qquad
 \ind_{\mathcal H}(\theta)\,\mu((E_1(Tp)\cup E_2)_\theta).
\]
By Fubini's theorem their integrals with respect to $\lambda$ satisfy the bounds just proved. For each function $f$ the set $\{f>8\int_\Theta f\,\mathrm d\lambda\}$ has measure at most $\frac18$. Since $\lambda(\mathcal H^c)=o(1)$, we can choose $\theta\in\mathcal H$ outside all three sets.
Fix such a $\theta$ and set $Y_P\triangleq\ind_{R_{v_P}}b_P$. Since $R_{j-1}\subseteq\bigcap_{a<k<j}E_{1k}(Tp)^c$, on $R_{j-1}$ we have
\[
 \mathcal A_{j-1}(Tp)=\bigcup\limits_{\substack{P\in\mathcal P\\v_P\geq j}}P,\qquad a<j\leq N.
\]
On $R_N^c\setminus(E_1(Tp)\cup E_2)$ we have $Q_C>A_*p$. Since $C_j$ depends only on $Z_{\leq j}$ for fixed $\theta$, we may replace $b_P$ by $\widehat P_j b_P$ in the integral over $C_j$. The Cauchy--Schwarz inequality then gives
\begin{align*}
 p-\sum\limits_{P\in\mathcal P}\mathsf I Y_P
 &=\sum\limits_{j=a+1}^N\mathsf I\ind_{C_j}\sum\limits_{\substack{P\in\mathcal P\\v_P\geq j}}b_P
 =\mathsf I Q_C\\
 &\leq\|Q_C\|_2\mu(E_1(Tp)\cup E_2)^{\frac{1}{2}}
 +\frac{\mathsf I Q_C^2}{A_*p}\\
 &\leq C\sqrt{1+T}\,p\,(CT^{-\frac{3}{2}}+o(1))^{\frac{1}{2}}
       +C(1+T)\frac{p}{A_*} .
\end{align*}
Choose $T,A_*$ sufficiently large and then $p$ sufficiently small so that
\[
 CT^{-\frac{3}{2}}+o(1)\leq\frac{1}{10},\qquad
 C\sqrt{1+T}(CT^{-\frac{3}{2}}+o(1))^{\frac{1}{2}}\leq\frac{1}{8},
 \qquad C\frac{1+T}{A_*}\leq\frac{1}{8}.
\]
Thus $\mu(E_1(Tp))\leq\frac{1}{10}$ and $\sum\limits_{P\in\mathcal P}\mathsf I Y_P\geq\frac{3p}{4}$. Since $R_j$ depends only on $Z_{\leq j}$ and is disjoint from $E_{2j}$,
\[
 \widehat P_{v_P}Y_P=\ind_{R_{v_P}}\widehat P_{v_P}b_P
 \leq pL^{-3}.
\]
Also, $R_{v_P}\subseteq R_j$ whenever $v_P\geq j$. Hence
\begin{align*}
 \sum\limits_{P\in\mathcal P}\mathsf I(\widehat P_{v_P}Y_P)^2&\leq pL^{-3}\sum\limits_{P\in\mathcal P}\mathsf I Y_P\leq p^2L^{-3},\\
 \sum\limits_{\substack{P\in\mathcal P\\v_P\geq j}}\widehat P_jY_P&\leq
 \mathbf1_{R_j}Q(j)\leq A_*p,\quad a<j\leq N.
\end{align*}
For $j=a$, we have $\sum\limits_{P\in\mathcal P}\widehat P_aY_P=\sum\limits_{P\in\mathcal P}\mathsf I Y_P\leq p$, so \eqref{eq:choice-second} holds.
\end{proof}

\subsection{Grouping vectors in a Hilbert space}\label{sub:finish-induction}

Fix the translations given by Lemma~\ref{lem:choose-shift}. We shall divide $\mathcal P$ into $K$ groups to apply Lemma~\ref{lem:rare}. In each group we need an upper bound for the sum of the $A(P)$ and an $L^2$ estimate for the sum of the functions $\widehat P_{v_P}Y_P$. We obtain both estimates by grouping the vectors $(A(P),\widehat P_{v_P}Y_P)$ in $\mathbb R\oplus L^2(\mu)$.
\begin{lemma}\label{lem:group-exceed}
There are absolute constants $c_*,p_0,D>0$ such that, when $p$ is sufficiently small, $\frac{p}{4}<p_0$, and $M_0\geq2D$,
\[
 \mu(\mathcal E_{Tp})\geq \frac{c_*p^2}{16} .
\]
\end{lemma}
\begin{proof}
Take $K=\lceil\log(4/p)\rceil$ as in \eqref{rare:KL} with $p/4$ in place of $p$. Here we keep $L=\log(1/p)$ and $R=L^{90}$. Write
\[
 f_P\triangleq\widehat P_{v_P}Y_P,\qquad f\triangleq\sum\limits_{P\in\mathcal P}f_P,\qquad
 h_P\triangleq (A(P),f_P).
\]
We first estimate $\|f\|_2$. If $v_P\leq v_Q$, then $\widehat P_{v_P} f_Q=\widehat P_{v_P}Y_Q$ by \eqref{eq:proj-int}. Since $f_P$ is nonnegative and depends only on $Z_{\leq v_P}$, \eqref{eq:choice-second} gives
\begin{align*}
 \|f\|_2^2
 &\leq 2\sum\limits_{P\in\mathcal P}\int_\Omega f_P
 \sum\limits_{Q:\,v_Q\geq v_P}f_Q\,\mathrm d\mu
 =2\sum\limits_{P\in\mathcal P}\int_\Omega f_P
 \sum\limits_{Q:\,v_Q\geq v_P}\widehat P_{v_P}Y_Q\,\mathrm d\mu\\
 &\leq 2A_*p\sum\limits_{P\in\mathcal P}\int_\Omega Y_P\,\mathrm d\mu
 \leq 2A_*p^2 .
\end{align*}
In the last inequality we used $Y_P\leq b_P$ and $\sum_{P\in\mathcal P}A(P)=p$.

We use a greedy algorithm to keep the $K$ sums close to their mean. Start with $K$ empty groups and consider the sets $P\in\mathcal P$ in any order. Write $H_l$ for the sum of the vectors already in group $l$ and $\overline H=K^{-1}\sum_{q=1}^K H_q$. Place $h_P$ in a group $l$ for which $\langle H_l,h_P\rangle$ is least. Then $\langle H_l-\overline H,h_P\rangle\leq0$. Since the mean changes by $h_P/K$, the increase in $\sum_{q=1}^K\|H_q-\overline H\|^2$ is
\[
 2\langle H_l-\overline H,h_P\rangle+
 \Big(1-\frac1K\Big)\|h_P\|^2\leq \|h_P\|^2 .
\]
Summing over $P$ and using \eqref{eq:atom} and \eqref{eq:choice-second}, we obtain
\begin{equation}\label{eq:dc-group-a}
 \sum\limits_{l=1}^K\|H_l-\overline H\|^2
 \leq\sum\limits_{P\in\mathcal P}\big(A(P)^2+\|f_P\|_2^2\big)
 \leq p^2(R^{-1}+L^{-3})<\left(\frac{p}{8K}\right)^2
\end{equation}
for sufficiently small $p$, since $K=O(L)$ and $R=L^{90}$.

Let $\mathcal P_l$ be the family of sets $P$ in group $l$ and put
\[
 S_l\triangleq\bigcup\limits_{P\in\mathcal P_l}P,\qquad
 f_l^*\triangleq\sum\limits_{P\in\mathcal P_l}f_P .
\]
Now $H_l=(A(S_l),f_l^*)$ and $\overline H=(p/K,f/K)$. By \eqref{eq:dc-group-a}, $|A(S_l)-p/K|\leq p/(8K)$ and $\|f_l^*-f/K\|_2\leq p/(8K)$. In particular, each group is nonempty. Since $\mu(\Omega)=1$ and $\int_\Omega f\,\mathrm d\mu\geq3p/4$ by \eqref{eq:choice-second}, we have
\begin{align}
 A(S_l)&\leq\frac{2p}{K},\qquad
 \sum\limits_{P\in\mathcal P_l}\int_\Omega Y_P\,\mathrm d\mu
 =\int_\Omega f_l^*\,\mathrm d\mu\geq\frac{3p}{4K}-\frac{p}{8K}\geq\frac{p}{2K},\notag\\
 \|f_l^*\|_2&\leq\frac{\|f\|_2}{K}+\frac{p}{8K}
 \leq\Big(\sqrt{2A_*}+\frac18\Big)\frac pK\leq(A_*+1)\frac pK .
 \label{eq:dc-group-b}
\end{align}
Since $S_l$ is a union of members of $\mathcal P$ and $\theta\in\mathcal H$, \eqref{eq:quiet} gives
\begin{equation}\label{eq:dc-group-low}
 \mu\{\max\limits_{i\in S_l} U_i(X_N)>h_{a+1}\}
 \leq A(S_l)+p^{\frac{11}{10}}\leq\frac{3p}{K}.
\end{equation}
Write $G_l\triangleq \{\sum\limits_{P\in\mathcal P_l}Y_P=1\}$. By \eqref{eq:dc-group-b} and the pairwise disjointness of the sets $\{Y_P=1\}$, $\mu(G_l)\geq\frac{p}{2K}$. Set $\Gamma_l(t)\triangleq \mu(G_l\cap\{(Z_{a+1})_1\leq t\})$. Since $0\leq \Gamma_l(t)-\Gamma_l(s)\leq\gamma_1((s,t])$ for $s<t$, taking $\lambda_l\triangleq \inf\limits\{t\in\mathbb R:\Gamma_l(t)\geq \frac{p}{4K}\}$ gives
\[
 \mathscr A_l\triangleq G_l\cap\{(Z_{a+1})_1\leq \lambda_l\},\qquad \mu(\mathscr A_l)=\frac{p}{4K} .
\]
Let $z$ denote the Gaussian coordinates $(Z_j)_{j=a+1}^N$. On $\mathscr A_l$, set $i_l(z)\triangleq \sum\limits_{i=1}^m i b_i(z)$. Then $i_l$ is Borel measurable, $i_l(z)\in S_l$, and $U_{i_l(z)}(X_N)>h_a$. For $s\ge0$, set
\begin{align*}
 D_l(j)&\triangleq \widehat P_j\mathbf1_{\mathscr A_l},\qquad a\le j\le N,\\
 F_j&\triangleq \{\max\limits_{a\le k<j}D_l(k)\le \frac{p}{4K}e^s<D_l(j)\},\qquad a<j\le N,\\
 F&\triangleq \bigsqcup\limits_{j=a+1}^N F_j .
\end{align*}
Since the $F_j$ are pairwise disjoint and each $F_j$ depends only on $Z_{\leq j}$,
\[
 \frac{p}{4K}e^s\mu(F)\leq\sum\limits_{j=a+1}^N\int_{F_j}D_l(j)\,\mathrm d\mu
 =\int_F\ind_{\mathscr A_l}\,\mathrm d\mu\leq\frac{p}{4K}.
\]
Thus $\mu(F)\leq e^{-s}$. If $z\in\mathscr A_l$ and $D_l(v_{i_l(z)})(z)>\frac{p}{4K}e^s$, then $z\in F_j$ for some $j\leq v_{i_l(z)}$, since $D_l(a)=\frac{p}{4K}$. The unique $P\in\mathcal P_l$ with $Y_P(z)=1$ contains $i_l(z)$, so $v_P\geq j$. For each such $P$, $F_j$ depends only on $Z_{\leq v_P}$, so $\int_{F_j}Y_P\,\mathrm d\mu=\int_{F_j}f_P\,\mathrm d\mu$. By \eqref{eq:dc-group-b},
\begin{align}
 \mu\{z\in\mathscr A_l:D_l(v_{i_l})>\tfrac{p}{4K} e^s\}
 &\leq\sum\limits_{j=a+1}^N\int_{F_j}
 \sum\limits_{\substack{P\in\mathcal P_l\\ v_P\geq j}}f_P\,\mathrm d\mu
 \leq\int_F f_l^*\,\mathrm d\mu\notag\\
 &\leq\|f_l^*\|_2\mu(F)^{\frac{1}{2}}
 \leq(A_*+1)\frac{p}{K} e^{-\frac{s}{2}}.
 \label{eq:dc-group-tail}
\end{align}
Return to the families $\mathcal V_j(Tp)$ defined by \eqref{eq:charge-static} and \eqref{eq:charge-high}. Set $\mathcal R\triangleq \{(i,i'):i\in S_l,\ i'\in S_{l'},\ 1\leq l<l'\leq K\}$. For $(i,i')\in\mathcal R$, set
\[
 j_0\triangleq \min\limits(v_i,v_{i'}),\qquad D_{ii'}=D_{i'i}\triangleq \bigcap\limits_{a<j<j_0} E_{1j}(Tp)^c .
\]
Then $D_{ii'}$ depends only on $Z_{\leq j_0}$. By Lemma~\ref{lem:choose-shift},
\[
 \mu\Big(\bigcap\limits_{(i,i')\in\mathcal R}D_{ii'}\Big)\geq1-\mu(E_1(Tp))\geq\frac{9}{10}.
\]
Let $V(i)$ be the unique member of $\bigcup_{j=a+1}^N\mathcal V_j(Tp)$ containing $i$. On $D_{ii'}$,
\[
 \{i,i'\}\subseteq\mathcal A_{j_0-1}(Tp)=\mathcal A_{j_0-1}(\infty).
\]
If $n_{j_0}(i)=n_{j_0}(i')$, then $i,i'$ belong to the same element of $\mathcal V_{j_0}(\infty)$, contradicting $i\in S_l$, $i'\in S_{l'}$, and $l\ne l'$. Hence $n_{j_0}(i)\ne n_{j_0}(i')$. Since $\min(v_i,v_{i'})=j_0$, \eqref{eq:charge-static} puts at least one of $i,i'$ in a member of $\mathcal V_{j_0}(Tp)$. Thus $V(i)\ne V(i')$.

Recall that $r_a=1-u_a$. For $a\leq j\leq N$, put
\[
 t_j\triangleq\frac{u_j-u_a}{r_a},\qquad B_{t_j}\triangleq\frac{X_j-x}{\sqrt{r_a}}.
\]
Then
\[
 B_{t_j}-B_{t_{j-1}}=\sqrt{t_j-t_{j-1}}Z_j,\qquad a<j\leq N.
\]
Recall \eqref{vnew:partition} and \eqref{rare:KL}. Take $\Pi=\{t_j:a\le j\le N\}$ and set
\[
 (\Phi z)_{j-a}\triangleq \sqrt{t_j-t_{j-1}}\,Z_j,\quad a<j\le N,\qquad
 \gamma\triangleq \Phi_\#\mu=\bigotimes\limits_{j=a+1}^N N(0,(t_j-t_{j-1})I_n) .
\]
We now apply Lemma~\ref{lem:rare} with $p/4$ in place of $p$. For $1\le l\le K$ and $(i,i')\in\mathcal R$, take
\[
 \mathcal L_l=S_l,\quad A_l=\Phi(\mathscr A_l),\quad
 \ell_l=i_l\circ\Phi^{-1},\quad D^{\,\prime}_{ii'}\triangleq \Phi(D_{ii'}).
\]
Write $w=\Phi z$. Since $\Phi$ is invertible in each coordinate, $\ind_{D^{\,\prime}_{ii'}}$ depends only on the coordinates $w_{k-a}$ with $a<k\leq\min(v_i,v_{i'})$. Also, $P_l^0=\frac{4K}{p}\ind_{A_l}$. By \eqref{vmod:prefix}, integrating over $w_{j+1-a},\ldots,w_{N-a}$ gives, for $a\leq j\leq N$,
\[
 P_l^0(t_j,\Phi z)=\frac{4K}{p}\widehat P_j\ind_{\mathscr A_l}(z)
 =\frac{4K}{p}D_l(j)(z)\quad\mu\text{-almost everywhere}.
\]
Set
\[
 \widetilde U_i(z)\triangleq U_i(x+\sqrt{r_a}\,z)-h_{a+1},\qquad
 C_0\triangleq \max\limits\{12,4(A_*+1)\}.
\]
In Lemma~\ref{lem:rare}, use the parameters $t_{v_i}$. The function $\widetilde U_i+\frac{r_a}{2}|\cdot|^2$ is convex, and $\widetilde U_i(B_1)=U_i(X_N)-h_{a+1}$. By \eqref{eq:dc-group-low} and \eqref{eq:dc-group-tail}, for $s\geq0$ we have
\begin{align*}
 \sum\limits_{l=1}^K\mu\{\max\limits_{i\in S_l}\widetilde U_i(B_1)>0\}&\leq 3p=12\cdot\frac{p}{4},\\
 \mu\Big\{z\in \mathscr A_l:\log^+\Big(\frac{4K}{p}D_l(v_{i_l})\Big)>s\Big\}&\leq C_0\frac{p}{4K} e^{-\frac{s}{C_0}}.
\end{align*}
Take the constants $c_*,p_0,D$ corresponding to $C_0$ in Lemma~\ref{lem:rare}. Since $p>2^{-a}$, we have $\log(\frac{4}{p})<(a+2)\log 2$. Thus, when $M_0\geq2D$,
\[
 \widetilde U_{i_l}(B_1)>h_a-h_{a+1}=M_0(a+1)r_a\geq Dr_a\log(\frac{4}{p})
 \qquad\text{on}\,\mathscr A_l .
\]
Consequently, if $\frac{p}{4}<p_0$, then
\begin{equation}\label{eq:dc-group-hit}
 \mu\Bigg(\bigcup\limits_{1\leq l<l'\leq K}\
 \bigcup\limits_{\substack{i\in S_l\\ i'\in S_{l'}}}
 \Big(D_{ii'}\cap\{\min\limits(U_i(X_N),U_{i'}(X_N))>h_{a+1}\}\Big)\Bigg)
 \geq \frac{c_*p^2}{16} .
\end{equation}
Recall \eqref{snew:choice} and \eqref{snew:extra}. On each intersection in \eqref{eq:dc-group-hit},
\[
 V(i)\ne V(i'),\qquad
 b_{V(i)}+b_{V(i')}\leq1,\qquad
 \min\limits\{U_i(X_N),U_{i'}(X_N)\}>h_{a+1}.
\]
Thus at least one of $V(i),V(i')$ belongs to $\mathcal W_{Tp}$. This shows that the union in \eqref{eq:dc-group-hit} is contained in $\mathcal E_{Tp}$.
\end{proof}

\begin{theorem}\label{thm:assign}
There are absolute constants $\delta,c>0$ and $M_0<\infty$ such that \eqref{eq:di-target} holds simultaneously for $0\leq k\leq N$, $y\in\mathbb R^n$, and $I\subseteq\{1,\ldots,m\}$.
\end{theorem}
\begin{proof}
By Lemmas~\ref{lem:di-failure} and \ref{lem:di-sim} and Corollary~\ref{cor:charge-line}, choose $\kappa_0>0$ so that these three conclusions hold whenever $\kappa_*\leq\kappa_0$. Decrease $\kappa_0$ further so that Lemma~\ref{lem:extra} holds when $c\leq\frac{\kappa_0}{16C_*}$. Take the absolute constants $T,A_*$ from Lemma~\ref{lem:choose-shift}, and then $c_*,p_0,D$ from Lemma~\ref{lem:group-exceed}. Let $\eta_0>0$ be the minimum of the upper bounds on $p$ in Lemmas~\ref{lem:tube}, \ref{lem:newmoment}, \ref{lem:choose-shift}, and \ref{lem:group-exceed}. Take
\[
 0<\eta<\min\limits\left\{1,\eta_0,\frac{1}{2T},4p_0\right\}.
\]
Take $\delta_\eta,c_\eta,\kappa_\eta,M_\eta$ from Lemma~\ref{lem:di-large}. Denoting the constant in \eqref{eq:choice-extra} by $C$, choose successively
\begin{gather*}
 0<\delta<\min\limits\left\{\frac{1}{16},\delta_\eta,\frac{c_*}{32C}\right\},\\
 0<c<\min\limits\left\{\frac{1}{16},c_\eta,
 \frac{\delta}{C_*}\min\limits\{\kappa_0,\kappa_\eta\},\frac{c_*}{32C(1+T)}\right\},\qquad
 M_0\geq\max\limits\{256,2D,M_\eta,D_{\frac{\eta}{8}}\}.
\end{gather*}

Suppose that \eqref{eq:di-target} fails at $(a,I,x)$ but holds for all $k>a$. By Lemma~\ref{lem:di-large}, $p<\eta$. Combining Lemmas~\ref{lem:group-exceed} and \ref{lem:choose-shift} gives
\[
 \frac{c_*p^2}{16}\leq \mu(\mathcal E_{Tp})
 \leq C\{\delta+c(1+T)\}p^2 .
\]
This contradicts the choice of constants. Since \eqref{eq:di-target} holds for $k=N$, induction on $N-k$ proves the assertion.
\end{proof}

\begin{corollary}\label{cor:assign}
Let $1\leq s_1<\cdots<s_m\leq2$, with $16r_N<|s_i-s_l|$ whenever $i\ne l$. Take $a=0$ and $x=0$, and suppose that $U_i+\frac{|\cdot|^2}{2}$ is convex for every $i$. By \eqref{snew:levels}, $h_0=4M_0$. Write $p\triangleq p_0([m],0)$. Then there are nonnegative square-integrable functions $(g_i)_{i=1}^m$ satisfying
\begin{equation}\label{eq:assigned}
 g_i\ind_{\{U_i(X_N)\leq0\}}=0,\qquad
 \mathsf I\sum\limits_{i=1}^m g_i\geq c' p,\qquad \mathcal D_0(g)\leq p ,
\end{equation}
where $c'>0$ is an absolute constant. If each $U_i$ is jointly measurable in its argument and an additional variable, then the $g_i$ can be chosen jointly measurable in the Gaussian coordinates and that variable.
\end{corollary}
\begin{proof}
By Theorem~\ref{thm:assign}, $V_0([m],0)\geq \frac{cp}{2}$. Taking $L=\frac{cp}{2}$ and $\epsilon=\frac{1}{2}$ in Lemma~\ref{lem:di-scale} gives
\[
 \mathcal D_0(g)\leq\frac{cp}{2}\leq p,\qquad
 2\mathsf I\sum\limits_{i=1}^m g_i\geq\mathcal D_0(g)+\frac{cp}{4}\geq\frac{cp}{4}.
\]
Thus we may take $c'=\frac{c}{8}$ in \eqref{eq:assigned}. If the additional variable is $\lambda$, then $A_l(\lambda),B_l(\lambda),p(\lambda)$ in Lemma~\ref{lem:di-scale} are measurable. The sets in \eqref{sel:choose} are therefore measurable in the additional variable as well, so $g$ is jointly measurable.
\end{proof}

\subsection{A quadratic estimate for the Ornstein--Uhlenbeck semigroup}\label{sub:second-moment}

Corollary~\ref{cor:assign} gives functions on a Gaussian product space. In the proof of Theorem~\ref{thm:ou-hit} we shall make an orthogonal change of variables and integrate in all but one variable. Proposition~\ref{prop:lin-spectral} estimates a quadratic form in the resulting functions on $\mathbb R^d$.

Let $(G,\gamma)=(\mathbb R^d,\gamma_d)$, where $d\geq1$, and fix $0<a\leq\frac14$. In this subsection and the next, we write $P_s\triangleq U_{as}$ for $s\geq0$ and denote its kernel by $p_s(x,\mathrm dy)$. By \eqref{eq:finite-mehler}, for $f\in L^1(\gamma)$ and $\gamma$-almost every $x$,
\begin{equation}\label{sel:OU}
 P_sf(x)=\int_G f(y)\,p_s(x,\mathrm dy)
 =\int_G f(e^{-as}x+\varsigma_{as}\xi)\,\mathrm d\gamma(\xi).
\end{equation}
In particular, $p_0(x,\cdot)$ is the unit point mass at $x$. By \eqref{r7:h-kernel}, $P_s$ preserves the integral with respect to $\gamma$, and $P_sP_t=P_{s+t}$ for $s,t\geq0$.
For $m\geq0$, denote by $\mathcal H_m$ the span of the Hermite polynomials of total degree $m$ in the usual orthogonal Hermite basis. Let $-L$ be the generator of $(U_{as})_{s\geq0}$. By the Hermite expansion and Mehler's formula \cite[Theorem 1.3.2 and Proposition 1.5.1, pp.~22, 26]{Nualart2019},
\begin{equation}\label{unew:spectrum}
 \begin{gathered}
 L^2(\gamma)=\bigoplus\limits_{m\geq0}\mathcal H_m,\qquad
 P_s=e^{-sL}=P_s^*,\quad s\geq0,\\
 L|_{\mathcal H_m}=am\,\mathrm{Id},\quad m\geq0.
 \end{gathered}
\end{equation}

We first prove an $L^4$ estimate which will be used in Lemma~\ref{lem:lin-frequency}.

\begin{lemma}\label{lem:ou-L4}
Let $B>0$ and $0\leq u<v\leq B/4$. For every real-valued $g\in L^2(\gamma)$ and $\gamma$-almost every $x$,
\begin{equation}\label{eq:ou-L4}
 \left(\int_G\int_G|P_{B-v}g(z)-P_{B-u}g(y)|^4\,p_{v-u}(y,\mathrm dz)\,p_u(x,\mathrm dy)\right)^{\frac12}
 \leq C\frac{v-u}{B}P_B(g^2)(x).
\end{equation}
\end{lemma}

\begin{proof}
For $m\geq0$ and $Y\in\mathcal H_m$, taking exponents $2$ and $4$ in the Gaussian hypercontractivity inequality \cite[equation (1.24), p.~27]{Nualart2019} gives
\begin{equation}\label{eq:ou-fourth}
 \|Y\|_{L^4}\leq3^{\frac{m}{2}}\|Y\|_{L^2}.
\end{equation}
By \eqref{unew:spectrum} and invariance of $\gamma$ under $P_B$, for $\gamma$-almost every $x\in G$ we have
\begin{align*}
 g(e^{-aB}x+\varsigma_{aB}y)
       &=\sum\limits_{m\geq0}g_{x,m}(y),\qquad g_{x,m}\in\mathcal H_m,\\
 \sum\limits_{m\geq0}\|g_{x,m}\|_2^2&=P_B(g^2)(x)<\infty .
\end{align*}
Fix such an $x$. For $0\leq s\leq B$, put $\theta_s\triangleq(e^{2as}-1)/(e^{2aB}-1)$. On $(G^2,\gamma\otimes\gamma)$, with coordinates $(\eta,\xi)$, put
\[
 Y_u\triangleq\eta,\qquad
 Y_v\triangleq\sqrt{\frac{\theta_u}{\theta_v}}\,\eta+
 \sqrt{1-\frac{\theta_u}{\theta_v}}\,\xi,\qquad
 x_s\triangleq e^{-as}x+\varsigma_{as}Y_s\quad(s=u,v).
\]
Then $x_v=e^{-a(v-u)}x_u+\varsigma_{a(v-u)}\xi$. Thus the double integral in \eqref{eq:ou-L4} is the integral of $|P_{B-v}g(x_v)-P_{B-u}g(x_u)|^4$ with respect to $\gamma\otimes\gamma$. This also holds when $u=0$, in which case $x_u=x$.

For $s=u,v$ we have $e^{-a(B-s)}\varsigma_{as}=\varsigma_{aB}\sqrt{\theta_s}$ and $\varsigma_{a(B-s)}=\varsigma_{aB}\sqrt{1-\theta_s}$. Applying \eqref{eq:vit-Q} and \eqref{unew:spectrum} to the preceding Hermite expansion gives
\[
 P_{B-s}g(x_s)=\sum\limits_{m\geq0}M_{m,s}\quad\text{in }L^2(\gamma\otimes\gamma),\qquad
 M_{m,s}\triangleq\theta_s^{\frac{m}{2}}g_{x,m}(Y_s),
\]
where $M_{0,s}=g_{x,0}$ also for $s=0$. Indeed, $Q_{\sqrt{\theta_s}}$ multiplies the Hermite polynomials of degree $m$ by $\theta_s^{m/2}$, and each $Y_s$ maps $\gamma\otimes\gamma$ to $\gamma$.

For $m\geq1$, put $D_m\triangleq M_{m,v}-M_{m,u}$. Both summands belong to the Hermite subspace of degree $m$ on $G^2$, since $Y_v$ is the first coordinate of an orthogonal change of variables in $(\eta,\xi)$. Such a change preserves the Gaussian measure and the spaces of polynomials of degree at most $m$ and at most $m-1$, hence also their orthogonal difference. Moreover,
\[
 \int_G M_{m,v}\,\mathrm d\gamma(\xi)
 =\theta_v^{\frac{m}{2}}Q_{\sqrt{\theta_u/\theta_v}}g_{x,m}(\eta)=M_{m,u}.
\]
Thus $D_m$ is orthogonal to $M_{m,u}$, and
\[
 \|D_m\|_2^2=\|M_{m,v}\|_2^2-\|M_{m,u}\|_2^2
 =(\theta_v^m-\theta_u^m)\|g_{x,m}\|_2^2.
\]
Convexity of $\theta$ and $\theta_B=1$ give
\[
 \theta_v\leq\frac{v}{B}\leq\frac{1}{4},\qquad
 \theta_v-\theta_u\leq\frac{v-u}{B-v},\qquad
 \theta_v^m-\theta_u^m\leq m4^{1-m}\frac{v-u}{B-v}.
\]
By \eqref{eq:ou-fourth} and the Cauchy--Schwarz inequality,
\begin{align*}
 \biggl(\sum\limits_{m\geq1}\|D_m\|_{L^4(\gamma\otimes\gamma)}\biggr)^2
 &\leq\biggl(\sum\limits_{m\geq1}3^{\frac{m}{2}}
 (\theta_v^m-\theta_u^m)^{\frac{1}{2}}\|g_{x,m}\|_2\biggr)^2\\
 &\leq\frac{v-u}{B-v}
 \biggl(\sum\limits_{m\geq1}3^m m4^{1-m}\biggr)
 \sum\limits_{m\geq1}\|g_{x,m}\|_2^2\\
 &\leq C\frac{v-u}{B}P_B(g^2)(x).
\end{align*}
Hence $\sum_{m\geq1}D_m$ converges in $L^4(\gamma\otimes\gamma)$. Its $L^2$ limit is $P_{B-v}g(x_v)-P_{B-u}g(x_u)$, since $M_{0,v}=M_{0,u}$. The triangle inequality now gives \eqref{eq:ou-L4}.
\end{proof}

Let $N\in\mathbb N$ and let $(s_i)_{i\in[N]}$ be pairwise distinct points in $[1,2]$. Use $r_k$ from \eqref{snew:proj}. Take an integer $K\geq1$ such that $r_{K-1}\leq |s_i-s_l|$ for all distinct $i,l\in[N]$. Let $0=\tau_0<\tau_1<\cdots<\tau_K=1$. For $1\leq k\leq K$, write $\delta_k\triangleq\tau_k-\tau_{k-1}$ and suppose that
\begin{equation}\label{eq:lin-times}
 \frac{1}{4}r_{k-1}\leq\delta_k\leq2r_{k-1},\qquad
 1-\tau_k\leq r_{k-1}.
\end{equation}
On $G^{K+1}$ with coordinates $(x,\xi_1,\ldots,\xi_K)$ and measure $\mu=\gamma^{\otimes(K+1)}$, put
\begin{equation}\label{eq:ou-coords}
 Z_0\triangleq x,\qquad Z_k\triangleq e^{-a\delta_k}Z_{k-1}+\varsigma_{a\delta_k}\xi_k,\quad 1\leq k\leq K.
\end{equation}
Write $\mathsf I f\triangleq\int_{G^{K+1}} f\,\mathrm d\mu$, and set $A_k=\mathsf A_{k+1}$ in \eqref{eq:coord-avg}, with $x$ as the first coordinate. Thus $A_k$ integrates in $\xi_{k+1},\ldots,\xi_K$. In particular, $A_K f=f$. By \eqref{sel:OU}, $(Z_k)_\#\mu=\gamma$ for each $k$. For $0\leq k\leq j\leq\ell\leq K$ and a nonnegative Borel function $H$ on $G^2$, successive integration and the semigroup property give
\begin{equation}\label{eq:ou-coord-pair}
 A_k H(Z_j,Z_\ell)=\int_G\int_G H(y,z)\,p_{\tau_\ell-\tau_j}(y,\mathrm dz)\,p_{\tau_j-\tau_k}(Z_k,\mathrm dy).
\end{equation}
Write $J_k f\triangleq f\circ Z_k$. Then $J_k:L^2(\gamma)\to L^2(\mu)$ is an isometry. Its adjoint $J_k^*$ satisfies
\[
 \int_G (J_k^*g)f\,\mathrm d\gamma=\mathsf I\big[g f(Z_k)\big],\qquad f\in L^2(\gamma),\quad g\in L^2(\mu).
\]
By \eqref{eq:ou-coords}, the sum of the squares of the coefficients of $Z_k$ is one. Complete this row of coefficients to an orthogonal matrix $O_k$ acting on the $K+1$ variables in $G$. By invariance of $\mu$ under $O_k$,
\[
 (J_k^*g)(y)=\int_{G^K}g(O_k^{-1}(y,w))\,\mathrm d\gamma^{\otimes K}(w).
\]
Thus $J_k^*$ preserves nonnegativity and integrals, and $J_kJ_k^*$ is the orthogonal projection onto the functions of $Z_k$. Taking $H(y,z)=f(z)$ in \eqref{eq:ou-coord-pair} gives $A_kJ_\ell=J_kP_{\tau_\ell-\tau_k}$ for $k\leq\ell$.

Let $g\in L^2(\mu;\mathbb R^N)$ with $g_i\geq0$ for each $i$. For $0\leq k\leq K$, $r>0$, and $t\in\mathbb R$, put
\begin{equation}\label{unew:lin-data}
 F^k\triangleq A_k g,\qquad u\triangleq J_K^*g,\qquad
 K_r(t)\triangleq\exp\left(-\frac{t^2}{4r^2}\right),
\end{equation}
where $A_k$ and $J_K^*$ act on each component separately. Set
\begin{equation}\label{eq:lin-budget}
 D\triangleq\sum\limits_{i\in[N]}\mathsf I g_i^2+
 \sum\limits_{k=1}^{K-1}\sum\limits_{i,l=1}^{N}
 (K_{r_{k-1}}-K_{r_k})(s_i-s_l)\,\mathsf I(F_i^k F_l^k).
\end{equation}
\begin{proposition}\label{prop:lin-spectral}
With the above notation, there is an absolute constant $C$ such that
\begin{equation}\label{eq:lin-main}
 \sum\limits_{i,l=1}^N\langle u_i,P_{|s_i-s_l|}u_l\rangle_{L^2(\gamma)}
 \leq CD .
\end{equation}
\end{proposition}

The proof also applies on any measure space with $(Z_k)_\#\mu=\gamma$ if the $A_k$ are orthogonal projections preserving nonnegativity, $A_k A_\ell=A_k$ for $k\leq\ell$, $A_Kg=g$, and \eqref{eq:ou-coord-pair} holds for bounded $H$. Indeed, taking $H=1$ gives $A_k1=1$, so $\mathsf I A_k f=\mathsf I f$ by self-adjointness. For $f\geq0$ we set $A_k f=\lim_{b\to\infty}A_k(f\wedge b)$. Both $\mathsf I A_k f=\mathsf I f$ and \eqref{eq:ou-coord-pair} extend to nonnegative functions by monotone convergence.

To prove Proposition~\ref{prop:lin-spectral}, we first smooth the point masses at the $s_i$ on the circle. We then use the Hermite expansion in the Gaussian variable to estimate the contribution of the different frequencies.

Equip the circle $\mathbb T\triangleq\mathbb R\big/(2\pi\mathbb Z)$ with Lebesgue measure $\mathrm dz$. Recall the one-dimensional heat kernel in \eqref{r6:s01:heat-operators}. For $y\in\mathbb R$ and $r>0$, set
\[
 c_r\triangleq(2\sqrt\pi\,r)^{\frac{1}{2}},\quad
 \chi_r(y)\triangleq c_r\sum\limits_{b\in\mathbb Z}h_{r^2}(y+2\pi b).
\]
For $v\in\mathbb R^N$, an even function $R:\mathbb R\to\mathbb R$, $z\in\mathbb T$, and $t\in\mathbb R$, write
\begin{equation}\label{unew:periodic}
 \begin{gathered}
 T_r v(z)\triangleq\sum\limits_{i\in[N]}\chi_r(z-s_i)v_i,\qquad
 [v]_R\triangleq\sum\limits_{i,l\in[N]}R(s_i-s_l)v_iv_l,\\
 R_r(t)\triangleq\sum\limits_{b\in\mathbb Z}K_r(t+2\pi b).
 \end{gathered}
\end{equation}
By the Fourier transform of the Gaussian function and Parseval's identity on $\mathbb T$ \cite[Chapter V, Theorem 1.4; Chapter III, Theorem 1.3(ii)]{SteinShakarchi2003},
\begin{equation}\label{eq:lin-parseval}
 \int_{\mathbb T}|T_r v|^2\,\mathrm dz
 =[v]_{R_r}
 =\frac{r}{\sqrt\pi}\sum\limits_{m\in\mathbb Z}e^{-r^2m^2}
 \biggl|\sum\limits_{i\in[N]} e^{-\mathrm i m s_i}v_i\biggr|^2.
\end{equation}
If $v\in L^2(\mu;\mathbb R^N)$, then
\[
 \|T_r v\|_2^2=\int_{\mathbb T}\mathsf I|T_r v(z)|^2\,\mathrm dz
 =\mathsf I\,[v]_{R_r}.
\]
If $v\in L^2(\gamma;\mathbb R^N)$, the corresponding norm is that of $L^2(\mathrm dz\,\mathrm d\gamma)$.

\begin{lemma}\label{lem:lin-modulus}
Let $d\in L^2(\mu;\mathbb R^N)$ and let $A$ be an orthogonal projection on $L^2(\mu)$ preserving nonnegativity, with $A1=1$. Put $b\triangleq(A|d_i|)_{i\in[N]}$. Then, for $0<r<R$,
\begin{equation}\label{eq:lin-modulus}
 \|A|T_R d|\|_2^2
 \leq\|A|T_r d|\|_2^2+\mathsf I\,[b]_{R_R-R_r}.
\end{equation}
\end{lemma}

\begin{proof}
By truncation it suffices to prove the estimate for bounded $d_i$, since $A$ and $T_t$ are bounded on the respective $L^2$ spaces. For $r\leq t\leq R$ and $i\in[N]$, set $Y\triangleq T_t d$, $Z\triangleq A|Y|$, and $a_i\triangleq A(d_i\operatorname{sgn}Y)$, with $\operatorname{sgn}0\triangleq0$. Primes denote derivatives with respect to $z$. Since $\partial_t(c_th_{t^2})=\frac{1}{2t}c_th_{t^2}+t(c_th_{t^2})''$,
\begin{equation}\label{unew:grad}
\begin{aligned}
 Z&=\sum\limits_{i\in[N]} a_i\chi_t(z-s_i),&
 Z'&=\sum\limits_{i\in[N]} a_i\chi_t'(z-s_i),\\
 \partial_t Z&=\frac{1}{2t}Z+tB,&
 B&\triangleq A\bigl((\operatorname{sgn}Y)Y''\bigr)
   =\sum\limits_{i\in[N]} a_i\chi_t''(z-s_i).
\end{aligned}
\end{equation}
The first derivatives in \eqref{unew:grad} are weak derivatives, and
\begin{equation}\label{eq:lin-parts}
 \mathsf I\int_{\mathbb T}ZB\,\mathrm dz
 \leq-\mathsf I\int_{\mathbb T}|Z'|^2\,\mathrm dz .
\end{equation}
For $\varepsilon>0$, set $f_\varepsilon(y)\triangleq\sqrt{y^2+\varepsilon^2}$, $Z_\varepsilon\triangleq Af_\varepsilon(Y)$, and $B_\varepsilon\triangleq A(f'_\varepsilon(Y)Y'')$.
Convexity of $f_\varepsilon$ and integration by parts on $\mathbb T$ give
\[
 Z_\varepsilon''=A(f_\varepsilon''(Y)|Y'|^2)+B_\varepsilon\geq B_\varepsilon,\qquad
 \int_{\mathbb T}Z_\varepsilon B_\varepsilon\,\mathrm dz
 \leq-\int_{\mathbb T}|Z_\varepsilon'|^2\,\mathrm dz.
\]
Since
\[
 |f_\varepsilon'|\leq1,\qquad
 |Y|+|\partial_tY|+|Y'|+|Y''|\leq C_{r,R}\sum\limits_{i\in[N]} |d_i|\in L^2,
\]
by the dominated convergence theorem, as $\varepsilon\downarrow0$ we have, in $L^2(\mathrm dt\,\mathrm dz\,\mathrm d\mu)$ on $r\leq t\leq R$,
\[
 (Z_\varepsilon,\partial_t Z_\varepsilon,Z_\varepsilon',B_\varepsilon)
 \longrightarrow
 \bigl(Z,A((\operatorname{sgn}Y)\partial_t Y),A((\operatorname{sgn}Y)Y'),B\bigr).
\]
This gives \eqref{unew:grad} and \eqref{eq:lin-parts}. Thus $t\mapsto\|Z\|_2^2$ is absolutely continuous, and almost everywhere,
\begin{align}
 \frac{\mathrm d}{\mathrm dt}\|Z\|_2^2
 &=\frac{1}{t}\mathsf I\int_{\mathbb T}(Z^2+2t^2 ZB)\,\mathrm dz\notag\\
 &\leq\frac{1}{t}\mathsf I\int_{\mathbb T}
 \bigl(Z^2+t^2 ZB-t^2|Z'|^2\bigr)\,\mathrm dz .\label{eq:lin-combine}
\end{align}

For $i\in[N]$ and $h\in\mathbb Z$, set $x_{ih}\triangleq s_i-2\pi h$ and $\Phi_{ih}\triangleq c_th_{t^2}(z-x_{ih})$. Using
\[
 \Phi_{ih}'=-\frac{z-x_{ih}}{t^2}\Phi_{ih},\qquad
 \Phi_{ih}''=\left(\frac{(z-x_{ih})^2}{t^4}-\frac{1}{t^2}\right)\Phi_{ih}
\]
and $|a_i|\leq b_i$, we expand and symmetrize in $(i,h)$ and $(l,k)$ to obtain
\begin{align*}
 &Z^2+t^2 ZB-t^2|Z'|^2\\
 &\quad=\sum\limits_{i,l\in[N]}\sum\limits_{h,k\in\mathbb Z}
 a_i a_l\Phi_{ih}\Phi_{lk}\frac{(x_{ih}-x_{lk})^2}{2t^2}\\
 &\quad\leq\sum\limits_{i,l\in[N]}\sum\limits_{h,k\in\mathbb Z}
 b_i b_l\Phi_{ih}\Phi_{lk}\frac{(x_{ih}-x_{lk})^2}{2t^2}.
\end{align*}
Since
\[
 c_t^2\int_{\mathbb R}h_{t^2}(z)h_{t^2}(z-y)\,\mathrm dz=K_t(y),\qquad
 \partial_t K_t(y)=\frac{y^2}{2t^3}K_t(y),
\]
for $i,l\in[N]$ and $j\in\mathbb Z$ we have
\[
 \sum\limits_{h\in\mathbb Z}\int_{-\pi}^{\pi}
 \Phi_{ih}\Phi_{l,h+j}\,\mathrm dz=K_t(s_i-s_l+2\pi j).
\]
Equation \eqref{eq:lin-combine} gives
\[
 \frac{\mathrm d}{\mathrm dt}\|Z\|_2^2
 \leq \sum\limits_{i,l\in[N]}\mathsf I(b_i b_l)
 \sum\limits_{j\in\mathbb Z}\partial_t K_t(s_i-s_l+2\pi j)
 =\mathsf I\,[b]_{\partial_t R_t}.
\]
Hence
\[
 \|A|T_Rd|\|_2^2-\|A|T_rd|\|_2^2
 \leq\mathsf I\int_r^R[b]_{\partial_t R_t}\,\mathrm dt
 =\mathsf I\,[b]_{R_R-R_r}.\qedhere
\]
\end{proof}

\begin{lemma}\label{lem:lin-budget}
Recall \eqref{unew:lin-data}, \eqref{eq:lin-budget}, and \eqref{unew:periodic}. Set
\[
 d^k\triangleq F^k-F^{k-1},\quad 1\leq k\leq K,\qquad
 B_k\triangleq\mathsf I\,[F^k]_{R_{r_{k-1}}-R_{r_k}},\quad 1\leq k<K.
\]
Then
\begin{equation}\label{eq:lin-summary}
 \|T_1 F^0\|_2^2+\sum\limits_{k=1}^K\|T_{r_{k-1}}d^k\|_2^2+
 \sum\limits_{k=1}^{K-1}B_k\leq CD .
\end{equation}
Moreover, for integers $m\geq1$ and $1\leq k\leq K-m$, set $Y_k\triangleq|T_{r_{k-1}}d^{k+m}|$. Then
\begin{equation}\label{eq:lin-Y}
 \sum\limits_{k=1}^{K-m}\|Y_k\|_2^2\leq C2^mD,\qquad
 \sum\limits_{k=1}^{K-m}\|A_kY_k\|_2^2\leq C(1+m)D.
\end{equation}
\end{lemma}

\begin{proof}
Distinct $s_i,s_l$ are at distance at least $r_{K-1}$. Thus, for $0<r\leq r_{K-1}$,
\begin{equation}\label{unew:rows}
 \sup\limits_{i\in[N]}\sum\limits_{l\in[N]}K_r(s_i-s_l)
 \leq1+2\sum\limits_{b\geq1}e^{-\frac{b^2}{4}}\leq C .
\end{equation}
Hence
\[
 \mathsf I\,[g]_{K_{r_{K-1}}}
 \leq\frac{1}{2}\sum\limits_{i,l\in[N]}K_{r_{K-1}}(s_i-s_l)\mathsf I(g_i^2+g_l^2)
 \leq C\sum\limits_{i\in[N]}\mathsf I g_i^2.
\]
For $v\in\mathbb R^N$ and $r>0$, the Gaussian convolution formula gives
\[
 [v]_{K_r}=\left\|\sum\limits_{i\in[N]}v_i c_rh_{r^2}(\cdot-s_i)\right\|_{L^2(\mathbb R)}^2.
\]
For $1\leq k\leq h<K$, applying the $L^2$ contraction $A_h$ to the sum on the right and integrating in the real variable gives
\begin{align*}
 \mathsf I\,[F^h]_{K_{r_h}}
 &=\mathsf I\,[A_hF^{h+1}]_{K_{r_h}}\leq\mathsf I\,[F^{h+1}]_{K_{r_h}},\\
 \mathsf I\,[F^h]_{K_{r_{h-1}}}-\mathsf I\,[F^{h+1}]_{K_{r_h}}
 &\leq\mathsf I\,[F^h]_{K_{r_{h-1}}-K_{r_h}} .
\end{align*}
Since $F^K=g$, summing over $k\leq h<K$ gives
\[
 \mathsf I\,[F^k]_{K_{r_{k-1}}}
 \leq\mathsf I\,[g]_{K_{r_{K-1}}}+
 \sum\limits_{h=k}^{K-1}\mathsf I\,[F^h]_{K_{r_{h-1}}-K_{r_h}}
 \leq CD.
\]
For $|y|\leq1$ and $0<r\leq1$,
\begin{equation}\label{unew:period-error}
 0\leq R_r(y)-K_r(y)
 \leq K_r(y)\sum\limits_{b\in\mathbb Z\setminus\{0\}}
 \exp\left(-\frac{4\pi^2 b^2-4\pi|b|}{4r^2}\right)
 \leq C e^{-\frac{c}{r^2}}K_r(y).
\end{equation}
Combining this with $F_i^h\geq0$ and $|s_i-s_l|\leq1$ gives
\begin{align*}
 \mathsf I\,[g]_{R_{r_{K-1}}}+\sum\limits_{h=1}^{K-1}B_h
 &\leq CD+C\sum\limits_{h=1}^{K-1}e^{-\frac{c}{r_{h-1}^2}}
                     \mathsf I\,[F^h]_{K_{r_{h-1}}}
 \leq C'D .
\end{align*}
Here $\sum\limits_{h\geq1}e^{-\frac{c}{r_{h-1}^2}}=\sum\limits_{h\geq1}e^{-c4^{h-1}}<\infty$. For $1\leq k\leq K$, since $A_{k-1}d^k=0$, \eqref{eq:lin-parseval} gives
\[
 \|T_{r_{k-1}}d^k\|_2^2
 =\mathsf I\,[F^k]_{R_{r_{k-1}}}-\mathsf I\,[F^{k-1}]_{R_{r_{k-1}}}.
\]
Thus
\[
 \|T_1 F^0\|_2^2+\sum\limits_{k=1}^K\|T_{r_{k-1}}d^k\|_2^2
 =\mathsf I\,[g]_{R_{r_{K-1}}}+\sum\limits_{h=1}^{K-1}B_h .
\]
This proves \eqref{eq:lin-summary}.

For $R\geq r>0$, \eqref{eq:lin-parseval} and \eqref{eq:lin-summary} give
\[
 \|T_R v\|_2^2\leq\frac{R}{r}\|T_r v\|_2^2,\qquad
 \sum\limits_{k=1}^{K-m}\|Y_k\|_2^2
 \leq2^m\sum\limits_{\ell=m+1}^K\|T_{r_{\ell-1}}d^\ell\|_2^2\leq C2^mD.
\]
For $1\leq k\leq K-m$, $k\leq h<k+m$, and $i\in[N]$,
\[
 A_h|d_i^{k+m}|\leq A_h(F_i^{k+m}+F_i^{k+m-1})=2F_i^h .
\]
Since $R_{r_{h-1}}\geq R_{r_h}$ pointwise and $A_h=A_hA_{h+1}$, \eqref{eq:lin-modulus} and the $L^2$ contraction property of $A_h$ give
\begin{align*}
 \|A_h|T_{r_{h-1}}d^{k+m}|\|_2^2
 &\leq\|A_h|T_{r_h}d^{k+m}|\|_2^2+4B_h\\
 &\leq\|A_{h+1}|T_{r_h}d^{k+m}|\|_2^2+4B_h .
\end{align*}
Summing over $k\leq h<k+m$ and using $\|A_{k+m}\|_{2\to2}\leq1$ gives
\[
 \|A_kY_k\|_2^2\leq\|T_{r_{k+m-1}}d^{k+m}\|_2^2
 +4\sum\limits_{h=k}^{k+m-1}B_h .
\]
Thus $\#\{k:1\leq k\leq K-m,\ k\leq h<k+m\}\leq m$ and \eqref{eq:lin-summary} yield
\[
 \sum\limits_{k=1}^{K-m}\|A_kY_k\|_2^2
 \leq\sum\limits_{\ell=m+1}^K\|T_{r_{\ell-1}}d^\ell\|_2^2+
 4m\sum\limits_{h=1}^{K-1}B_h\leq C(1+m)D.
\]
\end{proof}

\begin{lemma}\label{lem:lin-frequency}
Recall $L$ from \eqref{unew:spectrum} and $u$ from \eqref{unew:lin-data}. For $r>0$, set $\Pi(r)\triangleq\mathbf1_{[0,\frac{1}{r}]}(L)$, where $L$ acts only on the Gaussian variable. Then
\begin{equation}\label{eq:lin-frequency}
 \|\Pi(1)T_1u\|_2^2+
 \sum\limits_{k\geq1}r_{k-1}
 \|L^{\frac{1}{2}}\Pi(r_{k-1})T_{r_{k-1}}u\|_2^2\leq CD .
\end{equation}
\end{lemma}

\begin{proof}
For $0\leq k\leq K$, write $n^k\triangleq J_k^*g$. Thus $n^K=u$. Since $A_kJ_k=J_k$ and $A_{k-1}J_k=J_{k-1}P_{\delta_k}$, taking adjoints gives
\[
 J_k^*F^k=n^k,\qquad J_k^*F^{k-1}=P_{\delta_k}n^{k-1}
 =J_k^*J_{k-1}n^{k-1}\qquad(1\leq k\leq K).
\]
For $1\leq k\leq K$ and $z\in\mathbb T$, set
\[
 U\triangleq(T_{r_{k-1}} n^{k-1})(z,Z_{k-1}),\qquad
 V\triangleq(T_{r_{k-1}} n^k)(z,Z_k),\qquad W\triangleq T_{r_{k-1}} d^k(z).
\]
By the preceding identities, $J_k^*(U+W)=T_{r_{k-1}}n^k(z,\cdot)$, so $V=J_kJ_k^*(U+W)$. Moreover, $A_{k-1}U=U$ and $A_{k-1}W=0$. Hence $V$ is orthogonal to $U+W-V$, and $U$ is orthogonal to $W$.
Consequently,
\begin{align*}
 \|V\|_2^2+\frac{1}{2}\|U-V\|_2^2
 &\leq\|V\|_2^2+\|U+W-V\|_2^2+\|W\|_2^2\\
 &=\|U\|_2^2+2\|W\|_2^2 .
\end{align*}
Also, $A_{k-1}V=(P_{\delta_k}T_{r_{k-1}} n^k)(z,Z_{k-1})$. Since $A_{k-1}$ is an orthogonal projection and $A_{k-1}U=U$,
\begin{align*}
 \|U-V\|_2^2
 &\geq\|V-A_{k-1}V\|_2^2\\
 &=\|T_{r_{k-1}} n^k\|_2^2-\|P_{\delta_k}T_{r_{k-1}} n^k\|_2^2\\
 &\geq c\,r_{k-1}\|L^{\frac{1}{2}}\Pi(r_{k-1})T_{r_{k-1}} n^k\|_2^2 .
\end{align*}
Indeed, when $0\leq r_{k-1}\alpha\leq1$, \eqref{eq:lin-times} gives $1-e^{-2\delta_k\alpha}\geq 1-e^{-\frac{r_{k-1}\alpha}{2}}\geq c r_{k-1}\alpha$. Since $n_i^k\geq0$,
\[
 \|T_{r_k}n^k\|_2^2=\int_G [n^k]_{R_{r_k}}\,\mathrm d\gamma
 \leq\int_G [n^k]_{R_{r_{k-1}}}\,\mathrm d\gamma=\|T_{r_{k-1}}n^k\|_2^2.
\]
Also, $n^0=J_0^*F^0$ gives $\|T_1n^0\|_2\leq\|T_1F^0\|_2$. Thus, for $1\leq k\leq K$,
\begin{align*}
 &\|T_{r_{k-1}}n^k\|_2^2+c\,r_{k-1}\|L^{\frac{1}{2}}\Pi(r_{k-1})T_{r_{k-1}}n^k\|_2^2\\
 &\qquad\leq\|T_{r_{k-1}}n^{k-1}\|_2^2+2\|T_{r_{k-1}}d^k\|_2^2.
\end{align*}
Combining this with $\|T_1n^1\|_2^2\leq\|T_1F^0\|_2^2+2\|T_1d^1\|_2^2$, summing over $1\leq k\leq K$, and using \eqref{eq:lin-summary} gives
\begin{equation}\label{eq:lin-n}
 \|T_1 n^1\|_2^2+
 \sum\limits_{k=1}^{K}r_{k-1}
 \|L^{\frac{1}{2}}\Pi(r_{k-1})T_{r_{k-1}}n^k\|_2^2\leq CD .
\end{equation}
For $1\leq k\leq K$, take $f_k\in L^2(\mathrm dz\,\mathrm d\gamma;\mathbb R)$ such that
\begin{equation}\label{unew:tests}
 f_k=\Pi(r_{k-1})f_k,\qquad \sum\limits_{k=1}^K\|f_k\|_2^2\leq1.
\end{equation}
Set
\begin{align*}
 G_{k,\ell}&\triangleq A_\ell(f_k(z,Z_K))
 =(P_{1-\tau_\ell}f_k)(z,Z_\ell),\qquad k\leq\ell\leq K,\\
 D_{k,\ell}&\triangleq G_{k,\ell}-G_{k,\ell-1},\qquad k<\ell\leq K .
\end{align*}
Since $A_\ell D_{k,\ell}=D_{k,\ell}$ and $A_{\ell-1}D_{k,\ell}=0$, we have $\mathsf I(g_iD_{k,\ell})=\mathsf I(d_i^\ell D_{k,\ell})$ for each $i$. By $u=J_K^*g$, $n^k=J_k^*g$ and the self-adjointness of $P_{1-\tau_k}$, we obtain
\begin{align}
 \langle T_{r_{k-1}}(u-P_{1-\tau_k}n^k),f_k\rangle
 &=\mathsf I\int_{\mathbb T}
 T_{r_{k-1}}g\,(G_{k,K}-G_{k,k})\,\mathrm dz\notag\\
 &=\sum\limits_{\ell=k+1}^K\mathsf I\int_{\mathbb T}
 T_{r_{k-1}}d^\ell\,D_{k,\ell}\,\mathrm dz .\label{eq:lin-dual}
\end{align}
Fix an integer $1\leq m<K$. For $1\leq k\leq K-m$, set $h_k\triangleq e^{(4r_{k-1}-1+\tau_k)L}f_k$. By \eqref{eq:lin-times} and \eqref{unew:tests},
\[
 0\leq 4r_{k-1}-1+\tau_k\leq4r_{k-1},\quad
 \sum\limits_{k=1}^{K-m}\|h_k\|_2^2\leq e^8\sum\limits_{k=1}^{K-m}\|f_k\|_2^2\leq e^8,\quad
 P_{4r_{k-1}-1+\tau_k}h_k=f_k.
\]
Hence, for $j\in\{k+m-1,k+m\}$,
\[
 G_{k,j}=(P_{4r_{k-1}-(\tau_j-\tau_k)}h_k)(z,Z_j).
\]
By \eqref{eq:lin-times},
\[
 0\leq\tau_{k+m-1}-\tau_k<\tau_{k+m}-\tau_k\leq1-\tau_k
 \leq r_{k-1},\qquad \frac{\delta_{k+m}}{4r_{k-1}}\leq2^{-m}.
\]
Set $H_k\triangleq(P_{4r_{k-1}} h_k^2)(z,Z_k)$. By \eqref{eq:ou-coord-pair}, $A_k|D_{k,k+m}|^4$ is the double integral in \eqref{eq:ou-L4} with $g=h_k(z,\cdot)$, $x=Z_k$,
\[
 B=4r_{k-1},\qquad u=\tau_{k+m-1}-\tau_k,\qquad v=\tau_{k+m}-\tau_k.
\]
Since $(Z_k)_\#\mu=\gamma$ and $\int_{G} P_Bh_k^2\,\mathrm d\gamma=\int_{G} h_k^2\,\mathrm d\gamma$, \eqref{eq:ou-L4} gives
\begin{equation}\label{eq:lin-D4}
 (A_k|D_{k,k+m}|^4)^{\frac{1}{2}}\leq C2^{-m}H_k,\qquad
 \sum\limits_{k=1}^{K-m}\mathsf I\int_{\mathbb T}H_k\,\mathrm dz\leq e^8 .
\end{equation}
For nonnegative $f,g$ the inequality $(A_k(fg))^2\leq A_k(f^2)A_k(g^2)$ follows by applying $A_k$ to $(f-tg)^2$ for rational $t$ and then using truncation. Applying this inequality twice with $Y_k$ as in \eqref{eq:lin-Y}, we obtain
\[
 A_k(Y_k |D_{k,k+m}|)
 \leq (A_kY_k)^{\frac{1}{2}}(A_kY_k^2)^{\frac{1}{4}}
 (A_k|D_{k,k+m}|^4)^{\frac{1}{4}}
 \leq C2^{-\frac{m}{2}}H_k^{\frac{1}{2}}(A_kY_k)^{\frac{1}{2}}(A_kY_k^2)^{\frac{1}{4}}.
\]
H\"older's inequality, \eqref{eq:lin-D4}, and \eqref{eq:lin-Y} then give
\begin{align*}
 \sum\limits_{k=1}^{K-m}\mathsf I\int_{\mathbb T}Y_k|D_{k,k+m}|\,\mathrm dz
 &\leq C2^{-\frac{m}{2}}
 \biggl(\sum\limits_{k=1}^{K-m}\|A_kY_k\|_2^2\biggr)^{\frac{1}{4}}
 \biggl(\sum\limits_{k=1}^{K-m}\|Y_k\|_2^2\biggr)^{\frac{1}{4}}\\
 &\leq C2^{-\frac{m}{4}}(1+m)^{\frac{1}{4}}\sqrt D .
\end{align*}
By \eqref{eq:lin-dual} and $L^2$ duality, taking the supremum over $(f_k)_{k=1}^K$ satisfying \eqref{unew:tests} gives
\begin{equation}\label{eq:lin-projection}
 \begin{aligned}
 &\sum\limits_{k=1}^K\|\Pi(r_{k-1})T_{r_{k-1}}(u-P_{1-\tau_k}n^k)\|_2^2\\
 &\quad=\left(\sup\limits_{(f_k)_{k=1}^K}\sum\limits_{k=1}^K
 \langle T_{r_{k-1}}(u-P_{1-\tau_k}n^k),f_k\rangle\right)^2\\
 &\quad\leq CD\left(\sum\limits_{m\geq1}2^{-\frac{m}{4}}(1+m)^{\frac{1}{4}}\right)^2\leq C'D .
 \end{aligned}
\end{equation}
For $1\leq k\leq K$, \eqref{unew:spectrum} gives
\begin{align*}
 \|\Pi(1)T_1u\|_2
 &\leq\|\Pi(1)T_1(u-P_{1-\tau_1}n^1)\|_2+\|T_1n^1\|_2,\\
 \|\sqrt{r_{k-1}L}\,\Pi(r_{k-1})T_{r_{k-1}}u\|_2
 &\leq\|\Pi(r_{k-1})T_{r_{k-1}}(u-P_{1-\tau_k}n^k)\|_2+\|\sqrt{r_{k-1}L}\,\Pi(r_{k-1})T_{r_{k-1}} n^k\|_2 .
\end{align*}
By \eqref{eq:lin-n} and \eqref{eq:lin-projection},
\[
 \|\Pi(1)T_1u\|_2^2+
 \sum\limits_{k=1}^{K}r_{k-1}
 \|\sqrt L\,\Pi(r_{k-1})T_{r_{k-1}}u\|_2^2\leq CD .
\]
When $k>K$, \eqref{unew:rows} and \eqref{unew:period-error} give, for $v\in L^2(\gamma;\mathbb R^N)$,
\[
 \sup\limits_{i\in[N]}\sum\limits_{l\in[N]} R_{r_{k-1}}(s_i-s_l)\leq C,\qquad
 \|T_{r_{k-1}} v\|_2^2\leq
 \frac{1}{2}\sum\limits_{i,l\in[N]}R_{r_{k-1}}(s_i-s_l)(\|v_i\|_2^2+\|v_l\|_2^2)
 \leq C\sum\limits_{i\in[N]}\|v_i\|_2^2.
\]
Therefore
\begin{align*}
 &\sum\limits_{k>K}r_{k-1}\|L^{\frac{1}{2}}\Pi(r_{k-1})T_{r_{k-1}}u\|_2^2\\
 &\qquad\leq C\sum\limits_{i\in[N]}\sum\limits_{k>K}
 r_{k-1}\|L^{\frac{1}{2}}\Pi(r_{k-1})u_i\|_2^2
 \leq C'\sum\limits_{i\in[N]}\|u_i\|_2^2\leq C'D .
\end{align*}
Here we used the contraction property of $J_K^*$ and the sum of a geometric series. Indeed, for $\alpha>0$ the series below has first term at most $1$ and common ratio $\frac12$, so
\[
 \sum\limits_{\substack{k\geq1\\r_{k-1}\alpha\leq1}}r_{k-1}\alpha
 \leq2,\qquad
 \sum\limits_{i\in[N]}\|u_i\|_2^2\leq\sum\limits_{i\in[N]}\mathsf I g_i^2\leq D.
\]
When $\alpha=0$, the series on the left-hand side is zero.
\end{proof}

\begin{proof}[Proof of Proposition~\ref{prop:lin-spectral}]
For $\alpha\geq0$, extend $e^{-\alpha|t|}$ from $[-\pi,\pi]$ to a $2\pi$-periodic function. For $m\in\mathbb Z$, write
\[
 b_m(\alpha)\triangleq\frac{1}{\pi}\int_0^\pi e^{-\alpha t}\cos(mt)\,\mathrm dt
 =\begin{cases}
 \frac{\alpha(1-(-1)^m e^{-\pi\alpha})}{\pi(\alpha^2+m^2)}, &\alpha>0,\\
 \mathbf1_{\{m=0\}}, &\alpha=0 .
 \end{cases}
\]
Since $\sum\limits_{m\in\mathbb Z}|b_m(\alpha)|<\infty$ and $|s_i-s_l|\leq1<\pi$, \cite[Chapter II, Corollary 2.3]{SteinShakarchi2003} gives, for every $z\in\mathbb R^N$,
\[
 \sum\limits_{i,l\in[N]}z_i z_l e^{-\alpha|s_i-s_l|}
 =\sum\limits_{m\in\mathbb Z}b_m(\alpha)
 \biggl|\sum\limits_{i\in[N]} z_i e^{-\mathrm i m s_i}\biggr|^2 .
\]
If $m=0$ and $0\leq\alpha\leq1$, then $b_0(\alpha)\leq1$. Otherwise, set $R\triangleq\max\limits\{\alpha,|m|\}\geq1$. Take $k\geq1$ such that $\frac{1}{2R}<r_{k-1}\leq\frac{1}{R}$. Then $r_{k-1}\alpha\leq1$ and $r_{k-1}|m|\leq1$, and hence
\[
 b_m(\alpha)\leq\frac{2\alpha}{\pi R^2}
 \leq C\alpha r_{k-1}^2 e^{-r_{k-1}^2m^2}.
\]
Thus, for $m\in\mathbb Z$ and $\alpha\geq0$,
\[
 b_m(\alpha)\leq\mathbf1_{\{m=0,\,\alpha\leq1\}}
  +C\sum\limits_{\substack{k\geq1\\r_{k-1}\alpha\leq1}}\alpha r_{k-1}^2 e^{-r_{k-1}^2m^2}.
\]
By \eqref{eq:lin-parseval} and $b_m(\alpha)\geq0$,
\begin{align*}
 \sum\limits_{i,l\in[N]}z_i z_l e^{-\alpha|s_i-s_l|}
 &\leq C\mathbf1_{\{\alpha\leq1\}}\|T_1 z\|_{L^2(\mathbb T)}^2\\
 &\quad+C\sum\limits_{\substack{k\geq1\\r_{k-1}\alpha\leq1}}
 r_{k-1}\alpha\|T_{r_{k-1}}z\|_{L^2(\mathbb T)}^2 .
\end{align*}
By \eqref{unew:spectrum}, take an orthonormal Hermite basis $(e_j')_{j\geq1}$ of $L^2(\gamma)$ such that $Le_j'=\alpha_j e_j'$ for every $j\geq1$. For $i\in[N]$ and $j\geq1$, write $z_{ij}\triangleq\langle u_i,e_j'\rangle_{L^2(\gamma)}$. Applying the preceding estimate with $z=(z_{ij})_{i\in[N]}$ and $\alpha=\alpha_j$, and using Parseval's identity for the Hermite expansion \cite[Theorem 1.3.2]{Nualart2019} and \eqref{eq:lin-frequency}, we obtain
\begin{align*}
 \sum\limits_{i,l\in[N]}\langle u_i,P_{|s_i-s_l|}u_l\rangle
 &=\sum\limits_{j\geq1}\sum\limits_{i,l\in[N]}z_{ij}z_{lj}e^{-\alpha_j|s_i-s_l|}\\
 &\leq C\left(\|\Pi(1)T_1u\|_2^2+
 \sum\limits_{k\geq1} r_{k-1}
 \|\sqrt L\,\Pi(r_{k-1})T_{r_{k-1}}u\|_2^2\right)\leq C'D .
\end{align*}
\end{proof}

\needspace{14\baselineskip}
\subsection{Proof of Theorem \texorpdfstring{\ref*{thm:ou-hit}}{\getrefnumber{thm:ou-hit}}}\label{sub:proof-hit}

\begin{proof}
Set $d=m$, $s_i=t_i/a$ and $P_s=U_{as}$ as in \eqref{sel:OU}. Take $h_0$ from Corollary~\ref{cor:assign} and put $F=F_{h_0}$. We first derive a lower bound for $\sum_i\int_{\mathbb R^m} w_i\,\mathrm d\gamma_m$ from the quadratic form in \eqref{eq:lin-main}.

For $u,v\in L^2(\gamma_m;\mathbb R^N)$, write
\[
 \mathcal B(u,v)\triangleq
 \sum\limits_{i,l=1}^N\langle u_i,P_{|s_i-s_l|}v_l\rangle_{L^2(\gamma_m)},\qquad
 T_i\triangleq\sum\limits_{l=i}^N P_{s_l-s_i}v_l .
\]
By the semigroup property, $T_N=v_N$ and $T_i-v_i=P_{s_{i+1}-s_i}T_{i+1}$ for $i<N$. In particular, $\|T_i-v_i\|_2\leq\|T_{i+1}\|_2$ by \eqref{unew:spectrum}. Using the symmetry of $P_s$, we obtain
\begin{align*}
 \mathcal B(v,v)&=\sum\limits_{i=1}^N\big(2\langle v_i,T_i\rangle-\|v_i\|_2^2\big)
 =\sum\limits_{i=1}^N\big(\|T_i\|_2^2-\|T_i-v_i\|_2^2\big)
 \geq\|T_1\|_2^2 .
\end{align*}
Thus $\mathcal B$ is symmetric and positive semidefinite. For $v=w$, \eqref{eq:ou-weights} gives $T_i=S_i$. Since $S_i=1$ on $E_i$ and $w_i=0$ on $E_i^c$, we have $\mathcal B(w,w)\leq2\sum_i\int_{\mathbb R^m} w_i\,\mathrm d\gamma_m$. If $u_i\geq0$ and $u_i=0$ on $E_i^c$, then
\[
 \sum\limits_i\int_{\mathbb R^m} u_i\,\mathrm d\gamma_m=\sum\limits_i\langle u_i,S_i\rangle
 \leq\mathcal B(u,w),
\]
since all the terms with $l<i$ in $\mathcal B(u,w)$ are nonnegative. Applying the Cauchy--Schwarz inequality to $\mathcal B$ gives
\begin{equation}\label{eq:ou-sum}
 \left(\sum\limits_i\int_{\mathbb R^m} u_i\,\mathrm d\gamma_m\right)^2
 \leq 2\mathcal B(u,u)\sum\limits_i\int_{\mathbb R^m} w_i\,\mathrm d\gamma_m .
\end{equation}
It remains to choose such $u_i$ with $\sum_i\int_{\mathbb R^m} u_i\,\mathrm d\gamma_m\geq c'\gamma_m(F)$ and $\mathcal B(u,u)\leq C\gamma_m(F)$.
\proofstep
We choose the parameters in Proposition~\ref{prop:lin-spectral} so as to apply Corollary~\ref{cor:assign}. Recall $r_k$ from \eqref{snew:proj}. Take $K\geq1$ such that $16r_K<|s_i-s_l|$ whenever $i\ne l$. Put $\beta_k\triangleq1-r_k$ for $0\leq k<K$ and $\beta_K\triangleq1$, as in \eqref{snew:sum}. For $0\leq b\leq1$ and $0\leq k\leq K$, set
\[
 f(b)\triangleq\frac{\log(1+(e^{2a}-1)b)}{2a},\qquad
 \tau_k\triangleq f(\beta_k).
\]
Concavity of $f$ and $f(0)=0,\ f(1)=1$ give
\[
 f(b)\geq b,\qquad
 \frac{1}{2}\leq e^{-2a}\leq f'(b)
 =\frac{e^{2a}-1}{2a(1+(e^{2a}-1)b)}
 \leq e^{2a}\leq2.
\]
Hence, for $1\leq k\leq K$,
\[
 \frac{r_{k-1}}{4}\leq\frac{\beta_k-\beta_{k-1}}{2}
 \leq\tau_k-\tau_{k-1}\leq2(\beta_k-\beta_{k-1})\leq2r_{k-1},\quad
 1-\tau_k\leq1-\beta_k\leq r_{k-1}.
\]

\proofstep
We compare $D$ in \eqref{eq:lin-budget} with $\mathcal D_0$ in \eqref{eq:dc-D}. Use the coordinates $(x,\xi_1,\ldots,\xi_K)$ in \eqref{eq:ou-coords} and take $g\in L^2(\mu;\mathbb R^N)$ with nonnegative components. Recall \eqref{unew:lin-data} and \eqref{unew:periodic}. Since $K_{r_{K-1}}(0)=1$ and $A_{k-1}(F^k-F^{k-1})=0$, we have
\begin{align*}
 D&\leq\mathsf I\,[g]_{K_{r_{K-1}}}
   +\sum\limits_{k=1}^{K-1}\mathsf I\,[F^k]_{K_{r_{k-1}}-K_{r_k}}\\
  &=\mathsf I\,[F^0]_{K_1}+
   \sum\limits_{k=1}^K\mathsf I\,[F^k-F^{k-1}]_{K_{r_{k-1}}}.
\end{align*}
For $r>0$, $t,\xi\in\mathbb R$, and $f\in L^1(\mathbb R)$, write $\kappa_r(t)\triangleq e^{-\frac{|t|}{r}}$ and $\widehat f(\xi)\triangleq\int_{\mathbb R}e^{-\mathrm i t\xi}f(t)\,\mathrm dt$. Then
\[
 \widehat K_r(\xi)=2\sqrt{\pi}\,r e^{-r^2\xi^2}
 \leq C\,\frac{2r}{1+r^2\xi^2}=C\widehat\kappa_r(\xi).
\]
Recall $|\cdot|_r$ from \eqref{snew:kernel}. By the Fourier inversion formula \cite[Chapter V, Theorem 1.9 and Section 1.7]{SteinShakarchi2003}, for every $v\in\mathbb R^N$ we have
\[
 [v]_{K_r}=\frac{1}{2\pi}\int_{\mathbb R}\widehat K_r(\xi)
 \left|\sum\limits_{i\in[N]} v_i e^{-\mathrm i s_i\xi}\right|^2\,\mathrm d\xi
 \leq C[v]_{\kappa_r}=C|v|_r^2.
\]
Put $\rho\triangleq\gamma_m^{\otimes K}$, so that $\mathrm d\mu=\mathrm d\gamma_m(x)\,\mathrm d\rho(\xi)$. For fixed $x$, $F^k(x,\cdot)$ is obtained by integrating $g(x,\cdot)$ in $\xi_{k+1},\ldots,\xi_K$. Thus, for $\gamma_m$-almost every $x$, \eqref{eq:dc-D} gives
\[
 \mathcal D_0(g(x,\cdot))=2|F^0(x)|_1^2+
 \sum\limits_{k=1}^K(1+r_{k-1})\int_{(\mathbb R^m)^K} |F^k(x,\xi)-F^{k-1}(x,\xi)|_{r_{k-1}}^2\,\mathrm d\rho(\xi).
\]
Consequently,
\begin{equation}\label{eq:lin-bridge}
 D\leq C\int_{\mathbb R^m}\mathcal D_0(g(x,\cdot))\,\mathrm d\gamma_m(x).
\end{equation}

\proofstep
Fix $x\in G$. For $0\leq k\leq K$, set
\[
 B_k\triangleq\frac{e^{a\tau_k}Z_k-x}{\sqrt{e^{2a}-1}}.
\]
Then $B_0=0$ and, for $1\leq k\leq K$,
\[
 B_k-B_{k-1}
 =\frac{e^{a\tau_k}\varsigma_{a\delta_k}}{\sqrt{e^{2a}-1}}\xi_k
 =\sqrt{\frac{e^{2a\tau_k}-e^{2a\tau_{k-1}}}{e^{2a}-1}}\,\xi_k
 =\sqrt{\beta_k-\beta_{k-1}}\,\xi_k .
\]
In particular, $Z_K=e^{-a}x+\varsigma_a B_K$. For $i\in[N]$ and $y\in\mathbb R^m$, set
\[
 W_{i,x}(y)\triangleq V_i(e^{-a}x+\varsigma_a y),\qquad
 p(x)\triangleq\rho\{\xi:\max\limits_{i\in[N]} W_{i,x}(B_K)>h_0\}.
\]
By \eqref{eq:ou-semiconvex}, $W_{i,x}(y)+|y|^2/2$ is convex in $y$, since
\[
 W_{i,x}(y)+\frac{|y|^2}{2}
 =\left(V_i+\frac{|\cdot|^2}{2\varsigma_a^2}\right)(e^{-a}x+\varsigma_a y)
 -\frac{e^{-a}}{\varsigma_a}\langle x,y\rangle-\frac{e^{-2a}|x|^2}{2\varsigma_a^2}.
\]
By the formula for $B_k-B_{k-1}$, the sums $B_k$ are precisely those in \eqref{snew:sum} with initial point zero and coordinates $\xi_1,\ldots,\xi_K$. Applying Corollary~\ref{cor:assign} to $(W_{i,x})_{i\in[N]}$ and using \eqref{eq:assigned} and \eqref{eq:dc-positive}, we obtain nonnegative functions $g_i$ jointly measurable in $(x,\xi)$ such that $g_i\ind_{\{Z_K\notin E_i\}}=0$ and
\[
 \sum\limits_{i\in[N]}\int_{(\mathbb R^m)^K} g_i(x,\xi)^2\,\mathrm d\rho(\xi)\leq\mathcal D_0(g(x,\cdot))\leq p(x),\qquad
 \sum\limits_{i\in[N]}\int_{(\mathbb R^m)^K} g_i(x,\xi)\,\mathrm d\rho(\xi)\geq c'p(x).
\]
Since $(Z_K)_\#\mu=\gamma_m$, we have $\int_{\mathbb R^m} p(x)\,\mathrm d\gamma_m(x)=\mu\{Z_K\in F\}=\gamma_m(F)$. In particular, $g\in L^2(\mu;\mathbb R^N)$ and $D\leq C\gamma_m(F)$ by \eqref{eq:lin-bridge}.

Take $u=J_K^*g$ as in \eqref{unew:lin-data}. Each $u_i$ is nonnegative and
\[
 \int_{E_i^c}u_i\,\mathrm d\gamma_m=\mathsf I(g_i\ind_{\{Z_K\notin E_i\}})=0 .
\]
Thus $u_i$ vanishes almost everywhere on $E_i^c$. By the definition of $J_K^*$ and Proposition~\ref{prop:lin-spectral},
\[
 \sum\limits_{i=1}^N\int_{\mathbb R^m} u_i\,\mathrm d\gamma_m=\mathsf I\sum\limits_{i=1}^N g_i\geq c'\gamma_m(F),
 \qquad \mathcal B(u,u)\leq CD\leq C'\gamma_m(F).
\]
Substituting in \eqref{eq:ou-sum}, we obtain
\begin{equation}\label{unew:finite-hit}
 (c'\gamma_m(F))^2\leq 2C'\gamma_m(F)\sum\limits_{i=1}^N\int_{\mathbb R^m} w_i\,\mathrm d\gamma_m .
\end{equation}
If $\gamma_m(F)>0$, division by $(c')^2\gamma_m(F)$ proves \eqref{eq:ou-hit}. If $\gamma_m(F)=0$, the assertion is immediate.
\end{proof}

\subsection{The uniform bound for \texorpdfstring{$\mathsf K_d$}{Kd}}\label{sub:boundK}

\begin{proposition}\label{prop:uniformK}
Let $C$ and $h_0$ be as in Theorem~\ref{thm:ou-hit}. Then
\begin{equation}\label{eq:uniformK}
 \mathsf K_*\triangleq\sup\limits_{d\in\mathbb N}\mathsf K_d\leq Ce^{h_0}.
\end{equation}
\end{proposition}

\begin{proof}
Fix $d\in\mathbb N$ and take $m=d$ in \eqref{eq:finite-mehler}. By Lemma~\ref{lem:mehler-heat} with $I=[1,2]$, it suffices to prove \eqref{eq:mehler-test} with $L=Ce^{h_0}$. Write $S=\{s_1,\ldots,s_N\}$, where $1\leq s_1<\cdots<s_N\leq2$. Take $0<a\leq\frac{1}{4}$ and put $t_i=as_i$. Let $\lambda>0$ and $0\leq g\in L^1(\mathbb R^d,\mathrm dx)$. We may suppose $\int_{\mathbb R^d} g\,\mathrm dx>0$, since otherwise all the averages vanish. Put
\[
 b=\lambda e^{-h_0},\qquad V_i(x)=\log\frac{U_{t_i}g(x)}{b},\qquad i\in[N].
\]
The Gaussian density is positive and bounded, so
$0<U_{t_i}g(x)\leq(2\pi\varsigma_{t_i}^2)^{-d/2}\int_{\mathbb R^d} g\,\mathrm dx$.
By dominated convergence $V_i$ is continuous.

We first verify \eqref{eq:ou-semiconvex}. By \eqref{eq:finite-mehler},
\begin{align*}
 \Psi_i(x)&\triangleq V_i(x)+\frac{|x|^2}{2(e^{2t_i}-1)}\\
 &=\log\int_{\mathbb R^d}
 \exp\left(\frac{e^{-t_i}\langle x,y\rangle}{\varsigma_{t_i}^2}
             -\frac{|y|^2}{2\varsigma_{t_i}^2}\right)
 \frac{g(y)}{b(2\pi\varsigma_{t_i}^2)^{\frac{d}{2}}}\,\mathrm dy .
\end{align*}
For $x,z\in\mathbb R^d$ and $0<\theta<1$, applying H\"older's inequality with exponents $\frac{1}{\theta}$ and $\frac{1}{1-\theta}$ gives
\[
 \Psi_i(\theta x+(1-\theta)z)\leq\theta\Psi_i(x)+(1-\theta)\Psi_i(z).
\]
Since $t_i\geq a$, we have
\begin{equation}\label{eq:witness-positive}
 \frac{1}{\varsigma_a^2}-\frac{1}{e^{2t_i}-1}
 \geq\frac{1}{1-e^{-2a}}-\frac{1}{e^{2a}-1}=1 .
\end{equation}
Adding the convex function $\frac{|x|^2}{2}(\varsigma_a^{-2}-(e^{2t_i}-1)^{-1})$ to $\Psi_i$ proves \eqref{eq:ou-semiconvex}.

Here $E_i=\{U_{t_i}g>b\}$ and $F_{h_0}=\{\max_{i\in[N]}U_{t_i}g>\lambda\}$. Since $w_i$ vanishes outside $E_i$, we have $bw_i\leq w_iU_{t_i}g$. By \eqref{eq:ou-hit}, the symmetry in \eqref{r7:h-kernel}, Tonelli's theorem, and \eqref{eq:ou-weights},
\begin{align*}
 b\gamma_d(F_{h_0})
 &\leq Cb\sum\limits_{i=1}^N\int_{\mathbb R^d} w_i\,\mathrm d\gamma_d
 \leq C\sum\limits_{i=1}^N\int_{\mathbb R^d} w_iU_{t_i}g\,\mathrm d\gamma_d\\
 &=C\int_{\mathbb R^d} g\sum\limits_{i=1}^N U_{t_i}w_i\,\mathrm d\gamma_d
 \leq C\int_{\mathbb R^d} g\,\mathrm d\gamma_d .
\end{align*}
Multiplication by $e^{h_0}$ gives \eqref{eq:mehler-test}, as desired.
\end{proof}

\addtocontents{toc}{\protect\newpage}

\section{A dimension-free estimate for ball averages}\label{sec:finite}\markboth{\thesection\quad Ball averages}{}

To finish the proof of Theorem~\ref{intro:maximal-estimates} we compare ball averages with heat averages. We prove the comparison for the product of Lebesgue measure and a Gaussian measure. The case without a Gaussian factor gives the remaining inequality in Theorem~\ref{intro:maximal-estimates}. We shall need the Gaussian factor in Section~\ref{sec:balls}.

\subsection{The estimate for product measures}\label{sub:pressure}

Recall $M(A)$ from \eqref{eq:finite-spectrum}. In the estimates for product measures we shall need a bound for the following product in terms of $M(A)$. For $q\in\mathbb N_0$, $A=\operatorname{diag}(A_i)_{i=1}^q$ with $A_i>0$, and $s>0$, set
\begin{equation}\label{eq:pressure}
 P_s(A)\triangleq \prod\limits_{i=1}^q\left(1-\frac{s A_i}{(A_i+s)^2}\right)^{-\frac{1}{2}},\quad
 P(A)\triangleq \sup\limits_{s>0}P_s(A),\quad
 \widetilde P(A)\triangleq (1+M(A))^4 P(A).
\end{equation}
When $q=0$, set $M(0)=0$ and $P(0)=1$. For a submatrix $A_I=\operatorname{diag}(A_i)_{i\in I}$, $I\subseteq[q]$, we use the same notation with the product taken over $i\in I$.

\begin{lemma}\label{lem:spectral-sum}
Let $A=\operatorname{diag}(A_i)_{i=1}^d$ with $d\in\mathbb N_0$ and $A_i>0$. Suppose that $M\geq1$ and
\begin{equation}\label{eq:finiteM}
 \sup\limits_{v>0}\#\{1\le i\le d:v<A_i\le2v\}\le M .
\end{equation}
If $u,\delta>0$, then
\begin{equation}\label{eq:sumAM}
 \sum\limits_{i\in[d],\,A_i\ge u}(\frac{u}{A_i})^\delta+
 \sum\limits_{i\in[d],\,A_i<u}(\frac{A_i}{u})^\delta\le \frac{2M}{1-2^{-\delta}}.
\end{equation}
Moreover, $P(A_I)\leq e^{\frac{8M}{3}}$ for every $I\subseteq[d]$.
\end{lemma}
\begin{proof}
By \eqref{eq:finiteM}, for $v>0$ we have
\[
 \#\{1\le i\le d:v\le A_i<2v\}=\lim\limits_{t\uparrow v}\#\{1\le i\le d:t<A_i\le2t\}\le M.
\]
Thus, for each $k\in\mathbb N_0$, each of the intervals $[2^ku,2^{k+1}u)$ and $[2^{-k-1}u,2^{-k}u)$ contains at most $M$ of the $A_i$. Grouping the terms according to these intervals and summing gives
\begin{align*}
 \sum\limits_{i\in[d],\,A_i\ge u}(\frac{u}{A_i})^\delta+\sum\limits_{i\in[d],\,A_i<u}(\frac{A_i}{u})^\delta
 &\le 2M\sum\limits_{k=0}^\infty 2^{-k\delta},\\
 \log P_s(A_I)&\le\frac{2}{3}\sum\limits_{i\in I}\min\limits\{\frac{s}{A_i},\frac{A_i}{s}\}\le \frac{8}{3} M ,
\end{align*}
where the last inequality follows from the first line with $u=s$ and $\delta=1$, and for the first inequality in the second line, we used
\[
 0\leq\frac{sA_i}{(A_i+s)^2}\leq\min\limits\left\{\frac14,\frac{s}{A_i},\frac{A_i}{s}\right\},
 \qquad -\log(1-v)\leq\frac{4v}{3},\quad 0\leq v\leq\frac14 .
\]
Taking the supremum over $s>0$ proves the last assertion.
\end{proof}

Let $n,q\in\mathbb N_0$ with $n+q>0$, let $A=\operatorname{diag}(A_i)_{i=1}^q$, where $A_i>0$, and put $\gamma_A=N(0,A)$. For $x,y\in\mathbb R^n$ and $t,z\in\mathbb R^q$, write
\begin{equation}\label{eq:mx-base}
 X=(x,t),\qquad Y=(y,z),\qquad
 \mathrm d\nu(Y)=\mathrm dy\,\mathrm d\gamma_A(z).
\end{equation}
We equip $\mathbb R^0$ with unit point mass. In particular, when $q=0$, $\nu$ is Lebesgue measure on $\mathbb R^n$. Recall $\widetilde P(A)$ from \eqref{eq:pressure}. Fix $B\geq1$ and suppose that
\begin{equation}\label{eq:mx-spectral}
 n\ge 1,\qquad 1\le M\le n^{\frac{1}{10}},\qquad M(A)\le M,\qquad \Xi\triangleq M\log n,\qquad
 q\le B\Xi.
\end{equation}
\begin{theorem}\label{thm:mixed}
Let $\nu$ be the product measure in \eqref{eq:mx-base}, and suppose that \eqref{eq:mx-spectral} holds. There is a constant $C_B$, depending only on $B$, such that, for every $0\le f\in L^1(\nu)$ and $\lambda>0$,
\[
 \lambda\,\nu\left\{X:
     \sup\limits_{r>0}D_r^\nu f(X)>\lambda\right\}
 \le C_B \widetilde P(A)\mathsf K_{n+q}\|f\|_{L^1(\nu)} .
\]
\end{theorem}

We first prove a maximal inequality for the heat averages of a product measure. We then pass to balls in Sections~\ref{sub:compare-balls}--\ref{sub:proof-mixed}.

\subsection{The Gaussian factor}\label{sub:gaussian-factor}

Fix an integer $m\ge1$. Let $n,d\in\mathbb N_0$, $1\le n+d\le m$, and $(A_i)_{i=1}^d\in(0,\infty)^d$, and set $A\triangleq\operatorname{diag}(A_i)_{i=1}^d$. For $I\subseteq[d]$ and $z\in\mathbb R^d$, use the notation
\[
 A_I\triangleq \operatorname{diag}(A_i)_{i\in I},\qquad
 \gamma_{A,I}\triangleq N(0,A_I),\qquad z_I\triangleq (z_i)_{i\in I},\qquad I^c\triangleq [d]\setminus I.
\]
For $a\ge0$ and $s>0$, set, on $\mathbb R^n\times\mathbb R^d$,
\begin{equation}\label{eq:heat-prod}
 \gamma_A\triangleq N(0,A),\quad \nu\triangleq \mathrm dx\otimes\gamma_A,\quad
 \mu^{(a)}\triangleq \nu*h_a,\quad p_a\triangleq \frac{\mathrm d\mu^{(a)}}{\mathrm d(x,z)},\quad
 \mathcal T_s f\triangleq \frac{H_s(f\nu)}{H_s\nu}.
\end{equation}
Here points of $\mathbb R^n\times\mathbb R^d$ are written as $X=(x,z)$ and $Y=(y,w)$, and $f\in L^1(\nu)$. Superscripts on $h_s$ and $H_s$ indicate the dimension. We use the conventions $h_0\triangleq \delta_0$, $H_s\mu\triangleq \frac{\mathrm d(\mu*h_s)}{\mathrm d(x,z)}$, $H_s^0\triangleq I$, $h_s^0\triangleq 1$, and $\mathsf K_0\triangleq 1$, and equip $\mathbb R^0$ with unit point mass. Recall \eqref{eq:pressure} and suppose that $M\ge1$ satisfies \eqref{eq:finiteM}.

For $I\subseteq[d]$, $s>0$ and $i\in I$, write
\[
 d_i(s)\triangleq A_i^2+A_i s+s^2,\qquad
 c_{s,i}\triangleq\frac{A_i(A_i+s)}{d_i(s)},\qquad
 c_s\triangleq\operatorname{diag}(c_{s,i})_{i\in I}.
\]
For $x,y\in\mathbb R^I$, set
\[
 J_s(x)\triangleq\int_{\mathbb R^I} e^{-\frac{|x-y|^2}{2s}}\,\mathrm d\gamma_{A,I}(y),\qquad
 K_s(x,y)\triangleq\frac{e^{-\frac{|x-y|^2}{2s}}}{J_s(x)}.
\]
Recall that $P(A_I)\le e^{\frac{8M}{3}}$ by Lemma~\ref{lem:spectral-sum}. We put $\gamma_0\triangleq\delta_0$.

\begin{lemma}\label{lem:heat-product}
For every nonnegative Borel function $\phi$ on $\mathbb R^I$ and every $y\in\mathbb R^I$, we have
\begin{equation}\label{eq:ob-adj}
 \begin{aligned}
 &\int_{\mathbb R^I} \phi(x)K_s(x,y)\,\mathrm d\gamma_{A,I}(x)\\
 &\quad=P_s(A_I)\exp\left(-\frac{1}{2}\sum\limits_{i\in I}\frac{s y_i^2}{d_i(s)}\right)
 \int_{\mathbb R^{\# I}} \phi(c_s y+\sqrt{s c_s}\,\xi)\,\mathrm d\gamma_{\# I}(\xi).
 \end{aligned}
\end{equation}
\end{lemma}
\begin{proof}
Gaussian integration and completing the square give, for $i\in I$,
\begin{align*}
 J_s(x)&=\prod\limits_{i\in I}\sqrt{\frac{s}{A_i+s}}e^{-\frac{x_i^2}{2(A_i+s)}},\\
 \frac{(x_i-y_i)^2}{s}+\frac{x_i^2}{A_i}-\frac{x_i^2}{A_i+s}
 &=\frac{(x_i-c_{s,i}y_i)^2}{s c_{s,i}}+\frac{s y_i^2}{d_i(s)}.
\end{align*}
Hence
\[
 \prod\limits_{i\in I}\sqrt{\frac{(A_i+s)c_{s,i}}{A_i}}
 =\prod\limits_{i\in I}\frac{A_i+s}{\sqrt{d_i(s)}}=P_s(A_I).
\]
The change of variables $x=c_s y+\sqrt{s c_s}\,\xi$ now gives \eqref{eq:ob-adj}.
\end{proof}

For $I\subseteq[d]$, let $X_I\triangleq\mathbb R^n\times\mathbb R^I$ and $\nu_I\triangleq\mathrm dx\otimes\gamma_{A,I}$. On $X_I$, let $\mathcal T_s^I$ denote the operator obtained by replacing $\nu$ with $\nu_I$ in \eqref{eq:heat-prod}. Let $K_s^I$ denote the kernel in \eqref{eq:ob-adj} corresponding to $A_I$. For $x=(x_0,x_1,\ldots,x_d)\in\mathbb R^n\times\mathbb R^d$, write $x^I$ for $(x_0,x_I)$.

\subsection{The estimate for \texorpdfstring{$u\leq s\leq2u$}{u to 2u}}\label{sub:dyadic}

Fix $u>0$. We first consider the case where all the diagonal entries $A_i$ are large compared with $u$. In Lemma~\ref{lem:heat-dyadic} we separate the remaining coordinates into two groups according to the size of $A_i/u$.

Set
\begin{equation}\label{eq:jc-h}
 h\triangleq \lceil8\log_2(2+M)\rceil,\qquad U\triangleq 2^h.
\end{equation}
\begin{lemma}\label{lem:jlocal}
If $u>0$ and $A_i\ge Uu$ for all $i\in[d]$, then, for $g\in L^1(\nu)$ and $\lambda>0$,
\[
 \lambda\nu\{\sup\limits_{u\le s\le2u}\mathcal T_s |g|>\lambda\}
 \le C\mathsf K_m \|g\|_{L^1(\nu)} .
\]
\end{lemma}
\begin{proof}
Recall \eqref{eq:heat-prod}. Let $u\le s\le2u$, and write $G\triangleq |g|p_0$. In \eqref{eq:sumAM}, group the terms with $A_i\ge Uu$ according to the intervals $[2^kUu,2^{k+1}Uu)$ and sum over $k\in\mathbb N_0$ to obtain
\begin{equation}\label{eq:j-head}
 \sum\limits_{i\in[d],\,A_i\ge Uu}(\frac{u}{A_i})^{\frac{1}{8}}
 \le\frac{M U^{-\frac{1}{8}}}{1-2^{-\frac{1}{8}}}\le C .
\end{equation}
\[
 \frac{p_s(z)}{p_0(z)}
 =\prod\limits_{i=1}^d(1+\frac{s}{A_i})^{-\frac{1}{2}}
 \exp\left(\frac{1}{2}\sum\limits_{i=1}^d\frac{s z_i^2}{A_i(A_i+s)}\right)
 \ge e^{-C}.
\]
Thus $\mathcal T_s |g|\le C \frac{H_sG}{p_0}$. For $1\le i\le d$, set
$r_i\triangleq \sqrt u(\frac{A_i}{u})^{\frac{1}{8}}$, $L_i\triangleq 8\sqrt u(\frac{A_i}{u})^{\frac{1}{4}}$, and
\[
 S_sG(X)\triangleq \int_{\{|w_i-z_i|\le r_i,\ 1\le i\le d\}}h_s(X-Y)G(Y)\,\mathrm dY .
\]
Let $\sigma$ be normalized Lebesgue measure on $\Theta\triangleq\prod\limits_{i=1}^d[0,L_i)$. For $\vartheta\in\Theta$ and $z\in\mathbb R^d$, set
\begin{gather*}
 \mathcal P_\vartheta\triangleq \left\{\prod\limits_{i=1}^d[\vartheta_i+k_iL_i,\vartheta_i+(k_i+1)L_i): k\in\mathbb Z^d\right\},\\
 E_z\triangleq \{\vartheta\in\Theta:\operatorname{dist}(z_i,\vartheta_i+L_i\mathbb Z)>r_i,\ 1\le i\le d\}.
\end{gather*}
In the $i$-th interval the excluded set has length $2r_i$. Thus, by \eqref{eq:j-head},
\[
 \sigma(E_z)=\prod\limits_{i=1}^d(1-\frac{2r_i}{L_i})\ge \exp\left(-\frac{1}{2}\sum\limits_{i=1}^d(\frac{u}{A_i})^{\frac{1}{8}}\right)\ge e^{-C}.
\]
Let $z_0$ be the center of $P\in\mathcal P_\vartheta$, and set $G_P\triangleq G\mathbf1_{\mathbb R^n\times P}$. If $z\in P$ and $\vartheta\in E_z$, then $|w_i-z_i|\le r_i$ for every $1\le i\le d$ implies $w\in P$. Hence $S_sG(X)\le H_s G_P(X)$. Moreover, \eqref{eq:j-head} gives
\[
 \sum\limits_{i=1}^d\frac{L_i^2}{A_i}=64\sum\limits_{i=1}^d\Big(\frac{u}{A_i}\Big)^{\frac{1}{2}}\le C.
\]
Hence
\[
 e^{-C}\le\frac{p_0(z)}{p_0(z_0)\exp(-\langle A^{-1}z_0,z-z_0\rangle)}
 =\exp\left(-\frac{1}{2}\sum\limits_{i=1}^d\frac{|z_i-z_{0,i}|^2}{A_i}\right)\le 1,\quad z\in P.
\]
Choose a unit vector $\theta\in\mathbb R^{n+d}$ such that $(0,A^{-1}z_0)=|A^{-1}z_0|\theta$. Set
\[
 \xi\triangleq \langle X,\theta\rangle,\qquad \eta\triangleq X-\xi\theta,\qquad
 v(\xi)\triangleq p_0(z_0)\exp\!\left(\langle A^{-1}z_0,z_0\rangle-|A^{-1}z_0|\xi\right).
\]
Identify $\theta^\perp$ isometrically with $\mathbb R^{n+d-1}$. When $z\in P$, we have $e^{-C}v(\xi)\le p_0(z)\le v(\xi)$. Since $h_s^1\le\sqrt2 h_{2u}^1$,
\[
 H_sG_P(\xi,\eta)\le H_s^{n+d-1}G_\xi(\eta),\qquad
 G_\xi(\eta)\triangleq \sqrt2\int_{\mathbb R} h_{2u}^1(\xi-\xi')G_P(\xi',\eta)\,\mathrm d\xi'.
\]
Recall \eqref{r6:s01:heat-operators}. For $0\le k\le m$, $\phi\in L^1(\mathbb R^k)$, and $\zeta\in\mathbb R^k$, set $\phi_u(\zeta)\triangleq\phi(\sqrt u\,\zeta)$. The identity, valid for $1\le t\le2$,
\[
 (H_{ut}^k \phi)(\sqrt u\,\zeta)=H_t^k \phi_u(\zeta),\qquad
 \|\phi_u\|_1=u^{-\frac{k}{2}}\|\phi\|_1
\]
and Lemma~\ref{lem:monK} give
\begin{equation}\label{eq:vit-K}
 \left\|\sup\limits_{u\le s\le 2u} H_s^k|\cdot|\right\|_{1\to1,\infty;\mathrm dx}
 =\mathsf K_k\le\mathsf K_m .
\end{equation}
Taking $k=n+d-1$ in \eqref{eq:vit-K} gives
\begin{align*}
 &\int_{\mathbb R^n\times P}\mathbf1_{\{\sup\limits_{u\le s\le2u} H_sG_P>\lambda p_0\}}p_0\,\mathrm dX\\
 &\quad\le\int_{\mathbb R} v(\xi)\left|\{\eta:\sup\limits_{u\le s\le2u} H_s^{n+d-1}G_\xi(\eta)>\lambda e^{-C}v(\xi)\}\right|\,\mathrm d\xi\\
 &\quad\le\frac{C\mathsf K_m}{\lambda}\int_{\mathbb R} \|G_\xi\|_1\,\mathrm d\xi
 =\frac{C\sqrt2\mathsf K_m}{\lambda}\int_{\mathbb R^{n+d}} G_P\,\mathrm dX .
\end{align*}
For each $\vartheta$, sum over $P\in\mathcal P_\vartheta$ and then integrate in $\vartheta$. Since $S_sG(X)\le H_sG_P(X)$ for $z\in P$ and $\vartheta\in E_z$, Tonelli's theorem and the lower bound for $\sigma(E_z)$ give
\begin{equation}\label{r7:h-Sint}\begin{aligned}
 &e^{-C}\lambda\nu\{\sup\limits_{u\le s\le2u} S_sG>\lambda p_0\}\\
 &\quad\le\int_\Theta\sum\limits_{P\in\mathcal P_\vartheta}
 \lambda\int_{\mathbb R^n\times P}\mathbf1_{\{\sup\limits_{u\le s\le2u} H_sG_P>\lambda p_0\}}p_0\,\mathrm dX\,\mathrm d\sigma(\vartheta)
 \\&\quad\le C\mathsf K_m\|G\|_1.
\end{aligned}\end{equation}
For $D\subseteq[d]$, set
\[
 H_{s,D}G(X)\triangleq \int_{\{Y:\{1\le i\le d:|w_i-z_i|>r_i\}=D\}}h_s(X-Y)G(Y)\,\mathrm dY ,
 \qquad H_sG=\sum\limits_{D\subseteq[d]} H_{s,D}G.
\]
For $i\in D$ and $v\in\mathbb R$, set
\[
 k_i(v)\triangleq \sqrt2\,h_{2u}^1(v)\mathbf1_{\{|v|>r_i\}},\qquad
 G_{z_D}(y,w_{D^c})\triangleq \int_{\mathbb R^D} G(y,w)\prod\limits_{i\in D}k_i(z_i-w_i)\,\mathrm dw_D .
\]
For $I\subseteq[d]$, let $p_I$ denote the density of $\gamma_{A,I}$. We have $p_0=p_Dp_{D^c}$, and restricting the Gaussian coordinates in $S_s$ to $D^c$ gives
\[
 H_{s,D}G(X)\le S_s^{D^c}G_{z_D}(x,z_{D^c}).
\]
Taking the level $\lambda p_D(z_D)$ in \eqref{r7:h-Sint} and then integrating in $z_D$ gives
\begin{equation}\label{r7:h-Dint}\begin{aligned}
 \lambda\nu\{\sup\limits_{u\le s\le2u} H_{s,D}G>\lambda p_0\}
 &\le C\mathsf K_m\int_{\mathbb R^D}\|G_{z_D}\|_1\,\mathrm dz_D
 \\&=C\mathsf K_m\|G\|_1 W_D,\qquad W_D\triangleq \prod\limits_{i\in D}\|k_i\|_1 .
\end{aligned}\end{equation}
When $n+\#D^c=0$, we have $S_s^{D^c}G_{z_D}=G_{z_D}$. In this case \eqref{r7:h-Dint} follows by integrating $\lambda p_D\mathbf1_{\{G_{z_D}>\lambda p_D\}}\le G_{z_D}$ in $z_D$.
Gaussian integration gives $\|k_i\|_1\le Ce^{-c(\frac{A_i}{u})^{\frac{1}{4}}}$. Combining this with \eqref{eq:j-head}, we obtain
\[
 S\triangleq \sum\limits_{D\subseteq[d]} W_D^{\frac{1}{2}}=\prod\limits_{i=1}^d(1+\|k_i\|_1^{\frac{1}{2}})
 \le\exp\left(C\sum\limits_{i=1}^d(\frac{u}{A_i})^{\frac{1}{8}}\right)\le C .
\]
By \eqref{r7:h-Dint} and $\sum\limits_{D\subseteq[d]}\frac{W_D^{\frac{1}{2}}}{S}=1$,
\begin{align*}
 \lambda\nu\{\sup\limits_{u\le s\le2u} H_sG>\lambda p_0\}
 &\le\sum\limits_{D\subseteq[d]} \lambda\nu\{\sup\limits_{u\le s\le2u} H_{s,D}G>\frac{\lambda p_0 W_D^{\frac{1}{2}}}{S}\}
 \\&\le C\mathsf K_m S^2\|G\|_1.
 \qedhere
\end{align*}
\end{proof}

\begin{lemma}\label{lem:jder}
Suppose that $a\ge4u>0$, $D\triangleq \sum\limits_{i=1}^d A_i^{-1}$, and $aD\le1$. Then, for every real-valued $g\in L^2(\mu^{(a)})$,
\[
 \left\|\sup\limits_{0\le t\le2u}|H_{a-t}g-H_ag|\right\|_{L^2(\nu)}
 \le C\frac{u}{a}\|g\|_{L^2(\mu^{(a)})} .
\]
\end{lemma}
\begin{proof}
Take $g\in C_c^\infty(\mathbb R^{n+d})$ and $v\in[\frac{a}{2},a]$.
Let $\|\cdot\|_{\rm HS}$ denote the Hilbert--Schmidt norm. Differentiating the heat kernel gives, for $1\le i,j\le n+d$,
\begin{align*}
 \sqrt v\,\partial_i H_vg(X)&=\int_{\mathbb R^{n+d}} \xi_i g(X+\sqrt v\,\xi)\,\mathrm d\gamma_{n+d}(\xi),\\
 v\partial_{ij}H_vg(X)&=\int_{\mathbb R^{n+d}} (\xi_i\xi_j-\mathbf1_{\{i=j\}})g(X+\sqrt v\,\xi)\,\mathrm d\gamma_{n+d}(\xi).
\end{align*}
For each $X$, we apply Bessel's inequality to $\xi\mapsto g(X+\sqrt v\,\xi)$ with respect to the orthonormal system in $L^2(\gamma_{n+d})$
\[
 \{\xi_i:1\le i\le n+d\}
 \cup\Big\{\frac{\xi_i^2-1}{\sqrt2}:1\le i\le n+d\Big\}
 \cup\{\xi_i\xi_j:1\le i<j\le n+d\} .
\]
By the preceding identities, we obtain
\[
 \begin{aligned}
 &v|\nabla H_vg|^2+\frac{v^2}{2}\|\nabla^2 H_vg\|_{\rm HS}^2\\
 &\quad=v\sum\limits_{i=1}^{n+d}|\partial_i H_vg|^2+\frac{v^2}{2}\sum\limits_{i=1}^{n+d}|\partial_{ii}H_vg|^2
       +v^2\sum\limits_{1\le i<j\le n+d}|\partial_{ij}H_vg|^2
 \le H_v(g^2).
 \end{aligned}
\]
Moreover, by \eqref{eq:heat-prod}, $\mu^{(v)}=\nu*h_v$ and
\[
 \frac{p_v}{p_a}\le\prod\limits_{i=1}^d\sqrt{\frac{A_i+a}{A_i+v}}\le e^{\frac{aD}{2}} .
\]
Thus Tonelli's theorem and the symmetry of $h_v$ give
\[
 \int_{\mathbb R^{n+d}} H_v(g^2)\,\mathrm d\nu=\int_{\mathbb R^{n+d}} g^2p_v\,\mathrm dX\le e^{\frac{aD}{2}}\int_{\mathbb R^{n+d}} g^2\,\mathrm d\mu^{(a)} .
\]

Integrating by parts twice gives
\begin{align*}
 &\int_{\mathbb R^{n+d}}\left((\Delta H_vg)^2-\|\nabla^2 H_vg\|_{\rm HS}^2\right)p_0\,\mathrm dX\\
 &\quad=\int_{\mathbb R^{n+d}} \left(\nabla^2 H_vg\,\nabla H_vg-\Delta H_vg\,\nabla H_vg\right)\cdot\nabla p_0\,\mathrm dX\\
 &\quad=\int_{\mathbb R^{n+d}}\left\langle(\nabla^2p_0-(\Delta p_0)I)\nabla H_vg,\nabla H_vg\right\rangle\,\mathrm dX,\\
 &\nabla^2p_0-(\Delta p_0)I
 = p_0\big(DI-\operatorname{diag}(0,A^{-1})\big)\\
 &\qquad+\frac{\nabla p_0(\nabla p_0)^{\mathsf T}-|\nabla p_0|^2 I}{p_0}\le Dp_0 I .
\end{align*}
Thus $\|\Delta H_vg\|_{L^2(\nu)}^2\le e^{\frac{aD}{2}}(\frac{2}{v^2}+\frac{D}{v})\|g\|_{L^2(\mu^{(a)})}^2$. Since $\partial_v H_vg=\frac{1}{2}\Delta H_vg$,
\[
 \left\|\sup\limits_{0\le t\le2u}|H_{a-t}g-H_ag|\right\|_{L^2(\nu)}
 \le\frac{1}{2}\int_{a-2u}^a\|\Delta H_vg\|_{L^2(\nu)}\,\mathrm dv
 \le C\frac{u}{a}\|g\|_{L^2(\mu^{(a)})} .
\]
Choose $(g_k)_{k\ge1}\subset C_c^\infty(\mathbb R^{n+d})$ such that $g_k\to g$ in $L^2(\mu^{(a)})$. Then
\begin{align*}
 \sup\limits_{\frac{a}{2}\le v\le a}|H_v(g_k-g)(X)|^2
 &\le\|g_k-g\|_{L^2(\mu^{(a)})}^2
 \int_{\mathbb R^{n+d}}\sup\limits_{\frac{a}{2}\le v\le a}\frac{h_v(X-Y)^2}{p_a(Y)}\,\mathrm dY\\
 &\le C_{X,A,a}\|g_k-g\|_{L^2(\mu^{(a)})}^2\int_{\mathbb R^{n+d}} e^{-\frac{|Y|^2}{4a}}\,\mathrm dY\longrightarrow0.
\end{align*}
By Fatou's lemma,
\begin{align*}
 &\left\|\sup\limits_{0\le t\le2u}|H_{a-t}g-H_ag|\right\|_{L^2(\nu)}\\
 &\quad\le\liminf\limits_{k\to\infty}\left\|\sup\limits_{0\le t\le2u}|H_{a-t}g_k-H_ag_k|\right\|_{L^2(\nu)}
 \le C\frac{u}{a}\|g\|_{L^2(\mu^{(a)})}.\qedhere
\end{align*}
\end{proof}

\begin{lemma}\label{lem:jbridge}
Let $k\in\mathbb N$ and $0<l<w$, and let $g:\mathbb R^k\to[0,1]$ be a Borel function. There is a measurable function $0\le L(y,z)\le1$ such that, for $x,y\in\mathbb R^k$ and $l<v\le\sqrt{lw}$,
\begin{align}
 h_v(x-y)(H_{w-v}g(x))^2
 &\le \int_{\mathbb R^k} h_l(z-y)h_{v-l}(x-z)L(y,z)\,\mathrm dz,\label{eq:jb1}\\
 \int_{\mathbb R^k} h_l(z-y)L(y,z)\,\mathrm dz&\le4H_wg(y).\label{eq:jb2}
\end{align}
\end{lemma}
\begin{proof}
Recall \eqref{eq:vit-Q}, and set
\[
 G_y(\xi)\triangleq g(y+\sqrt w\,\xi),\qquad
 L(y,z)\triangleq \left(\sup\limits_{0\le\rho\le1}Q_\rho G_y\left(\frac{z-y}{\sqrt l}\right)\right)^2 .
\]
For fixed $y,z$, the map $\rho\mapsto Q_\rho G_y(\frac{z-y}{\sqrt l})$ is continuous on $[0,1)$. Thus the supremum can be restricted to $\mathbb Q\cap[0,1]$, so $L$ is jointly Borel measurable. Moreover,
\begin{equation}\label{r7:h-bridge}
 \frac{h_l(z-y)h_{v-l}(x-z)}{h_v(x-y)}
 =h_{\frac{l(v-l)}{v}}\left(z-y-\frac{l}{v}(x-y)\right).
\end{equation}
Since $\sqrt{\frac{l}{v}}\frac{v}{\sqrt{lw}}=\sqrt{\frac{v}{w}}$ and $\frac{v}{\sqrt{lw}}\le1$, \eqref{eq:vit-Q} and \eqref{r7:h-kernel} give
\[
 H_{w-v}g(x)=Q_{\sqrt{\frac{v}{w}}}G_y(\frac{x-y}{\sqrt v})
 =Q_{\sqrt{\frac{l}{v}}}\big(Q_{\frac{v}{\sqrt{lw}}}G_y\big)(\frac{x-y}{\sqrt v}).
\]
By \eqref{r7:h-bridge} and Jensen's inequality,
\[
 (H_{w-v}g(x))^2\le \int_{\mathbb R^k}\frac{h_l(z-y)h_{v-l}(x-z)}{h_v(x-y)}L(y,z)\,\mathrm dz .
\]
By \eqref{eq:Q-sup}, applying \cite[Chapter III, Section 3, p.~73]{Stein1970} and \cite[Theorem 2.1, with $p=2$]{CHMNW2026} to $Q_{e^{-t}}$ gives
\[
 \int_{\mathbb R^k} h_l(z-y)L(y,z)\,\mathrm dz
 =\left\|\sup\limits_{0\le\rho\le1}Q_\rho G_y\right\|_{L^2(\gamma_k)}^2
 \le4\int_{\mathbb R^k} G_y^2\,\mathrm d\gamma_k\le4H_wg(y).
 \qedhere
\]
\end{proof}

\begin{lemma}\label{lem:heat-dyadic}
Under the assumptions of \eqref{eq:heat-prod} and \eqref{eq:finiteM}, for every $f\in L^1(\nu)$ and $u,\lambda>0$ we have
\[
 \lambda\nu\{\sup\limits_{u\le s\le2u}\mathcal T_s |f|>\lambda\}
 \le C(1+M)^2 P(A)\mathsf K_m\|f\|_{L^1(\nu)} .
\]
\end{lemma}
\begin{proof}
Recall $h,U$ from \eqref{eq:jc-h}. For $u\le s\le2u$, set
\begin{gather*}
 S\triangleq \{1\le i\le d:\frac{u}{U}\le A_i<Uu\},\quad
 T\triangleq \{1\le i\le d:A_i<\frac{u}{U}\},\\
 J\triangleq (S\cup T)^c,\quad \nu=\nu_J\otimes\gamma_{A,S}\otimes\gamma_{A,T}.
\end{gather*}
By \eqref{eq:sumAM}, we have
\begin{align*}
 K_s^T(x_T,y_T)&\le W_T(x_T)\triangleq \exp\left(\frac{\sum\limits_{i\in T}A_i+|x_T|^2}{2u}\right),\\
 \int_{\mathbb R^T} W_T\,\mathrm d\gamma_{A,T}
 &=\prod\limits_{i\in T}\frac{e^{\frac{A_i}{2u}}}{\sqrt{1-\frac{A_i}{u}}}
 \le \exp\left(C\sum\limits_{i\in T}\frac{A_i}{u}\right)\le e^{\frac{CM}{U}}\le C .
\end{align*}
For $S$, we have
\begin{equation}\label{eq:dy-rough}
 \sup\limits_{y\in\mathbb R^S}\int_{\mathbb R^S}\sup\limits_{u\le s\le2u}K_s^S(x,y)\,\mathrm d\gamma_{A,S}(x)
 \le C(1+\# S)\max\limits_{u\le s\le2u}P_s(A) .
\end{equation}
Write $E_s(y)\triangleq\sum\limits_{i\in S}\frac{s y_i^2}{d_i(s)}$. By the formula for $J_s$ in the proof of Lemma~\ref{lem:heat-product},
\[
 2s\partial_s\log K_s^S(x,y)=
 \sum\limits_{i\in S}\left(-\frac{A_i}{A_i+s}-\frac{sx_i^2}{(A_i+s)^2}
 +\frac{(x_i-y_i)^2}{s}\right).
\]
Substituting $x_i=c_{s,i}y_i+\sqrt{s c_{s,i}}\,\xi_i$ and using
\[
 \frac{s c_{s,i}^2}{(A_i+s)^2}=\frac{s A_i^2}{d_i(s)^2}\le\frac{s}{d_i(s)},
 \qquad
 \frac{(1-c_{s,i})^2}{s}=\frac{s^3}{d_i(s)^2}\le\frac{s}{d_i(s)}
\]
gives $|s\partial_s\log K_s^S|\le C(\#S+E_s(y)+|\xi|^2)$. Applying \eqref{eq:ob-adj} with $\phi=|s\partial_s\log K_s^S(\cdot,y)|$ and using $\int_{\mathbb R^{\# S}}|\xi|^2\,\mathrm d\gamma_{\#S}(\xi)=\#S$ and $P_s(A_S)\le P_s(A)$, we obtain
\[
 \int_{\mathbb R^S} |s\partial_sK_s^S(x,y)|\,\mathrm d\gamma_{A,S}(x)
 \le C P_s(A)\,e^{-\frac{E_s(y)}{2}}\big(\#S+E_s(y)\big).
\]
Therefore
\begin{align*}
 \int_{\mathbb R^S}\sup\limits_{u\le s\le 2u} K_s^S\,\mathrm d\gamma_{A,S}
 &\le P_u(A)+\int_u^{2u}\int_{\mathbb R^S}|\partial_t K_t^S|\,\mathrm d\gamma_{A,S}\,\mathrm dt\\
 &\le C(1+\#S)\max\limits_{u\le t\le 2u}P_t(A).
\end{align*}
This proves \eqref{eq:dy-rough}. Set
\[
 G_{x_S,x_T}(y^J)\triangleq W_T(x_T)
 \int_{\mathbb R^S\times\mathbb R^T}\sup\limits_{u\le t\le2u} K_t^S(x_S,y_S)|f(y^J,y_S,y_T)|
          \,\mathrm d\gamma_{A,S}(y_S)\,\mathrm d\gamma_{A,T}(y_T) .
\]
The inequality
\begin{align*}
 \mathcal T_s|f|(x)
 &=\mathcal T_s^J\left[\int_{\mathbb R^S\times\mathbb R^T}
 K_s^S(x_S,y_S)K_s^T(x_T,y_T)|f(\cdot,y_S,y_T)|
 \,\mathrm d\gamma_{A,S}(y_S)\,\mathrm d\gamma_{A,T}(y_T)\right](x^J)\\
 &\le\mathcal T_s^J G_{x_S,x_T}(x^J),
\end{align*}
together with Lemma~\ref{lem:jlocal} and Tonelli's theorem gives
\begin{align}
 \lambda\nu\{\sup\limits_{u\le s\le2u}\mathcal T_s |f|>\lambda\}
 &\le C\mathsf K_m \int_{\mathbb R^S\times\mathbb R^T}\|G_{x_S,x_T}\|_{L^1(\nu_J)}\,\mathrm d\gamma_{A,S}(x_S)\,\mathrm d\gamma_{A,T}(x_T)\label{r7:h-fibre}\\
 &\le C\mathsf K_m(1+\# S)P(A)\|f\|_{L^1(\nu)} .\notag
\end{align}
If $n+\#J=0$, \eqref{r7:h-fibre} follows from integrating $\lambda\mathbf1_{\{G_{x_S,x_T}>\lambda\}}\le G_{x_S,x_T}$. By \eqref{eq:finiteM} and \eqref{eq:jc-h}, we have
\[
 \#S=\sum\limits_{k=-h}^{h-1}\#\{1\le i\le d:2^ku\le A_i<2^{k+1}u\}
 \le2Mh\le C(1+M)^2.\qedhere
\]
\end{proof}

\subsection{The estimate for all positive times}\label{sub:all-times}

Summing the estimates for $[u,2u]$ over all dyadic $u$ would give a divergent series. For $u_j\leq s\leq Uu_j$, we group the coordinates with $A_i<u_j/U$ according to $2^{-l}u_j/U\leq A_i<2^{1-l}u_j/U$, $l\geq1$. The telescoping sum in \eqref{eq:jc-telescope} allows us to take the supremum over $j$ in each term before summing over $l$.

\begin{theorem}\label{th:joint}
Let $\nu$ be as in \eqref{eq:heat-prod}, with $A=\operatorname{diag}(A_i)_{i=1}^d$. Then, for $\alpha>0$ and $f\in L^1(\nu)$, we have
\[
 \alpha\nu\left\{\sup\limits_{s>0}\mathcal T_s|f|>\alpha\right\}
 \le C\widetilde P(A)\mathsf K_m\|f\|_{L^1(\nu)} .
\]
\end{theorem}

\begin{proof}
Recall $P(A)$ and $\widetilde P(A)$ from \eqref{eq:pressure}. We may assume that $f\ge0$, and throughout the proof $\|f\|_1$ denotes the norm with respect to $\nu$. Take $M=\max\limits\{1,M(A)\}$, and let $h,U$ be as in \eqref{eq:jc-h}. Fix $\varnothing\ne T\subset(0,\infty)$ with $\#T<\infty$.

\proofstep
For $J\subseteq[d]$ and $b\ge0$, set $\nu_{J,b}\triangleq \nu_J*h_b$ on $X_J$, and define
\begin{equation}\label{eq:heat-BJ}
 B^J_{s,b}g\triangleq \frac{H_{s-b}(g\nu_{J,b})}{H_s\nu_J},\qquad 0\le b<s.
\end{equation}
For $0\le c<b<s$, since $h_{s-b}*h_{b-c}=h_{s-c}$,
\[
 B^J_{s,b}\ge0,\qquad B^J_{s,b}1=1,\qquad
 B^J_{s,b} B^J_{b,c}=B^J_{s,c}.
\]
Here the superscript indicates the coordinates on which the operators act. In particular, $B^J_{s,0}=\mathcal T_s^J$. Write $E_Jf\triangleq \int_{\mathbb R^{J^c}} f\,\mathrm d\gamma_{A,J^c}$.

\proofstep
For $1\le i\le d$, work in the coordinate $\frac{x_i}{\sqrt{A_i}}$. For $q\ge0$, write $\lambda_q\triangleq N(0,1+q)$, and let $\Pi_{\lambda_q}$ denote integration with respect to $\lambda_q$. For $v>q\ge0$ and $x,y\in\mathbb R$, set
\[
 G_{v,q}g\triangleq \frac{H_{v-q}(g\lambda_q)}{H_v{\lambda_0}},\qquad
 g_{v,q}(x,y)\triangleq \sqrt{\frac{1+v}{v-q}}\,
 \exp\left(\frac{x^2}{2(1+v)}-\frac{(x-y)^2}{2(v-q)}\right).
\]
Then $G_{v,q}g(x)=\int_{\mathbb R} g_{v,q}(x,y)g(y)\,\mathrm d\lambda_q(y)$. For $v\ge4$ and $0\le q\le\frac{1}{8}$, set
\[
 c(v)\triangleq 1-\frac{2}{v},\qquad D_{v,q}\triangleq \Pi_{\lambda_q}+c(v)(I-\Pi_{\lambda_0})G_{v,q}.
\]
Use the convention $G_{0,0}\triangleq I$. Then
\begin{equation}\label{eq:jc-factor}
 D_{v,q}1=1,\qquad D_{v,q}G_{q,0}=D_{v,0},\qquad
 D_{v,q}\ge c(v)G_{v,q}.
\end{equation}
Indeed,
\[
 G_{v,q}1=1,\qquad G_{v,q}G_{q,0}=G_{v,0},\qquad \Pi_{\lambda_q}G_{q,0}=\Pi_{\lambda_0}.
\]
Set $w(y)\triangleq \int_{\mathbb R} g_{v,q}(x,y)\,\mathrm d{\lambda_0}(x)$. The identity
\[
 g_{v,q}(x,y)\,\mathrm d\lambda_q(y)=
 N\Big(\frac{1+q}{1+v}x,\frac{(1+q)(v-q)}{1+v}\Big)(\mathrm dy)
\]
gives
\[
 w\lambda_q=N\left(0,1+q-\frac{(1+q)^2v}{(1+v)^2}\right),\qquad
 \sup\limits_{y\in\mathbb R} w(y)=\left(1-\frac{(1+q)v}{(1+v)^2}\right)^{-\frac{1}{2}}\le c(v)^{-1}.
\]
Thus $d_{v,q}\triangleq 1-c(v)w+c(v)g_{v,q}\ge c(v)g_{v,q}$ is the kernel of $D_{v,q}$ with respect to $\lambda_q$. Using $e^t-1\le te^t$ for $t\ge0$ and $\|\partial_x e^{-\frac{(x-y)^2}{2(v-q)}}\|_\infty\le C v^{-\frac{1}{2}}$, we obtain
\[
 |g_{v,q}(x,y)-g_{v,q}(0,y)|
 \le C\left(\frac{x^2}{1+v}e^{\frac{x^2}{2(1+v)}}+\frac{|x|}{\sqrt v}\right)
 \le C v^{-\frac{1}{2}} w_*(x),\quad w_*(x)\triangleq (1+x^2)e^{\frac{x^2}{10}}.
\]
Since $d_{v,q}(x,y)-1=c(v)\int_{\mathbb R}(g_{v,q}(x,y)-g_{v,q}(z,y))\,\mathrm d{\lambda_0}(z)$, we obtain
\begin{equation}\label{eq:jc-env}
 \sup\limits_{y\in\mathbb R}|d_{v,q}(x,y)-1|\le C v^{-\frac{1}{2}}w_*(x),\qquad w_*\in L^2({\lambda_0}).
\end{equation}
\proofstep
For $j\in\mathbb Z$ and $l\in\mathbb N_0$, set $u_j\triangleq U^{-j}$ and
\begin{equation}\label{hnew:JT}
 J_j\triangleq \{1\le i\le d:A_i\ge \frac{u_j}{U}\},\qquad
 T_j^l\triangleq \{1\le i\le d:2^{-l}\frac{u_j}{U}\le A_i<\frac{u_j}{U}\}.
\end{equation}
By \eqref{eq:finiteM}, for each integer $l\ge1$,
\[
 \#(T_j^l\setminus T_j^{l-1})
 =\#\Big\{1\le i\le d:2^{-l}\frac{u_j}{U}\le A_i<2^{1-l}\frac{u_j}{U}\Big\}\le M.
\]
For $s\in[u_j,Uu_j]$, define
\begin{equation}\label{hnew:Aj}
\mathcal A^l_{j,s}f\triangleq
 \left(\mathcal T_s^{J_j}\otimes\bigotimes\limits_{i\in T_j^l} D_{\frac{s}{A_i},0}\right)E_{J_j\cup T_j^l} f .
\end{equation}
For $i\in T_j^l$, the operator $D_{\frac{s}{A_i},0}$ acts on the coordinate $x_i/\sqrt{A_i}$, and $\frac{s}{A_i}\ge U\ge4$. By \eqref{eq:jc-factor},
\begin{equation}\label{eq:jc-telescope}
 \mathcal T_sf
 \le C\left(\mathcal A^0_{j,s}f+
 \sum\limits_{l\ge1}|\mathcal A^l_{j,s}f-\mathcal A^{l-1}_{j,s}f|\right).
\end{equation}
Indeed, for sufficiently large $L$, we have $J_j\cup T_j^L=[d]$ and
\begin{align*}
 \mathcal T_sf&\le\left(\prod\limits_{i\in J_j^c}c\Big(\frac{s}{A_i}\Big)^{-1}\right)\mathcal A_{j,s}^Lf,\\
 \mathcal A_{j,s}^Lf&=\mathcal A_{j,s}^0 f+\sum\limits_{l=1}^L(\mathcal A_{j,s}^l-\mathcal A_{j,s}^{l-1})f.
\end{align*}
Moreover,
\[
 \prod\limits_{i\in J_j^c}c(\frac{s}{A_i})^{-1}
 \le\exp\left(C\sum\limits_{i\in[d],\,A_i<\frac{u_j}{U}}\frac{A_i}{u_j}\right)\le\exp(\frac{CM}{U})\le C.
\]
Fix $l\in\mathbb N_0$. Set $d_l\triangleq 2l+12$, and for $r\in\{0,\ldots,d_l-1\}$ set
\begin{equation}\label{hnew:js}
 S_j\triangleq T\cap[u_j,Uu_j],\quad
 \mathcal J\triangleq \{j\in\mathbb Z:S_j\ne\varnothing\},\quad
 \mathcal J_r\triangleq \{j\in\mathcal J:j\equiv r\pmod{d_l}\}.
\end{equation}
For $i,j\in\mathcal J_r$, write $i\prec j$ if $i<j$ and $(i,j)\cap\mathcal J_r=\varnothing$. For $j\in\mathcal J_r$, set
\begin{equation}\label{hnew:bj}
 I_j\triangleq J_j\cup T_j^l,\qquad b_j\triangleq 2^{-l-3}\frac{u_j}{U^2},\qquad
 Y_j\triangleq \mathcal T_{b_j}^{I_j} E_{I_j}f .
\end{equation}
Then $\int_{X_{I_j}} Y_j\,\mathrm d\nu_{I_j,b_j}=\|f\|_1$. When $i\prec j$,
\[
 \frac{b_i}{b_j}=\frac{u_i}{u_j}\ge U^{2l+12},\qquad
 (Uu_j)^2\le b_j(b_i-b_j),\qquad
 I_i=\{1\le k\le d:A_k\ge 8Ub_i\}\subset J_j.
\]
Indeed,
\[
 \frac{b_i}{b_j}-1\ge U^{2l+12}-1\ge 2^{2l+6}U^6=\left(\frac{Uu_j}{b_j}\right)^2.
\]

When $i\prec j$, set
\[
 \widetilde E_{ij}g\triangleq \int_{\mathbb R^{I_j\setminus I_i}} g\,\mathrm d\left(\bigotimes\limits_{k\in I_j\setminus I_i}N(0,A_k+b_j)\right),\qquad
 V_{ij}\triangleq B^{I_i}_{b_i,b_j}\widetilde E_{ij}.
\]
By the convolution semigroup property of the Gaussian kernels $h_t$ and Tonelli's theorem, for nonnegative Borel functions $g,h$ on $X_{I_i}$ and $X_{I_j}$, respectively,
\begin{equation}\label{eq:jc-step}
 V_{ij}1=1,\qquad V_{ij}Y_j=Y_i,\qquad
 \int_{X_{I_i}} g\,V_{ij}h\,\mathrm d\nu_{I_i,b_i}
 =\int_{X_{I_j}} (H_{b_i-b_j}g) h\,\mathrm d\nu_{I_j,b_j} .
\end{equation}
In \eqref{eq:jc-step}, $H_{b_i-b_j}$ acts by convolution only on $X_{I_i}$, and the resulting function is extended to be constant in the remaining variables.

\proofstep
Fix a nonempty $\mathcal J_r$ and $\beta>0$. Let $j_0=\min\mathcal J_r$ and $q_{j_0}=1$. For $i\prec j$, put $q_j=H_{b_i-b_j}(q_i\mathbf1_{\{Y_i\le\beta\}})$. Thus, with
\begin{equation}\label{eq:jc-q}
 e_j\triangleq q_j\mathbf1_{\{Y_j>\beta\}},\qquad r_j\triangleq q_j-e_j,\qquad j\in\mathcal J_r,
\end{equation}
we have $q_j=H_{b_i-b_j}r_i$ for $i\prec j$. Since $I_i\subset J_j$ in this case, for every $j\in\mathcal J_r$ we have $0\le q_j\le1$, and $q_j$ depends only on the coordinates in $X_{J_j}$. By \eqref{eq:jc-step},
\[
 \int_{X_{I_j}} q_j Y_j\,\mathrm d\nu_{I_j,b_j}=\int_{X_{I_i}} r_iY_i\,\mathrm d\nu_{I_i,b_i}
 =\int_{X_{I_i}}(q_i-e_i)Y_i\,\mathrm d\nu_{I_i,b_i},\quad i\prec j.
\]
Summing gives
\begin{equation}\label{eq:jc-stop}
 \sum\limits_{j\in\mathcal J_r}\int_{X_{I_j}} e_jY_j\,\mathrm d\nu_{I_j,b_j}\le \|f\|_1,\qquad
 \sum\limits_{j\in\mathcal J_r}\int_{X_{I_j}} e_j\,\mathrm d\nu_{I_j,b_j}\le \frac{\|f\|_1}{\beta} .
\end{equation}
Let $P_j$ denote integration with respect to the product measure $\bigotimes\limits_{k\in T_j^l}N(0,A_k+b_j)$, and write
\begin{equation}\label{eq:heat-ZJ}
 Z_j\triangleq Y_j\wedge 2\beta,\qquad
 U_j\triangleq P_j(Y_j-Z_j),\qquad
 L_j\triangleq \big(P_j|Z_j-P_j Z_j|^2\big)^{\frac{1}{2}}.
\end{equation}
By $0\le Z_j\le 2\beta$ and \eqref{hnew:bj}, we have
\[
 0\le U_j\le P_jY_j,\qquad L_j^2=P_jZ_j^2-(P_jZ_j)^2\le2\beta P_jY_j,\qquad
 \int_{X_{J_j}} P_jY_j\,\mathrm d\nu_{J_j,b_j}=\|f\|_1.
\]
Thus $U_j\in L^1(\nu_{J_j,b_j})$ and $L_j\in L^2(\nu_{J_j,b_j})$. We claim that
\begin{equation}\label{eq:jc-budgets}
 \sum\limits_{j\in\mathcal J_r}\int_{X_{J_j}} q_j U_j\,\mathrm d\nu_{J_j,b_j}\le \|f\|_1,\qquad
 \sum\limits_{j\in\mathcal J_r}\int_{X_{J_j}} q_j L_j^2\,\mathrm d\nu_{J_j,b_j}\le4\beta \|f\|_1 .
\end{equation}
By \eqref{eq:jc-stop},
\begin{align*}
 \sum\limits_{j\in\mathcal J_r}\int_{X_{J_j}} q_j U_j\,\mathrm d\nu_{J_j,b_j}
 &=\sum\limits_{j\in\mathcal J_r}\int_{X_{I_j}} q_j(Y_j-Z_j)\,\mathrm d\nu_{I_j,b_j}\\
 &\le\sum\limits_{j\in\mathcal J_r}\int_{X_{I_j}} e_jY_j\,\mathrm d\nu_{I_j,b_j}\le \|f\|_1.
\end{align*}
Set $J(y)\triangleq y^2-(y-2\beta)_+^2$. For $0\le x\le\beta$ and $y\ge0$,
\[
 J(y)-J(x)-J'(x)(y-x)
 = |(y\wedge2\beta)-x|^2+2(2\beta-x)(y-2\beta)_+.
\]
Suppose that $i\prec j$, and fix $x\in X_{I_i}$ in $V_{ij}$. Since $I_i\subset J_j$, \eqref{eq:jc-step} and \eqref{eq:heat-ZJ} give
\[
 P_j|Z_j-Y_i(x)|^2=L_j^2+|P_jZ_j-Y_i(x)|^2,\qquad
 (V_{ij}Y_j)(x)=Y_i(x).
\]
Since $r_i(x)>0$ implies $Y_i(x)\le\beta$, we have $r_iV_{ij}L_j^2\le r_i(V_{ij}J(Y_j)-J(Y_i))$. Applying \eqref{eq:jc-step} again gives
\begin{align*}
 \int_{X_{J_j}} q_j L_j^2\,\mathrm d\nu_{J_j,b_j}
 &\le\int_{X_{I_i}} r_i\big(V_{ij}J(Y_j)-J(Y_i)\big)\,\mathrm d\nu_{I_i,b_i}\\
 &\le\int_{X_{I_j}} J(Y_j)\,\mathrm d\nu_{I_j,b_j}-\int_{X_{I_i}} J(Y_i)\,\mathrm d\nu_{I_i,b_i} .
\end{align*}
By $0\le r_i\le1$, the convexity of $J$, and Jensen's inequality, we have $V_{ij}J(Y_j)\ge J(V_{ij}Y_j)=J(Y_i)$. Combining $L_{j_0}^2\le P_{j_0}J(Y_{j_0})$ with the bound $J(y)\le4\beta y$ for $y\ge0$, and summing the preceding inequality over $\mathcal J_r$, we obtain
\[
 \sum\limits_{j\in\mathcal J_r}\int_{X_{J_j}} q_jL_j^2\,\mathrm d\nu_{J_j,b_j}
 \le\max\limits_{j\in\mathcal J_r}\int_{X_{I_j}} J(Y_j)\,\mathrm d\nu_{I_j,b_j}
 \le4\beta\|f\|_1.
\]

\proofstep
Recall \eqref{hnew:bj} and \eqref{eq:jc-q}. For $j\in\mathcal J_r$ and $s\in[u_j,Uu_j]$, extend functions on $X_{I_i}$ to be constant in the remaining coordinates, and set
\[
 \widehat q_{j,s}\triangleq \begin{cases}
 1,&j=j_0,\\
 H_{b_i-s}r_i,&i\prec j
 \end{cases}.
\]
For $h\prec i<j$, the semigroup property gives $H_{b_i-s}q_i=H_{b_h-s}r_h$. Since $q_{j_0}=1$, the sum of $H_{b_i-s}(q_i-r_i)$ over $i<j$ telescopes, giving
\[
 1-\widehat q_{j,s}=\sum\limits_{i\in\mathcal J_r,\,i<j}H_{b_i-s}e_i .
\]
We next prove that there is a measurable set $N_r$ such that, for all $j\in\mathcal J_r$ and $u_j\le s\le Uu_j$,
\begin{equation}\label{eq:jc-output}
 \nu(N_r)\le C \frac{\|f\|_1}{\beta},\qquad
 \widehat q_{j,s}(X)\ge\frac{1}{2}\quad(X\notin N_r).
\end{equation}
By \eqref{eq:jc-stop},
\[
 \int_{\mathbb R^{n+d}}\sum\limits_{i\in\mathcal J_r} H_{b_i}e_i\,\mathrm d\nu
 =\sum\limits_{i\in\mathcal J_r}\int_{X_{I_i}} e_i\,\mathrm d\nu_{I_i,b_i}\le \frac{\|f\|_1}{\beta}.
\]

Since $I_i=\{k:A_k\ge 8Ub_i\}$, summing over the dyadic intervals $[2^v\cdot 8Ub_i,2^{v+1}\cdot 8Ub_i)$ and using \eqref{eq:finiteM} gives
\[
 b_i\sum\limits_{k\in I_i}A_k^{-1}
 \le\frac{M}{8U}\sum\limits_{v\ge0}2^{-v}=\frac{M}{4U}\le1 .
\]
For $i,j\in\mathcal J_r$ with $i<j$, set
$R_{ij}\triangleq \sup\limits_{0\le t\le Uu_j}|H_{b_i-t}e_i-H_{b_i}e_i|$. Since $b_i\ge2Uu_j$, taking $a=b_i$ and $u=\frac{Uu_j}{2}$ in Lemma~\ref{lem:jder} gives
\[
 \|R_{ij}\|_{L^2(\nu)}
 \le C 2^{l+3}U^{3-(j-i)}\|e_i\|_{L^2(\nu_{I_i,b_i})}.
\]
If $\dim X_{I_i}=0$, then $R_{ij}=0$. By the triangle inequality in $L^2(\nu;\ell^2(\mathcal J_r))$ and \eqref{eq:jc-stop},
\begin{align*}
 &\left\|\sup\limits_{j\in\mathcal J_r}\sum\limits_{i\in\mathcal J_r,\,i<j} R_{ij}\right\|_{L^2(\nu)}\\
 &\quad\le\sum\limits_{k\ge1}\left(\sum\limits_{\substack{j\in\mathcal J_r\\ j-kd_l\in\mathcal J_r}}\|R_{j-kd_l,j}\|_{L^2(\nu)}^2\right)^{\frac{1}{2}}\\
 &\quad\le C\sum\limits_{k\ge1}2^{l+3}U^{3-kd_l}
 \left(\sum\limits_{i\in\mathcal J_r}\|e_i\|_{L^2(\nu_{I_i,b_i})}^2\right)^{\frac{1}{2}}\\
 &\quad\le C\Big(\frac{\|f\|_1}{\beta}\Big)^{\frac{1}{2}}.
\end{align*}
Here $\sum\limits_{k\ge1}2^{l+3}U^{3-kd_l}\le \frac{1}{64}$ uniformly in $l,h$.

Take
\[
 N_r\triangleq
 \left\{\sum\limits_{i\in\mathcal J_r} H_{b_i}e_i>\frac14\right\}
 \cup\left\{\sup\limits_{j\in\mathcal J_r}\sum\limits_{i\in\mathcal J_r,\,i<j}R_{ij}>\frac14\right\}.
\]
For $v\geq0$ and $p\geq1$ we have $\mathbf1_{\{v>1/4\}}\leq(4v)^p$. Taking $p=1$ for the first set and $p=2$ for the second, the preceding estimates give $\nu(N_r)\le C\frac{\|f\|_1}{\beta}$. When $X\notin N_r$,
\[
 1-\widehat q_{j,s}(X)\le\sum\limits_{i\in\mathcal J_r} H_{b_i}e_i(X)+\sum\limits_{i\in\mathcal J_r,\,i<j}R_{ij}(X)\le\frac12.
\]
Thus \eqref{eq:jc-output} holds.

\proofstep
Recall \eqref{eq:heat-BJ} and \eqref{eq:pressure}. For $p\in\{1,2\}$, $0\le G\in L^p(\nu_{J_j,b_j})$, and $\lambda>0$, we have
\begin{equation}\label{eq:jc-local}
 \nu_{J_j}\left\{\sup\limits_{u_j\le s\le Uu_j}
  \widehat q_{j,s}^2 B^{J_j}_{s,b_j}G>\lambda\right\}
 \le \frac{C \widetilde P(A)\mathsf K_m}{\lambda^p}\int_{X_{J_j}} q_j G^p\,\mathrm d\nu_{J_j,b_j} .
\end{equation}
If $\dim X_{J_j}=0$, then $\widehat q_{j,s}=q_j$, $B^{J_j}_{s,b_j}=I$, and
\[
 \lambda^p\mathbf1_{\{q_j^2G>\lambda\}}\le q_j^{2p}G^p\le q_jG^p .
\]
Otherwise, since $B^{J_j}_{s,b_j}1=1$ and $0\le\widehat q_{j,s}\le1$, Jensen's inequality gives
\[
 (\widehat q_{j,s}^2B^{J_j}_{s,b_j}G)^p
 \le \widehat q_{j,s}^2 B^{J_j}_{s,b_j}(G^p).
\]
Thus it suffices to prove \eqref{eq:jc-local} for $p=1$, since applying this case to $G^2$ at level $\lambda^2$ gives the case $p=2$. We now assume that $p=1$. If $i\prec j$, then
\[
 b_j<s-b_j,\qquad (s-b_j)^2\le(Uu_j)^2\le b_j(b_i-b_j).
\]
When $i\prec j$ and $\dim X_{I_i}>0$, apply Lemma~\ref{lem:jbridge} with $l=b_j$, $w=b_i-b_j$, $v=s-b_j$, and $g=r_i$, and denote the resulting function by $\Lambda_i$. Let $\pi_i:X_{J_j}\to X_{I_i}$ denote the coordinate projection. Set
\[
 L(y,z)\triangleq
 \begin{cases}
 1,&j=j_0,\\
 r_i^2,&i\prec j,\ \dim X_{I_i}=0,\\
 \Lambda_i(\pi_i y,\pi_i z),&i\prec j,\ \dim X_{I_i}>0 .
 \end{cases}
\]
Then $0\le L\le1$ does not depend on $s$. By \eqref{eq:jc-q}, \eqref{eq:jb1}, \eqref{eq:jb2}, and $h_{s-2b_j}*h_{b_j}=h_{s-b_j}$,
\begin{align*}
 \widehat q_{j,s}(x)^2 h_{s-b_j}(x-y)
 &\le\int_{X_{J_j}} h_{s-2b_j}(x-z)h_{b_j}(z-y)L(y,z)\,\mathrm dz,\\
 \int_{X_{J_j}} h_{b_j}(z-y)L(y,z)\,\mathrm dz&\le4q_j(y).
\end{align*}
Take
\[
 \Phi(z)\triangleq \frac{\int_{X_{J_j}} h_{b_j}(z-y)L(y,z)G(y)\,\mathrm d\nu_{J_j,b_j}(y)}{H_{2b_j}\nu_{J_j}(z)} .
\]
Thus Tonelli's theorem and \eqref{eq:heat-BJ} give
\begin{gather*}
 \widehat q_{j,s}^2 B^{J_j}_{s,b_j}G\le B^{J_j}_{s,2b_j}\Phi
 =\frac{H_{s-2b_j}(\Phi\nu_{J_j,2b_j})}{H_{s-2b_j}\nu_{J_j,2b_j}},\\
 \int_{X_{J_j}}\Phi\,\mathrm d\nu_{J_j,2b_j}\le4\int_{X_{J_j}} q_j G\,\mathrm d\nu_{J_j,b_j}.
\end{gather*}
For $k\in J_j$, we have $A_k\ge\frac{u_j}{U}$. Grouping and summing as in the proof of \eqref{eq:sumAM}, we obtain
\[
 2b_j\sum\limits_{k\in J_j} A_k^{-1}\le\frac{4b_jMU}{u_j}\le \frac{M}{2U},\qquad
 \frac{\mathrm d\nu_{J_j}}{\mathrm d\nu_{J_j,2b_j}}\le
 \prod\limits_{k\in J_j}(1+\frac{2b_j}{A_k})^{\frac{1}{2}}\le C .
\]
Since $2b_j\le \frac{A_k}{4}$,
the inequalities $t<A_k+2b_j\le2t$ imply $\frac{t}{2}<A_k\le2t$, and hence $M(A_{J_j}+2b_j I)\le2M$. For $t,v>0$, the estimate
\[
 \left|v\partial_v\log\Big(1-\frac{tv}{(t+v)^2}\Big)\right|
 \le\frac{tv}{(t+v)^2-tv}\le\frac{1}{3}
\]
and \eqref{eq:pressure} give
\[
 \log\frac{P_t(A_{J_j}+2b_j I)}{P_t(A)}\le\frac{1}{6}\sum\limits_{k\in J_j}\log(1+\frac{2b_j}{A_k})\le C .
\]
The relations
\[
 \frac{Uu_j-2b_j}{u_j-2b_j}\le 2U,\qquad
 [u_j-2b_j,Uu_j-2b_j]\subset\bigcup\limits_{k=0}^h[2^k(u_j-2b_j),2^{k+1}(u_j-2b_j)],
\]
together with Lemmas~\ref{lem:heat-dyadic} and \ref{lem:monK} give
\begin{align*}
 &\lambda\nu_{J_j}\{\sup\limits_{u_j\le s\le Uu_j}\widehat q_{j,s}^2 B^{J_j}_{s,b_j}G>\lambda\}\\
 &\quad\le C\lambda\nu_{J_j,2b_j}\{\sup\limits_{u_j\le s\le Uu_j}B^{J_j}_{s,2b_j}\Phi>\lambda\}\\
 &\quad\le C(h+1)(1+2M)^2P(A)\mathsf K_m\int_{X_{J_j}}\Phi\,\mathrm d\nu_{J_j,2b_j}\\
 &\quad\le C \widetilde P(A)\mathsf K_m\int_{X_{J_j}} q_jG\,\mathrm d\nu_{J_j,b_j}.
\end{align*}
This proves \eqref{eq:jc-local}.

\proofstep
Recall \eqref{hnew:JT}, \eqref{hnew:Aj}, and \eqref{hnew:js}. When $l=0$, take $\beta=\frac{\alpha}{4}$. By \eqref{eq:heat-ZJ}, for $j\in\mathcal J_r$ and $s\in S_j$ we have
\[
 \mathcal A^0_{j,s}f=B^{J_j}_{s,b_j}(Z_j+U_j)\le\frac{\alpha}{2}+B^{J_j}_{s,b_j}U_j.
\]
Thus, if $X\notin N_r$ and $\mathcal A^0_{j,s}f(X)>\alpha$, \eqref{eq:jc-output} gives $\widehat q_{j,s}^2 B^{J_j}_{s,b_j}U_j>\frac{\alpha}{8}$. Combining \eqref{eq:jc-local} and \eqref{eq:jc-budgets}, we obtain
\begin{align*}
 &\nu\{\sup\limits_{j\in\mathcal J,\,s\in S_j}\mathcal A^0_{j,s}f>\alpha\}\\
 &\quad\le \sum\limits_{r=0}^{d_0-1}\Big(C\frac{\|f\|_1}{\beta}+\frac{C\widetilde P(A)\mathsf K_m}{\alpha}
 \sum\limits_{j\in\mathcal J_r}\int_{X_{J_j}} q_j U_j\,\mathrm d\nu_{J_j,b_j}\Big)\\
 &\quad\le C d_0 \widetilde P(A)\mathsf K_m \frac{\|f\|_1}{\alpha}.
\end{align*}
Henceforth assume that $l\ge1$.
By \eqref{hnew:JT} and \eqref{hnew:bj}, we have $\frac{b_j}{A_i}\le\frac{1}{8U}$ for $i\in T_j^l$. Let $B\triangleq T_j^l\setminus T_j^{l-1}$, and set
\[
 R_{j,s}\triangleq \left(\bigotimes\limits_{i\in T_j^{l-1}}D_{\frac{s}{A_i},\frac{b_j}{A_i}}\right)\otimes
 \left(\bigotimes\limits_{i\in B}D_{\frac{s}{A_i},\frac{b_j}{A_i}}-\bigotimes\limits_{i\in B}\Pi_{\lambda_{b_j/A_i}}\right).
\]
By \eqref{eq:jc-factor} and $\Pi_{\lambda_q}G_{q,0}=\Pi_{\lambda_0}$,
\[
 \mathcal A^l_{j,s}f-\mathcal A^{l-1}_{j,s}f
 =\left(B^{J_j}_{s,b_j}\otimes R_{j,s}\right)Y_j,\qquad R_{j,s}1=0 .
\]
Recall the estimate in \eqref{eq:jc-env}. For $i\in T_j^l$, set
$a_i^*\triangleq C\sqrt{\frac{A_i}{u_j}}\,w_*(\frac{x_i}{\sqrt{A_i}})$, and define
\[
 W_j(x_{T_j^l})\triangleq 2^{\frac{l}{2}}
 \prod\limits_{i\in T_j^{l-1}}(1+a_i^*)
 \left(\prod\limits_{i\in B}(1+a_i^*)-1\right).
\]
By
\begin{align*}
 &\bigotimes\limits_{i\in B}D_{\frac{s}{A_i},\frac{b_j}{A_i}}-\bigotimes\limits_{i\in B}\Pi_{\lambda_{b_j/A_i}}\\
 &\quad= \sum\limits_{\varnothing\ne S\subseteq B}
 \bigotimes\limits_{i\in S}(D_{\frac{s}{A_i},\frac{b_j}{A_i}}-\Pi_{\lambda_{b_j/A_i}})\otimes\bigotimes\limits_{i\in B\setminus S}\Pi_{\lambda_{b_j/A_i}}
\end{align*}
and \eqref{eq:jc-env}, the kernel of $R_{j,s}$ with respect to $P_j$ satisfies
\begin{equation}\label{eq:jc-prod}
 \|R_{j,s}(x_{T_j^l},\cdot)\|_{L^\infty(P_j)}\le 2^{-\frac{l}{2}}W_j(x_{T_j^l}),\qquad
 \|W_j\|_{L^2(\gamma_{A,T_j^l})}\le C .
\end{equation}
Indeed, $\|a_i^*\|_2\le C\sqrt{\frac{A_i}{u_j}}$. By the product structure of the measure and $\# B\le M$,
\begin{align*}
 2^{-\frac{l}{2}}\|W_j\|_2
 &\le\prod\limits_{i\in T_j^{l-1}}(1+\|a_i^*\|_2)
 \left(\prod\limits_{i\in B}(1+\|a_i^*\|_2)-1\right)\\
 &\le\exp\left(C\sum\limits_{i\in T_j^l}\sqrt{\frac{A_i}{u_j}}\right) C\sum\limits_{i\in B}\sqrt{\frac{A_i}{u_j}}\\
 &\le\exp\left(\frac{CM}{\sqrt U}\sum\limits_{v=0}^{l-1}2^{-\frac{v}{2}}\right)
 \frac{CM}{\sqrt U}\,2^{-\frac{l-1}{2}}\le C'2^{-\frac{l}{2}}.
\end{align*}
Since $R_{j,s}1=0$, \eqref{eq:jc-prod} and $P_j|Z_j-P_j Z_j|\le L_j$ give
\[
 |\mathcal A^l_{j,s}f-\mathcal A^{l-1}_{j,s}f|
 \le 2^{-\frac{l}{2}}W_j\left(B^{J_j}_{s,b_j}U_j+B^{J_j}_{s,b_j}L_j\right).
\]
Take $\beta=2^{\frac{l}{2}}\alpha$. If $j\in\mathcal J_r$, $s\in S_j$, $X\notin N_r$, and $|\mathcal A^l_{j,s}f(X)-\mathcal A^{l-1}_{j,s}f(X)|>\alpha$, then \eqref{eq:jc-output} gives
\[
 \max\limits_{G\in\{U_j,L_j\}} W_j\widehat q_{j,s}^2 B^{J_j}_{s,b_j}G>\frac{\beta}{8}.
\]
For $p\in\{1,2\}$, integrating \eqref{eq:jc-local} in $x_{T_j^l}$ and using $\|W_j\|_p\le\|W_j\|_2\le C$ gives
\begin{align*}
 &\nu\left\{\sup\limits_{u_j\le s\le Uu_j} W_j\widehat q_{j,s}^2 B^{J_j}_{s,b_j}G>\frac{\beta}{8}\right\}\\
 &\le\int_{\{W_j>0\}}
 \nu_{J_j}\left\{\sup\limits_{u_j\le s\le Uu_j}\widehat q_{j,s}^2 B^{J_j}_{s,b_j}G>\frac{\beta}{8W_j(x_{T_j^l})}\right\}\,\mathrm d\gamma_{A,T_j^l}(x_{T_j^l})\\
 &\quad\le C \widetilde P(A)\mathsf K_m\left(\frac{8}{\beta}\right)^p
 \int_{\mathbb R^{T_j^l}} W_j^p\,\mathrm d\gamma_{A,T_j^l}\int_{X_{J_j}} q_j G^p\,\mathrm d\nu_{J_j,b_j}\\
 &\quad\le\frac{C \widetilde P(A)\mathsf K_m}{\beta^p}\int_{X_{J_j}} q_j G^p\,\mathrm d\nu_{J_j,b_j} .
\end{align*}
Take $p=1$ for $U_j$ and $p=2$ for $L_j$. By \eqref{eq:jc-budgets},
\begin{align*}
 &\nu\{\sup\limits_{j\in\mathcal J_r,\,s\in S_j}|\mathcal A^l_{j,s}f-\mathcal A^{l-1}_{j,s}f|>\alpha\}\\
 &\quad\le \frac{C \widetilde P(A)\mathsf K_m}{\beta}\left(\|f\|_1+
 \sum\limits_{j\in\mathcal J_r}\int_{X_{J_j}} q_j U_j\,\mathrm d\nu_{J_j,b_j}+
 \frac{1}{\beta}\sum\limits_{j\in\mathcal J_r}\int_{X_{J_j}} q_j L_j^2\,\mathrm d\nu_{J_j,b_j}\right)\\
 &\quad\le C \widetilde P(A)\mathsf K_m\frac{2^{-\frac{l}{2}} \|f\|_1}{\alpha}.
\end{align*}
Summing over $0\le r<d_l$ gives
\[
 \nu\left\{\sup\limits_{j\in\mathcal J,\,s\in S_j}|\mathcal A^l_{j,s}f-\mathcal A^{l-1}_{j,s}f|>\alpha\right\}
 \le C d_l \widetilde P(A)\mathsf K_m2^{-\frac{l}{2}} \frac{\|f\|_1}{\alpha} .
\]
Let $C_0$ be the constant in \eqref{eq:jc-telescope}, and for $l\in\mathbb N_0$ set $\alpha_l\triangleq \frac{1-2^{-\frac{1}{4}}}{C_0}\alpha2^{-\frac{l}{4}}$.
By \eqref{eq:jc-telescope} and $C_0\sum\limits_{l\ge0}\alpha_l=\alpha$,
\begin{align*}
 &\alpha\nu\left\{\sup\limits_{s\in T}\mathcal T_s f>\alpha\right\}\\
 &\quad\le\alpha\nu\left\{\sup\limits_{j\in\mathcal J,\,s\in S_j}\mathcal A^0_{j,s}f>\alpha_0\right\}\\
 &\qquad+\alpha\sum\limits_{l\ge1}\nu\left\{\sup\limits_{j\in\mathcal J,\,s\in S_j}|\mathcal A^l_{j,s}f-\mathcal A^{l-1}_{j,s}f|>\alpha_l\right\}\\
 &\quad\le C \widetilde P(A)\mathsf K_m \|f\|_1\sum\limits_{l\ge0}(2l+12)2^{-\frac{l}{4}}
 \le C' \widetilde P(A)\mathsf K_m \|f\|_1.
\end{align*}
Choose a sequence of finite sets $(T_k)_{k\ge1}$ such that $T_k\uparrow\mathbb Q_+$. For $t>0$, the relations
\[
 \sup\limits_{\frac{t}{2}\le s\le2t}h_s(X-Y)\le(\pi t)^{-\frac{n+d}{2}},
 \quad
 H_s\nu(X)=p_s(X)\xrightarrow[s\to t]{}p_t(X)>0
\]
and the dominated convergence theorem give $\lim\limits_{s\to t}\mathcal T_s f(X)=\mathcal T_t f(X)$. Therefore
\[
 \sup\limits_{s\in T_k}\mathcal T_s f\uparrow\sup\limits_{s\in\mathbb Q_+}\mathcal T_sf=\sup\limits_{s>0}\mathcal T_s f.
 \qedhere
\]
\end{proof}

\subsection{Comparison with heat averages}\label{sub:compare-balls}

A direct comparison gives the factor $\sqrt{n+q+M}$ in \eqref{eq:mm-rough}. To remove this factor, we shall first restrict the radii as in Lemma~\ref{lem:mx-local} and then vary the center of the ball in the first $n$ coordinates.

Let $n,q,A$ and $\nu$ be as in \eqref{eq:mx-base}, with $n\ge1$. In this subsection put $N\triangleq n+q$. We use \eqref{eq:heat-prod} with $d=q$ and $m=N$, including the case $q=0$. Continue to denote ball averages by $D_r^\nu$ as in \eqref{eq:Dr}. For $s>0$ and $0\le f\in L^1(\nu)$, \eqref{eq:heat-prod} and Lemma~\ref{lem:heat-product} give
\begin{equation}\label{eq:mx-operators}
 \begin{aligned}
 Z_s(t)&\triangleq\int_{\mathbb R^{n+q}} e^{-\frac{|X-Y|^2}{2s}}\,\mathrm d\nu(Y)=(2\pi s)^{\frac{n}{2}}J_s(t),\\
 J_s(t)&=\prod\limits_{i=1}^q\sqrt{\frac{s}{A_i+s}}
 \exp\left(-\frac{1}{2}\sum\limits_{i=1}^q\frac{t_i^2}{A_i+s}\right),\\
 K_s(t,z)&=\frac{e^{-\frac{|t-z|^2}{2s}}}{J_s(t)},\qquad
 \mathcal T_s f(X)=\int_{\mathbb R^{n+q}} h_s(x-y)K_s(t,z) f(Y)\,\mathrm d\nu(Y).
 \end{aligned}
\end{equation}
For $s>0$, set
\begin{equation}\label{eq:saddle-notation}
 D_s(t)\triangleq\sum\limits_{i=1}^q\frac{s t_i^2}{(A_i+s)^2},\qquad
 R_s(t)\triangleq\sqrt{s\left(n+\sum\limits_{i=1}^q\frac{A_i}{A_i+s}+D_s(t)\right)} .
\end{equation}

\begin{lemma}\label{lem:saddle}
For fixed $t$, the map $s\mapsto R_s(t)$ is a strictly increasing bijection of $(0,\infty)$ onto itself. For every $s>0$,
\begin{equation}\label{eq:saddle}
 D_{R_s(t)}^\nu f(X)\le C\sqrt{N+D_s(t)}\,\mathcal T_s f(X).
\end{equation}
\end{lemma}

\begin{proof}
By \eqref{eq:saddle-notation},
\[
 \frac{\mathrm d R_s(t)^2}{\mathrm ds}
 =n+\sum\limits_{i=1}^q\frac{A_i^2}{(A_i+s)^2}
       +2\sum\limits_{i=1}^q\frac{s A_i t_i^2}{(A_i+s)^3}>0 .
\]
Since $n\ge1$, \eqref{eq:saddle-notation} gives $\lim\limits_{s\downarrow0}R_s(t)=0$ and $\lim\limits_{s\to\infty}R_s(t)=\infty$. To compare the two averages, we make the change of variables
\[
 U\triangleq\frac{y-x}{\sqrt{s}},\quad V_i\triangleq\frac{z_i-\lambda_i t_i}{\sqrt{s\lambda_i}},\quad
 \lambda_i\triangleq\frac{A_i}{A_i+s},\quad 1\le i\le q .
\]
Write $\xi\triangleq(U,V_1,\ldots,V_q)$ and denote the inverse map by $Y(\xi)$. For $1\le i\le q$, the identity
\[
 \frac{(t_i-z_i)^2}{s}+\frac{z_i^2}{A_i}
 =\frac{A_i+s}{s A_i}\left(z_i-\frac{A_it_i}{A_i+s}\right)^2+\frac{t_i^2}{A_i+s}
\]
and \eqref{eq:mx-operators} give
\begin{equation}\label{anew:normal}
 \begin{gathered}
 h_s(x-y)K_s(t,z)\,\mathrm d\nu(Y)=\mathrm d\gamma_N(\xi),\\
 Q(\xi)\triangleq\frac{|X-Y(\xi)|^2}{s}
 =\sum\limits_{j=1}^n U_j^2+\sum\limits_{i=1}^q(\sqrt{\lambda_i}V_i-c_i)^2,\qquad
 c_i\triangleq\frac{\sqrt{s}\,t_i}{A_i+s}.
 \end{gathered}
\end{equation}
In this proof the norms are taken with respect to $\gamma_N$. We have
\[
 m\triangleq\int_{\mathbb R^N} Q\,\mathrm d\gamma_N=\frac{R_s(t)^2}{s},\qquad
 \sigma^2\triangleq\|Q-m\|_2^2=2n+2\sum\limits_{i=1}^q\lambda_i^2+4\sum\limits_{i=1}^q\lambda_i c_i^2 .
\]
Indeed, $Q-m=\sum\limits_{j=1}^N W_j$, where each $W_j$ has the form $a(\xi_j^2-1)+b\xi_j$ with $a,b\in\mathbb R$. For every $k\ge1$, integration by parts gives $\int_{\mathbb R} v^{2k}\,\mathrm d\gamma_1(v)=(2k-1)\int_{\mathbb R} v^{2k-2}\,\mathrm d\gamma_1(v)$, and the integrals of odd powers vanish by symmetry. Thus
\[
 \|W_j\|_2^2=2a^2+b^2,\qquad
 \|W_j\|_4^4=60a^4+60a^2b^2+3b^4\le15\|W_j\|_2^4 .
\]
Since the $W_j$ depend on distinct coordinates and $\int_{\mathbb R^N} W_j\,\mathrm d\gamma_N=0$, expanding the fourth power and integrating in each coordinate gives
\[
 \|Q-m\|_4^4
 =\sum\limits_{j=1}^N\|W_j\|_4^4
 +6\sum\limits_{1\le j<k\le N}\|W_j\|_2^2\|W_k\|_2^2
 \le15\sigma^4 .
\]
Combining this with H\"older's inequality, we obtain
\[
 \sigma^2\le\|Q-m\|_1^{\frac{2}{3}}\|Q-m\|_4^{\frac{4}{3}},
 \qquad \|Q-m\|_1\ge\frac{\sigma}{\sqrt{15}}.
\]
Write $F(v)\triangleq\gamma_N\{Q\le v\}$ for $v\in\mathbb R$. Since $\int_{\mathbb R^N}(Q-m)\,\mathrm d\gamma_N=0$, the Cauchy--Schwarz inequality gives, for $\eta\in\{-1,1\}$,
\[
 \frac{\sigma}{2\sqrt{15}}\le\frac{\|Q-m\|_1}{2}
 =\int_{\mathbb R^N}(\eta(Q-m))_+\,\mathrm d\gamma_N
 \le\sigma\sqrt{\gamma_N\{\eta(Q-m)>0\}}.
\]
Since $\sigma>0$, this and the bound $\mathbf1_{\{Q>m+8\sigma\}}\le (Q-m)^2/(64\sigma^2)$ give
\[
 \frac{1}{60}\le F(m)\le\frac{59}{60},\qquad F(m+8\sigma)\ge\frac{63}{64}.
\]
For $a>0$, apply Pr\'ekopa's theorem \cite[Theorem 3.3]{SWlog} to the log-concave function
$e^{-\frac{|\xi|^2}{2}}\mathbf1_{\{Q(\xi)\le v\le a\}}$ and then let $a\uparrow\infty$ to see that $\log F$ is concave. Use the convention $\log0\triangleq-\infty$. Since $\frac{63}{64}>\frac{59}{60}$, the concavity of $\log F$ gives
\[
 \log F(m)-\log F(m-1)
 \ge\frac{\log F(m+8\sigma)-\log F(m)}{8\sigma}
 \ge\frac{c_0}{\sigma}
\]
for some absolute constant $c_0>0$. Thus
\[
 F(m)-F(m-1)\ge\frac{1-e^{-\frac{c_0}{\sigma}}}{60}
 \ge\frac{c_0}{60(\sigma+c_0)}.
\]
By \eqref{anew:normal}, fixing $(\xi_j)_{2\le j\le n+q}$ gives $\#\{\xi_1:Q(\xi)=m\}\le2$. Thus Fubini's theorem yields $\gamma_N\{Q=m\}=0$. Consequently,
\begin{equation}\label{eq:mx-denominator}
 \begin{aligned}
 \frac{\nu(B(X,R_s(t)))}{e^{\frac{m}{2}} Z_s(t)}
 &=\int_{\{Q\le m\}} e^{\frac{Q-m}{2}}\,\mathrm d\gamma_N\\
 &\ge e^{-\frac{1}{2}}(F(m)-F(m-1))\ge\frac{c}{1+\sigma}.
 \end{aligned}
\end{equation}
Combining this with \eqref{eq:mx-operators}, we obtain
\[
 D_{R_s(t)}^\nu f(X)
 =\frac{\int_{\{Q\le m\}}f(Y(\xi))e^{\frac{Q-m}{2}}\,\mathrm d\gamma_N(\xi)}
 {\int_{\{Q\le m\}}e^{\frac{Q-m}{2}}\,\mathrm d\gamma_N(\xi)}
 \le C(1+\sigma)\mathcal T_s f(X).
\]
Since $0<\lambda_i\le1$ and $\sum\limits_{i=1}^q c_i^2=D_s(t)$, we have $\sigma^2\le2N+4D_s(t)$. This proves \eqref{eq:saddle}.
\end{proof}

We next show that the radii corresponding to large values of $D_s(t)$ give an $L^1$ estimate. We first replace the supremum in $s$ by an integral. We shall then integrate in the center $X$ using \eqref{eq:ob-adj}.

\begin{lemma}\label{lem:highgrad}
Suppose that $M\ge1$ and $M(A)\le M$. There is an absolute constant $B_0$ such that, for every $B\ge B_0$, if we set
\begin{equation}\label{r7:angle-IB}
 T\triangleq B(M+\log(2+N)),\qquad \mathcal I_B(t)\triangleq\{s>0:D_s(t)\ge T\},
\end{equation}
then, with the convention $\sup\limits\varnothing\triangleq0$,
\begin{equation}\label{eq:saddle-high}
 \left\|\sup\limits_{s\in\mathcal I_B(t)}D_{R_s(t)}^\nu f(X)\right\|_{L^1(\nu)}
 \le C\|f\|_{L^1(\nu)} .
\end{equation}
\end{lemma}

\begin{proof}
Write $G(X,s)\triangleq D_{R_s(t)}^\nu f(X)$. Since $\nu$ is finite on bounded sets and $\nu(\partial B(X,r))=0$ for every $r>0$, the dominated convergence theorem gives continuity of $G$ in $(X,s)$ for $s>0$. Let $\operatorname{pr}_X$ denote projection onto the first factor. For $\lambda>0$,
\begin{equation}\label{r7:angle-projection}
 \left\{X:\sup\limits_{s\in\mathcal I_B(t)}G(X,s)>\lambda\right\}
 =\bigcup\limits_{l\ge1}\operatorname{pr}_X
 \left\{(X,s):\frac1l\le s\le l,\ D_s(t)\ge T,\ G(X,s)\ge\lambda+\frac1l\right\}.
\end{equation}
Each projection on the right is closed by continuity and compactness of $[1/l,l]$. Thus the supremum is Borel measurable.

Fix $s\in\mathcal I_B(t)$ and put $p=N+D_s(t)$. For $s\le v\le s(1+1/p)$, we have $v\le2s$. By \eqref{eq:saddle-notation} and \eqref{eq:mx-operators},
\[
 \frac12 D_s(t)\le D_v(t)\le2D_s(t),\qquad
 \partial_{\log v}\log Z_v(t)
 =\frac12\left(n+\sum\limits_{i=1}^q\frac{A_i}{A_i+v}+D_v(t)\right)\le p .
\]
Hence $Z_v(t)/Z_s(t)\le(1+1/p)^p\le e$. Since $f\ge0$, the quantity
\[
 Z_v(t)\mathcal T_v f(X)=\int_{\mathbb R^{n+q}} e^{-\frac{|X-Y|^2}{2v}}f(Y)\,\mathrm d\nu(Y)
\]
is nondecreasing in $v$. Consequently $\mathcal T_s f(X)\le e\mathcal T_v f(X)$ throughout this interval. There $N+D_v(t)\ge p/2$ and $D_v(t)\ge T/2$. Integrating with respect to $\mathrm dv/v$ and using $\log(1+1/p)\ge1/(2p)$, we obtain from \eqref{eq:saddle}
\begin{equation}\label{eq:saddle-integral}
 \sup\limits_{s\in\mathcal I_B(t)}G(X,s)
 \le C\int_0^\infty\mathbf1_{\{D_v(t)\ge T/2\}}
 (N+D_v(t))^{\frac32}\mathcal T_v f(X)\,\frac{\mathrm dv}{v}.
\end{equation}

Recall $P_v(A)$ from \eqref{eq:pressure} and $c_v,c_{v,i},d_i(v)$ from Lemma~\ref{lem:heat-product} with $I=[q]$. For $v>0$ and every nonnegative Borel function $\varphi$ on $\mathbb R^q$, \eqref{eq:ob-adj} gives
\begin{equation}\label{eq:ma-path}
 \begin{aligned}
 \int_{\mathbb R^q}\varphi(t)K_v(t,z)\,\mathrm d\gamma_A(t)&=m_v(z)\int_{\mathbb R^q}\varphi(t_v)\,\mathrm d\gamma_q(g),\\
 t_v&\triangleq c_v z+\sqrt{v c_v}\,g,\\
 m_v(z)&\triangleq P_v(A)\exp\left(-\frac{\langle(I_q-c_v)z,z\rangle}{2v}\right).
 \end{aligned}
\end{equation}
Put $a_i(v)\triangleq\min\{A_i/v,v/A_i\}$ and $V_v\triangleq\sum\limits_{i=1}^q a_i(v)$. Since $v A_i/d_i(v)\le a_i(v)$ and $d_i(v)\le(A_i+v)^2$, \eqref{eq:sumAM} and \eqref{eq:pressure} give
\begin{equation}\label{r7:angle-pressure}
 \begin{aligned}
 \log P_v(A)&=\frac12\sum\limits_{i=1}^q\log\left(1+\frac{vA_i}{d_i(v)}\right)
 \le\frac12 V_v\le2M,\\
 \frac{\langle(I_q-c_v)z,z\rangle}{v}
 &=\sum\limits_{i=1}^q\frac{v z_i^2}{d_i(v)}\ge D_v(z),\qquad
 m_v(z)\le e^{2M-D_v(z)/2}.
 \end{aligned}
\end{equation}

For $D=D_v(z)$, \eqref{eq:ma-path} and $(a+b)^2\le2a^2+2b^2$ give
\[
 D_v(t_v)\le2D+2W,\qquad
 W\triangleq\sum\limits_{i=1}^q w_i g_i^2,\qquad
 w_i\triangleq\frac{v^2 c_{v,i}}{(A_i+v)^2}\le a_i(v).
\]
Here we used $c_{v,i}\le\min\{1,A_i/v\}$. Since $0\le w_i\le1$ and $-\log(1-u)\le2u$ for $0\le u\le1/4$, Gaussian integration gives
\[
 \int_{\mathbb R^q} e^{W/8}\,\mathrm d\gamma_q(g)=\prod\limits_{i=1}^q(1-w_i/4)^{-1/2}\le e^{V_v/4}.
\]
It follows from $e^u-1\le u e^u$ for $u\ge0$ and \eqref{r7:angle-pressure} that
\begin{align*}
 m_v(z)\int_{\mathbb R^q}\big(e^{D_v(t_v)/16}-1\big)\,\mathrm d\gamma_q(g)
 &\le e^{2M-D/2}\big(e^{D/8+V_v/4}-1\big)\\
 &\le e^{3M}\big(D e^{-D/4}+V_v\big).
\end{align*}
For $T\ge2$ and $u\ge T/2$, we have
\[
 (N+u)^{\frac32}\le C N^{\frac32}e^{u/32}
 \le C N^{\frac32}e^{-T/64}\big(e^{u/16}-1\big),
\]
since $N\ge1$, $u/32\ge T/64$ and $1-e^{-u/16}\ge1-e^{-1/16}$. The subtraction of $1$ allows us to integrate the preceding bound over all $v>0$. Indeed,
\[
 \int_0^\infty V_v\,\frac{\mathrm dv}{v}=2q,\qquad
 \int_0^\infty D_v(z)e^{-D_v(z)/4}\,\frac{\mathrm dv}{v}\le Cq .
\]
The first equality follows by splitting the integral of each $a_i(v)$ at $v=A_i$. To see the second inequality, put $u_i(v)=(z_i^2/A_i)a_i(v)$. Then
\[
 \frac{u_i(v)}4\le\frac{vz_i^2}{(A_i+v)^2}\le u_i(v),\qquad
 D_v(z)e^{-D_v(z)/4}\le\sum\limits_{i=1}^q u_i(v)e^{-u_i(v)/16}.
\]
When $z_i\ne0$, the substitution $u=u_i(v)$ on $(0,A_i)$ and $(A_i,\infty)$ gives
\[
 \int_0^\infty u_i(v)e^{-u_i(v)/16}\,\frac{\mathrm dv}{v}
 =2\int_0^{z_i^2/A_i}e^{-u/16}\,\mathrm du\le32.
\]
For $z_i=0$ the integral vanishes.

Finally, by \eqref{eq:saddle-integral}, \eqref{eq:mx-operators}, \eqref{eq:ma-path} and Tonelli's theorem, the left-hand side of \eqref{eq:saddle-high} is at most
\begin{align*}
 &C N^{\frac32}e^{-T/64}\int_{\mathbb R^{n+q}} f(Y)
 \int_0^\infty m_v(z)\int_{\mathbb R^q}\big(e^{D_v(t_v)/16}-1\big)\,\mathrm d\gamma_q(g)\,\frac{\mathrm dv}{v}\,\mathrm d\nu(Y)\\
 &\quad\le C N^{\frac32}q e^{3M-T/64}\|f\|_{L^1(\nu)} .
\end{align*}
Taking $B_0=256$ gives $3M-T/64\le-M-4\log(2+N)$ for $B\ge B_0$. Since $q\le N$, this proves \eqref{eq:saddle-high}.
\end{proof}

\subsection{Estimates on the sphere}\label{sub:sphere}

For $k\in\mathbb N_0$ and $n\in\mathbb N$, let $\mathcal H^k$ denote $k$-dimensional Hausdorff measure, and set
\begin{equation}\label{r7:heat-sphere}
 S^k\triangleq\{p\in\mathbb R^{k+1}:|p|=1\},\quad
 v_n\triangleq |B_{\mathbb R^n}(0,1)|,\quad
 \sigma_{n-1}\triangleq\frac{\mathcal H^{n-1}|_{S^{n-1}}}{\mathcal H^{n-1}(S^{n-1})}.
\end{equation}
\begin{lemma}\label{lem:g-sphere}
For $t\in[-1,1]$, set $L(t)\triangleq \cosh(10\sqrt n\,t)$. There is an absolute constant $A$ such that, for every $H\ge1$ and $\varepsilon>0$, one can choose $D,n_0\in\mathbb N$ with the following property.
Let $n,q\in\mathbb Z$, $n\ge n_0$, $(q+1)\log n\le\sqrt n$, and $q\ge0$. Let $\nu$ be a positive measure on $S^{n+q}$ with $\nu(S^{n+q})\le1$, and let $F_0\subset S^{n+q}$ be measurable with $\nu(F_0)\ge\varepsilon$. Suppose that for every $p\in F_0$ there is a $d\in[\frac{D}{\sqrt n},1)$ such that, for every $u>0$,
\begin{equation}\label{eq:g-cap}
 \nu\{p':|p'-dp|\le u\}\le
 H e^{d\sqrt n}\left(u^2+\frac{d(1-d)}{\sqrt n}\right)^{\frac{n}{2}}.
\end{equation}
Then there is a Borel set $E\subset S^{n+q}$ with $\nu(E)>0$ such that $\rho\triangleq \frac{\nu|_E}{\nu(E)}$ satisfies
\[
 \iint_{E^2} L(\langle p,p'\rangle)\,\mathrm d\rho(p)\,\mathrm d\rho(p')\le A .
\]
\end{lemma}

\begin{proof}
Take $D\triangleq \lceil\max\limits\{20,\log(\frac{H}{\varepsilon})\}\rceil$ and $n_0\triangleq 4D^2$. For each integer $j\ge D$, set
\begin{align*}
 I_j&\triangleq \big[\frac{j}{\sqrt n},\frac{j+1}{\sqrt n}\big)\cap(0,1),\\
 \mathscr C&\triangleq \bigcap\limits_{u\in\mathbb Q_+}\left\{(p,d)\in S^{n+q}\times(0,1):
 \nu(B(dp,u))\le H e^{d\sqrt n}\Big(u^2+\frac{d(1-d)}{\sqrt n}\Big)^{\frac{n}{2}}\right\},\\
 E_j&\triangleq \{p\in S^{n+q}:\text{there is }d\in I_j\text{ such that }(p,d)\in\mathscr C\}.
\end{align*}
If $(p_k,d_k)_{k\ge1}\subset\mathscr C$ and $(p_k,d_k)\to(p,d)\in S^{n+q}\times(0,1)$, then, for $u\in\mathbb Q_+$, Fatou's lemma gives
\[
 \nu(B(dp,u))\le\liminf\limits_{k\to\infty}\nu(B(d_kp_k,u))
 \le H e^{d\sqrt n}\Big(u^2+\frac{d(1-d)}{\sqrt n}\Big)^{\frac{n}{2}}.
\]
Thus $\mathscr C$ is relatively closed. For $u>0$, the identities
\[
 I_j=\bigcup\limits_{k\ge2}
 \Big[\frac{j}{\sqrt n},\min\limits\Big\{\frac{j+1}{\sqrt n},1\Big\}-\frac{1}{k}\Big],
 \quad
 \overline B(dp,u)=\bigcap\limits_{\substack{v\in\mathbb Q_+\\v>u}}B(dp,v)
\]
show that $E_j$ is $\sigma$-compact and that $(p,d)\in\mathscr C$ is equivalent to \eqref{eq:g-cap}. Hence $F_0\subset\bigcup\limits_{j\ge D}E_j$, and therefore
\[
 \sum\limits_{j\ge D}\nu(E_j)\ge\varepsilon>\sum\limits_{j\ge D}\frac{\varepsilon}{j^2}.
\]
We can therefore choose $j\ge D$ such that $\nu(E_j)\ge\frac{\varepsilon}{j^2}$. Take $E=E_j$, and set $a\triangleq \frac{j-1}{\sqrt n}$ and $\theta\triangleq 1-a^2$. By \eqref{eq:heatkernel}, on $\mathbb R^{n+q+1}$ we have
\[
 M_v(t)\triangleq \mathcal K_v(\sqrt n\,p,\sqrt n\,p')
 =(1-v^2)^{-\frac{n+q+1}{2}}\exp\left(\frac{nv(t-v)}{1-v^2}\right),
 \quad t=\langle p,p'\rangle,\quad 0<v<1 .
\]
Set $\mathcal E_v\triangleq \iint_{E^2} M_v(\langle p,p'\rangle)\,\mathrm d\rho(p)\,\mathrm d\rho(p')$.

Fix $p\in E_j$ and $d\in I_j$ such that $(p,d)\in\mathscr C$. Set $r\triangleq d-a$ and $\delta\triangleq \frac{d(1-d)}{\sqrt n}$. By \eqref{eq:g-cap} and $|p'-dp|^2=1+d^2-2d\langle p,p'\rangle$, we obtain
\[
 F_p(t)\triangleq \nu\{p':\langle p,p'\rangle\ge t\}
 \le H e^{d\sqrt n}\big(\theta+r^2+\delta-2d(t-a)\big)^{\frac{n}{2}},\qquad 0\le t\le1 .
\]
Using $\log x\le\log(1+r)+\frac{x-1-r}{1+r}$ and
$\frac{d}{1+r}-a=\frac{r(1-a)}{1+r}$, we obtain
\begin{align*}
 &M_a(t)F_p(t)\\
 &\quad\le H\theta^{-\frac{q+1}{2}}\exp\left(d\sqrt n-\frac{nr(t-a)}{(1+a)(1+r)}
 +\frac{n}{2}\left[\log(1+r)-\frac{r}{1+r}+\frac{r^2+\delta}{(1+r)\theta}\right]\right).
\end{align*}
Since $\frac{1}{\sqrt n}\le r\le \frac{2}{\sqrt n}$ and $1-a\ge\frac{1}{\sqrt n}$, we have
\begin{align*}
 \frac{r}{(1+a)(1+r)}&\asymp n^{-\frac{1}{2}},\qquad
 \theta^{-1}\le (1-a)^{-1}\le1+a\sqrt n=j,\\
 n\left(\log(1+r)-\frac{r}{1+r}\right)&\le nr^2\le4,\qquad
 \frac{n(r^2+\delta)}{\theta}\le4j+d\sqrt n\le6j .
\end{align*}
Since $(q+1)\log n\le\sqrt n$,
\[
 (q+1)\log(\theta^{-1})
 \le
 \begin{cases}
  2(q+1)a^2\le 2j,&a\le\frac{1}{2},\\
  \frac{(q+1)\log n}{2}\le j,&a>\frac{1}{2} .
 \end{cases}
\]
Thus
\[
 M_a(t)F_p(t)\le H e^{Cj-c\sqrt n\,t},\qquad
 \log M_a(0)=-\frac{n+q+1}{2}\log\theta-\frac{na^2}{\theta}
 \le-\frac{q+1}{2}\log\theta\le Cj.
\]
By $M_a'(t)=\frac{na}{\theta}M_a(t)$ and Tonelli's theorem,
\begin{align*}
 \int_{S^{n+q}} M_a(\langle p,p'\rangle)\,\mathrm d\nu(p')
 &\le M_a(0)+\frac{na}{\theta}\int_0^1 M_a(t)F_p(t)\,\mathrm dt\\
 &\le e^{Cj}\left(1+\frac{CHa\sqrt n}{\theta}\right)\le CH j^2 e^{Cj}.
\end{align*}
Hence, since $j\ge D$ and $\nu(E_j)\ge\frac{\varepsilon}{j^2}$,
\begin{equation}\label{eq:g-energy}
 \log\mathcal E_a\le Cj+\log(\frac{CHj^4}{\varepsilon})\le C'a\sqrt n .
\end{equation}
Take $0<\tau<1$ and $F\triangleq \int_{E} \mathcal K_{\sqrt a}(\cdot,\sqrt n\,p)\,\mathrm d\rho(p)$. By \eqref{r7:h-kernel} in dimension $n+q+1$, the norms with respect to $\gamma_{n+q+1}$ satisfy
\[
 \|F\|_1=1,\quad\|F\|_2^2=\mathcal E_a,\quad
 \|Q_{\sqrt\tau}F\|_2^2=\mathcal E_{a\tau}.
\]
Apply \cite[Theorem 5.1(i)]{LMP} with exponents $1+\tau$ and $2$ and time $-\frac{1}{2}\log\tau$, and then use H\"older's inequality, to obtain
\begin{equation}\label{eq:g-contract}
 \mathcal E_{a\tau}\le\|F\|_{1+\tau}^2
 \le\|F\|_1^{\frac{2(1-\tau)}{1+\tau}}
       \|F\|_2^{\frac{4\tau}{1+\tau}}=\mathcal E_a^{\frac{2\tau}{1+\tau}}.
\end{equation}
Choose $0<b<1$ such that $\frac{b}{1-b^2}=\frac{10}{\sqrt n}$. Since $b<\frac{10}{\sqrt n}<a$, taking $\tau=\frac{b}{a}$ in \eqref{eq:g-contract} and using \eqref{eq:g-energy} gives
\[
 \log\mathcal E_b\le \frac{2b}{a+b}C'a\sqrt n\le20C'.
\]
Moreover, since $\frac{n+q+1}{2}\log(1-b^2)+10b\sqrt n\le-\frac{nb^2}{2}+10b\sqrt n\le50$,
\[
 e^{10\sqrt n\,t}=(1-b^2)^{\frac{n+q+1}{2}}e^{10b\sqrt n}M_b(t)\le e^{50}M_b(t).
\]
For $k\in\mathbb N$, the identity
\[
 \iint_{E^2}\langle p,p'\rangle^k\,\mathrm d\rho(p)\,\mathrm d\rho(p')
 =\left|\int_{E} p^{\otimes k}\,\mathrm d\rho(p)\right|^2\ge0
\]
gives
\[
 \iint_{E^2} \sinh(10\sqrt n\,\langle p,p'\rangle)\,\mathrm d\rho(p)\,\mathrm d\rho(p')
 =\sum\limits_{j=0}^\infty\frac{(10\sqrt n)^{2j+1}}{(2j+1)!}
 \left|\int_{E} p^{\otimes(2j+1)}\,\mathrm d\rho(p)\right|^2\ge0 .
\]
Hence
\[
 \iint_{E^2} L(\langle p,p'\rangle)\,\mathrm d\rho(p)\,\mathrm d\rho(p')
 \le \iint_{E^2} e^{10\sqrt n\,\langle p,p'\rangle}\,\mathrm d\rho(p)\,\mathrm d\rho(p')
 \le e^{50+20C'} .
 \qedhere
\]
\end{proof}

\begin{lemma}\label{lem:g-aux}
Let $r,R>0$, $z\in\mathbb R^n$, $|z|=R$, and $u\triangleq n\log(\frac{R}{r})$. For fixed $A>0$, if $|u|\le A\sqrt n$, then
\begin{equation}\label{eq:g-stir}
 v_nR^n h_{\frac{r^2}{n}}(z)=v_n\Big(\frac{n}{2\pi e}\Big)^{\frac{n}{2}}
       e^{u-\frac{n}{2}(e^{\frac{2u}{n}}-1)}\asymp_A n^{-\frac{1}{2}}.
\end{equation}
Let $n\ge2$ and $(\lambda,\delta_n)\in\{(\gamma_n,1),(\sigma_{n-1},\frac{1}{\sqrt n})\}$. For every Borel set $F$ satisfying $\lambda(F)\ge n^{-40}$, we have
\begin{equation}\label{eq:g-conc}
 \lambda\{z:\operatorname{dist}(z,F)>C\delta_n\sqrt{\log n}\}\le n^{-40}.
\end{equation}
For the kernel $\mathcal K_d$ in \eqref{eq:heatkernel}, given $0<d<1$ and $x,y,E_x,E_y\in\mathbb R^n$, we have
\begin{equation}\label{eq:g-mehler}
\begin{aligned}
 &\sqrt{\mathcal K_d(x+\frac{E_x}{d},y)\mathcal K_d(y+\frac{E_y}{d},x)}\\
 &\quad=\mathcal K_d(x+\frac{E_x}{2d},y+\frac{E_y}{2d})\exp\left(
 -\frac{|E_x|^2+|E_y|^2+\frac{2\langle E_x,E_y\rangle}{d}}{8(1-d^2)}
 \right),
\end{aligned}
\end{equation}
and, for every positive measure $\rho$ on $\mathbb R^n$ of mass one,
\begin{equation}\label{eq:g-energy-lower}
 \iint_{(\mathbb R^n)^2} \mathcal K_d(x',y')\,\mathrm d\rho(x')\,\mathrm d\rho(y')\ge1 .
\end{equation}
Let $m\in\mathbb N$, and let $(E_i)_{i=1}^m$ be pairwise disjoint measurable subsets of $\mathbb R^n$ with $|E_i|<\infty$.
For $(\lambda_i)_{i=1}^m\in[0,\infty)^m$,
\begin{equation}\label{eq:g-density}
 \left\|\sum\limits_{i=1}^m H_{\lambda_i}\mathbf1_{E_i}\right\|_2\le2\left(\sum\limits_{i=1}^m|E_i|\right)^{\frac{1}{2}} .
\end{equation}
\end{lemma}
\begin{proof}
When $|u|\le A\sqrt n$, Stirling's formula \cite[Equation 5.11.3]{DLMF} gives
\[
 \frac{\pi^{\frac{n}{2}}}{\Gamma(1+\frac{n}{2})}\Big(\frac{n}{2\pi e}\Big)^{\frac{n}{2}}\asymp n^{-\frac{1}{2}},\qquad
 0\le\frac{n}{2}(e^{\frac{2u}{n}}-1)-u\le\frac{u^2}{n}e^{\frac{2|u|}{n}}\le A^2 e^{2A}.
\]
This proves \eqref{eq:g-stir}. Let $c>0$ denote the absolute constant in \cite[Theorems 5.1.4 and 5.2.2]{Vershynin2018}. Taking $\varphi\triangleq \operatorname{dist}(\cdot,F)$, $\bar\varphi\triangleq\int_{\operatorname{supp}\lambda}\varphi\,\mathrm d\lambda$ and $t\triangleq \delta_n\sqrt{\frac{42\log n}{c}}$, we obtain
\[
 \lambda\{|\varphi-\bar\varphi|\ge t\}
 \le2e^{-\frac{ct^2}{\delta_n^2}}=2n^{-42}<\lambda(F).
\]
Since $\varphi$ vanishes on $F$, we have $\bar\varphi<t$. Thus $\lambda\{\varphi>2t\}\le 2n^{-42}\le n^{-40}$, which proves \eqref{eq:g-conc}.
Expanding the exponents in \eqref{eq:heatkernel}, all terms involving $x$ or $y$ cancel, yielding
\begin{align*}
 &8(1-d^2)\log\frac{\sqrt{\mathcal K_d(x+\frac{E_x}{d},y)\mathcal K_d(y+\frac{E_y}{d},x)}}{\mathcal K_d(x+\frac{E_x}{2d},y+\frac{E_y}{2d})}\\
 &\quad=-|E_x|^2-|E_y|^2-\frac{2\langle E_x,E_y\rangle}{d}.
\end{align*}
This gives \eqref{eq:g-mehler}.
By the symmetry and semigroup property of $\mathcal K_d$ in \eqref{r7:h-kernel} and Jensen's inequality,
\[
 \iint_{(\mathbb R^n)^2} \mathcal K_d(x',y')\,\mathrm d\rho(x')\,\mathrm d\rho(y')
 =\int_{\mathbb R^n}\left(\int_{\mathbb R^n} \mathcal K_{\sqrt d}(x',z)\,\mathrm d\rho(x')\right)^2\,\mathrm d\gamma_n(z)\ge1 .
\]
For $0\le h\in C_c(\mathbb R^n)$, we have $\lim\limits_{t\downarrow0}H_th=h$. By \cite[Chapter III, Section 3, p.~73]{Stein1970} and \cite[Theorem 2.1, with $p=2$]{CHMNW2026},
\begin{align*}
 &\int_{\mathbb R^n} h\sum\limits_{i=1}^m H_{\lambda_i}\mathbf1_{E_i}\,\mathrm dx
 =\sum\limits_{i=1}^m\int_{E_i}H_{\lambda_i}h\,\mathrm dx
 \le\int_{\bigcup\limits_{i=1}^m E_i}\sup\limits_{t>0} H_t h\,\mathrm dx\\
 &\quad\le\left(\sum\limits_{i=1}^m|E_i|\right)^{\frac{1}{2}}
 \left\|\sup\limits_{t>0}H_th\right\|_{L^2(\mathbb R^n)}
 \le 2\left(\sum\limits_{i=1}^m|E_i|\right)^{\frac{1}{2}}\|h\|_2 .
\end{align*}
The self-duality of $L^2(\mathbb R^n)$ and the density of $C_c(\mathbb R^n)$ in $L^2(\mathbb R^n)$ \cite[Theorems 4.11 and 4.12]{Brezis2011} give \eqref{eq:g-density}.
\end{proof}

\begin{lemma}\label{lem:g-anti}
Let $m,n\in\mathbb N$, $1\le s\le n^{\frac{1}{4}}$, and $A>0$, and let $\tau$ be a positive Borel measure on $\mathbb R^m$ of mass one. Given a Borel map $(q,a):\mathbb R^m\to S^{n-1}\times\mathbb R$, set $C_A\triangleq e^{20}(1+32A)$. Then there are an integer $0\le N\le n^{16}$ and $(v_i)_{i=1}^N\subset S^{n-1}$ such that
\begin{gather*}
 \tau'\triangleq \tau\big|_{\{y:\inf\limits_{1\le i\le N}|q(y)-v_i|\ge\frac{1}{8}\}},\\
 \gamma_n\left\{g:\tau'\{y:|\langle g,q(y)\rangle-a(y)|\le\frac{A}{s}\}>\frac{C_A}{s}\right\}\le n^{-40}.
\end{gather*}
\end{lemma}
\begin{proof}
When $n=1$, take $N=0$. Suppose that $n\ge2$, and set $k\triangleq \lceil2\log n\rceil$ and $\delta\triangleq \frac{1}{32}$. Fix a finite $\delta$-net $(w_i)_{i=1}^r$ of $S^{n-1}$. For $1\le i\le r$, set
\[
 F_i\triangleq \{y:|q(y)-w_i|<\frac{1}{8}\},\quad \tau_0\triangleq \tau,\quad
 \tau_i\triangleq \begin{cases}\tau_{i-1}|_{F_i^c},&\tau_{i-1}(F_i)>n^{-16},\\
 \tau_{i-1},&\tau_{i-1}(F_i)\le n^{-16}.
 \end{cases}
\]
For $1\le i\le r$ and a Borel set $D\subset\mathbb R^m$, we have
\[
 \tau_i(D)=\tau_{i-1}(D)
 -\mathbf1_{\{\tau_{i-1}(F_i)>n^{-16}\}}\tau_{i-1}(D\cap F_i).
\]
Thus, if $(q,a)$ depends in a jointly Borel way on a parameter and $\tau$ is a Borel kernel of mass one, then each $\tau_i$ is a Borel kernel. Let $(v_1,\ldots,v_N)$ be the subsequence of $(w_i)$ for which $\tau_{i-1}(F_i)>n^{-16}$. Then
\[
 Nn^{-16}\le 1-\tau_r(\mathbb R^m),\quad \tau'=\tau_r,\quad \max\limits_{1\le i\le r}\tau'(F_i)\le n^{-16}.
\]
Let $P_V$ denote the orthogonal projection onto a subspace $V$ with $1\le\dim V\le k$. By \cite[Corollary 4.2.13]{Vershynin2018}, choose a $\delta$-net $\mathcal N$ of $V\cap S^{n-1}$ such that $\#\mathcal N\le65^{\dim V}$. For each $w\in\mathcal N$, choose $1\le i(w)\le r$ with $|w-w_{i(w)}|\le\delta$. If $\operatorname{dist}(q(y),V)<\delta$, then
\[
 \Big|q(y)-\frac{P_Vq(y)}{|P_Vq(y)|}\Big|<2\delta.
\]
The choice of $\mathcal N$ and the triangle inequality give $\min\limits_{w\in\mathcal N}|q(y)-w_{i(w)}|<4\delta=\frac{1}{8}$. Since $k\le3\log n$ and $3\log65<13$, we obtain
\[
 \tau'\{\operatorname{dist}(q,V)<\delta\}
 \le\sum\limits_{w\in\mathcal N}\tau'(F_{i(w)})\le 65^k n^{-16}\le n^{-3}.
\]
For $y\in\mathbb R^m$ and $g\in\mathbb R^n$, set
\[
 A_y\triangleq \{g:|\langle g,q(y)\rangle-a(y)|\le \tfrac{A}{s}\},\qquad
 X(g)\triangleq \int_{\mathbb R^m}\mathbf1_{A_y}(g)\,\mathrm d\tau'(y).
\]
Fix $1\le l\le k$ and $y_1,\ldots,y_{l-1}\in\mathbb R^m$. Put $V\triangleq\operatorname{span}\{q(y_i):1\le i<l\}$ and write $g=u+w$ with $u\in V$ and $w\in V^\perp$. In these coordinates $\gamma_n=\gamma_V\otimes\gamma_{V^\perp}$, where the factors are the standard Gaussian measures on the respective subspaces, with unit mass at zero in dimension zero.

Fix $u\in V$. If $d\triangleq\operatorname{dist}(q(y),V)\ge\delta$, the condition $u+w\in A_y$ restricts the coordinate of $w$ along $P_{V^\perp}q(y)/d$ to an interval of length $2A/(sd)$. Since the density of $\gamma_1$ is bounded by $1/\sqrt{2\pi}$, the estimate for $\tau'\{d<\delta\}$ gives
\begin{equation}\label{r7:h-slice}
 \begin{aligned}
 \int_{V^\perp} X(u+w)\,\mathrm d\gamma_{V^\perp}(w)
 &=\int_{\mathbb R^m}\gamma_{V^\perp}\{w:u+w\in A_y\}\,\mathrm d\tau'(y)\\
 &\le n^{-3}+\frac{64A}{s\sqrt{2\pi}}
 \le\frac{1+32A}{s}.
 \end{aligned}
\end{equation}
When $l=1$, we have $V=\{0\}$ and $d=1$, so \eqref{r7:h-slice} still holds. Membership in $D\triangleq\bigcap\limits_{1\le i<l}A_{y_i}$ depends only on $u$. Taking $D=\mathbb R^n$ for $l=1$ and integrating in $u$, we obtain
\[
 \int_D X\,\mathrm d\gamma_n\le\frac{1+32A}{s}\,\gamma_n(D).
\]
Integrating in $y_1,\ldots,y_{l-1}$ with respect to $(\tau')^{\otimes(l-1)}$ and using Fubini's theorem, we obtain
\begin{align*}
 \int_{\mathbb R^n} X^l\,\mathrm d\gamma_n
 &\le\frac{1+32A}{s}\int_{\mathbb R^n} X^{l-1}\,\mathrm d\gamma_n,\\
 \gamma_n\{X>\frac{C_A}{s}\}
 &\le \left(\frac{s}{C_A}\right)^k\int_{\mathbb R^n} X^k\,\mathrm d\gamma_n
 \le e^{-20k}\le n^{-40}.
 \qedhere
\end{align*}
\end{proof}

\subsection{Volumes and directions}\label{sub:directions}

From now on, fix $B\ge1$ and assume \eqref{eq:mx-spectral}. Recall \eqref{eq:mx-base}, \eqref{eq:mx-operators} and \eqref{eq:saddle-notation}.
Recall $v_n$ from \eqref{r7:heat-sphere}. In what follows, $s$ denotes the parameter $r^2/n$ corresponding to a radius $r>0$. For $0\le f\in L^1(\nu)$, write
\begin{equation}\label{eq:mx-size}
 \mu\triangleq f\nu,\qquad m\triangleq\int_{\mathbb R^{n+q}} f\,\mathrm d\nu,\qquad
 N_r(t)\triangleq v_n r^n J_s(t),\qquad
 p_x(y)\triangleq\frac{y-x}{|y-x|},\quad y\ne x .
\end{equation}
Set $p_x(x)\triangleq(1,0,\ldots,0)\in\mathbb R^n$. By \eqref{eq:mx-spectral}, for sufficiently large $n$,
\begin{equation}\label{eq:ma-small}
 \Xi\log n\le n^{\frac{1}{10}}(\log n)^2=o(\sqrt n),\qquad
 \frac{\Xi^2}{n}=o(1),\qquad(q+1)\log n\le\sqrt n.
\end{equation}
\begin{lemma}\label{lem:mx-volume}
Suppose that \eqref{eq:mx-spectral} holds. For sufficiently large $n$, $X\in\mathbb R^{n+q},\ r>0$, we have
\begin{equation}\label{eq:ma-volume}
 \begin{aligned}
 \nu(B(X,r))&\le N_r(t),\qquad
 \partial_{\log s}\log J_s(t)
 =\frac{1}{2}\left(\sum\limits_{i=1}^q\frac{A_i}{A_i+s}+D_s(t)\right),\\
 \nu(B(X,r))&\ge\frac{1}{4}N_r(t)\qquad\text{when }D_s(t)\le B(M+\log n)\text{ holds} .
 \end{aligned}
\end{equation}
For all $s,v>0$ and $t,t'\in\mathbb R^q$, we have
\begin{equation}\label{eq:ma-D}
 \begin{aligned}
 D_v(t)&\le\max\limits(\frac{v}{s},\frac{s}{v})D_s(t),\\
 |\sqrt{D_s(t')}-\sqrt{D_s(t)}|&\le \frac{|t'-t|}{\sqrt s},\\
 |\log J_s(t')-\log J_s(t)|
 &\le\frac{\sqrt{D_s(t')}+\sqrt{D_s(t)}}{2\sqrt s}|t'-t| .
 \end{aligned}
\end{equation}
\end{lemma}
\begin{proof}
Write $U\triangleq\frac{|t-z|^2}{s}$. By Fubini's theorem,
\[
 \frac{\nu(B(X,r))}{v_n r^n}=\int_{\mathbb R^q}(1-\frac{U}{n})_+^{\frac{n}{2}}\,\mathrm d\gamma_A(z)
 \le\int_{\mathbb R^q} e^{-\frac{U}{2}}\,\mathrm d\gamma_A(z)=J_s(t).
\]
When $D_s(t)\le B(M+\log n)$, \eqref{anew:normal} gives
\[
 \int_{\mathbb R^q} U K_s(t,z)\,\mathrm d\gamma_A(z)=\sum\limits_{i=1}^q\frac{A_i}{A_i+s}+D_s(t)
 \le q+B(M+\log n)\le 3B\Xi .
\]
Integrating $\mathbf1_{\{U>6B\Xi\}}\le U/(6B\Xi)$ against $K_s(t,z)\,\mathrm d\gamma_A(z)$ gives $\int_{\{U\le6B\Xi\}}K_s(t,z)\,\mathrm d\gamma_A(z)\ge\frac{1}{2}$.
On $U\le6B\Xi$, \eqref{eq:ma-small} gives
\[
 \frac{n}{2}\log\left(1-\frac{U}{n}\right)\ge-\frac{U}{2}-\frac{U^2}{n}\ge-\frac{U}{2}-\log 2 .
\]
Therefore
\[
 \frac{\nu(B(X,r))}{N_r(t)}
 \ge\frac{1}{2}\int_{\{U\le6B\Xi\}}K_s(t,z)\,\mathrm d\gamma_A(z)\ge\frac{1}{4}.
\]
By \eqref{eq:mx-operators},
\[
 2s\partial_s\log J_s(t)=\sum\limits_{i=1}^q
 \left(1-\frac{s}{A_i+s}+\frac{s t_i^2}{(A_i+s)^2}\right)
 =\sum\limits_{i=1}^q\frac{A_i}{A_i+s}+D_s(t).
\]
If $q=0$, then $J_s=1$ and $D_s=0$. If $q\ge1$, write $E_s\triangleq\operatorname{diag}\bigl(\frac{\sqrt s}{A_i+s}\bigr)_{i=1}^q$. Then
\begin{align*}
 D_s(t)&=|E_st|^2,\qquad \|E_s\|\le s^{-\frac{1}{2}},\\
 \|E_v E_s^{-1}\|^2
 &=\max\limits_{1\le i\le q}\frac{v(A_i+s)^2}{s(A_i+v)^2}
 \le \max\limits\left\{\frac{v}{s},\frac{s}{v}\right\},\\
 |\sqrt{D_s(t')}-\sqrt{D_s(t)}|&\le |E_s(t'-t)|\le\frac{|t'-t|}{\sqrt{s}},\\
 \left|\log\frac{J_s(t')}{J_s(t)}\right|
 &=\frac{|\langle E_s(t'+t),t'-t\rangle|}{2\sqrt s}
 \le\frac{(|E_st'|+|E_st|)|t'-t|}{2\sqrt s}.
\end{align*}
\end{proof}

For $Y\ne X$, write
\begin{equation}\label{eq:mx-logdist}
 R\triangleq|X-Y|,\qquad u_{x,t;r}(Y)\triangleq n\log\frac{R}{r},\qquad
 \mathrm d\Lambda_{x,t}(Y)\triangleq\frac{\mathrm d\mu(Y)}{N_R(t)} .
\end{equation}
Use the conventions $u_{x,t;r}(X)\triangleq-\infty$ and $\Lambda_{x,t}(\{X\})\triangleq0$. In what follows, write $u$ for $u_{x,t;r}(Y)$ when the parameters are clear. Recall $P(A)$ from \eqref{eq:pressure}.

\begin{lemma}\label{lem:ma-fubini}
Suppose that \eqref{eq:mx-spectral} holds. For sufficiently large $n$, $r,L_0>0$, $B_1\ge C(B,L_0)$, and any interval $I\subset\mathbb R$,
\begin{equation}\label{r7:angle-fubini}
 \begin{aligned}
 \int_{\mathbb R^{n+q}} \Lambda_{x,t}\{u_{x,t;r}\in I\}\,\mathrm d\nu(X)&\le eP(A)m|I|,\\
 \int_{\mathbb R^{n+q}} \Lambda_{x,t}\left\{u_{x,t;r}\in I,\ |t-z|^2>B_1\frac{R^2}{n}\Xi\right\}\,\mathrm d\nu(X)&\le n^{-L_0M}m|I|.
 \end{aligned}
\end{equation}
\end{lemma}

\begin{proof}
For $l\in\mathbb N$, as $l\to\infty$ we have $I\cap[-l,l]\uparrow I$. By the monotone convergence theorem, it suffices to consider bounded intervals $I$. Recall $\sigma_{n-1}$ from \eqref{r7:heat-sphere}. Fix $Y$, and set $\rho\triangleq|x-y|$ and $\theta\triangleq p_x(y)$. When $R>|t-z|$, the identities
$\rho^2=R^2-|t-z|^2$ and $\rho\,\mathrm d\rho=\frac{R^2}{n}\,\mathrm du$ give
\[
 \begin{aligned}
 \frac{\mathrm dx}{v_n R^n}
 &=\frac{n\rho^{n-1}\,\mathrm d\rho}{R^n}\,\mathrm d\sigma_{n-1}(\theta)
 =\left(1-\frac{|t-z|^2}{R^2}\right)^{\frac{n}{2}-1}
   \,\mathrm du\,\mathrm d\sigma_{n-1}(\theta)\\
 &\le e\,e^{-\frac{n|t-z|^2}{2R^2}}\,\mathrm du\,\mathrm d\sigma_{n-1}(\theta).
 \end{aligned}
\]
Recall $t_s,m_s$ from \eqref{eq:ma-path}. After the change of variables, $R=re^{\frac{u}{n}}$, and here $s=R^2/n$. By \eqref{eq:mx-size} and \eqref{eq:ma-path}, for every nonnegative Borel function $\varphi(X,Y)$ we have
\begin{equation}\label{eq:mx-polar}
 \begin{aligned}
 &\int_{\mathbb R^{n+q}}\frac{\mathbf1_{\{u\in I\}}\varphi(X,Y)}{N_R(t)}\,\mathrm d\nu(X)\\
 &\quad\le e\int_I m_s(z)\int_{\mathbb R^q}
 \int_{S^{n-1}}\!\mathbf1_{\{|t_s-z|<R\}}\,
 \varphi((x_s,t_s),Y)\,\mathrm d\sigma_{n-1}(\theta)\,\mathrm d\gamma_q(g)\,\mathrm du ,\\
 &x_s\triangleq y-\sqrt{(R^2-|t_s-z|^2)_+}\,\theta .
 \end{aligned}
\end{equation}
Take $\varphi=1$. Since $m_s(z)\le P_s(A)\le P(A)$, Tonelli's theorem gives
\[
 \int_{\mathbb R^{n+q}}\Lambda_{x,t}\{u_{x,t;r}\in I\}\,\mathrm d\nu(X)
 \le e\int_{\mathbb R^{n+q}}\int_I m_s(z)\,\mathrm du\,\mathrm d\mu(Y)\le eP(A)m|I|.
\]
Next take $\varphi=\mathbf1_{\{|t-z|^2>B_1\frac{R^2}{n}\Xi\}}$. By \eqref{eq:ma-path},
\[
 \frac{|t_s-z|}{\sqrt s}
 \le\frac{|(I_q-c_s)z|}{\sqrt s}+|g|,\qquad
 m_s(z)\le P(A)\exp\left(-\frac{|(I_q-c_s)z|^2}{2s}\right).
\]
If $|t_s-z|^2>B_1s\Xi$, at least one of the two terms in the first bound exceeds $\sqrt{B_1\Xi}/2$. Using the bound for $m_s(z)$ in the first case and applying Markov's inequality to $e^{|g|^2/4}$ in the second, we obtain
\[
 \begin{aligned}
 &m_s(z)\,\gamma_q\{g:|t_s-z|^2>B_1s\Xi\}\\
 &\quad\le P(A)\left(e^{-\frac{B_1\Xi}{8}}+e^{-\frac{B_1\Xi}{16}}\int_{\mathbb R^q} e^{\frac{|g|^2}{4}}\,\mathrm d\gamma_q(g)\right)
 \le 2\exp(2M+\frac{B\Xi}{2}-\frac{B_1\Xi}{16}).
 \end{aligned}
\]
Here $P(A)\le e^{2M}$ follows from \eqref{r7:angle-pressure}, and $\int_{\mathbb R^q} e^{\frac{|g|^2}{4}}\,\mathrm d\gamma_q(g)=2^{\frac{q}{2}}$. Taking $\frac{B_1}{16}>L_0+\frac{B}{2}+4$, we obtain, for sufficiently large $n$,
\[
 e\,m_s(z)\,\gamma_q\{g:|t_s-z|^2>B_1s\Xi\}
 \le2e\,e^{2M-(L_0+4)\Xi}\le n^{-L_0M}.
\]
Substituting into \eqref{eq:mx-polar} and integrating in $Y$ gives the second inequality in \eqref{r7:angle-fubini}.
\end{proof}

Given $H\ge1$, set
\begin{equation}\label{eq:mx-XH}
 X_H\triangleq\{(x,t):\mu(B((x,t),r))\le H N_r(t)\ \text{for every }r>0\}.
\end{equation}
Since $n\ge1$ and $\mu\ll\nu$, we have $\mu(\partial B(X,r))=0$. Thus the dominated convergence theorem gives
\[\begin{gathered}
 (X,r)\mapsto\mu(B(X,r))-H N_r(t)\ \text{is continuous},\\
 X_H=\bigcap\limits_{r\in\mathbb Q_+}\{X:\mu(B(X,r))-H N_r(t)\le0\}
 \quad\text{is closed}.\end{gathered}
\]

We next estimate the angle between the directions from $x$ to $y$ and $y'$. Outside a set of centers of controlled measure, we can do this by integrating over $E\times E$ with a suitable measure on $E$.

\begin{lemma}\label{lem:ma-angle}
There is an absolute constant $C_*$ with the following property. For fixed $B,B_1,H\ge1$ and $\beta>0$, if \eqref{eq:mx-spectral} holds and $n$ is sufficiently large, there is a Borel set $Z$ satisfying
$\nu(Z)\le C_{B,B_1,H,\beta}P(A)m$. For each $X\in X_H\setminus Z$, take $r>0$. If $D_s(t)\le B(M+\log n)$ and a Borel set $E$ satisfies
\begin{equation}\label{r7:angle-E}
 E\subset B(X,r)\cap\{|t-z|^2\le B_1s\Xi\},\qquad
 \mu(E)\ge\beta N_r(t),
\end{equation}
then there is a positive measure $\omega$ of mass one satisfying
\begin{equation}\label{eq:ma-angle}
 \omega\le\frac{2\mu|_E}{\mu(E)},\qquad
 \iint_{E^2} \exp\left(10\sqrt n|\langle p_x(y),p_x(y')\rangle|\right)
    \,\mathrm d\omega(Y)\,\mathrm d\omega(Y')\le C_* .
\end{equation}
\end{lemma}

\begin{proof}
Retain the function $L$ from Lemma~\ref{lem:g-sphere}, denote the constant there by $A_*$, and take $C_*=8A_*$. Both $A_*$ and $C_*$ are absolute constants. Throughout this proof, $C$ and the lower bound on $n$ may depend on $B,B_1,H,\beta$. For $i\in\mathbb Z$, set
\begin{equation}\label{r7:angle-ri}
 r_i\triangleq e^{\frac{i}{n}},\qquad s_i=\frac{r_i^2}{n}.
\end{equation}
Use the convention $p^{\otimes0}\triangleq1$. For $p,p^{\prime}\in S^{n-1}$, define, in $\bigoplus\limits_{j\ge0}(\mathbb R^n)^{\otimes 2j}$,
\begin{equation}\label{eq:mx-tensor}
 \Psi(p)\triangleq\left(\frac{(10\sqrt n)^j p^{\otimes 2j}}{\sqrt{(2j)!}}\right)_{j\ge0},
 \qquad
 \langle\Psi(p),\Psi(p')\rangle=L(\langle p,p'\rangle).
\end{equation}
Suppose that $X_0=(x_0,t_0)\in X_H$, $r>0$, $D_s(t_0)\le B(M+\log n)$, and $E$ satisfies \eqref{r7:angle-E} with $X=X_0$, but that no positive measure of mass one satisfies \eqref{eq:ma-angle}. Set
\[
 \mathcal C_0\triangleq\left\{\int_{E}\Psi(p_{x_0}(y))\,\mathrm d\omega:
 0\le\omega\le\frac{2\mu|_E}{\mu(E)},\ \int_{E}\mathrm d\omega=1\right\}.
\]
By $e^{|v|}\le2\cosh v$ and \eqref{eq:mx-tensor}, for every vector $v$ in $\mathcal C_0$ and every $\omega$ representing it as above, we have
\[
 \|v\|^2=\iint_{E^2} L(\langle p_{x_0}(y),p_{x_0}(y')\rangle)\,\mathrm d\omega(Y)\,\mathrm d\omega(Y')
 >\frac{C_*}{2}.
\]
By the projection theorem for closed convex subsets of a Hilbert space \cite[Theorem 5.2]{Brezis2011}, let $F_0$ be the projection of $0$ onto $\overline{\mathcal C_0}$. For every $v\in\mathcal C_0$,
\[
 \|F_0\|^2=\inf\limits_{v\in\mathcal C_0}\|v\|^2\ge\frac{C_*}{2}=4A_*,
 \quad F\triangleq\frac{F_0}{\|F_0\|},\quad \langle F,v\rangle\ge\|F_0\| .
\]
Set $E_0\triangleq E\cap\{\langle F,\Psi(p_{x_0}(y))\rangle\ge2\sqrt{A_*}\}$. If $\mu(E_0)<\frac{\mu(E)}{2}$, then
\[
 2\sqrt{A_*}\le\left\langle F,\int_{E\setminus E_0}\Psi(p_{x_0}(y))\,
 \frac{\mathrm d\mu}{\mu(E\setminus E_0)}\right\rangle<2\sqrt{A_*}.
\]
Thus $\mu(E_0)\ge\frac{\mu(E)}{2}$.

Recall \eqref{r7:angle-ri}. Take $i=\lceil n\log r\rceil$, so that $r\le r_i<e^{\frac{1}{n}}r$. When $s\le v\le s_i$, \eqref{eq:ma-D} gives $D_v(t_0)\le4B\Xi$. Hence \eqref{eq:ma-volume} yields
\[
 \log\frac{N_{r_i}(t_0)}{N_r(t_0)}\le 1+\frac{q+4B\Xi}{n}\le2.
\]
Choose $C_0>0$ such that $He^{2-C_0}\le\frac{\beta}{4}$. By the monotonicity of $v\mapsto J_v(t_0)$ in \eqref{eq:ma-volume} and \eqref{eq:mx-XH},
\[
 \mu(B(X_0,r_i(1-\frac{C_0}{n})))\le H e^{-C_0}N_{r_i}(t_0)\le\frac{\mu(E)}{4} .
\]
Write
\[
 E_1\triangleq E_0\setminus B\left(X_0,r_i\left(1-\frac{C_0}{n}\right)\right),\quad
 \mu(E_1)\ge\frac{\mu(E)}{4}\ge\frac{\beta}{4e^2}N_{r_i}(t_0),\quad
 \tau\triangleq\frac{\mu|_{E_1}}{\mu(E_1)}.
\]
By \eqref{eq:mx-tensor} and $E_1\subseteq E_0$, for every positive measure $\rho$ of mass one satisfying $\rho\ll\tau$, we have
\begin{equation}\label{anew:tau}
 \begin{gathered}
 \tau\le\frac{4e^2\mu}{\beta N_{r_i}(t_0)},\qquad D_{s_i}(t_0)\le4B\Xi,\\
 1-\frac{C_0}{n}\le \frac{|Y-X_0|}{r_i}\le1,\qquad
 |z-t_0|^2\le B_1s_i\Xi\qquad\tau\text{-almost everywhere},\\
 \iint_{E_1^2} L(\langle p_{x_0}(y),p_{x_0}(y')\rangle)\,\mathrm d\rho(Y)\,\mathrm d\rho(Y')\\
 =\left\|\int_{E_1}\Psi(p_{x_0}(y))\,\mathrm d\rho\right\|^2
 \ge\left\langle F,\int_{E_1}\Psi(p_{x_0}(y))\,\mathrm d\rho\right\rangle^2\ge4A_*.
 \end{gathered}
\end{equation}
\proofstep
For each triple $(i,X_0,\tau)$ obtained from \eqref{r7:angle-E} and \eqref{anew:tau}, put $b_X(Y)=(y-x)/r_i$ and $\bar b_X=\int_{\mathbb R^{n+q}} b_X\,\mathrm d\tau$. For $\zeta\in\{-1,1\}$, let $\mathcal T_\zeta$ consist of the triples for which
\begin{equation}\label{r7:angle-b}
 \tau\{\zeta\langle b_{X_0},\bar b_{X_0}\rangle\ge0\}\ge\frac{1}{2}.
\end{equation}
Since $\tau$ has mass one, every triple belongs to at least one of these two families. Set $J_*\triangleq2+\frac{8e^{2+3\sqrt B}H}{\beta}$.
On the open set $|t-t_0|<\sqrt{\frac{s_i}{\Xi}}$, define
\begin{equation}\label{eq:mx-comp}
 \begin{aligned}
 F_i(X;X_0,\tau)\triangleq{}&2+n\int_{\mathbb R^{n+q}}(1-\frac{|Y-X|^2}{r_i^2})\,\mathrm d\tau(Y)\\
 &-32J_*\left(\sqrt n\,\frac{|x-x_0|}{r_i}
             +\sqrt{\Xi}\,\frac{|t-t_0|}{\sqrt{s_i}}\right).
 \end{aligned}
\end{equation}
Write
\[
 O(i,X_0,\tau)\triangleq
 \left\{X:|t-t_0|<\sqrt{\frac{s_i}{\Xi}},\ F_i(X;X_0,\tau)>1\right\}.
\]
Since $F_i(X_0;X_0,\tau)\ge2$ and $\mathbb R^{n+q}$ is second countable, for each $\zeta\in\{-1,1\}$ there is an at most countable subfamily $\mathcal C_\zeta\subseteq\mathcal T_\zeta$ such that
\begin{equation}\label{r7:angle-cover}
 \bigcup\limits_{(i,X_0,\tau)\in\mathcal T_\zeta} O(i,X_0,\tau)
 =\bigcup\limits_{(i,X_0,\tau)\in\mathcal C_\zeta} O(i,X_0,\tau).
\end{equation}
Fix a nonempty finite subfamily $\mathcal F\subset\mathcal C_\zeta$, and set
$\mathcal I\triangleq\{i\in\mathbb Z:\exists\, X_0,\tau,\ (i,X_0,\tau)\in\mathcal F\}$. For $i\in\mathcal I$, set
\begin{equation}\label{r7:angle-max}
 B_i(X)\triangleq\max\limits\bigg(\{0\}\cup
 \Big\{F_i(X;X_0,\tau):(i,X_0,\tau)\in\mathcal F,\
 |t-t_0|<\sqrt{\frac{s_i}{\Xi}}\Big\}\bigg).
\end{equation}

For $X\in X_H$ at which $F_i$ is defined, \eqref{anew:tau} and \eqref{eq:ma-D} give
\begin{equation}\label{r7:angle-Js}
 D_{s_i}(t)\le9B\Xi,\qquad
 |\log J_{s_i}(t)-\log J_{s_i}(t_0)|\le3\sqrt B .
\end{equation}
For $0<u\le1$, since $\tau\le\frac{4e^2\mu}{\beta N_{r_i}(t_0)}$, \eqref{eq:mx-XH} gives
\[
 \tau\{|Y-X|\le u r_i\}\le\frac{4e^2 H N_{u r_i}(t)}{\beta N_{r_i}(t_0)}
 \le \frac{J_*-2}{2}u^n.
\]
Since $\mu(\partial B(X,u r_i))=0$, Tonelli's theorem gives
\[
 n\int_{\mathbb R^{n+q}}(1-\frac{|Y-X|^2}{r_i^2})_+\,\mathrm d\tau
 =2n\int_0^1 u\,\tau\{|Y-X|\le u r_i\}\,\mathrm du\le J_*-2.
\]
For fixed $i\in\mathcal I$, write the triples in $\mathcal F$ with first index $i$ as $(i,X_{0,l},\tau_l)_{l=1}^{m_i}$. Put $F_{i,l}(X)=F_i(X;X_{0,l},\tau_l)$, extending it by $-\infty$ outside its domain. By \eqref{r7:angle-max}, the Borel sets
\[
 D_{i,l}\triangleq X_H\cap\{F_{i,l}=B_i>0\}\cap\bigcap\limits_{1\le k<l}\{F_{i,k}<B_i\},\qquad 1\le l\le m_i
\]
partition $X_H\cap\{B_i>0\}$. On $D_{i,l}$ write $(X_0,\tau)=(X_{0,l},\tau_l)$. By \eqref{eq:mx-comp},
\begin{equation}\label{r7:angle-maxbounds}
 \begin{aligned}
 B_i(X)&\le J_*,\qquad
 \sqrt n\,\frac{|x-x_0|}{r_i}+\sqrt{\Xi}\,\frac{|t-t_0|}{\sqrt{s_i}}\le \frac{1}{32},\\
 n\int_{\mathbb R^{n+q}}(\frac{|Y-X|^2}{r_i^2}-1)_+\,\mathrm d\tau&\le J_* .
 \end{aligned}
\end{equation}
Take $C_1\ge\max\limits(C_0,16J_*)$. Since $|a-1|\le|a^2-1|$ for $a\ge0$, Markov's inequality and the preceding bounds give
\[
 \tau\left\{\left|\frac{|Y-X|}{r_i}-1\right|>\frac{C_1}{n}\right\}
 \le\frac{n}{C_1}\int_{\mathbb R^{n+q}}\left|1-\frac{|Y-X|^2}{r_i^2}\right|\,\mathrm d\tau
 \le\frac{2J_*}{C_1}\le\frac{1}{8}.
\]
Set
\begin{equation}\label{r7:angle-S}
 \begin{aligned}
 S\triangleq\{Y:\ &1-\frac{C_1}{n}\le \frac{|Y-X|}{r_i}\le1+\frac{C_1}{n},\quad
          \zeta\langle b_{X_0}(Y),\bar b_{X_0}\rangle\ge0,\\
         &1-\frac{C_0}{n}\le \frac{|Y-X_0|}{r_i}\le1,\quad |z-t_0|^2\le B_1s_i\Xi\}.
 \end{aligned}
\end{equation}
By \eqref{anew:tau} and \eqref{r7:angle-b}, we have $\tau(S)\ge\frac{1}{2}-\frac{1}{8}=\frac{3}{8}$. Moreover, by \eqref{r7:angle-maxbounds},
\[
 |t-t_0|\le\frac{1}{32}\sqrt{\frac{s_i}{\Xi}},\qquad
 b_X-b_{X_0}=\bar b_X-\bar b_{X_0}=\frac{x_0-x}{r_i},\qquad
 \frac{|x_0-x|}{r_i}\le\frac{1}{32\sqrt n}.
\]
For $Y\in S$, since $|b_{X_0}(Y)|,|\bar b_{X_0}|\le1$, we have
\begin{equation}\label{eq:ma-S}
 |z-t|^2\le B_2s_i\Xi,\qquad
 \zeta\langle b_X(Y),\bar b_X\rangle\ge-\frac{C}{\sqrt n},
 \qquad B_2\triangleq2B_1+2 .
\end{equation}

\proofstep
Set $T\triangleq1+\frac{C_1}{n}$. For $Y\in S$, write
\begin{equation}\label{r7:angle-p}
 b\triangleq\frac{y-x}{T r_i},\qquad c\triangleq\frac{z-t}{T r_i},\qquad
 h\triangleq(1-|b|^2-|c|^2)^{\frac{1}{2}},\qquad p(Y)\triangleq(b,c,h)\in S^{n+q}.
\end{equation}
By \eqref{r7:angle-S} and \eqref{eq:ma-S},
\[
 \begin{aligned}
 h^2+|c|^2&\le 1-\left(\frac{1-\frac{C_1}{n}}{1+\frac{C_1}{n}}\right)^2+\frac{B_2\Xi}{n}\le C\frac{\Xi}{n},\\
 |b-p_{x_0}(y)|&\le \frac{|x-x_0|}{T r_i}+\left|1-\frac{|y-x_0|}{T r_i}\right|
 \le\frac{1}{32\sqrt n}+C\frac{\Xi}{n}.
 \end{aligned}
\]
Thus, for $Y,Y'\in S$,
\[
 10\sqrt n\,|\langle p(Y),p(Y')\rangle-\langle p_{x_0}(y),p_{x_0}(y')\rangle|
 \le \frac{5}{8}+C\frac{\Xi}{\sqrt n}<\log2 .
\]
When $u,u+v\in[-1,1]$, we have $L(u+v)\le e^{10\sqrt n|v|}L(u)$. Combining this with \eqref{anew:tau}, for every positive measure $\rho$ on $S$ with $\rho(S)=1$ and $\rho\ll\tau$, we obtain
\begin{equation}\label{eq:ma-large}
 \iint_{S^2} L(\langle p(Y),p(Y')\rangle)\,\mathrm d\rho(Y)\,\mathrm d\rho(Y')\ge 2A_* .
\end{equation}

\proofstep
For $Y\in S$, choose $g$ along the curve in \eqref{eq:ma-path} such that $t_{s_i}=t$. When $q\ge1$, we have
\[
 g=(s_i c_{s_i})^{-\frac{1}{2}}(t-c_{s_i} z).
\]
When $q=0$, take $g=0$, so that $t_v=0$. For $v>0$ with $nv>|t_v-z|^2$, set
\begin{equation}\label{eq:ma-coupled}
 w\triangleq\frac{y-x}{\sqrt{r_i^2-|t-z|^2}},\qquad
 x_v\triangleq y-\sqrt{nv-|t_v-z|^2}\,w,\qquad X_v\triangleq(x_v,t_v).
\end{equation}
Then $X_{s_i}=X$, and
\[
 |w|^2=1+\frac{|X-Y|^2-r_i^2}{r_i^2-|t-z|^2}
 \le1+\frac{\frac{2C_1}{n}+\frac{C_1^2}{n^2}}{1-B_2\frac{\Xi}{n}}
 \le (1+\frac{3C_1}{n})^2 .
\]

For $j\in\mathcal I$ with $j<i$, set $d\triangleq1-\frac{r_j}{r_i}\in(0,1)$, so that $s_j=(1-d)^2s_i$. If $X_{s_j}$ is defined and
\begin{equation}\label{eq:ma-hit}
 X_{s_j}\in X_H,\qquad |t_{s_j}-z|^2\le B_2s_j\Xi ,
\end{equation}
then
\begin{equation}\label{eq:ma-motion}
 \begin{aligned}
 |t_{s_j}-t-d(z-t)|&\le C d(1-d)\sqrt{s_i\Xi},\\
 |x_{s_j}-x-d(y-x)|&\le C \frac{d(1-d)r_i\Xi}{n} .
 \end{aligned}
\end{equation}
Indeed, by \eqref{eq:ob-adj}, for $1\le k\le q$ we have $1-c_{s_i,k}\le \frac{s_i}{A_k+s_i}$, and hence
\[
 \begin{aligned}
 |(I_q-c_{s_i})t|&\le\sqrt{s_iD_{s_i}(t)},\qquad
 |(I_q-c_{s_i})z|\le\sqrt{s_iD_{s_i}(t)}+|t-z|,\\
 |\sqrt{c_{s_i}}\,g|&=\frac{|t-c_{s_i} z|}{\sqrt{s_i}}\le C\sqrt{\Xi}.
 \end{aligned}
\]
For $1\le k\le q$ and $v>0$, \eqref{eq:ob-adj} gives
\[
 -\partial_{\log v} c_{v,k}
 =c_{v,k}(1-c_{v,k})\frac{2A_k+v}{A_k+v}
 \le 2\min\limits(c_{v,k},1-c_{v,k}).
\]
For $v>0$, set
$\alpha_v\triangleq\frac{t_v-z}{\sqrt v}=-\frac{(I_q-c_v)z}{\sqrt v}+\sqrt{c_v}g$. If $|\alpha_v|^2<n$, also set
$\beta_v\triangleq(1-\frac{|\alpha_v|^2}{n})^{\frac{1}{2}}$. For $\frac{s_i}{4}\le v\le s_i$ and $1\le k\le q$, we have $c_{s_i,k}\le c_{v,k}\le (\frac{s_i}{v})^2c_{s_i,k}\le16c_{s_i,k}$. Hence, for sufficiently large $n$,
\[
 \begin{aligned}
 |\alpha_v|+|\partial_{\log v}\alpha_v|
 &\le C\left(\frac{|(I_q-c_{s_i})z|}{\sqrt{s_i}}+|\sqrt{c_{s_i}}g|\right)\le C\sqrt{\Xi},\\
 |\partial_{\log v}\beta_v|
 &=\frac{|\langle\alpha_v,\partial_{\log v}\alpha_v\rangle|}{n\beta_v}
 \le C\frac{\Xi}{n}.
 \end{aligned}
\]
When $d\le\frac{1}{2}$, we have $s_j\ge s_i/4$ and $\big|\log\frac{s_j}{s_i}\big|\le4d$, so we may integrate the preceding derivative estimates over $[s_j,s_i]$. When $d>\frac{1}{2}$, \eqref{eq:ma-S} and \eqref{eq:ma-hit} give, for $v\in\{s_i,s_j\}$,
\[
 |\alpha_v|\le\sqrt{B_2\Xi},\qquad |1-\beta_v|\le\frac{B_2\Xi}{n}.
\]
Thus, in both cases,
\[
 \begin{aligned}
 t_{s_j}-t-d(z-t)&=\sqrt{s_j}(\alpha_{s_j}-\alpha_{s_i}),&
 |\alpha_{s_j}-\alpha_{s_i}|&\le Cd\sqrt{\Xi},\\
 x_{s_j}-x-d(y-x)&=-r_j(\beta_{s_j}-\beta_{s_i})w,&
 |\beta_{s_j}-\beta_{s_i}|&\le Cd\frac{\Xi}{n} .
 \end{aligned}
\]
This gives \eqref{eq:ma-motion}.

\proofstep
Fix $Y,d$ satisfying \eqref{eq:ma-hit}.
For $Y'\in S$, write $p(Y')=(b',c',h')$ as in \eqref{r7:angle-p}. By \eqref{eq:ma-motion},
\begin{equation}\label{eq:ma-distance}
 \frac{|Y'-X_{s_j}|^2}{T^2r_i^2}
 \le |p(Y')-d p(Y)|^2+C d(1-d)\frac{\Xi}{n}.
\end{equation}
Indeed, write $\delta_X\triangleq\frac{X_{s_j}-X-d(Y-X)}{T r_i}=(\delta_{X,x},\delta_{X,t})$. Then \eqref{eq:ma-motion} gives
$|\delta_{X,x}|\le C\frac{d(1-d)\Xi}{n}$ and $|\delta_{X,t}|\le Cd(1-d)\sqrt{\frac{\Xi}{n}}$.
Since $|b'-db|\le2$ and $|c'-dc|\le C\sqrt{\frac{\Xi}{n}}$,
\[
 \begin{aligned}
 \frac{|Y'-X_{s_j}|^2}{T^2r_i^2}
 &=|(b'-db,c'-dc)-\delta_X|^2\\
 &\le |p(Y')-d p(Y)|^2+4|\delta_{X,x}|+C\sqrt{\frac{\Xi}{n}}\,|\delta_{X,t}|+|\delta_X|^2\\
 &\le |p(Y')-d p(Y)|^2+C\frac{d(1-d)\Xi}{n} .
 \end{aligned}
\]
Moreover, by \eqref{eq:ma-motion}, \eqref{eq:ma-S}, \eqref{r7:angle-Js}, and \eqref{eq:ma-D},
\[
 |t_{s_j}-t|\le C d\sqrt{s_i\Xi},\qquad
 D_{s_i}(t_{s_j})\le C\Xi,\qquad
 |\log J_{s_i}(t_{s_j})-\log J_{s_i}(t)|\le C d\Xi .
\]

For $0<u\le1$, take $u_*^2\triangleq u^2+C\frac{d(1-d)\Xi}{n}$ as in \eqref{eq:ma-distance}. Since $X_{s_j}\in X_H$ and $T^n\le e^{C_1}$, \eqref{r7:angle-Js} gives
\[
 \tau\{Y'\in S:|p(Y')-d p(Y)|\le u\}
 \le \tau\{|Y'-X_{s_j}|\le T r_i u_*\}
 \le C_{B,H,\beta}\,u_*^n\,\frac{J_{T^2u_*^2s_i}(t_{s_j})}{J_{s_i}(t)} .
\]
If $T u_*\le1$, then $J_{T^2u_*^2s_i}(t_{s_j})\le J_{s_i}(t_{s_j})$.
Otherwise, $T^2u_*^2\le 1+C_{B,B_1,H,\beta}\frac{1+d\Xi}{n}$,
and $D_v(t_{s_j})\le C\Xi$ for $s_i\le v\le T^2u_*^2s_i$.
Thus \eqref{eq:ma-volume} gives
\[
 \log \frac{J_{T^2u_*^2s_i}(t_{s_j})}{J_{s_i}(t_{s_j})}
 =\frac{1}{2}\int_{s_i}^{T^2u_*^2s_i}
 \left(\sum\limits_{k=1}^q\frac{A_k}{A_k+v}+D_v(t_{s_j})\right)\,\frac{\mathrm dv}{v}
 \le C_{B,B_1,H,\beta}\frac{\Xi(1+d\Xi)}{n}=o(1).
\]
By \eqref{eq:ma-small}, when $n$ is sufficiently large, $C\Xi\le\sqrt n$. Hence, for $0<u\le1$,
\begin{equation}\label{r7:angle-cap}
 \tau\{Y'\in S:|p(Y')-d p(Y)|\le u\}
 \le C_{B,B_1,H,\beta}\,e^{d\sqrt n}
 \left(u^2+\frac{d(1-d)}{\sqrt n}\right)^{\frac{n}{2}}.
\end{equation}
When $u>1$, the left-hand side of \eqref{r7:angle-cap} is at most $1$. Thus, for $Y,d$ satisfying \eqref{eq:ma-hit}, the measure $\sigma\triangleq p_\#(\tau|_S)$ satisfies \eqref{eq:g-cap} at $p(Y)$.
In Lemma~\ref{lem:g-sphere}, take $\varepsilon=\frac{1}{8}$ and replace $H$ by $\max\limits\{1,C_{B,B_1,H,\beta}\}$, where the constant is taken from \eqref{r7:angle-cap}, and choose the corresponding $D$.
Set
\begin{equation}\label{r7:angle-hit}
 S'\triangleq\bigcup\limits_{\substack{j\in\mathcal I,\ j<i\\ 1-\frac{r_j}{r_i}\ge\frac{D}{\sqrt n}}}
 \left\{Y\in S:|t_{s_j}-z|^2\le B_2s_j\Xi,\ X_{s_j}\in X_H\right\}.
\end{equation}
Since $B_2\Xi<n$, \eqref{eq:ma-path} and \eqref{eq:ma-coupled} show that $S'$ is Borel. By \eqref{r7:angle-p},
\[
 p(S')=\{u\in S^{n+q}:u_{n+q+1}\ge0,\ X+T r_i(u_k)_{k=1}^{n+q}\in S'\},\qquad
 \sigma(p(S'))=\tau(S').
\]
If $\tau(S')\ge\frac{1}{8}$, then, by \eqref{eq:ma-small}, applying Lemma~\ref{lem:g-sphere} with $F_0=p(S')$ and $\nu=\sigma$ gives a Borel set $E'$ such that $\sigma(E')>0$ and
\[
 \iint_{(E')^2} L(\langle p,p'\rangle)\,\mathrm d(\sigma|_{E'})(p)\,\mathrm d(\sigma|_{E'})(p')
 \le A_*\sigma(E')^2 .
\]
Set $\rho\triangleq\frac{\tau|_{S\cap p^{-1}(E')}}{\sigma(E')}$. Then $\rho\ll\tau$ and $\rho(S)=1$, and \eqref{eq:ma-large} gives
\[
 2A_*\le\iint_{S^2} L(\langle p(Y),p(Y')\rangle)\,\mathrm d\rho(Y)\,\mathrm d\rho(Y')
 \le A_*,
\]
a contradiction.
Set $S_i(X)\triangleq S\setminus S'$. Since $\tau(S)\ge\frac{3}{8}$ and $\tau(S')<\frac{1}{8}$,
\begin{equation}\label{eq:ma-ray}
 \tau(S_i(X))\ge\frac{1}{4}.
\end{equation}
For $Y\in S_i(X)$ and $j\in\mathcal I$ with $j<i$, if \eqref{eq:ma-hit} holds, then \eqref{r7:angle-hit} gives $d<\frac{D}{\sqrt n}$.
When $B_i(X)=0$ or $X\notin X_H$, take $S_i(X)=\varnothing$.
On each $D_{i,l}$ the pair $(X_0,\tau)$ is fixed. Thus \eqref{r7:angle-S}, \eqref{eq:ma-coupled} and \eqref{r7:angle-hit} show that $\{(X,Y):Y\in S_i(X)\}$ is Borel.
\proofstep
For $i,j\in\mathcal I$, write $j\prec i$ if $\zeta j>\zeta i$. Set
\begin{equation}\label{r7:angle-Delta}
 \Delta_i(X)\triangleq\big(B_i(X)-\max\limits_{j\in\mathcal I:\,j\prec i}B_j(X)\big)_+ ,
\end{equation}
where the maximum over the empty set is taken to be zero. For $X\in X_H$, \eqref{eq:ma-ray}, \eqref{anew:tau}, and \eqref{r7:angle-Js} give
\[
 \Delta_i(X)\le
 \frac{16e^{2+3\sqrt B}}{\beta N_{r_i}(t)}
 \int_{\mathbb R^{n+q}}\Delta_i(X)\mathbf1_{\{Y\in S_i(X)\}}\,\mathrm d\mu(Y).
\]
Fix $Y$ and $i$, and first change variables in $x$ according to \eqref{eq:ma-coupled}. On the set where $Y\in S_i(X)$,
\[
 \frac{\mathrm dx}{N_{r_i}(t)}
 =\frac{(1-\frac{|t-z|^2}{r_i^2})^{\frac{n}{2}}}{v_n J_{s_i}(t)}\,\mathrm dw
 \le K_{s_i}(t,z)\frac{\mathrm dw}{v_n},\qquad |w|\le1+\frac{3C_1}{n}.
\]
By \eqref{r7:angle-Delta}, we have $\sum\limits_{i\in\mathcal I}\Delta_i(X)=\max\limits_{i\in\mathcal I}B_i(X)$. Changing variables in $t$ according to \eqref{eq:ma-path} and using $m_{s_i}(z)\le P(A)$ gives
\begin{equation}\label{r7:angle-sum}
 \begin{aligned}
 &\nu\{X\in X_H:\max\limits_{i\in\mathcal I} B_i(X)>1\}\\
 &\ \le\frac{C_BP(A)}{\beta v_n}\int_{\mathbb R^{n+q}}\mathrm d\mu(Y)
 \int_{|w|\le1+\frac{3C_1}{n}}\!\mathrm dw\int_{\mathbb R^q}\mathrm d\gamma_q(g)
 \sum\limits_{i\in\mathcal I}\Delta_i(X_{s_i})\mathbf1_{\{X_{s_i}\in X_H,\ Y\in S_i(X_{s_i})\}}.
 \end{aligned}
\end{equation}
If $X_{s_i}$ in \eqref{eq:ma-coupled} is undefined, set the corresponding term to zero.

Fix $Y=(y,z)\in\mathbb R^{n+q}$, $w\in\mathbb R^n$ and $g\in\mathbb R^q$. We first compare any two positive terms in the sum in \eqref{r7:angle-sum}. Let $j<i$ be their indices, so that $r_j<r_i$ by \eqref{r7:angle-ri}. For $k=i,j$, the positivity of the corresponding term gives
\[
 X_{s_k}\in X_H,\qquad Y\in S_k(X_{s_k}).
\]
Since $S_k(X_{s_k})$ is contained in the set $S$ in \eqref{r7:angle-S} for $X=X_{s_k}$ and radius $r_k$, \eqref{eq:ma-S} gives
\[
 |t_{s_k}-z|^2\le B_2s_k\Xi<ns_k=r_k^2,\qquad k=i,j.
\]

Consider the path used to define $S'$ in \eqref{r7:angle-hit} for $X=X_{s_i}$ and radius $r_i$. We show that at time $s_j$ this path passes through the point $X_{s_j}$ in the term with index $j$ in \eqref{r7:angle-sum}. When $q\ge1$, all the diagonal entries of $c_{s_i}$ are positive. Thus \eqref{eq:ma-path} determines $g$ uniquely from $t_{s_i}$ and $z$. Since $r_i^2-|t_{s_i}-z|^2>0$, \eqref{eq:ma-coupled} also determines $w$ uniquely. We recover the original $g,w$ from
\[
 g=(s_i c_{s_i})^{-\frac{1}{2}}(t_{s_i}-c_{s_i}z),\qquad
 w=\frac{y-x_{s_i}}{\sqrt{r_i^2-|t_{s_i}-z|^2}} .
\]
When $q=0$, we have $g=0$ and $t_v=0$ for all $v>0$, and the second formula gives $w=(y-x_{s_i})/r_i$. In either case, substituting these same $g,w$ in \eqref{eq:ma-path} and \eqref{eq:ma-coupled} at $v=s_j$ gives
\[
 t_{s_j}=c_{s_j}z+\sqrt{s_j c_{s_j}}\,g,\qquad
 x_{s_j}=y-\sqrt{r_j^2-|t_{s_j}-z|^2}\,w .
\]
These are precisely the two coordinates of $X_{s_j}$ in the term with index $j$.

Since $X_{s_j}\in X_H$ and $|t_{s_j}-z|^2\le B_2s_j\Xi$, both conditions in \eqref{eq:ma-hit} hold on this path. If $1-r_j/r_i\ge D/\sqrt n$, then \eqref{r7:angle-hit} gives $Y\in S'$, contrary to $Y\in S_i(X_{s_i})=S\setminus S'$. Hence
\[
 1-\frac{r_j}{r_i}<\frac{D}{\sqrt n}.
\]

Let $i_1\prec\cdots\prec i_N$ be the indices of all the positive terms in \eqref{r7:angle-sum}. Suppose first that $N\ge1$ and set
\[
 X_j^*\triangleq X_{s_{i_j}}=(x_j^*,t_j^*),\quad 1\le j\le N,\qquad
 d_j\triangleq1-\frac{r_{i_{j+1}}}{r_{i_j}},\quad 1\le j<N .
\]
Set $R_-\triangleq\min\limits_{1\le j\le N}r_{i_j}$ and $R_+\triangleq\max\limits_{1\le j\le N}r_{i_j}$. If $R_-<R_+$, applying the preceding estimate to the indices corresponding to $R_-$ and $R_+$ gives $1-R_-/R_+<D/\sqrt n$. This inequality is immediate when $R_-=R_+$. By the definition of $\prec$, the radii $r_{i_1},\ldots,r_{i_N}$ decrease when $\zeta=1$ and increase when $\zeta=-1$. Thus
\[
 \sum_{j=1}^{N-1}|r_{i_{j+1}}-r_{i_j}|=R_+-R_-.
\] 
Taking $n$ sufficiently large that $D/\sqrt n\le1/2$, we obtain
\begin{equation}\label{r7:angle-dsum}
 \begin{aligned}
 &\zeta d_j\ge0,\qquad 1\le j<N,\\
 &\sum\limits_{1\le j<N}|d_j|
 \le\frac{1}{R_-}\sum\limits_{1\le j<N}|r_{i_{j+1}}-r_{i_j}|
 =\frac{R_+}{R_-}-1
 \le\left(1-\frac{D}{\sqrt n}\right)^{-1}-1\le\frac{2D}{\sqrt n}.
 \end{aligned}
\end{equation}
For $1\le j<N$, set $\Delta x_j\triangleq x_{j+1}^*-x_j^*$ and $\Delta t_j\triangleq t_{j+1}^*-t_j^*$. When $d_j<0$, interchanging the two points gives the relative change in radius $-\frac{d_j}{1-d_j}$, and
\[
 \Delta x_j-d_j(y-x_j^*)
 =-(1-d_j)\left(-\Delta x_j+\frac{d_j}{1-d_j}(y-x_{j+1}^*)\right).
\]
Combining this with $|d_j|\le2D/\sqrt n$ in \eqref{r7:angle-dsum}, in either ordering \eqref{eq:ma-motion} and \eqref{eq:ma-S} give
\[
 |\Delta x_j-d_j(y-x_j^*)|\le C\frac{|d_j|r_{i_j}\Xi}{n},\qquad
 |\Delta t_j|\le C|d_j|\sqrt{s_{i_j}\Xi}.
\]
Let $l$ be the unique index for which $X_j^*\in D_{i_j,l}$ and write $(X_0,\tau)=(X_{0,l},\tau_l)$ for the corresponding pair. By \eqref{r7:angle-maxbounds} and \eqref{r7:angle-dsum},
\[
 \sqrt{\frac{\Xi}{s_{i_j}}}\,|t_{j+1}^*-t_0|\le\frac{1}{32}+C|d_j|\Xi\le\frac{1}{32}+C\frac{D\Xi}{\sqrt n}<1.
\]

Set $\bar z\triangleq\int_{\mathbb R^{n+q}} z'\,\mathrm d\tau(Y')$. By \eqref{eq:mx-comp}, \eqref{r7:angle-max} and the triangle inequality,
\[
 \begin{aligned}
 &B_{i_j}(X_{j+1}^*)-B_{i_j}(X_j^*)\\
 &\quad\ge \frac{2n}{r_{i_j}}\langle\Delta x_j,\bar b_{X_j^*}\rangle
       +\frac{2n}{r_{i_j}^2}\langle\Delta t_j,\bar z-t_j^*\rangle
       -\frac{n}{r_{i_j}^2}|X_{j+1}^*-X_j^*|^2\\
 &\qquad\quad-32J_*\left(\frac{\sqrt n}{r_{i_j}}|\Delta x_j|
                      +\sqrt{\frac{\Xi}{s_{i_j}}}|\Delta t_j|\right).
 \end{aligned}
\]
By \eqref{anew:tau},
\[
 |\bar z-t_j^*|\le\int_{\mathbb R^{n+q}}|z'-t_0|\,\mathrm d\tau(Y')+|t_j^*-t_0|
 \le\sqrt{B_1s_{i_j}\Xi}+\frac{1}{32}\sqrt{\frac{s_{i_j}}{\Xi}}.
\]
Since $\zeta d_j\ge0$, \eqref{eq:ma-S} gives
\[
 \begin{aligned}
 \frac{2n}{r_{i_j}}\langle\Delta x_j,\bar b_{X_j^*}\rangle
 &=2nd_j\langle b_{X_j^*}(Y),\bar b_{X_j^*}\rangle+O(|d_j|\Xi)\\
 &\ge-C\sqrt n\,|d_j|,\\
 \frac{2n}{r_{i_j}^2}|\Delta t_j|\,|\bar z-t_j^*|&\le C|d_j|\Xi,\qquad
 \frac{n}{r_{i_j}^2}|X_{j+1}^*-X_j^*|^2\le Cnd_j^2,\\
 \frac{\sqrt n}{r_{i_j}}|\Delta x_j|+\sqrt{\frac{\Xi}{s_{i_j}}}|\Delta t_j|
 &\le C(\sqrt n+\Xi)|d_j| .
 \end{aligned}
\]
Therefore
\[
 B_{i_j}(X_{j+1}^*)\ge
 B_{i_j}(X_j^*)-C J_*(\sqrt n|d_j|+n d_j^2).
\]
Since $\Delta_{i_{j+1}}(X_{j+1}^*)>0$, we have
\[
 \Delta_{i_{j+1}}(X_{j+1}^*)\le B_{i_{j+1}}(X_{j+1}^*)-B_{i_j}(X_{j+1}^*).
\]
Adding and using \eqref{r7:angle-dsum} and $\Delta_{i_1}(X_1^*)\le B_{i_1}(X_1^*)$, we obtain
\[
 \begin{aligned}
 \sum\limits_{j=1}^N\Delta_{i_j}(X_j^*)
 &\le B_{i_N}(X_N^*)+C J_*\sum\limits_{1\le j<N}(\sqrt n|d_j|+nd_j^2)\\
 &\le J_*+C J_*(D+D^2).
 \end{aligned}
\]
If $N=0$, the sum in \eqref{r7:angle-sum} is zero. Since
\[
 \int_{\mathbb R^{n+q}}\mathrm d\mu(Y)\int_{|w|\le1+\frac{3C_1}{n}}\!\frac{\mathrm dw}{v_n}
 \int_{\mathbb R^q}\mathrm d\gamma_q(g)
 =m\left(1+\frac{3C_1}{n}\right)^n\le m e^{3C_1},
\]
we deduce from \eqref{r7:angle-sum} that, for every nonempty finite subfamily $\mathcal F\subset\mathcal C_\zeta$,
\[
 \nu\left(X_H\cap\bigcup\limits_{(i,X_0,\tau)\in\mathcal F} O(i,X_0,\tau)\right)
 =\nu\left\{X\in X_H:\max\limits_{i\in\mathcal I}B_i(X)>1\right\}
 \le C_{B,B_1,H,\beta}P(A)m.
\]
Choose finite subfamilies $\mathcal F_{\zeta,l}\uparrow\mathcal C_\zeta$ for $l\in\mathbb N$ and $\zeta\in\{-1,1\}$. Set
\begin{align*}
 Z&\triangleq X_H\cap\bigcup\limits_{\zeta\in\{-1,1\}}\bigcup\limits_{(i,X_0,\tau)\in\mathcal C_\zeta}O(i,X_0,\tau),\\
 \nu(Z)&\le\sum\limits_{\zeta\in\{-1,1\}}\lim\limits_{l\to\infty}
 \nu\left(X_H\cap\bigcup\limits_{(i,X_0,\tau)\in\mathcal F_{\zeta,l}}O(i,X_0,\tau)\right)
 \le 2C_{B,B_1,H,\beta}P(A)m.
\end{align*}
By \eqref{r7:angle-cover} and $X_0\in O(i,X_0,\tau)$, the lemma follows.
\end{proof}

\subsection{Restriction of the radii}\label{sub:localization}

Recall $P(A),\widetilde P(A)$ from \eqref{eq:pressure} and $\mathcal T_s$ from \eqref{eq:mx-operators}. Under \eqref{eq:mx-base}, \eqref{eq:mx-spectral}, and \eqref{eq:mx-size}, for $0\le f\in L^1(\nu)$ write
\begin{equation}\label{eq:mx-max}
 \mathcal M_\nu f\triangleq\sup\limits_{r>0}D_r^\nu f,\quad
 \mathcal T_* f\triangleq\sup\limits_{s>0}\mathcal T_s f,\quad
 L\triangleq\|\mathcal M_\nu\|_{1\to1,\infty},\quad
 \mathsf D\triangleq\widetilde P(A)\mathsf K_{n+q}.
\end{equation}
All weak-type constants are taken over nonnegative functions. For $a>0$, write
\[
 H_a^x f(x,t)\triangleq\int_{\mathbb R^n}h_a(x-y)f(y,t)\,\mathrm dy,\qquad H_0^x f\triangleq f .
\]
Take $B_0\ge1$ as in Lemma~\ref{lem:highgrad}, and set
\begin{equation}\label{eq:mx-choices}
 \begin{aligned}
 \Delta&\triangleq M+\log n,\quad B_*\triangleq12B_0,\quad
 \bar B\triangleq10(B+B_*+1),\quad R_0\triangleq32(n+q)^3,\\
 L_{\rm loc}&\triangleq
 \sup\limits_{u>0}\left\|\sup\limits_{\substack{u\le r\le2R_0u\\D_{\frac{r^2}{n}}(t)\le2B_*\Delta}}
             D_r^\nu\right\|_{1\to1,\infty}.
 \end{aligned}
\end{equation}

\begin{lemma}\label{lem:mx-local}
Suppose that \eqref{eq:mx-spectral} holds. For $0\le f\in L^1(\nu)$ and $\lambda,s>0$, we have
\begin{equation}\label{eq:mm-heat}
 \lambda\nu\{\mathcal T_* f>\lambda\}\le C\mathsf D m,\qquad
 \int_{\mathbb R^{n+q}}\mathcal T_s f\,\mathrm d\nu\le P(A)m,
\end{equation}
and
\begin{equation}\label{eq:mm-rough}
 L\le C\sqrt{n+q+M}\,\mathsf D .
\end{equation}
For sufficiently large $n$, we also have
\begin{equation}\label{eq:mm-local}
 L\le C+C_B L_{\rm loc}.
\end{equation}
\end{lemma}
\begin{proof}
By \eqref{eq:mx-operators} and \eqref{eq:ma-path},
\[
 \int_{\mathbb R^{n+q}}\mathcal T_s f\,\mathrm d\nu
 =\int_{\mathbb R^{n+q}} m_s(z)\,\mathrm d\mu(y,z)\le P(A)m .
\]
Combining this with Theorem~\ref{th:joint} gives \eqref{eq:mm-heat}.
Recall $D_v(t),R_v(t)$ from \eqref{eq:saddle-notation} and $\mathcal I_{B_0}(t)$ from \eqref{r7:angle-IB}. Write
\[
 G(X)\triangleq\sup\limits_{v\in\mathcal I_{B_0}(t)}D_{R_v(t)}^\nu f(X).
\]
When $v\notin\mathcal I_{B_0}(t)$, we have
\[
 n+q+D_v(t)\le n+q+B_0(M+\log(2+n+q))\le C(n+q+M).
\]
Combining Lemmas~\ref{lem:saddle} and \ref{lem:highgrad}, we obtain
\[
 \mathcal M_\nu f(X)\le G(X)+C\sqrt{n+q+M}\,\mathcal T_* f(X),\qquad\|G\|_{L^1(\nu)}\le Cm .
\]
By \eqref{eq:mm-heat} and $\mathsf D\ge1$,
\[
 \lambda\nu\{\mathcal M_\nu f>\lambda\}
 \le 2\|G\|_{L^1(\nu)}+C\sqrt{n+q+M}\,\mathsf D m
 \le C'\sqrt{n+q+M}\,\mathsf D m.
\]
This is \eqref{eq:mm-rough}. Henceforth assume that $n$ is sufficiently large. By \eqref{eq:mx-spectral}, we have $q+B_*\Delta=o(n)$. For $r=R_v(t)$ and $s=r^2/n$, if $v\notin\mathcal I_{B_0}(t)$, then \eqref{r7:angle-IB} and \eqref{eq:saddle-notation} give
\[
 D_v(t)\le B_0(M+\log(2+n+q))\le\frac{B_*}{3}\Delta,\qquad
 1\le\frac{s}{v}\le1+\frac{q+D_v(t)}{n}\le2.
\]
Thus \eqref{eq:ma-D} gives $D_s(t)\le 2D_v(t)<B_*\Delta$. Combining this with the bijection in Lemma~\ref{lem:saddle}, we obtain
\[
 \sup\limits_{r>0:D_{\frac{r^2}{n}}(t)>B_*\Delta}D_r^\nu f(X)\le G(X).
\]

Fix $\lambda>0$ and a nonempty finite interval of integers $I\subset\mathbb Z$, and set
\begin{equation}\label{r7:angle-localE}
 E\triangleq\bigcup\limits_{k\in I}
 \left\{X:\exists\,r\in[R_0^k,R_0^{k+1}],\ D_r^\nu f(X)>\lambda,\
 D_{\frac{r^2}{n}}(t)\le B_*\Delta\right\}.
\end{equation}
Since $(X,r)\mapsto\big(D_r^\nu f(X),D_{\frac{r^2}{n}}(t)\big)$ is continuous for $r>0$ and $[R_0^k,R_0^{k+1}]$ is compact, taking projections as in \eqref{r7:angle-projection} gives
\[
 E=\bigcup\limits_{k\in I}\bigcup\limits_{l\ge1}
 \operatorname{pr}_X\left\{(X,r): R_0^k\le r\le R_0^{k+1},\
 D_r^\nu f(X)\ge\lambda+\frac{1}{l},\ D_{\frac{r^2}{n}}(t)\le B_*\Delta\right\}.
\]
Thus $E$ is an $F_\sigma$ set. Enumerate $I\times\mathbb Q_+=\{(k_j,r_j):j\ge1\}$. For $j\ge1$, set
\begin{equation}\label{r7:angle-localB}
 \begin{aligned}
 \mathscr B_j&\triangleq\left\{X\in E:R_0^{k_j}\le r_j\le R_0^{k_j+1},\ D_{r_j}^\nu f(X)>\lambda,\
 D_{\frac{r_j^2}{n}}(t)\le\frac{3B_*\Delta}{2}\right\},\\
 E&=\bigcup\limits_{j\ge1}\mathscr B_j,\qquad
 (k(X),r(X))\triangleq(k_j,r_j),\quad X\in\mathscr B_j\setminus\bigcup\limits_{1\le l<j}\mathscr B_l.
 \end{aligned}
\end{equation}
Thus $k,r$ are Borel functions. For $j\in I$, put $a_j=R_0^j/(4(n+q)^2)$ and divide $\mathbb R^{n+q}$ into half-open cubes of side $a_j$. We use the same translation $\theta$ for all $j$. With $j_*=\max I$, let $\omega$ be normalized Lebesgue measure on $[0,a_{j_*})^{n+q}$ and set
\[
 \mathcal C_j\triangleq\{\theta+a_j(v+[0,1)^{n+q}):v\in\mathbb Z^{n+q}\}.
\]
We shall use the points $X$ for which the ball of radius $\frac32 R_0^{k(X)+1}$ centered at $X$ lies inside a single cube of $\mathcal C_j$ for every $j\in I$ with $j\geq k(X)+2$. Put
\begin{equation}\label{r7:angle-Et}
 E_\theta\triangleq\left\{X\in E:\operatorname{dist}\Big(X,\bigcup\limits_{J\in\mathcal C_j}\partial J\Big)>
 \frac{3}{2}R_0^{k(X)+1},\quad j\in I,\ j\ge k(X)+2\right\}.
\end{equation}
Fix $X\in E$ and $j\in I$. Since $a_{j_*}/a_j=R_0^{j_*-j}$ is an integer, integration in each coordinate $\theta_\ell$ reduces by periodicity to integration over $[0,a_j)$. Thus for $b>0$ and $1\leq\ell\leq n+q$,
\[
 \omega\{\theta:\operatorname{dist}(X_\ell,\theta_\ell+a_j\mathbb Z)\leq b\}
 =\min\{1,2b/a_j\}.
\]
Every face of a cube is perpendicular to one of the coordinate axes. Summing over $\ell$ with $b=\frac32 R_0^{k(X)+1}$ gives
\[
 \omega\left\{\theta:\operatorname{dist}\Big(X,\bigcup\limits_{J\in\mathcal C_j}\partial J\Big)
 \le\frac32R_0^{k(X)+1}\right\}
 \le\frac{3(n+q)R_0^{k(X)+1}}{a_j}.
\]
Thus, for $X\in E$,
\[
 \omega\{\theta:X\in E_\theta\}\ge 1-\sum\limits_{j\ge k(X)+2}12(n+q)^3 R_0^{k(X)+1-j}
 =1-\frac{12(n+q)^3}{R_0-1}\ge\frac{1}{2}.
\]
Set $r'\triangleq r(X)+\sqrt{n+q}\,a_{k(X)}$. When $r(X)\le\rho\le r'$, \eqref{r7:angle-localB} and \eqref{eq:ma-D} give
\[
 \frac{r'}{r(X)}\le1+\frac{1}{4(n+q)^{\frac{3}{2}}},\qquad
 D_{\frac{\rho^2}{n}}(t)\le\left(\frac{r'}{r(X)}\right)^2\frac{3B_*\Delta}{2}
 \le2B_*\Delta .
\]
Since $n+B\Xi+2B_*\Delta\le2n$, replacing $B$ by $2\bar B$ in \eqref{eq:ma-volume} and integrating gives
\begin{equation}\label{r7:angle-localvol}
 \frac{\nu(B(X,r'))}{\nu(B(X,r(X)))}
 \le4(\frac{r'}{r(X)})^{n+BM\log n+2B_*\Delta}
 \le4\exp\left(\frac{2n}{4(n+q)^{\frac{3}{2}}}\right)\le4e .
\end{equation}
Fix $\theta$. For $k\in I$, set
\begin{equation}\label{r7:angle-localA}
 \begin{aligned}
 f_k&\triangleq\sum\limits_{J\in\mathcal C_k}\frac{\mu(J)}{\nu(J)}\mathbf1_J,\qquad
 G_k\triangleq\{f_k>\lambda/(8e)\},\\
 \mathscr A_k&\triangleq G_k\setminus\bigcup\limits_{\substack{j\in I\\j-k\in2\mathbb N}}G_j .
 \end{aligned}
\end{equation}
Since we use the same translation for all $j$ and $a_j/a_k=R_0^{j-k}$ is an integer for $j>k$, each $\mathscr A_k$ is a union of cubes in $\mathcal C_k$. Also $\bigcup_{k\in I}\mathscr A_k=\bigcup_{k\in I}G_k$, since each point $X$ in the latter union belongs to $\mathscr A_k$ for the largest $k$ with $X\in G_k$. If $j-k\in2\mathbb N$, then $\mathscr A_j\cap\mathscr A_k=\varnothing$. Hence $\sum_{k\in I}\mathbf1_{\mathscr A_k}\le2$, and
\[
 \sum\limits_{k\in I}\int_{\mathscr A_k} f_k\,\mathrm d\nu=\sum\limits_{k\in I}\int_{\mathscr A_k}f\,\mathrm d\nu\le2m,\qquad
 \sum\limits_{k\in I}\nu(\mathscr A_k)\le16e\frac{m}{\lambda} .
\]
Fix $k\in I$, and take $X\in E_\theta\setminus\bigcup\limits_{j\in I}\mathscr A_j$ satisfying $k(X)=k$. By the definitions of $a_k$ and $r'$,
\[
 U\triangleq\bigcup\limits_{\substack{J\in\mathcal C_k\\J\cap B(X,r(X))\ne\varnothing}}J
 \subset B(X,r')\subset B(X,\tfrac{3}{2}R_0^{k+1}).
\]
For every $j\in I$ with $j\ge k+2$, \eqref{r7:angle-Et} shows that $U$ is contained in the cube in $\mathcal C_j$ containing $X$. Since $X\notin G_j$ and $f_j$ is constant on this cube, $U\cap G_j=\varnothing$. Thus $U\cap G_k\subseteq\mathscr A_k$. Combining this with \eqref{r7:angle-localB} and \eqref{r7:angle-localvol}, we obtain
\[
 \begin{aligned}
 \lambda\nu(B(X,r(X)))
 &<\int_U f\,\mathrm d\nu=\int_U f_k\,\mathrm d\nu\\
 &\le \int_{B(X,r')} f_k\mathbf1_{\mathscr A_k}\,\mathrm d\nu
            +\frac{\lambda}{8e}\nu(B(X,r')),\\
 D_{r'}^\nu(f_k\mathbf1_{\mathscr A_k})(X)&>\frac{\lambda}{8e}.
 \end{aligned}
\]
By $R_0^k\le r'\le2R_0^{k+1}$ and \eqref{eq:mx-choices},
\[
 \nu(E_\theta)\le\sum\limits_{k\in I}\nu(\mathscr A_k)
 +\frac{8eL_{\rm loc}}{\lambda}\sum\limits_{k\in I}\int_{\mathscr A_k}f_k\,\mathrm d\nu
 \le \frac{16e(1+L_{\rm loc})m}{\lambda} .
\]
By Tonelli's theorem,
\[
 \frac{\nu(E)}{2}\le\int_E\omega\{\theta:X\in E_\theta\}\,\mathrm d\nu(X)
 =\int_{[0,a_{j_*})^{n+q}}\nu(E_\theta)\,\mathrm d\omega(\theta)
 \le\frac{16e(1+L_{\rm loc})m}{\lambda}.
\]
Take $I=\{-N,\ldots,N\}$ in \eqref{r7:angle-localE} and let $N\to\infty$. By the monotone convergence theorem,
\[
 \lambda\nu\{\mathcal M_\nu f>\lambda\}
 \le\|G\|_{L^1(\nu)}+32e(1+L_{\rm loc})m.
\]
This proves \eqref{eq:mm-local}.
\end{proof}

\subsection{Changes of center}\label{sub:ball-shifts}

Fix $B_\circ\ge1$ so that Lemma~\ref{lem:ma-fubini} holds with $L_0=10$ and $B_1=B_\circ$. Set
\begin{equation}\label{eq:mx-scale}
 \begin{gathered}
 \kappa\triangleq n^{\frac{1}{4}},\qquad \varepsilon\triangleq n^{-\frac{1}{40}},\qquad
 W\triangleq\varepsilon\sqrt n,\qquad b\triangleq\frac{\varepsilon^2}{M},\qquad
 \ell\triangleq\frac{\varepsilon}{\kappa}.
 \end{gathered}
\end{equation}
Since $1\le M\le n^{\frac{1}{10}}$, we have
\begin{equation}\label{eq:mm-scales}
 W=n^{\frac{19}{40}},\quad b^{-1}\le n^{\frac{3}{20}},\quad
 bM=n^{-\frac{1}{20}},\quad nb\ell^2=\frac{n^{\frac{2}{5}}}{M}\ge n^{\frac{3}{10}}.
\end{equation}
Retain the notation $s,R,u,\Lambda_{x,t}$ from \eqref{eq:mx-size} and \eqref{eq:mx-logdist}. For $1\le D\le\kappa^2$ and $C_0,c,B_1>0$,
let $P_D(X,r;C_0,c,B_1)$ denote the condition
\begin{equation}\label{eq:mx-PD}
 \Lambda_{x,t}\{|u|\le C_0D,\ |t-z|^2\le B_1 s\Xi\}\ge cD.
\end{equation}
For $j\in\mathbb Z$, write $\rho_j\triangleq re^{\frac{j+1}{n}}$.
\begin{lemma}\label{lem:mx-stir}
Suppose that $n$ is sufficiently large, $r>0$, and $D_s(t)\le\bar B\Delta$. For fixed $C_0>0$, when $|u|\le C_0\sqrt n+2$, we have
\begin{equation}\label{eq:mm-stir}
 N_{|X-Y|}(t)\asymp e^u N_r(t),\qquad
 N_{|X-Y|}(t)\,h_s(x-y)K_s(t,z)\asymp n^{-\frac{1}{2}}.
\end{equation}
For every integer $j$ with $|j|\le C_0\sqrt n+1$, we have
\begin{equation}\label{eq:mm-unit}
 \Lambda_{x,t}\{j\le u<j+1\}\le C_{B,C_0}\mathcal M_\nu f(X).
\end{equation}
For $1\le D\le\kappa^2$ and $c,B_1>0$, the condition $P_D(X,r;C_0,c,B_1)$ implies $\mathcal M_\nu f(X)\ge c_{B,C_0,c}>0$.
\end{lemma}
\begin{proof}
By \eqref{eq:mx-logdist}, we have $R=re^{\frac{u}{n}}$. For every $v$ between $s$ and $\frac{R^2}{n}$, \eqref{eq:ma-D} gives
$D_v(t)\le e^{\frac{2|u|}{n}}\bar B\Delta$. By \eqref{eq:ma-volume},
\[
 \left|\log\frac{J_{\frac{R^2}{n}}(t)}{J_s(t)}\right|
 \le\frac{|u|}{n}(q+e^{\frac{2|u|}{n}}\bar B\Delta)=o(1).
\]
Combining this with \eqref{eq:g-stir} and
\[
 \frac{N_R(t)}{N_r(t)}=e^u\frac{J_{\frac{R^2}{n}}(t)}{J_s(t)},\qquad
 N_R(t) h_s(x-y)K_s(t,z)
 =v_nR^n(2\pi s)^{-\frac{n}{2}}e^{-\frac{R^2}{2s}}\frac{J_{\frac{R^2}{n}}(t)}{J_s(t)}
\]
gives \eqref{eq:mm-stir}.
If $j\le u<j+1$, then \eqref{eq:mm-stir} gives
$N_R(t)\ge c_{B,C_0}N_{\rho_j}(t)$, and hence
\[
 \Lambda_{x,t}\{j\le u<j+1\}
 \le\frac{C_{B,C_0}\mu(B(X,\rho_j))}{N_{\rho_j}(t)}
 \le C_{B,C_0}D_{\rho_j}^\nu f(X).
\]
By \eqref{eq:mx-PD} and \eqref{eq:mm-unit},
\[
 cD\le\sum\limits_{\substack{j\in\mathbb Z\\-C_0D-1<j\le C_0D}}\Lambda_{x,t}\{j\le u<j+1\}
 \le(2C_0D+2)C_{B,C_0}\mathcal M_\nu f(X).
\]
\end{proof}

\begin{lemma}\label{lem:mm-dir}
Suppose that \eqref{eq:mx-spectral} holds and that $n$ is sufficiently large. Fix $C_0,B_1,c>0$. Recall $p_x(y)$ from \eqref{eq:mx-size} and $W,\ell$ from \eqref{eq:mx-scale}. If there are $\frac{1}{2}\le r\le n^6$ and
$e\in S^{n-1}$ such that $D_s(t)\le\frac{\bar B\Delta}{2}$ and
\begin{equation}\label{eq:mm-dir}
 \Lambda_{x,t}\{|u|\le C_0 W,\ |t-z|^2\le B_1s\Xi,\
             \langle p_x(y),e\rangle\ge\ell\}\ge cW ,
\end{equation}
then all such $X$ belong to a Borel set of $\nu$-measure at most $C\mathsf D m$, where $C$ depends only on $B,C_0,B_1,c$.
\end{lemma}

\begin{proof}
Set $G\triangleq\{\mathcal T_* f\le e^{\frac{\kappa}{4}}\}$. By \eqref{eq:mm-heat}, $\nu(G^c)\le C\mathsf D e^{-\frac{\kappa}{4}}m$.
By the dominated convergence theorem, each $\mathcal T_s f$ is continuous, so $G=\bigcap\limits_{s>0}\{\mathcal T_s f\le e^{\frac{\kappa}{4}}\}$ is closed. Retain $r_j$ from \eqref{r7:angle-ri}, and set
\[
 \mathcal J\triangleq\left\{j\in\mathbb Z:\frac{1}{4}\le r_j\le2n^6\right\},\quad
 \#\mathcal J\le 1+n\log(8n^6).
\]
Fix $C_1>4B_1+1$. For $j\in\mathcal J$, let $\mathcal D_j(Y)$ denote the set of all $\theta\in S^{n-1}$ for which \eqref{eq:mx-calD} holds for some $(\delta,t')\in\mathbb R\times\mathbb R^q$.
\begin{equation}\label{eq:mx-calD}
 \begin{gathered}
 1-\frac{C_1\Xi}{n}\le\delta\le e^{\frac{1}{n}},\qquad D_{\frac{r_j^2}{n}}(t')\le\bar B\Delta,\qquad
 |t'-z|^2\le \frac{2B_1 r_j^2\Xi}{n},\\
 (y-r_j\delta\theta,t')\in G .
 \end{gathered}
\end{equation}
By \eqref{eq:mx-calD}, $(\delta,t'-z)$ belongs to the compact set
\[
 \left[1-\frac{C_1\Xi}{n},e^{\frac{1}{n}}\right]\times
 \overline B\left(0,r_j\sqrt{\frac{2B_1\Xi}{n}}\right).
\]
Thus $\{(Y,\theta):\theta\in\mathcal D_j(Y)\}$ is closed. Set
\[
 j_*(Y)\triangleq\min\limits\{j\in\mathcal J:\sigma_{n-1}(\mathcal D_j(Y))\ge n^{-40}\},\qquad \min\limits\varnothing\triangleq +\infty .
\]
By Tonelli's theorem, the map $Y\mapsto\sigma_{n-1}(\mathcal D_j(Y))$ is measurable. Thus, for $l\in\mathbb Z$,
\[
 \{j_*\le l\}=\bigcup\limits_{\substack{j\in\mathcal J\\j\le l}}
 \{Y:\sigma_{n-1}(\mathcal D_j(Y))\ge n^{-40}\}\in\mathcal B(\mathbb R^{n+q}).
\]

Suppose that $X\in G$ satisfies \eqref{eq:mm-dir}, and that $Y$ belongs to the domain of integration on the left-hand side of \eqref{eq:mm-dir}. Take $j\triangleq\lfloor n\log R\rfloor$. By \eqref{eq:mx-logdist} and \eqref{eq:ma-D},
\[
 \begin{gathered}
 1\le \frac{R}{r_j}<e^{\frac{1}{n}},\qquad
 |\log(\frac{r_j}{r})|\le\frac{C_0W+1}{n},\qquad \frac{1}{4}\le r_j\le2n^6,\\
 D_{\frac{r_j^2}{n}}(t)\le2D_s(t),\qquad |t-z|^2\le\frac{2B_1 r_j^2\Xi}{n},\\
 1-\frac{2B_1\Xi}{n}\le\frac{R}{r_j}\sqrt{1-\frac{|t-z|^2}{R^2}}
 =\frac{|x-y|}{r_j}\le e^{\frac{1}{n}}.
 \end{gathered}
\]
Thus, taking $t'= t$ and $\delta=\frac{|x-y|}{r_j}$ in \eqref{eq:mx-calD} gives $p_x(y)\in\mathcal D_j(Y)$.
For each $j\in\mathcal J$, take $r= 1$ and $I= [j,j+1)$ in \eqref{eq:mx-polar} to obtain
\begin{equation}\label{mix:small-caps}
 \begin{aligned}
 &\int_{\mathbb R^{n+q}}\Lambda_{x,t}\{j\le n\log R<j+1,\ j<j_*(Y),\
                      p_x(y)\in\mathcal D_j(Y)\}\,\mathrm d\nu(X)\\
 &\qquad\le eP(A)\int_{\{j<j_*(Y)\}}\sigma_{n-1}(\mathcal D_j(Y))\,\mathrm d\mu(Y)
 \le en^{-40}P(A)m .
 \end{aligned}
\end{equation}
Let $A_j(X)$ denote the integrand with respect to $\nu$ on the left-hand side of \eqref{mix:small-caps}. Integrating the sum of the $A_j$ over its level set gives
\[
 Z_0\triangleq\left\{X:\sum\limits_{j\in\mathcal J} A_j(X)>\frac{cW}{2}\right\},\qquad
 \nu(Z_0)\lesssim\frac{n\log n}{W}n^{-40}P(A)m.
\]
For $X\in G\setminus Z_0$ satisfying \eqref{eq:mm-dir}, let $E$ be the intersection of the domain of integration in \eqref{eq:mm-dir} with $\{j_*(Y)\le n\log R\}$. Then $\Lambda_{x,t}(E)\ge\frac{cW}{2}$.

Set
\[
 \mathcal H\triangleq\left\{h\in\mathbb Z:[e^{hb},e^{(h+1)b})\cap
 \left[\frac{1}{2},n^6\right]\ne\varnothing\right\}.
\]
For each $h\in\mathcal H$, take $a_h\triangleq\frac{e^{2hb-8b}}{n}$. Fix $C_{\rm rad}>0$, and set
\begin{equation}\label{eq:mx-Fh}
 \begin{aligned}
 S_h(w,t)&\triangleq\left\{Y:
  \left|\frac{|y-w|}{\sqrt{a_h}}-\sqrt n\right|\le C_{\rm rad}\varepsilon,\
        |t-z|^2\le2B_1 a_h\Xi\right\},\\
 F_h(w,t)&\triangleq\frac{\mathbf1_{\{D_{a_h}(t)\le\bar B\Delta,\ \mathcal T_{a_h} f(w,t)>e^{\kappa}\}}}{\varepsilon}
 \int_{S_h(w,t)\cap\{j_*\le(h+2)bn\}} h_{a_h}(w-y)K_{a_h}(t,z)\,\mathrm d\mu(Y).
 \end{aligned}
\end{equation}
Take $h\triangleq\lfloor\frac{\log r}{b}\rfloor\in\mathcal H$ and $v\triangleq s-a_h$. Then \eqref{eq:ma-D} gives
\[
 8b\le e^{8b}-1\le\frac{v}{a_h}<e^{10b}-1\le12b,\qquad
 D_{a_h}(t)\le\frac{s}{a_h}D_s(t)\le\bar B\Delta .
\]
For $Y\in E$, \eqref{eq:mm-scales} gives $C_0W<nb$, and hence
\[
 j_*(Y)\le n\log r+C_0W\le(h+2)bn,\qquad
 |t-z|^2\le B_1s\Xi\le2B_1a_h\Xi .
\]
By the monotonicity of $J_s(t)$ in $s$ in \eqref{eq:ma-volume} and by \eqref{eq:mx-operators},
\[
 \frac{K_{a_h}(t,z)}{K_s(t,z)}\ge \exp\left(-\frac{v|t-z|^2}{2a_h s}\right)
 \ge e^{-C b\Xi}\gtrsim 1.
\]
Write $\eta\triangleq\frac{v}{s}$. Since $s=a_h+v$,
\begin{equation}\label{mix:bridge}
 \begin{aligned}
 \frac{|x-w|^2}{v}+\frac{|w-y|^2}{a_h}
 &=\frac{|x-y|^2}{s}+\frac{|w-x-\eta(y-x)|^2}{a_h\eta},\\
 h_v(x-w)h_{a_h}(w-y)&=h_s(x-y)h_{a_h\eta}(w-x-\eta(y-x)).
 \end{aligned}
\end{equation}
In the last factor of \eqref{mix:bridge}, make the change of variables
\[
 w=Z(U)\triangleq x+\eta(y-x)+\sqrt{a_h\eta}\,U,\qquad
 h_{a_h\eta}(w-x-\eta(y-x))\,\mathrm dw=\mathrm d\gamma_n(U).
\]
On $E$, $\frac{|y-x|^2}{s}=ne^{\frac{2u}{n}}-\frac{|t-z|^2}{s}=n+O(W+\Xi)=n+O(W)$. Writing $Z=Z(U)$ and expanding $Q\triangleq\frac{|Z-y|^2}{a_h}$ as in \eqref{anew:normal}, we have
\[
 \begin{aligned}
 \bar Q\triangleq\int_{\mathbb R^n} Q\,\mathrm d\gamma_n
 &=n\eta+(1-\eta)\frac{|y-x|^2}{s}=n+O(W),\\
 \int_{\mathbb R^n} (Q-\bar Q)^2\,\mathrm d\gamma_n
 &=2n\eta^2+4\eta(1-\eta)\frac{|y-x|^2}{s}=O(nb)=O(W^2).
 \end{aligned}
\]
Since $|\sqrt Q-\sqrt n|\le|Q-n|/\sqrt n$ and $\varepsilon\sqrt n=W$, applying Markov's inequality to $(Q-n)^2$ gives, for sufficiently large $C_{\rm rad}$,
\[
 \gamma_n\{U:Y\notin S_h(Z,t)\}
 \le\frac{\int_{\mathbb R^n}(Q-n)^2\,\mathrm d\gamma_n}{C_{\rm rad}^2W^2}\le\frac{1}{4}.
\]
Moreover, \eqref{eq:mm-dir} yields
\[
 \begin{gathered}
 \frac{\langle Z-x,e\rangle}{\sqrt v}
 =\frac{\sqrt\eta\,\langle y-x,e\rangle}{\sqrt s}+\sqrt{\frac{a_h}{s}}\langle U,e\rangle,\\
 \frac{\sqrt\eta\,\langle y-x,e\rangle}{\sqrt s}
 \ge\frac{\sqrt\eta\,|y-x|}{\sqrt s}\ell\ge c_1\sqrt{nb}\,\ell .
 \end{gathered}
\]
Write $V\triangleq\{w:\langle w-x,e\rangle\ge \frac{c_1\sqrt{vnb}\,\ell}{2}\}$.
Since $\int_{\mathbb R^n}\langle U,e\rangle^2\,\mathrm d\gamma_n(U)=1$ and $a_h\le s$, \eqref{eq:mm-scales} gives $\gamma_n\{U:Z\notin V\}\le\frac{4}{c_1^2nb\ell^2}\le\frac{1}{4}$. Combining the two bounds and integrating $h_v$ over the half-space $V$ \cite[Proposition 2.1.2]{Vershynin2018}, we obtain
\[
 \gamma_n\{U:Y\in S_h(Z,t),\ Z\in V\}\ge\frac{1}{2},\qquad
 \int_V h_v(x-w)\,\mathrm dw\le e^{-c_2nb\ell^2}.
\]
Let $I_h(w,t)$ denote the integral on the right-hand side of \eqref{eq:mx-Fh}. By $0\le I_h\le\mathcal T_{a_h} f$, $D_{a_h}(t)\le\bar B\Delta$, \eqref{mix:bridge}, and Tonelli's theorem,
\[
 \begin{aligned}
 \varepsilon F_h(w,t)&\ge I_h(w,t)-e^{\kappa},\\
 \int_V h_v(x-w)I_h(w,t)\,\mathrm dw
 &\ge\int_E h_s(x-y)K_{a_h}(t,z)
 \gamma_n\{U:Y\in S_h(Z,t),\,Z\in V\}\,\mathrm d\mu(Y).
 \end{aligned}
\]
Combining this with \eqref{eq:mm-stir} and $\Lambda_{x,t}(E)\ge\frac{cW}{2}$, we obtain
\[
 \begin{aligned}
 H_v^xF_h(x,t)
 &\ge \frac{1}{2\varepsilon}\int_E h_s(x-y)K_{a_h}(t,z)\,\mathrm d\mu(Y)
             -\frac{\exp(\kappa-c_2nb\ell^2)}{\varepsilon}\\
 &\ge \frac{c'}{\varepsilon\sqrt n}\Lambda_{x,t}(E)-o(1)
 \ge c''>0 .
 \end{aligned}
\]

Write $F\triangleq\sum\limits_{h\in\mathcal H}F_h$. By $\int_{\mathbb R^n}F_h(w,t)\,\mathrm dw\le\frac{m}{\varepsilon J_{a_h}(t)}$, Fubini's theorem, and Theorem~\ref{th:joint} applied to Lebesgue measure on $\mathbb R^n$ with dimension bound $n+q$ (so that $d=0$, $\mathcal T_s=H_s$ and $\widetilde P(0)=1$),
\[
 \nu\{\sup\limits_{v>0}H_v^x F\ge c''\}\le C\mathsf H_n\|F\|_{L^1(\nu)},\qquad
 \mathsf H_nP(A)\lesssim\mathsf D .
\]
Set
\[
 \mathcal H_0(Y)\triangleq\{h\in\mathcal H:(h-10)bn\le j_*(Y)\le(h+2)bn\},\qquad
 \#\mathcal H_0(Y)\le13 .
\]
In polar coordinates the radial density of $\gamma_n$ is $\psi_n(u)\triangleq nv_n(2\pi)^{-n/2}u^{n-1}e^{-u^2/2}$ for $u>0$. Taking $R=r=\sqrt n$ in \eqref{eq:g-stir} gives
\[
 \sup\limits_{u>0}\psi_n(u)
 =\frac{nv_n(n-1)^{\frac{n-1}{2}}e^{-\frac{n-1}{2}}}{(2\pi)^{\frac{n}{2}}}
 \le\sqrt{en}\,v_n\left(\frac{n}{2\pi e}\right)^{\frac{n}{2}}\le C .
\]
Write
\[
 W_h(w,t,Y)\triangleq\mathbf1_{S_h(w,t)}(Y)h_{a_h}(w-y)K_{a_h}(t,z).
\]
Recall $m_{a_h}(z)$ from \eqref{eq:ma-path}. By Tonelli's theorem,
\begin{align}
 \int_{\mathbb R^{n+q}} W_h(w,t,Y)\,\mathrm d\nu(w,t)
 &\le m_{a_h}(z)\,\int_{|u-\sqrt n|\le C_{\rm rad}\varepsilon}\psi_n(u)\,\mathrm du
 \le C P(A)\varepsilon,\notag\\
 \frac{1}{\varepsilon}\int_{\mathbb R^{n+q}}\sum\limits_{h\in\mathcal H_0(Y)}
 \int_{\mathbb R^{n+q}} W_h(w,t,Y)\,\mathrm d\nu(w,t)\,\mathrm d\mu(Y)
 &\le 13CP(A)m.\label{mix:close}
\end{align}

Fix $h\in\mathcal H$ and $Y$ satisfying $j_*(Y)<(h-10)bn$. For $w\in\mathbb R^n$, write $P_Y\triangleq\frac{y-w}{\sqrt{a_h}}$. Taking $P_Y=u\theta$ in polar coordinates gives \cite[Exercise 3.3.7]{Vershynin2018}
\[
 h_{a_h}(w-y)\,\mathrm dw=\mathrm d\sigma_{n-1}(\theta)\,\psi_n(u)\,\mathrm du .
\]
Since $\sigma_{n-1}(\mathcal D_{j_*(Y)}(Y))\ge n^{-40}$, \eqref{eq:g-conc} allows us to choose $C_{\rm ang}>0$ and write
\[
 \mathcal E_h(Y)\triangleq 
 \left\{w\ne y:\operatorname{dist}\left(\frac{P_Y}{|P_Y|},\mathcal D_{j_*(Y)}(Y)\right)
 > C_{\rm ang}\sqrt{\frac{\log n}{n}}\right\}.
\]
For each $j\in\mathcal J$, the graph of $\mathcal D_j$ is closed and $S^{n-1}$ is compact. Thus, for $u>0$, the set
\[
 \{(Y,v):\text{there exists }\theta\in\mathcal D_j(Y),\ |v-\theta|\leq u\}
\]
is closed. The measurability of $j_*$ implies that $\{(Y,w):j_*(Y)<(h-10)bn,\ w\in\mathcal E_h(Y)\}$ is a Borel set.
By \eqref{eq:mm-scales}, $\#\mathcal H\le 2+\frac{\log(2n^6)}{b}\le n$. Hence
\begin{align}
 \int_{\mathcal E_h(Y)}h_{a_h}(w-y)\,\mathrm dw&\le n^{-40},\notag\\
 \int_{\mathcal E_h(Y)\times\mathbb R^q} W_h(w,t,Y)\,\mathrm d\nu(w,t)
 &\le Cn^{-40}P(A)\varepsilon,\notag\\
 \frac{1}{\varepsilon}\sum\limits_{h\in\mathcal H}
 \int_{\{j_*<(h-10)bn\}}\int_{\mathcal E_h(Y)\times\mathbb R^q}
 W_h\,\mathrm d\nu\,\mathrm d\mu
 &\le Cn^{-39}P(A)m.\label{mix:far}
\end{align}

Fix $h\in\mathcal H$ and $j\in\mathcal J$ with $j<(h-10)bn$. Since
$\frac{1}{4n^6}\le \frac{r_j}{\sqrt{n a_h}}=e^{\frac{j}{n}-(h-4)b}<e^{-6b}$, set
\[
 d\triangleq 1-\frac{r_j}{\sqrt{n a_h}},\qquad \tau\triangleq (1-d^2)a_h,\qquad
 d\gtrsim b,\quad 1>d,\quad \frac{\tau}{a_h}\gtrsim n^{-6}.
\]
When $q\ge1$, for $k\in\mathbb Z^q$ set
\[
 J_k\triangleq\sqrt{\frac{\tau}{q}}\,(k+[0,1)^q),\qquad
 \mathscr J_{hj}(t)\triangleq
 \{J_k:k\in\mathbb Z^q,\ J_k\cap\overline B(t,\sqrt{2B_1a_h\Xi})\ne\varnothing\}.
\]
When $q=0$, set $\mathscr J_{hj}(t)\triangleq\{\{0\}\}$. By \eqref{eq:mx-spectral}, for $J\in\mathscr J_{hj}(t)$ we have
\[
 \operatorname{diam}J\le\sqrt\tau,\qquad
 \#\mathscr J_{hj}(t)\le\left(3+C\sqrt{\frac{q a_h\Xi}{\tau}}\right)^q
 \le \exp(C\Xi\log n).
\]
For $J\in\mathscr J_{hj}(t)$, set $\xi_{hjJ}(w,t)=0$ if $F_h(w,t)=0$, and, if $F_h(w,t)>0$, set
\[
 \begin{aligned}
 E_J&\triangleq\{Y\in S_h(w,t):z\in J,\ j_*(Y)=j,\ w\notin\mathcal E_h(Y)\},\\
 \xi_{hjJ}(w,t)&\triangleq\frac{1}{\mathcal T_{a_h} f(w,t)}\int_{E_J}
 h_{a_h}(w-y)K_{a_h}(t,z)\,\mathrm d\mu(Y).
 \end{aligned}
\]
In what follows, suppose that $\xi_{hjJ}(w,t)>0$, so that $F_h(w,t)>0$. Set
\[
 \mathrm d\pi(Y)\triangleq
 \frac{\mathbf1_{E_J}(Y)h_{a_h}(w-y)K_{a_h}(t,z)}{\xi_{hjJ}(w,t)\mathcal T_{a_h} f(w,t)}\,\mathrm d\mu(Y).
\]
For $Y\in E_J$, choose $\theta,\delta,t'$ satisfying \eqref{eq:mx-calD} and $|\frac{P_Y}{|P_Y|}-\theta|\le C_{\rm ang}\sqrt{\frac{\log n}{n}}$. Then
\[
 E_Y\triangleq(1-d)(P_Y-\sqrt n\,\delta\theta),\qquad
 x'_Y\triangleq w+\sqrt{a_h}(dP_Y+E_Y),\qquad (x'_Y,t')\in G .
\]
Indeed, $x'_Y=y-r_j\delta\theta$, and
\[
 \frac{|E_Y|}{1-d}
 \le \big||P_Y|-\sqrt n\big|+\sqrt n\,|\frac{P_Y}{|P_Y|}-\theta|+\sqrt n|\delta-1|
 \le C_{\rm rad}\varepsilon+C\sqrt{\log n}+C\frac{\Xi}{\sqrt n} .
\]
The tuples $(Y,\theta,\delta,t')$ satisfying \eqref{eq:mx-calD} and $|\frac{P_Y}{|P_Y|}-\theta|\le C_{\rm ang}\sqrt{\frac{\log n}{n}}$ form a Borel set whose section at each $Y\in E_J$ is nonempty and compact. A Borel selection therefore exists by \cite[Theorem 18.18]{Kechris1995}.
For every $Y'=(y',z')\in E_J$, since $\frac{r_j^2}{n}=(1-d)^2a_h\le\tau$, we have
\[
 |t'-z'|\le |t'-z|+\sqrt\tau\le C\sqrt{\tau\Xi},\qquad
 |t'-t|\le |t'-z|+|z-t|\le C\sqrt{a_h\Xi}.
\]
By the monotonicity of $s\mapsto J_s(t')$ in \eqref{eq:ma-volume} and the concavity of $\log J_{a_h}$ in \eqref{eq:mx-operators},
\[
 \log\frac{J_\tau(t')}{J_{a_h}(t)}
 \le\log\frac{J_{a_h}(t')}{J_{a_h}(t)}
 \le\langle\nabla\log J_{a_h}(t),t'-t\rangle
 \le\sqrt{\frac{D_{a_h}(t)}{a_h}}\,|t'-t|\le C\Xi .
\]
Consequently,
\[
 \frac{K_\tau(t',z')}{K_{a_h}(t,z')}
 \ge e^{-C\Xi}\frac{J_{a_h}(t)}{J_\tau(t')}\ge e^{-C'\Xi}.
\]

By $\tau=(1-d^2)a_h$ and \eqref{eq:heatkernel},
\[
 \frac{h_\tau(x'_Y-y')}{h_{a_h}(w-y')}=\mathcal K_d(P_Y+\frac{E_Y}{d},P_{Y'}).
\]
Since $\xi_{hjJ}(w,t)\mathcal T_{a_h} f(w,t)\,\mathrm d\pi(Y')$ is a restriction of $h_{a_h}(w-y')K_{a_h}(t,z')\,\mathrm d\mu(Y')$, the inclusion $(x'_Y,t')\in G$ gives
\[
 \int_{E_J}\mathcal K_d(P_Y+\frac{E_Y}{d},P_{Y'})\,\mathrm d\pi(Y')
 \le e^{C'\Xi}\frac{\mathcal T_\tau f(x'_Y,t')}{\xi_{hjJ}(w,t)\mathcal T_{a_h} f(w,t)}
 \le \frac{e^{C'\Xi-\frac{3\kappa}{4}}}{\xi_{hjJ}(w,t)}.
\]
Write $\widehat P_Y\triangleq P_Y+\frac{E_Y}{2d}$ and $Q(Y,Y')\triangleq\mathcal K_d(P_Y+\frac{E_Y}{d},P_{Y'})$.
By \eqref{eq:ma-small}, $\frac{\Xi}{\sqrt n}=o(1)$. Thus the estimate for $|E_Y|$ above gives, for $Y,Y'\in E_J$,
\[
 |E_Y|+|E_{Y'}|\le C(1-d)\sqrt{\log n}.
\]
Since $2\langle E_Y,E_{Y'}\rangle\le |E_Y|^2+|E_{Y'}|^2$ and $d\gtrsim b$, we have
\[
 \begin{aligned}
 \frac{|E_Y|^2+|E_{Y'}|^2+\frac{2\langle E_Y,E_{Y'}\rangle}{d}}{8(1-d^2)}
 &\le \frac{(1+\frac{1}{d})(|E_Y|^2+|E_{Y'}|^2)}{8(1-d^2)}
 =\frac{|E_Y|^2+|E_{Y'}|^2}{8d(1-d)}\\
 &\le C\frac{(1-d)\log n}{d}\le C\frac{\log n}{b}.
 \end{aligned}
\]
By the arithmetic--geometric mean inequality and \eqref{eq:g-mehler}, for every $Y,Y'\in E_J$,
\[
 \begin{aligned}
 &\frac{Q(Y,Y')+Q(Y',Y)}{2}\ge\sqrt{Q(Y,Y')Q(Y',Y)}\\
 &\quad=\mathcal K_d(\widehat P_Y,\widehat P_{Y'})\exp\left(
 -\frac{|E_Y|^2+|E_{Y'}|^2+\frac{2\langle E_Y,E_{Y'}\rangle}{d}}{8(1-d^2)}
 \right)\\
 &\quad\ge e^{-C\frac{\log n}{b}}\mathcal K_d(\widehat P_Y,\widehat P_{Y'}).
 \end{aligned}
\]
Integrating over $E_J^2$ and interchanging $Y$ and $Y'$ in the integral of $Q(Y',Y)$, we obtain
\[
 \iint_{E_J^2} Q(Y,Y')\,\mathrm d\pi(Y)\,\mathrm d\pi(Y')
 \ge e^{-C\frac{\log n}{b}}\iint_{E_J^2} \mathcal K_d(\widehat P_Y,\widehat P_{Y'})\,
              \mathrm d\pi(Y)\,\mathrm d\pi(Y').
\]
Applying \eqref{eq:g-energy-lower} to $(\widehat P)_\#\pi$ and using \eqref{eq:mm-scales}, we obtain
\[
 e^{-C\frac{\log n}{b}}\le\iint_{E_J^2} Q\,\mathrm d\pi\,\mathrm d\pi
 \le\frac{e^{C'\Xi-\frac{3\kappa}{4}}}{\xi_{hjJ}(w,t)}.
\]
Since $C'\Xi+C\frac{\log n}{b}=o(\kappa)$, we have $\xi_{hjJ}(w,t)\le e^{-\frac{\kappa}{2}}$. This estimate also holds when $\xi_{hjJ}(w,t)=0$. By \eqref{eq:mm-heat} and $\#\mathcal J\le C n\log n$,
\begin{align}
 &\frac{1}{\varepsilon}\sum\limits_{h\in\mathcal H}
 \sum\limits_{\substack{j\in\mathcal J\\j<(h-10)bn}}
 \int_{\mathbb R^{n+q}}\sum\limits_{J\in\mathscr J_{hj}(t)}
 \xi_{hjJ}(w,t)\mathcal T_{a_h} f(w,t)\,\mathrm d\nu(w,t)\notag\\
 &\qquad\le \frac{Cn^2\log n}{\varepsilon}
 \exp\left(C\Xi\log n-\frac{\kappa}{2}\right)P(A)m=o(P(A)m).\label{mix:remaining}
\end{align}
By \eqref{eq:mx-Fh}, \eqref{mix:close}, \eqref{mix:far}, and \eqref{mix:remaining}, $\|F\|_{L^1(\nu)}\le CP(A)m$. Set $Z\triangleq G^c\cup Z_0\cup\{\sup\limits_{v>0}H_v^x F\ge c''\}$. Then
\[
 \nu(Z)\le C\mathsf D m+C\mathsf H_nP(A)m\le C'\mathsf D m.\qedhere
\]
\end{proof}

\begin{lemma}\label{lem:mm-shift}
Recall $X_H$ from \eqref{eq:mx-XH} and $\kappa$ from \eqref{eq:mx-scale}. Under \eqref{eq:mx-spectral}, fix $C_0,c>0$, $H\ge1$, and $1\le B_1\le8B_\circ$. There are constants $p_0,c_3,c_4,C_3,C>0$, depending only on $B,C_0,c,H,B_1$, such that, for all sufficiently large $n$, there is a Borel set $Z\subset\mathbb R^{n+q}$ with $\nu(Z)\le CP(A)m$ for which the following holds whenever $X\in X_H\setminus Z$.
Let $r>0$ and $1\le D\le\kappa^2$ satisfy $D_s(t)\le\frac{\bar B\Delta}{2}$ and \eqref{eq:mx-PD}. For $0\le v\le2\kappa$, put $x_*\triangleq x+\frac{vrg}{n}$. Then for $g$ in a set of $\gamma_n$-measure at least $p_0$ we have
\begin{equation}\label{eq:mm-shift}
 \Lambda_{x_*,t}\{|u_{x_*,t;r}+\frac{v^2}{2}|\le C_3(D+\kappa),\
                         |t-z|^2\le B_1s\Xi\}\ge c_3D .
\end{equation}
When $D=1$ and $v=\kappa$, we may additionally require the existence of a measure $\eta\le\Lambda_{x_*,t}$
of mass at least $c_3$ on the set in \eqref{eq:mm-shift} and zero elsewhere, such that
\begin{equation}\label{eq:mm-strip}
 \begin{aligned}
 |\kappa\langle g,p_{x_*}(y)\rangle+u_{x_*,t;r}+\frac{\kappa^2}{2}|&\le C_3
                                      &&\quad\eta\text{-almost everywhere},\\
 \eta\{p_{x_*}(y)\in B(e,\frac{1}{8})\}&\le C e^{-c_4\kappa^2}
                                      &&\quad e\in S^{n-1}.
 \end{aligned}
\end{equation}
\end{lemma}

\begin{proof}
For $j\in\mathbb Z$, set
\[
 E_j\triangleq\{Y:j\le u<j+1,\ |u|\le C_0D,\ |t-z|^2\le B_1s\Xi\},
 \qquad a_j\triangleq\Lambda_{x,t}(E_j).
\]
By \eqref{eq:mx-PD} and $\#\{j\in\mathbb Z:a_j>0\}\le 2C_0D+2$, we have
\[
 I\triangleq\{j\in\mathbb Z:a_j\ge \frac{c}{4C_0+6}\},\qquad
 T\triangleq\sum\limits_{j\in I}a_j\ge cD-(2C_0D+2)\frac{c}{4C_0+6}\ge \frac{cD}{2} .
\]
For $j\in I$, since $|j|\le C_0\kappa^2+1$, \eqref{eq:ma-D} and \eqref{eq:mm-stir} give
\[
 \begin{aligned}
 D_{\frac{\rho_j^2}{n}}(t)&\le2D_s(t)\le\bar B\Delta,\qquad
 E_j\subset B(X,\rho_j)\cap\{|t-z|^2\le\frac{2B_1\rho_j^2\Xi}{n}\},\\
 \mu(E_j)&=\int_{E_j}N_R(t)\,\mathrm d\Lambda_{x,t}
       \ge c' a_j N_{\rho_j}(t)\ge\frac{c'c}{4C_0+6}N_{\rho_j}(t).
 \end{aligned}
\]
Recall $\Psi$ from \eqref{eq:mx-tensor}. Take the set $Z$ in Lemma~\ref{lem:ma-angle} corresponding to $\bar B,2B_1,H,\frac{c'c}{4C_0+6}$. Fix $X\in X_H\setminus Z$, choose $\omega_j$ satisfying \eqref{eq:ma-angle} for each $j\in I$, and write
$\omega\triangleq\frac{1}{T}\sum\limits_{j\in I}a_j\omega_j$.
By $N_R(t)\le N_{\rho_j}(t)$ on $E_j$, \eqref{eq:mx-tensor}, and the convexity of the squared norm, we have
\[
 \begin{aligned}
 &\mathrm d\omega\le\frac{2}{c'T}\sum\limits_{j\in I}\frac{\mathbf1_{E_j}\,\mathrm d\mu}{N_{\rho_j}(t)}
              \le \frac{C}{D}\,\mathrm d\Lambda_{x,t},\\
 &\iint_{(\mathbb R^{n+q})^2} e^{10\kappa^2|\langle p_x(y),p_x(y')\rangle|}\,\mathrm d\omega(Y)\,\mathrm d\omega(Y')\\
 &\qquad\le2\left\|\int_{\mathbb R^{n+q}}\Psi(p_x(y))\,\mathrm d\omega\right\|^2
 \le\frac{2}{T}\sum\limits_{j\in I}a_j\left\|\int_{E_j}\Psi(p_x(y))\,\mathrm d\omega_j\right\|^2
 \le2C_* .
 \end{aligned}
\]
Set $\mathrm d\omega_g\triangleq\mathbf1_{\{|\langle g,p_x(y)\rangle-v|\le2\}}
 e^{v\langle g,p_x(y)\rangle-\frac{v^2}{2}}\,\mathrm d\omega$.\par
\noindent Write $T_g\triangleq\int_{\mathbb R^{n+q}}\mathrm d\omega_g$ and $I_g\triangleq\iint_{(\mathbb R^{n+q})^2} e^{\kappa^2|\langle p_x(y),p_x(y')\rangle|}\,\mathrm d\omega_g(Y)\,\mathrm d\omega_g(Y')$.
Set $a_*\triangleq\gamma_1([-2,2])$. Recall that $\int_{\mathbb R^n} e^{\langle g,a\rangle}\,\mathrm d\gamma_n(g)=e^{|a|^2/2}$ for $a\in\mathbb R^n$ \cite[equation (2.12)]{Vershynin2018}. Integrating first in the direction $p_x(y)$ gives the first identity below. For the second bound, we drop the two indicators in $I_g$ and take $a=v(p_x(y)+p_x(y'))$. Since $|p_x(y)|=1$ and $v^2\le4\kappa^2$, we obtain
\[
 \begin{aligned}
 &\int_{\mathbb R^n} T_g\,\mathrm d\gamma_n(g)=\int_{v-2}^{v+2}e^{v a-\frac{v^2}{2}}\,\mathrm d\gamma_1(a)=a_*,\\
 &\int_{\mathbb R^n} T_g^2\,\mathrm d\gamma_n(g)\le\int_{\mathbb R^n} I_g\,\mathrm d\gamma_n(g)\\
 &\qquad\le\iint_{(\mathbb R^{n+q})^2} e^{\kappa^2|\langle p_x(y),p_x(y')\rangle|+v^2\langle p_x(y),p_x(y')\rangle}
        \,\mathrm d\omega(Y)\,\mathrm d\omega(Y')\le2C_* .
 \end{aligned}
\]
By the Cauchy--Schwarz inequality,
\[
 \frac{a_*}{2}\le\int_{\{T_g\ge\frac{a_*}{2}\}}T_g\,\mathrm d\gamma_n(g)
 \le(2C_*\,\gamma_n\{g:T_g\ge \frac{a_*}{2}\})^{\frac{1}{2}}.
\]
Take $p_0\triangleq\frac{a_*^2}{16C_*}$ and choose $C$ so that $\frac{2C_*}{C}+\frac{2}{C^2}\le p_0$. Since $\int_{\mathbb R^n}(|g|^2-n)^2\,\mathrm d\gamma_n(g)=2n$, Markov's inequality and Chebyshev's inequality give
\[
 \gamma_n\{g:I_g>C\}\le\frac{2C_*}{C},\qquad
 \gamma_n\{g:\big||g|^2-n\big|>C\sqrt n\}\le\frac{2}{C^2}.
\]
The union of these two sets has $\gamma_n$-measure at most $p_0$. Since $\gamma_n\{g:T_g\ge a_*/2\}\ge2p_0$, we obtain
\begin{equation}\label{mix:good-g}
 \gamma_n\{g:T_g\ge \frac{a_*}{2},\ I_g\le C,\ \big||g|^2-n\big|\le C\sqrt n\}\ge p_0 .
\end{equation}

Fix $g$ satisfying the three inequalities in \eqref{mix:good-g}. Then the bound $|t-z|^2\le B_1s\Xi$ gives, for $\omega_g$-almost every $Y$,
\[
 \frac{|y-x|}{r}=e^{\frac{u}{n}}(1+O(\frac{\Xi}{n})),\qquad
 |\langle g,p_x(y)\rangle-v|\le2 .
\]
Write $R_*\triangleq |(x_*,t)-Y|$. Expanding $R_*^2$ gives
\begin{equation}\label{mix:expand-u}
 \begin{aligned}
 u_{x_*,t;r}&=u+\frac{n}{2}\log\left(1-\frac{2v}{n} e^{-\frac{2u}{n}}\frac{|y-x|}{r}\langle g,p_x(y)\rangle
                             +\frac{v^2}{n^2}e^{-\frac{2u}{n}}|g|^2\right)\\
     &=u-v\langle g,p_x(y)\rangle+\frac{v^2}{2}+O(1).
 \end{aligned}
\end{equation}
Set $\delta\triangleq\frac{R_*^2}{R^2}-1$. By $|u|\le C_0\kappa^2$, $0\le v\le 2\kappa$, and \eqref{eq:mm-scales},
\begin{align*}
 &|\delta|\lesssim\frac{\kappa^2}{n},\qquad
 n|\log(1+\delta)-\delta|\lesssim n\delta^2\lesssim\frac{\kappa^4}{n}=1,\\
 &\left|\frac{n\delta}{2}+v\langle g,p_x(y)\rangle-\frac{v^2}{2}\right|\\
 &\quad\le v|\langle g,p_x(y)\rangle|
 \left|e^{-\frac{2u}{n}}\frac{|y-x|}{r}-1\right|
 +\frac{v^2}{2}\left|e^{-\frac{2u}{n}}\frac{|g|^2}{n}-1\right|\\
 &\quad\lesssim \frac{\kappa^2(\kappa^2+\Xi)}{n}+\frac{\kappa^2}{\sqrt n}\lesssim1 .
\end{align*}
Thus \eqref{mix:expand-u} gives $|u_{x_*,t;r}+\frac{v^2}{2}|\le C_0D+2v+O(1)\le C_3(D+\kappa)$.
By \eqref{eq:mm-stir},
\[
 \frac{\mathrm d\Lambda_{x_*,t}}{\mathrm d\Lambda_{x,t}}(Y)
 =\frac{N_R(t)}{N_{R_*}(t)}\asymp e^{u-u_{x_*,t;r}}
 \asymp e^{v\langle g,p_x(y)\rangle-\frac{v^2}{2}}.
\]
Let $E_*$ denote the domain of integration on the left-hand side of \eqref{eq:mm-shift}. Then
\[
 \mathrm d\omega_g\le\frac{C'}{D}\mathbf1_{E_*}\,\mathrm d\Lambda_{x_*,t},
 \qquad
 \Lambda_{x_*,t}(E_*)\ge \frac{D}{C'}T_g\ge \frac{a_*}{2C'}D .
\]
Hence \eqref{eq:mm-shift} holds with $c_3\triangleq\frac{a_*}{2C'}$.
When $D=1$ and $v=\kappa$,
\[
 \langle g,p_{x_*}(y)\rangle
 =\frac{|y-x|}{|y-x_*|}\langle g,p_x(y)\rangle
   -\frac{\kappa r}{n|y-x_*|}|g|^2=O(1).
\]
Here \eqref{mix:good-g}, \eqref{mix:expand-u}, and \eqref{eq:mx-PD} give $\frac{|y-x_*|}{r}=1+O(\frac{\kappa^2}{n})$, $|\langle g,p_x(y)\rangle-\kappa|\le2$, and $\frac{|g|^2}{n}=1+O(n^{-\frac{1}{2}})$. Consequently,
\begin{align*}
 u-u_{x_*,t;r}&=\frac{n}{2}\log\left(1+\frac{2\kappa r\langle y-x_*,g\rangle}{nR_*^2}
                  +\frac{\kappa^2r^2|g|^2}{n^2R_*^2}\right)\\
 &=\kappa\langle g,p_{x_*}(y)\rangle+\frac{\kappa^2}{2}
   +O\left(\frac{\kappa^4}{n}+\frac{\kappa^2}{\sqrt n}\right).
\end{align*}
Taking $\eta\triangleq\frac{\omega_g}{C'}$, the bound $|u|\le C_0$ yields the first assertion of \eqref{eq:mm-strip}.
Moreover, $|p_{x_*}(y)-p_x(y)|\le\frac{2|x_*-x|}{|y-x|}=O(\frac{\kappa}{\sqrt n})$. Write
$E_e\triangleq\{Y:p_{x_*}(y)\in B(e,\frac{1}{8})\}$ for $e\in S^{n-1}$. For $\eta\otimes\eta$-almost every $(Y,Y')\in E_e^2$, we have
\[
 |p_x(y)-p_x(y')|\le\frac{1}{4}+O\left(\frac{\kappa}{\sqrt n}\right)<1,\qquad
 \langle p_x(y),p_x(y')\rangle=1-\frac{|p_x(y)-p_x(y')|^2}{2}\ge\frac{1}{2}.
\]
It follows that
\[
 e^{\frac{\kappa^2}{2}}(C')^2\eta(E_e)^2\le I_g\le C.
\]
Hence $\eta(E_e)\le\frac{\sqrt C}{C'}e^{-\frac{\kappa^2}{4}}$, which proves the second assertion of \eqref{eq:mm-strip}.
\end{proof}

\subsection{The weak-type estimate for ball averages}\label{sub:proof-mixed}

In the notation of \eqref{eq:mx-max}, our aim is to prove $L\leq C_B\mathsf D$, where $\mathsf D=\widetilde P(A)\mathsf K_{n+q}$. We argue by contradiction. We first obtain disjoint sets of centers on which \eqref{eq:mx-PD} holds with $D=1$. We then show that if it holds for $D$, it also holds for $D'$ on disjoint sets of comparable total measure, for the two pairs $(D,D')=(1,W)$ and $(W,\sqrt n)$ in \eqref{mix:two-rows}. With $D'=\sqrt n$, the lower bound in \eqref{eq:mx-PD} cancels the factor $n^{-1/2}$ in \eqref{eq:mm-stir}, and the heat maximal inequality gives the contradiction.

\begin{proof}[Proof of Theorem~\ref{thm:mixed}]
\proofstep
Recall $L,\mathsf D,L_{\rm loc},R_0$ from \eqref{eq:mx-max} and \eqref{eq:mx-choices}. If the conclusion fails for some $B$, there is a sequence $(n_k,q_k,M_k,A_k)_{k\in\mathbb N}$ satisfying \eqref{eq:mx-spectral} for which the corresponding constants $L_k,\mathsf D_k$ satisfy $\frac{L_k}{\mathsf D_k}\ge k$. We omit the subscript $k$ below. Since $\frac{L}{\mathsf D}\to\infty$ and $q\le Bn^{\frac{1}{10}}\log n$, \eqref{eq:mm-rough} implies that $n\to\infty$. By \eqref{eq:mm-local}, we also have $L_{\rm loc}\ge c_B L$ for sufficiently large $n$.
By \eqref{eq:mx-choices}, choose $u_0,\lambda>0$ and $0\le f\in L^1(\nu)$ such that $m>0$ in \eqref{eq:mx-size} and
\begin{equation}\label{mix:level}
 E\triangleq\left\{X:\exists\,r\in[u_0,2R_0u_0],\ D_r^\nu f(X)>\lambda,\
 D_{\frac{r^2}{n}}(t)\le2B_*\Delta\right\},\qquad
 \lambda\nu(E)\ge\frac{c_B Lm}{2}.
\end{equation}
Write $D_s^A(t)$ to indicate the dependence of $D_s(t)$ on $A$. Set $A'\triangleq\frac{A}{u_0^2}$, $\nu'\triangleq\mathrm dx'\otimes\gamma_{A'}$, and $f'(X)\triangleq\frac{f(u_0X)}{\lambda}$. Then
\[
 \begin{gathered}
 \nu'(\frac{E}{u_0})=u_0^{-n}\nu(E),\quad \int_{\mathbb R^{n+q}} f'\,\mathrm d\nu'=u_0^{-n}\frac{m}{\lambda},\quad
 D_{\frac{r}{u_0}}^{\nu'} f'(\frac{X}{u_0})=\frac{D_r^\nu f(X)}{\lambda},\\
 D_{\frac{s}{u_0^2}}^{A'}(\frac{t}{u_0})=D_s^A(t),\qquad M(A')=M(A),\quad P(A')=P(A).
 \end{gathered}
\]
By \eqref{eq:weaknorm} and the invertibility of the dilation, $\|\mathcal M_{\nu'}\|_{1\to1,\infty}=L$. We may therefore assume that $u_0=\lambda=1$, so that
\begin{equation}\label{eq:mm-budget}
 \frac{c_B Lm}{2}\le\nu(E)\le Lm,\qquad P(A)m\le\mathsf D m=o(Lm).
\end{equation}
Retain $r_i,s_i$ from \eqref{r7:angle-ri} and take $\mathcal I_n\triangleq\{0,\ldots,\lceil n\log(2R_0)\rceil\}$.
For $X\in E$, choose $r$ satisfying \eqref{mix:level} and set $i\triangleq\lceil n\log r\rceil$. For $r\le\rho\le r_i$, \eqref{eq:ma-D} gives
\[
 1\le\frac{\rho}{r}\le e^{\frac{1}{n}},\qquad
 D_{\frac{\rho^2}{n}}(t)\le e^{\frac{2}{n}}D_{\frac{r^2}{n}}(t)
 \le2e^{\frac{2}{n}}B_*\Delta\le3B_*\Delta .
\]
Replacing $B$ by $\bar B$ in \eqref{eq:ma-volume}, we obtain
\[
 \log\frac{N_{r_i}(t)}{N_r(t)}
 \le (n+q+3B_*\Delta)\log(\frac{r_i}{r})\le2 ,
 \quad
 \mu(B(X,r_i))>\nu(B(X,r))\ge\frac{N_{r_i}(t)}{4e^2}.
\]
For $i\in \mathcal I_n$, set
\begin{equation}\label{eq:mx-initial}
 F_i\triangleq\left\{X\in E:D_{s_i}(t)\le3B_*\Delta,\
 \mu(B(X,r_i))\ge c_0N_{r_i}(t)\right\},\qquad c_0\triangleq\frac{1}{4e^2}.
\end{equation}
By the continuity of $(X,r)\mapsto D_r^\nu f(X)$ and $(t,r)\mapsto D_{\frac{r^2}{n}}(t)$ and the compactness of $[1,2R_0]$, the set $E$ in \eqref{mix:level} is an $F_\sigma$ set. Since $q=o(n)$,
\[
 E=\bigsqcup\limits_{i\in \mathcal I_n} E_i,\quad E_i\triangleq F_i\setminus\bigcup\limits_{0\le j<i}F_j,\qquad
 \#\mathcal I_n\le n^2,\qquad 1\le r_i\le n^5.
\]

Recall $X_H$ from \eqref{eq:mx-XH}. By \eqref{eq:ma-volume},
\[
 X_H^c\subset\{\mathcal M_\nu f>H\},\qquad \nu(X_H^c)\le\frac{Lm}{H}.
\]
Fix $H\ge1$ so that $\frac{1}{H}<\frac{c_B}{4}$, and replace $E_i$ by $E_i\cap X_H$. Choose $C_0>0$ so that $He^{-C_0}\le\frac{c_0}{2}$. For $X\in E_i$, \eqref{eq:mx-size} and the fact that $J_s(t)$ is increasing in $s$ give
\[
 \begin{aligned}
 \mu(B(X,r_ie^{-\frac{C_0}{n}}))&\le H N_{r_ie^{-\frac{C_0}{n}}}(t)\le\frac{c_0}{2}N_{r_i}(t),\\
 \Lambda_{x,t}\{-C_0\le u_{x,t;r_i}<0\}
 &\ge \frac{\mu(B(X,r_i)\setminus B(X,r_ie^{-\frac{C_0}{n}}))}{N_{r_i}(t)}
 \ge \frac{c_0}{2} .
 \end{aligned}
\]
Since $u_{x,t;r_i}<0$ implies $R<r_i$, Lemma~\ref{lem:ma-fubini} gives
\[
 \sum\limits_{i\in\mathcal I_n}\int_{\mathbb R^{n+q}}\Lambda_{x,t}\{-C_0\le u_{x,t;r_i}<0,\ |t-z|^2>B_\circ s_i\Xi\}
       \,\mathrm d\nu(X)
 \le n^2 C_0 n^{-10M}m .
\]
Recall $P_D$ from \eqref{eq:mx-PD}. Replace $E_i$ by $\{X\in E_i:P_1(X,r_i;C_0,\frac{c_0}{4},B_\circ)\}$. At each point removed from $E_i$ the corresponding integrand exceeds $c_0/4$. Thus the preceding estimate and \eqref{eq:mm-budget} give
\[
 Lm\ge\sum\limits_{i\in\mathcal I_n}\nu(E_i)\ge\frac{c_B Lm}{4}-\frac{4C_0 n^{-8}m}{c_0}\asymp Lm.
\]

\proofstep
Recall $\kappa,W,\ell$ from \eqref{eq:mx-scale}. Suppose that $(E_i)_{i\in\mathcal I_n}$ are pairwise disjoint and that $\sum\limits_{i\in\mathcal I_n}\nu(E_i)\asymp Lm$. For each $i\in\mathcal I_n$ and $X\in E_i$, suppose that $P_D(X,\widehat r_i;C_0,c,B_1)$ holds, with the parameters chosen as in the following table.
\begin{equation}\label{mix:two-rows}
 \begin{array}{c|cccccc}
 \text{Case}&D&D'&D_1&B_1&B_2&\widehat r_i\\ \hline
 1&1&W&\kappa&B_\circ&2B_\circ&r_i\\
 2&W&\kappa^2&W&4B_\circ&8B_\circ&r_ie^{-\frac{\kappa^2}{2n}}
 \end{array}
\end{equation}
For $X\in E_i$, we continue to require $D_{s_i}(t)\le3B_*\Delta$.
Thus, when $|\log(\frac{\rho}{r_i})|\le \frac{3}{\sqrt n}$, \eqref{eq:ma-D} gives
\begin{equation}\label{eq:mx-radii}
 \frac{1}{2}\le\rho\le n^6,\qquad
 D_{\frac{\rho^2}{n}}(t)\le e^{\frac{6}{\sqrt n}}3B_*\Delta
 \le4B_*\Delta<\frac{\bar B\Delta}{2} .
\end{equation}
Recall $X_H$ from \eqref{eq:mx-XH}. Choose $H\ge1$, independently of $n$, so that $\frac{Lm}{H}\le\frac{1}{4}\sum\limits_{i\in\mathcal I_n}\nu(E_i)$, and let $Z$ denote the corresponding exceptional set in Lemma~\ref{lem:mm-shift}. By \eqref{eq:mm-budget},
\[
 \sum\limits_{i\in\mathcal I_n}\nu((E_i\cap X_H)\setminus Z)
 \ge\frac{3}{4}\sum\limits_{i\in\mathcal I_n}\nu(E_i)-CP(A)m\gtrsim Lm.
\]
Replace $E_i$ by $(E_i\cap X_H)\setminus Z$. Let $\delta_i$ denote the unit point mass at $i$, and define on $\mathcal I_n\times\mathbb R^{n+q}\times\mathbb R^n$
\begin{equation}\label{eq:mx-pi}
 \Pi\triangleq\sum\limits_{i\in\mathcal I_n}\delta_i\otimes(\mathbf1_{E_i}\nu)\otimes\gamma_n,
 \qquad x_*\triangleq x+\frac{\kappa \widehat r_i g}{n},\qquad \widehat r_i^-\triangleq \widehat r_i e^{-\frac{\kappa^2}{2n}} .
\end{equation}
For $(\lambda_i)_{i\in \mathcal I_n}\in[0,\infty)^{\mathcal I_n}$, applying \eqref{eq:g-density} in the $x$ variable, squaring, and integrating in $t$ gives
\begin{equation}\label{eq:mm-density}
 \left\|\sum\limits_{i\in\mathcal I_n} H_{\lambda_i}^x\mathbf1_{E_i}\right\|_{L^2(\nu)}
 \le2\left(\sum\limits_{i\in\mathcal I_n}\nu(E_i)\right)^{\frac{1}{2}}.
\end{equation}

Recall the notation in \eqref{eq:mx-PD}. There exist $c_5,c'>0$ such that on a set of $\Pi$-measure at least $c'Lm$ we have
\begin{equation}\label{eq:mm-mid}
 P_{D_1}((x_*,t),\widehat r_i^-;2C_3,c_5,B_2) .
\end{equation}
When $D=W$, take $v=\kappa$ in Lemma~\ref{lem:mm-shift}. Since
\[
 u_{x_*,t;\widehat r_i^-}=u_{x_*,t;\widehat r_i}+\frac{\kappa^2}{2},\qquad
 \widehat r_i^2\le2(\widehat r_i^-)^2,\qquad W+\kappa\le2W ,
\]
for each $i\in \mathcal I_n$ and $X\in E_i$, taking $c_5=c_3$ in \eqref{eq:mm-shift} gives
\[
 \Pi\{\eqref{eq:mm-mid}\text{ holds}\}
 =\sum\limits_{i\in\mathcal I_n}\int_{E_i}\gamma_n\{g:\eqref{eq:mm-mid}\text{ holds}\}\,\mathrm d\nu
 \ge p_0\sum\limits_{i\in\mathcal I_n}\nu(E_i)\gtrsim Lm.
\]

When $D=1$, set
\[
 T_i\triangleq\{Y\ne(x_*,t):|u_{x_*,t;\widehat r_i^-}|\le2C_3\kappa,\ |t-z|^2\le \frac{B_1\widehat r_i^2\Xi}{n}\},
\]
and write $L_i(x_*,t)\triangleq\Lambda_{x_*,t}(T_i)$.
By \eqref{eq:mx-logdist} and the condition $|u_{x_*,t;\widehat r_i^-}|\le 2C_3\kappa$ on $T_i$, we have $L_i(x_*,t)<\infty$. When $L_i(x_*,t)\ge c_3$, take in Lemma~\ref{lem:g-anti}
\[
 \tau=\frac{\Lambda_{x_*,t}|_{T_i}}{L_i(x_*,t)},\qquad s=\kappa,\qquad A=C_3,\qquad
 q(y,z)=p_{x_*}(y).
\]
For $Y\ne(x_*,t)$, take $a(y,z)=-\frac{u_{x_*,t;\widehat r_i^-}(Y)}{\kappa}$, and take $a(x_*,t)=0$.
Denote the vectors in Lemma~\ref{lem:g-anti} by $(v_{il}(x_*,t))_{l=1}^{N_i(x_*,t)}$, where $0\le N_i(x_*,t)\le n^{16}$. Set
\[
 \mathcal C_i^0\triangleq\bigcup\limits_{l=1}^{N_i(x_*,t)}
 \left\{Y\in T_i:\left|p_{x_*}(y)-v_{il}(x_*,t)\right|<\frac{1}{8}\right\}.
\]
When $L_i(x_*,t)<c_3$, take $\mathcal C_i^0=\varnothing$. Set
\[
 R_i(x_*,t,g)\triangleq
 \Lambda_{x_*,t}\{Y\in T_i\setminus\mathcal C_i^0:
 |\kappa\langle g,p_{x_*}(y)\rangle+u_{x_*,t;\widehat r_i^-}(Y)|\le C_3\}.
\]
Let $Z_i$ be the set of $(x_*,t,g)$ such that $L_i(x_*,t)\ge c_3$ and the following inequality fails:
\begin{equation}\label{eq:mx-strip-bound}
 R_i(x_*,t,g)\le C \frac{L_i(x_*,t)}{\kappa} .
\end{equation}
By the Borel dependence on the parameters in Lemma~\ref{lem:g-anti} and by Lemma~\ref{lem:ma-fubini},
\[
 \begin{aligned}
 \gamma_n\{g:(x_*,t,g)\in Z_i\}&\le n^{-40}\mathbf1_{\{L_i\ge c_3\}},\\
 c_3\nu\{L_i\ge c_3\}&\le\int_{\mathbb R^{n+q}} L_i\,\mathrm d\nu\le4eC_3\kappa P(A)m .
 \end{aligned}
\]
For fixed $g$, translating $x\mapsto x_*$ gives
\begin{align*}
 \Pi\{(i,X,g):(x_*,t,g)\in Z_i\}
 &\le\sum\limits_{i\in\mathcal I_n}\int_{\mathbb R^{n+q}\times\mathbb R^n}
 \mathbf1_{Z_i}(x_*,t,g)\,\mathrm d\nu(x_*,t)\,\mathrm d\gamma_n(g)\\
 &\le Cn^2 n^{-40}\kappa P(A)m=o(Lm).
\end{align*}
By the Borel dependence on the parameters proved in Lemma~\ref{lem:g-anti} and Tonelli's theorem, the set $\mathcal E$ defined below is Borel.
\[
 \mathcal E\triangleq\left\{(i,X,g):X\in E_i,\ L_i(x_*,t)\ge c_3,\
 R_i(x_*,t,g)\ge\frac{c_3}{2}\right\}.
\]
Fix $i\in\mathcal I_n$ and $X\in E_i$. The set in \eqref{mix:good-g} has $\gamma_n$-measure at least $p_0$. For each $g$ in this set, choose $\eta\le\Lambda_{x_*,t}$ as in the proof of Lemma~\ref{lem:mm-shift}. By \eqref{eq:mm-strip},
\begin{align*}
 L_i(x_*,t)&\ge\eta(T_i)\ge c_3,\\
 R_i(x_*,t,g)&\ge\eta(T_i\setminus\mathcal C_i^0)
 \ge c_3-Cn^{16}e^{-c_4\kappa^2}\ge\frac{c_3}{2}.
\end{align*}
Thus \eqref{eq:mx-pi} gives
\begin{equation}\label{mix:eta-mass}
 \Pi(\mathcal E)=\sum\limits_{i\in\mathcal I_n}\int_{E_i}
 \gamma_n\{g:(i,X,g)\in\mathcal E\}\,\mathrm d\nu(X)
 \ge p_0\sum\limits_{i\in\mathcal I_n}\nu(E_i).
\end{equation}
If $(i,X,g)\in\mathcal E$ and $(x_*,t,g)\notin Z_i$, then \eqref{eq:mx-strip-bound} gives
\[
 \frac{c_3}{2}\le R_i(x_*,t,g)\le C\frac{L_i(x_*,t)}{\kappa}.
\]
Take $c_5=\frac{c_3}{2C}$. By $\widehat r_i^2\le2(\widehat r_i^-)^2$ and \eqref{mix:eta-mass},
\[
 \Pi\{\eqref{eq:mm-mid}\text{ holds}\}
 \ge\Pi(\mathcal E)-\Pi\{(i,X,g):(x_*,t,g)\in Z_i\}
 \ge p_0\sum\limits_{i\in\mathcal I_n}\nu(E_i)-o(Lm)\gtrsim Lm .
\]

For every Borel set $U\subset\mathbb R^{n+q}$, \eqref{eq:mx-pi}, \eqref{eq:mm-density}, and the Cauchy--Schwarz inequality give
\begin{equation}\label{eq:mx-transport}
 \Pi\{(x_*,t)\in U\}
 =\int_U\sum\limits_{i\in\mathcal I_n} H^x_{(\frac{\kappa \widehat r_i}{n})^2}\mathbf1_{E_i}\,\mathrm d\nu
 \lesssim\sqrt{Lm\nu(U)} .
\end{equation}
\proofstep
For $H'\ge1$, take the exceptional set $Z'$ in Lemma~\ref{lem:mm-shift} corresponding to $2C_3,c_5,B_2,H'$. For sufficiently large $H'$, \eqref{eq:mx-transport} and \eqref{eq:mm-budget} give
\[
 \begin{aligned}
 V&\triangleq\left\{(i,X,g):\eqref{eq:mm-mid}\text{ holds},\
 (x_*,t)\in X_{H'}\setminus Z'\right\},\\
 \Pi(V)&\ge c'Lm-C\sqrt{Lm\left(\frac{Lm}{H'}+CP(A)m\right)}\gtrsim Lm.
 \end{aligned}
\]
Fix $(i,X,g)\in V$ and $v\in J'\triangleq[\frac{\sqrt{D'}}{2},\sqrt{D'}]$. For $g_0\in\mathbb R^n$, set
\[
 w_0\triangleq x_*-\frac{v\widehat r_i g_0}{n},\qquad B(v)\triangleq\frac{\kappa^2+v^2}{2}.
\]
By \eqref{eq:mx-radii}, we may apply \eqref{eq:mm-shift} with radius $\widehat r_i^-$ and $v'\triangleq v \frac{\widehat r_i}{\widehat r_i^-}\le2\kappa$. Here we use $-g_0$ in place of $g$, since reflection preserves $\gamma_n$. As
\[
 \begin{gathered}
 0\le (v')^2-v^2=v^2(e^{\frac{\kappa^2}{n}}-1)\le\frac{2\kappa^4}{n}=2,\\
 u_{w_0,t;\widehat r_i^-}+\frac{(v')^2}{2}=u_{w_0,t;\widehat r_i}+B(v)+\frac{(v')^2-v^2}{2} ,
 \end{gathered}
\]
and $D_1\ge\kappa$, we obtain, for $g_0$ in a set of $\gamma_n$-measure at least $p_1>0$,
\begin{equation}\label{eq:mm-second}
 \Lambda_{w_0,t}\{|u_{w_0,t;\widehat r_i}+B(v)|\le C_6D_1,\
         |t-z|^2\le \frac{B_2 \widehat r_i^2\Xi}{n}\}\ge c_6D_1 .
\end{equation}

For each $v\in J'$, consider the product measure $\mathrm d\Pi(i,X,g)\,\mathrm d\gamma_n(g_1)$ and set
\[
 \rho\triangleq\frac{v}{2\kappa},\qquad g'\triangleq\rho g+\sqrt{1-\rho^2}\,g_1,\qquad
 w\triangleq x_*-\frac{v\widehat r_i g'}{n} .
\]
There are constants $c',C_7,c_7>0$, independent of $v$, such that on a set of $\Pi\otimes\gamma_n$-measure at least $c'Lm$ we have
\begin{equation}\label{eq:mm-cor}
 \Lambda_{w,t}\{|u_{w,t;\widehat r_i}+B(v)|\le C_7D_1,\
         |t-z|^2\le \frac{B_2 \widehat r_i^2\Xi}{n}\}\ge c_7D_1 .
\end{equation}
When $D=1$, set $Z=\varnothing$. When $D=W$, take the exceptional set $Z$ in Lemma~\ref{lem:mm-dir} corresponding to $(C_6,2B_2,\frac{c_6}{4})$. Set
\[
 F_{i,x_*,t}\triangleq\{g_0:\eqref{eq:mm-second}\text{ holds},\ (w_0,t)\notin Z\},
 \qquad \widetilde r_i\triangleq \widehat r_i e^{-\frac{B(v)}{n}} .
\]
Then $\widetilde r_i$ satisfies \eqref{eq:mx-radii} and $\widehat r_i^2\le2\widetilde r_i^2$. In the integral in $(g,g_0)$, make the orthogonal change of variables $(g,g_0)\mapsto(\kappa g-vg_0,vg+\kappa g_0)/\sqrt{\kappa^2+v^2}$. It preserves $\gamma_n\otimes\gamma_n$, and $w_0$ depends only on the first of the two new variables for fixed $i,X$. Thus \eqref{eq:mm-budget} and \eqref{eq:mm-density} give
\[
 (\Pi\otimes\gamma_n)\{(w_0,t)\in Z\}
 =\int_Z\sum\limits_{i\in\mathcal I_n} H^x_{(\kappa^2+v^2)\frac{\widehat r_i^2}{n^2}}\mathbf1_{E_i}\,\mathrm d\nu
 \lesssim\sqrt{Lm\nu(Z)}=o(Lm).
\]
Write $V_0\triangleq V\cap\{\gamma_n(F_{i,x_*,t})<\frac{p_1}{2}\}$. When $D=1$, the set $V_0$ is empty. When $D=W$, \eqref{eq:mm-second} gives
\[
 \frac{p_1}{2}\Pi(V_0)\le\int_{V_0}\gamma_n\{g_0:(w_0,t)\in Z\}\,\mathrm d\Pi=o(Lm).
\]
Hence $\Pi(V\setminus V_0)\gtrsim Lm$, and $\gamma_n(F_{i,x_*,t})\ge \frac{p_1}{2}$ on this set.

Recall $Q_\rho$ from \eqref{eq:vit-Q}. Fix $i,x_*,t$ satisfying $\gamma_n(F_{i,x_*,t})\ge \frac{p_1}{2}$, and set
\[
 \mathcal D_{i,x_*,t}\triangleq\left\{a\in\mathbb R^n:
 (Q_\rho\mathbf1_{F_{i,x_*,t}})(a)>\frac{p_1}{4}\right\}.
\]
By \eqref{eq:vit-Q} and the invariance of $\gamma_n$ under $Q_\rho$ \cite[Section 3]{LMP},
\[
 \frac{p_1}{2}\le\gamma_n(F_{i,x_*,t})
 =\int_{\mathbb R^n}Q_\rho\mathbf1_{F_{i,x_*,t}}\,\mathrm d\gamma_n
 \le\frac{p_1}{4}+\gamma_n(\mathcal D_{i,x_*,t}).
\]
Thus \eqref{eq:g-conc} gives
\[
 \gamma_n\{g:\operatorname{dist}(g,\mathcal D_{i,x_*,t})\ge C\sqrt{\log n}\}\le n^{-40}.
\]
Since $0\le\rho\le\frac{1}{2}$, the function $Q_\rho\mathbf1_{F_{i,x_*,t}}$ is continuous, so $\mathcal D_{i,x_*,t}$ is open. Enumerate $\mathbb Q^n=\{a_l:l\ge1\}$. When $\operatorname{dist}(g,\mathcal D_{i,x_*,t})<C\sqrt{\log n}$, choose the first vector $g_*$ in this enumeration satisfying
\[
 a_l\in\mathcal D_{i,x_*,t},\qquad |g-a_l|<C\sqrt{\log n}.
\]
Since $(Q_\rho\mathbf1_{F_{i,x_*,t}})(a_l)$ is measurable in $(i,x_*,t)$, the function $g_*$ is Borel measurable.
By \eqref{eq:mm-mid} and Lemma~\ref{lem:ma-fubini}, for each $i\in\mathcal I_n$,
\[
 B_i\triangleq\{(x_*,t):\eqref{eq:mm-mid}\text{ holds}\},\qquad
 \nu(B_i)\le\frac{4e C_3 P(A)m}{c_5}\le C P(A)m .
\]
For fixed $g$, translate $x\mapsto x_*$ and then integrate in $g$ to obtain
\begin{align*}
 V_*&\triangleq\{(i,X,g)\in V\setminus V_0:
 \operatorname{dist}(g,\mathcal D_{i,x_*,t})< C\sqrt{\log n}\},\\
 \Pi((V\setminus V_0)\setminus V_*)
 &\le\sum\limits_{i\in\mathcal I_n}\int_{B_i\cap\{\gamma_n(F_{i,x_*,t})\ge\frac{p_1}{2}\}}n^{-40}\,\mathrm d\nu(x_*,t)\\
 &\le Cn^2n^{-40}P(A)m=o(Lm).
\end{align*}
Hence $\Pi(V_*)\gtrsim Lm$. Fix $(i,X,g)\in V_*$.

When $D=1$, we have $\rho\le\frac{\sqrt\varepsilon}{2}$. For $a\in\mathbb R^n$, put $\mathrm d\gamma_a'(u)\triangleq h_{1-\rho^2}(u-\rho a)\,\mathrm du$. Write $\zeta\triangleq\rho(g_*-g)/\sqrt{1-\rho^2}$. By the Cameron--Martin formula \cite[Corollary~2.4.3, equation~(2.4.2), p.~61]{Bogachev1998} and Gaussian integration \cite[equation~(2.12), p.~22]{Vershynin2018},
\[
 \int_{\mathbb R^n}\left(\frac{\mathrm d\gamma_{g_*}'}{\mathrm d\gamma_g'}\right)^2\,\mathrm d\gamma_g'
 =\int_{\mathbb R^n} e^{2\langle \zeta,z\rangle-|\zeta|^2}\,\mathrm d\gamma_n(z)
 =\exp\left(\frac{\rho^2|g_*-g|^2}{1-\rho^2}\right).
\]
Since $\rho^2\log n=o(1)$, the bound $\gamma_{g_*}'(F_{i,x_*,t})>\frac{p_1}{4}$ and the Cauchy--Schwarz inequality give
\[
 \gamma_n\{g_1:g'\in F_{i,x_*,t}\}=\gamma_g'(F_{i,x_*,t})
 \ge (\frac{p_1}{4})^2\exp\left(-\frac{\rho^2|g-g_*|^2}{1-\rho^2}\right)\gtrsim1 .
\]
If $g'\in F_{i,x_*,t}$, substituting $g'$ for $g_0$ in \eqref{eq:mm-second} proves \eqref{eq:mm-cor} for every $C_7\ge C_6$ and $0<c_7\le c_6$.

When $D=W$, set
\[
 \widehat g_0\triangleq\rho g_*+\sqrt{1-\rho^2}\,g_1,\qquad
 \gamma_n\{g_1:\widehat g_0\in F_{i,x_*,t}\}
 =(Q_\rho\mathbf1_{F_{i,x_*,t}})(g_*)>\frac{p_1}{4}.
\]
If $\widehat g_0\in F_{i,x_*,t}$, replace $g_0$ by $\widehat g_0$ in $w_0$. Set $\delta\triangleq w-w_0$. Then
\[
 |\delta|=\frac{v\rho \widehat r_i}{n}|g-g_*|\le C \widehat r_i\kappa\frac{\sqrt{\log n}}{n} .
\]
Choose $e\in S^{n-1}$ so that $\delta=|\delta|e$, and let $T_0$ denote the domain of integration in \eqref{eq:mm-second}. Since $u_{w_0,t;\widetilde r_i}=u_{w_0,t;\widehat r_i}+B(v)$ and $(w_0,t)\notin Z$, applying Lemma~\ref{lem:mm-dir} to $\pm e$ gives
\[
 \Lambda_{w_0,t}\{Y\in T_0:|\langle p_{w_0}(y),e\rangle|<\ell\}
 \ge c_6W-\frac{2c_6W}{4}=\frac{c_6W}{2}.
\]
For $Y\in T_0$ satisfying $|\langle p_{w_0}(y),e\rangle|<\ell$, write $R'\triangleq |(w,t)-Y|$ and $R''\triangleq |(w_0,t)-Y|$. Since $R''\asymp \widehat r_i$, we have
\[
 \begin{aligned}
 |u_{w,t;\widehat r_i}-u_{w_0,t;\widehat r_i}|
 &=\frac{n}{2}\left|\log\left(1+\frac{|\delta|^2-2\langle y-w_0,\delta\rangle}{(R'')^2}\right)\right|\\
 &\lesssim n\left(\frac{|\delta|^2}{\widehat r_i^2}+\ell\frac{|\delta|}{\widehat r_i}\right)
 \lesssim\frac{\kappa^2(\log n)}{n}+\varepsilon\sqrt{\log n}=o(1).
 \end{aligned}
\]
For $\alpha$ between the values $R',R''$, \eqref{eq:ma-D} and $\frac{R''}{\widehat r_i}=e^{O(\frac{1}{\sqrt n})}$ give $D_{\frac{\alpha^2}{n}}(t)\lesssim\Delta$. Thus \eqref{eq:ma-volume} yields
\[
 \left|\log\frac{\mathrm d\Lambda_{w,t}}{\mathrm d\Lambda_{w_0,t}}(Y)\right|
 =\left|\log\frac{N_{R''}(t)}{N_{R'}(t)}\right|
 \le(n+q+C\Delta)|\log(\frac{R'}{R''})|=o(1).
\]
Take $C_7=C_6+1$ and $c_7=\frac{c_6}{4}$, and let $T_v$ denote the domain of integration in \eqref{eq:mm-cor}. Thus, when $D=W$ and $\widehat g_0\in F_{i,x_*,t}$,
\[
 \Lambda_{w,t}(T_v)
 \ge e^{-o(1)}\Lambda_{w_0,t}\{Y\in T_0:|\langle p_{w_0}(y),e\rangle|<\ell\}
 \ge\frac{c_6W}{4}=c_7D_1 .
\]
Combining the preceding estimates, for both $D\in\{1,W\}$ we have
\[
 (\Pi\otimes\gamma_n)\{\eqref{eq:mm-cor}\text{ holds}\}
 \ge\int_{V_*}\gamma_n\{g_1:\eqref{eq:mm-cor}\text{ holds}\}\,\mathrm d\Pi
 \gtrsim \Pi(V_*)\gtrsim Lm .
\]

\proofstep
By \eqref{eq:mx-pi} and $\rho=\frac{v}{2\kappa}$,
\[
 w=x+\frac{\widehat r_i}{n}\big((\kappa-v\rho)g-v\sqrt{1-\rho^2}\,g_1\big),\qquad
 (\kappa-v\rho)^2+v^2(1-\rho^2)=\kappa^2 .
\]
Hence, for each $i\in\mathcal I_n$, $X\in E_i$ and nonnegative Borel function $\varphi$ on $\mathbb R^n$, an orthogonal change of variables as above gives
\[
 \iint_{(\mathbb R^n)^2}\varphi(w)\,\mathrm d\gamma_n(g)\,\mathrm d\gamma_n(g_1)
 =\int_{\mathbb R^n}\varphi\left(x+\frac{\kappa\widehat r_i}{n}u\right)\,\mathrm d\gamma_n(u)
 = H_{(\frac{\kappa\widehat r_i}{n})^2}\varphi(x).
\]
Integrating in $X$ over $E_i$ and using the symmetry of the heat kernel, we see that the image of $\Pi\otimes\gamma_n$ under $(i,X,g,g_1)\mapsto(i,w,t)$ is
\[
 \Theta\triangleq\sum\limits_{i\in\mathcal I_n}\delta_i\otimes\big((H^x_{(\frac{\kappa \widehat r_i}{n})^2}\mathbf1_{E_i})(w,t)\,\mathrm d\nu(w,t)\big),
 \qquad\|\Theta\|=\sum\limits_{i\in\mathcal I_n}\nu(E_i)\asymp Lm .
\]
Put $\mathrm d\beta(v)\triangleq\frac{2}{\sqrt{D'}}\mathbf1_{J'}(v)\,\mathrm dv$, and set
$Q_i(w,t)\triangleq\beta\{v\in J':\eqref{eq:mm-cor}\text{ holds}\}$.
By \eqref{eq:mm-cor} and Tonelli's theorem,
\[
 \int_{\mathcal I_n\times\mathbb R^{n+q}} Q_i(w,t)\,\mathrm d\Theta(i,w,t)
 =\int_{J'}(\Pi\otimes\gamma_n)\{\eqref{eq:mm-cor}\text{ holds}\}\,\mathrm d\beta(v)
 \ge c'Lm.
\]
Choose a constant $a>0$, independently of $n$, so that $a\sum\limits_{i\in\mathcal I_n}\nu(E_i)\le\frac{c'Lm}{2}$. Then
\[
 U_i\triangleq\{(w,t):Q_i(w,t)\ge a,\ H^x_{(\frac{\kappa \widehat r_i}{n})^2}\mathbf1_{E_i}(w,t)>0\},
 \qquad
 \Theta\{(i,w,t):(w,t)\in U_i\}\ge \frac{c'Lm}{2} .
\]
Fix $i\in\mathcal I_n$ and $(w,t)\in U_i$. By the definition of $U_i$,
\[
 \int_{\mathbb R^n}h_{\frac{\kappa^2\widehat r_i^2}{n^2}}(w-x)\mathbf1_{E_i}(x,t)\,\mathrm dx>0 .
\]
Thus there exists $x\in\mathbb R^n$ such that $(x,t)\in E_i$. The assumption on $E_i$ following \eqref{mix:two-rows} then gives $D_{s_i}(t)\le3B_*\Delta$.
Since $B'(v)=v\ge\frac{\sqrt{D'}}{2}$, for each $Y$,
\[
 \beta\{v\in J':|u_{w,t;\widehat r_i}(Y)+B(v)|\le C_7D_1\}
 \le\frac{2}{\sqrt{D'}}\frac{2C_7D_1}{\frac{\sqrt{D'}}{2}}
 =\frac{8C_7D_1}{D'} .
\]
Since $u_{w,t;\widehat r_i^-}=u_{w,t;\widehat r_i}+\frac{\kappa^2}{2}$, $D_1,v^2\le D'$, and $\widehat r_i^2\le2(\widehat r_i^-)^2$,
\[
 T_v\subset T\triangleq\left\{Y:|u_{w,t;\widehat r_i^-}|\le(C_7+1)D',\
 |t-z|^2\le 2B_2\frac{(\widehat r_i^-)^2}{n}\Xi\right\}.
\]
By Tonelli's theorem,
\[
 \begin{aligned}
 a c_7D_1&\le \int_{J'}\Lambda_{w,t}(T_v)\,\mathrm d\beta(v)\\
 &\le \int_T\beta\{v\in J':|u_{w,t;\widehat r_i}(Y)+B(v)|\le C_7D_1\}\,\mathrm d\Lambda_{w,t}(Y)\\
 &\le \frac{8C_7D_1}{D'}\Lambda_{w,t}(T).
 \end{aligned}
\]
Hence $\Lambda_{w,t}(T)\ge\frac{ac_7 D'}{8C_7}$, which is the lower bound required in \eqref{eq:mx-PD}.

By \eqref{eq:mm-density} and the Cauchy--Schwarz inequality,
\[
 \begin{aligned}
 \frac{c'Lm}{2}&\le\int_{\bigcup\limits_{i\in\mathcal I_n} U_i}\sum\limits_{i\in\mathcal I_n} H^x_{(\frac{\kappa \widehat r_i}{n})^2}\mathbf1_{E_i}\,\mathrm d\nu\\
 &\le2\bigg(\sum\limits_{i\in\mathcal I_n}\nu(E_i)\bigg)^{\frac{1}{2}}\nu\bigg(\bigcup\limits_{i\in\mathcal I_n}U_i\bigg)^{\frac{1}{2}}.
 \end{aligned}
\]
By \eqref{eq:mx-radii} and Lemma~\ref{lem:mx-stir},
\[
 Lm\lesssim\nu\Big(\bigcup\limits_{i\in\mathcal I_n} U_i\Big)
 \le\nu\{\mathcal M_\nu f\ge c''\}\le\frac{Lm}{c''}.
\]
Set
\begin{equation}\label{mix:next-data}
 E_i'\triangleq U_i\setminus\bigcup\limits_{0\le j<i}U_j,\qquad
 \sum\limits_{i\in\mathcal I_n}\nu(E_i')\asymp Lm.
\end{equation}
By the preceding estimates, for each $i\in\mathcal I_n$ and $X\in E_i'$ we have
\[
 P_{D'}\left(X,\widehat r_i^-;C_7+1,\frac{ac_7}{8C_7},2B_2\right).
\]
In the first row of \eqref{mix:two-rows}, $2B_2=4B_\circ$. Together with \eqref{eq:mx-pi}, this shows that the resulting sets $E_i'$ and radii $\widehat r_i^-$ satisfy the conditions in the second row.

\proofstep
Applying the preceding estimate first with $(D,D')=(1,W)$ and then with $(D,D')=(W,\kappa^2)$ gives disjoint sets $E_i'$ satisfying \eqref{mix:next-data} and the bound above with $D'=\kappa^2=\sqrt n$. For $i\in\mathcal I_n$, take $r=\widehat r_i^-$ in \eqref{eq:mm-stir} and continue to denote the corresponding time by $s$. Let $T_i^\prime(X)$ denote the domain of integration on the left-hand side of \eqref{eq:mx-PD} with these choices. By \eqref{eq:mm-stir} and \eqref{eq:mx-PD}, for $X\in E_i'$ we have
\begin{align*}
 \mathcal T_* f(X)&\ge\mathcal T_{s}f(X)
 \ge\int_{T_i^\prime(X)}N_R(t)h_{s}(x-y)K_{s}(t,z)\,\mathrm d\Lambda_{x,t}(Y)\\
 &\gtrsim\frac{\Lambda_{x,t}(T_i^\prime(X))}{\sqrt n}\gtrsim1 .
\end{align*}
Hence there exists $\lambda_*>0$, independently of $n$, such that
\[
 Lm\asymp\sum\limits_{i\in\mathcal I_n}\nu(E_i')\le\nu\{\mathcal T_*f>\lambda_*\}
 \le\frac{C}{\lambda_*}\mathsf D m=o(Lm).
\]
This contradicts \eqref{eq:mm-budget}.
\end{proof}

\needspace{5\baselineskip}

\begin{proof}[Proof of Theorem~\ref{intro:maximal-estimates}]
Since $h_s$ is radially decreasing and has integral $1$, \cite[p.~62]{SteinSingular1970} gives
\[
 \sup\limits_{1\leq s\leq2}H_s|f|\leq\sup\limits_{s>0}H_s|f|\leq\mathcal M_n f .
\]
Take $q=0$ and $M=B=1$ in Theorem~\ref{thm:mixed}. Then $\nu$ is Lebesgue measure and $\widetilde P(0)=1$. By \eqref{eq:weaknorm} and Proposition~\ref{prop:uniformK},
\[
 \mathsf K_n\leq\mathsf H_n\leq\mathsf C_n\leq C_0\mathsf K_n
 \leq C_0\mathsf K_*<\infty .
\]
Taking $C_1=C_0\mathsf K_*$ gives the asserted weak-type inequality.
\end{proof}

\section{Weighted Vitali covering and differentiation}\label{sec:balls}\markboth{\thesection\quad Covering and differentiation}{}

In the classical proof of the Vitali covering theorem one uses a greedy algorithm. One chooses a ball of nearly maximal radius, discards the balls meeting it and repeats the procedure. As noted in the introduction, a fine cover in $H$ need not have a disjoint subfamily covering almost every point.

In Theorem~\ref{intro:covering} we allow the balls to overlap. If the balls $B_i$ already have weights $w_i$, the sum of the weighted indicators of any further balls must be bounded by $1-\sum_i w_i\ind_{\overline B_i}$. We first prove a local maximal inequality for the projections of $P$. In Lemma~\ref{lem:finite} we use it to bound $\sum_i w_iP(B_i)$ from below in terms of the measure of the given set of centers. We then apply the lemma where the remainder is positive. The same estimate gives the local weak-type inequality in Section~\ref{sub:local-weak}.
\subsection{Estimates for the projections}\label{sub:projection}

Recall $\pi_l,P_l,\varphi_l$ from \eqref{eq:coord-base}. For $z\in\mathbb R^l$ and $1\leq n\leq l$, write
\[
 T_n(z)\triangleq\sum\limits_{i=1}^n\frac{z_i^2}{a_i^2}.
\]
We use the same notation for $z\in H$. We shall only need the maximal inequality at centers where $T_n$ is not too large. At such a center, the density in the first $n$ coordinates varies by a bounded factor on a sufficiently small ball.

\begin{lemma}\label{lem:comparison}
Let $M\in\mathbb N$, $M(Q)\leq M$ and $B\geq1$. If $n$ is sufficiently large depending on $B,M$ and $n\leq l\leq n+BM\log n$, then, for every $0\leq g\in L^1(P_l)$ and $\lambda>0$,
\begin{equation}\label{eq:fixedd}
 \lambda P_l\left\{z:T_n(z)\leq n^3,\ 
 \sup\limits_{0<R\leq a_n/(16n^2)}D_R^{P_l}g(z)>\lambda\right\}
 \leq C_{B,M}\mathsf K_l\int_{\mathbb R^l}g\,\mathrm dP_l .
\end{equation}
\end{lemma}

\begin{proof}
Take $q=l-n$ and $A=\diag(a_{n+1}^2,\ldots,a_l^2)$ in \eqref{eq:mx-base}. Write $\phi(z)=\varphi_n(z_1,\ldots,z_n)$, so that $\mathrm dP_l=\phi\,\mathrm d\nu$. We have $M(A)\leq M$ and, for $n$ large, $M\leq n^{1/10}$. By Lemma~\ref{lem:spectral-sum}, $\widetilde P(A)\leq (1+M)^4e^{8M/3}$.

Denote the set in \eqref{eq:fixedd} by $E$. It is Borel by the same argument as in \eqref{eq:cont-ball}. For $z\in E$ and $|y-z|<R\leq a_n/(16n^2)$, the Cauchy--Schwarz inequality gives
\[
 |\log\phi(y)-\log\phi(z)|
 \leq T_n(z)^{1/2}\frac{R}{a_n}+\frac{R^2}{2a_n^2}
 \leq\frac{1}{16\sqrt n}+\frac{1}{512n^4}<1 .
\]
For $s>0$, set $g_s=g\ind_{\{\phi>s/e\}}$. Then $\int_{\mathbb R^l} g_s\,\mathrm d\nu\leq(e/s)\int_{\mathbb R^l} g\,\mathrm dP_l$. If $z\in E$ and $\phi(z)>s$, choose $R$ as in \eqref{eq:fixedd} with $D_R^{P_l}g(z)>\lambda$. On this ball $g_s=g$ and $\phi(z)/e\leq\phi\leq e\phi(z)$. Thus
\[
 \lambda<D_R^{P_l}g(z)\leq e^2D_R^\nu g_s(z),\qquad
 \lambda\nu(E\cap\{\phi>s\})\leq e^2 C_{B,M}\mathsf K_l\int_{\mathbb R^l} g_s\,\mathrm d\nu ,
\]
where the second inequality follows from Theorem~\ref{thm:mixed}. Integrating in $s$ and applying Tonelli's theorem gives
\[
 \lambda P_l(E)\leq e^2 C_{B,M}\mathsf K_l
 \int_{\mathbb R^l} g(y)\int_0^{e\phi(y)}\mathrm ds\,\mathrm d\nu(y)
 =e^3 C_{B,M}\mathsf K_l\int_{\mathbb R^l} g\,\mathrm dP_l .\qedhere
\]
\end{proof}

To reduce the problem to finite dimensions, we project $B(x,r)$ onto the first $l_j$ coordinates for $b_{j+1}<r\leq b_j$.
The next lemma shows how to choose $l_j$ so that the measure increases by at most a constant factor.

\begin{lemma}\label{lem:columns}
Let $M\in\mathbb N$ and suppose that $M(Q)\leq M$. There are strictly increasing sequences of positive integers $(n_j)$ and $(l_j)$ with $n_j\leq l_j\leq n_j+BM\log n_j$ for an absolute constant $B\geq1$, numbers $b_j\downarrow0$, $0<d_j<b_{j+1}$, and increasing compact sets $X_J\subset H$ with $P(X_J)\uparrow1$, where $j,J\in\mathbb N$. We have
\begin{equation}\label{eq:separation}
 2b_j\sum\limits_{1\leq k\leq j-2}\frac{1}{d_k}\leq\frac12 .
\end{equation}
If $x\in X_J$, $j\geq J$, $b_{j+1}<r\leq b_j$ and $z\in B(x,d_j)$, then
\begin{gather}
 T_{l_j}(x)\leq n_j^3,\qquad R\triangleq r+3d_j\leq\frac{a_{n_j}}{16n_j^2},\label{eq:inclusion}\\
 B(\pi_{l_j}x,r+d_j)\subset B(\pi_{l_j}z,R),\qquad
 P_{l_j}(B(\pi_{l_j}z,R))\leq4P(B(x,r)).\label{eq:projectionmass}
\end{gather}
\end{lemma}

\begin{proof}
Since $a_{i+M}^2>a_i^2/2$ would give at least $M+1$ eigenvalues in $(a_i^2/2,a_i^2]$, we have $a_{i+M}^2\leq a_i^2/2$. Grouping the tail in blocks of $M$ gives
\[
 \sum\limits_{i>l}a_i^2\leq M a_{l+1}^2\sum\limits_{h\geq0}2^{-h}=2M a_{l+1}^2 .
\]
Choose $n_1$ sufficiently large depending on $M$. For $j\geq1$, set
\begin{equation}\label{eq:blocks}
 n_{j+1}=n_j+M\lceil28\log_2 n_j\rceil,\quad
 l_j=n_{j+2},\quad b_j=n_j^5a_{n_{j+1}},\quad d_j=n_j^{-8}b_{j+1}.
\end{equation}
Then $a_{n_{j+1}}\leq n_j^{-14}a_{n_j}$ and $n_{j+1}\leq2n_j$. By \eqref{eq:blocks}, $l_j-n_j=M(\lceil28\log_2 n_j\rceil+\lceil28\log_2 n_{j+1}\rceil)$, so $l_j-n_j\leq BM\log n_j\leq n_j$ for an absolute $B$. Hence
\[
 b_j\leq n_j^{-9}a_{n_j},\qquad
 b_{j+1}/b_j\leq32n_j^{-14}.
\]
For $k\leq j-2$, $d_k\geq n_j^{-8}b_{j-1}$. Thus for $j\geq3$ the left-hand side of \eqref{eq:separation} is at most $2j n_j^8b_j/b_{j-1}\leq C n_j^{-5}$, since $j\leq n_j\leq2n_{j-1}$. This proves \eqref{eq:separation} for large $n_1$.

Write $x_{>l}=(x_i)_{i>l}$ and set
\[
 X_J=\bigcap\limits_{j\geq J}
 \{x:T_{l_j}(x)\leq n_j^3,\quad\|x_{>l_j}\|_{\ell^2}\leq n_ja_{l_j}\}.
\]
By \eqref{eq:coord-base} and Tonelli's theorem,
\[
 \int_H T_l\,\mathrm dP=l,\qquad
 \int_H\|x_{>l}\|_{\ell^2}^2\,\mathrm dP(x)=\sum\limits_{i>l}a_i^2.
\]
On $H\setminus X_J$, at least one of the ratios $T_{l_j}(x)/n_j^3$ and $\|x_{>l_j}\|_{\ell^2}^2/(n_j^2a_{l_j}^2)$ exceeds $1$ for some $j\geq J$. Integrating the sum of these ratios gives
\[
 P(H\setminus X_J)\leq
 \sum\limits_{j\geq J}\left(\frac{l_j}{n_j^3}
 +\frac{\sum_{i>l_j}a_i^2}{n_j^2a_{l_j}^2}\right)
 \leq(2+2M)\sum\limits_{j\geq J}n_j^{-2}\longrightarrow0.
\]
Each $X_J$ is closed. Its projections onto the first $l_j$ coordinates are bounded for $j\geq J$, and $n_ja_{l_j}\leq n_j^{-13}a_{n_j}\to0$. Thus for every $\epsilon>0$ we can first make the tails smaller than $\epsilon/2$ and then cover the projection by finitely many balls of radius $\epsilon/2$. This proves compactness.

For $x,r,z$ as in the statement, put $n=n_j$, $l=l_j$, $d=d_j$. We have $r+4d\leq2b_j\leq a_n/(16n^2)$ and
\[
 B(\pi_l x,r+d)\subset B(\pi_l z,r+3d)\subset B(\pi_l x,r+4d).
\]
Since $r>b_{j+1}=n_{j+1}^5a_l$, we may put
\[
 r'=\sqrt{r^2-4n^2a_l^2},\qquad \theta=\frac{r'}{r+4d},\qquad
 0\leq1-\theta\leq\frac{4n^2a_l^2}{r^2}+\frac{4d}{r}\leq8n^{-8}.
\]
If $|\pi_l(y-x)|<r'$ and $\|y_{>l}\|_{\ell^2}\leq na_l$, then $\|y-x\|_H<r$. By \eqref{eq:coord-base}, $P$ factors over the first $l$ coordinates and the remaining ones. The preceding tail estimate therefore gives
\[
 P(B(x,r))\geq(1-2M/n^2)P_l(B(\pi_l x,r')).
\]
The map $\Phi(y)=\theta y+(1-\theta)\pi_l x$ takes $B(\pi_l x,r+4d)$ onto $B(\pi_l x,r')$. By convexity,
\[
 T_l(\Phi(y))\leq\theta T_l(y)+(1-\theta)T_l(x)\leq T_l(y)+(1-\theta)n^3 .
\]
Changing variables in the Gaussian integral gives
\[
 \frac{P(B(x,r))}{P_l(B(\pi_l x,r+4d))}
 \geq(1-2M/n^2)\theta^l e^{-(1-\theta)n^3/2}\geq\frac14
\]
for large $n_1$, since $l\leq2n$ and $1-\theta\leq8n^{-8}$. This proves \eqref{eq:projectionmass}.
\end{proof}

\subsection{Weights for a finite family}\label{sub:packing}

For a family $\cB$ of open balls in $H$, write
\begin{equation}\label{eq:pack}
 \pc(\cB)\triangleq\sup\left\{\sum\limits_{i=1}^m w_iP(B_i):
 m\in\mathbb N_0,\ B_i\in\cB,\ w_i\geq0,\ 
 \sum\limits_{i=1}^m w_i\ind_{\overline B_i}\leq1\ \text{on }H\right\}.
\end{equation}
For $E\subset H$ and $\rho>0$, write $\cB\succ_\rho E$ if for each $x\in E$ there is some $0<r<\rho$ with $B(x,r)\in\cB$. Only balls of radius less than $\rho$ are needed in the next lemma.

\begin{lemma}\label{lem:finite}
Let $M\in\mathbb N$ and suppose that $M(Q)\leq M$. For all sufficiently large $J$, every Borel set $E\subset X_J$ and every $\cB\succ_{b_J} E$, we have
\begin{equation}\label{eq:cover-lower}
 \pc(\cB)\geq c_M P(E),\qquad
 c_M=\frac{1}{5(8+C_M\mathsf K_*)}>0 ,
\end{equation}
where $C_M$ depends only on $M$ and $\mathsf K_*$ is given by \eqref{eq:uniformK}.
\end{lemma}

\begin{proof}
Choose $J$ so that Lemma~\ref{lem:comparison} applies to $n_j,l_j$ for $j\geq J$. By inner regularity \cite[Theorem 17.11]{Kechris1995}, it suffices to prove \eqref{eq:cover-lower} for a nonempty compact set $E\subset X_J$.

\proofstep
For each $x\in E$ choose $B(x,r)\in\cB$ with $0<r<b_J$ and let $j$ be the index for which $b_{j+1}<r\leq b_j$. The balls $B(x,d_j)$ cover $E$. Take a finite subcover and denote the corresponding balls in $\cB$ by $B_i=B(x_i,r_i)$, with indices $j_i$. Write
$D_i=E\cap B(x_i,d_{j_i})$ and choose $a\in\{0,1\}$ such that
\[
 P\Big(\bigcup_{i\in I}D_i\Big)\geq P(E)/2,\qquad I\triangleq\{i:j_i\equiv a\pmod 2\}.
\]
Put $\mathcal J=\{j_i:i\in I\}$.

For $i\in I$ and $j=j_i$, define
\[
 U_i=B(\pi_{l_j}x_i,r_i+d_j),\qquad
 W_i=\pi_{l_j}^{-1}U_i,\qquad
 \psi_i(y)=\left(1-\frac{(|\pi_{l_j}(y-x_i)|-r_i)_+}{d_j}\right)_+ .
\]
Then $\ind_{\overline B_i}\leq\psi_i\leq\ind_{W_i}$. By \eqref{eq:projectionmass} with $z=x_i$, we have $P(W_i)\leq4P(B_i)$. We use $\psi_i$ to compare the weights at a center with the weights at nearby points.

\proofstep
We first estimate the contribution of the balls with $j_i=j$. Fix $j\in\mathcal J$ and let $I_j$ be any subset of $\{i\in I:j_i=j\}$. Put $n=n_j$, $l=l_j$ and $S_j=\bigcup_{i\in I_j}D_i$. We claim that there are $w_i\geq0$ such that
\begin{equation}\label{eq:scale-weights}
 \sum_{i\in I_j}w_i\ind_{W_i}\leq1\quad\text{on }H,\qquad
 P(S_j)\leq C_M\mathsf K_l\Lambda_j,\qquad
 \Lambda_j\triangleq\sum_{i\in I_j}w_iP(B_i).
\end{equation}
The assertion is clear if $I_j=\varnothing$. Otherwise, $P(B_i)>0$ by \eqref{eq:gauss-balls}. Put $f_i=\ind_{U_i}/P(B_i)$ on $\mathbb R^l$. We shall obtain the weights and the function in \eqref{eq:fixedd} from the same convex combination of the $f_i$.

For all sufficiently large integers $p$, every such convex combination $F$ satisfies
\[
 \sup_{y\in\mathbb R^l} F(y)\leq 2\|F\|_{L^p(P_l)} .
\]
Indeed, let $\delta$ be the least $P_l$-measure of a nonempty intersection of the $U_i$, $i\in I_j$. There are only finitely many such intersections, and each is open, so $\delta>0$. For $F(y)>0$, we have $F\geq F(y)$ on the intersection of all the $U_i$ containing $y$. Thus $\|F\|_{L^p(P_l)}\geq\delta^{1/p}F(y)$, and it suffices to take $\delta^{1/p}\geq1/2$.

Fix such an integer $p\geq2$. Among the functions
\[
 F=\sum\limits_{i\in I_j}\alpha_i f_i,\qquad
 \alpha_i\geq0,\qquad \sum\limits_{i\in I_j}\alpha_i=1,
\]
take one for which $\int_{\mathbb R^l} F^p\,\mathrm dP_l$ is least. The minimum exists since the integral is a polynomial in the $\alpha_i$ and the set of coefficient vectors is compact. Write $b=\sup_y F(y)>0$ and set
\[
 w_i=\frac{\alpha_i}{bP(B_i)},\qquad
 g_j=\frac{F^{p-1}}{\int_{\mathbb R^l} F^p\,\mathrm dP_l}.
\]
Then $\sum_{i\in I_j}w_i\ind_{W_i}=F\circ\pi_l/b\leq1$ everywhere and $\Lambda_j=1/b$. By H\"older's inequality,
\[
 \int_{\mathbb R^l} g_j\,\mathrm dP_l\leq\frac{1}{\|F\|_{L^p(P_l)}}\leq 2\Lambda_j.
\]
For each $i\in I_j$ and $0\leq t\leq1$, $(1-t)F+tf_i$ is also a convex combination. Hence
\[
 0\leq\left.\frac{\mathrm d}{\mathrm dt}\right|_{t=0+}\int_{\mathbb R^l} ((1-t)F+tf_i)^p\,\mathrm dP_l
 =p\int_{\mathbb R^l} F^{p-1}(f_i-F)\,\mathrm dP_l .
\]
Thus $\int_{\mathbb R^l} f_i g_j\,\mathrm dP_l\geq1$, or equivalently $\int_{U_i}g_j\,\mathrm dP_l\geq P(B_i)$.

If $z\in D_i$ with $i\in I_j$, then $z\in X_J$ and $T_n(z)\leq T_l(z)\leq n^3$. By \eqref{eq:inclusion} and \eqref{eq:projectionmass}, with $R_i=r_i+3d_j$,
\[
 R_i\leq\frac{a_n}{16n^2},\qquad
 D_{R_i}^{P_l}g_j(\pi_l z)
 \geq\frac{\int_{U_i}g_j\,\mathrm dP_l}{P_l(B(\pi_l z,R_i))}
 \geq\frac{P(B_i)}{4P(B_i)}=\frac14 .
\]
Since $(\pi_l)_\#P=P_l$, for $0<\lambda<1/4$ we obtain from \eqref{eq:fixedd}
\[
 \lambda P(S_j)\leq C_{B,M}\mathsf K_l\int_{\mathbb R^l} g_j\,\mathrm dP_l\leq2C_{B,M}\mathsf K_l\Lambda_j .
\]
Letting $\lambda\uparrow1/4$ gives \eqref{eq:scale-weights} with $C_M=8C_{B,M}$, since $B$ is an absolute constant.

\proofstep
We now combine these estimates. For $j\in\mathcal J$, put
\[
 Z_j=\sum_{\substack{k\in\mathcal J\\k<j}}L_k,\qquad
 I_j=\{i\in I:j_i=j,\ Z_j(x_i)\leq1\},\qquad
 L_j=\sum_{i\in I_j}w_i\psi_i ,
\]
where the weights for $I_j$ are given by \eqref{eq:scale-weights}. These formulas define $L_j$ by induction on $j$, with $Z_j=0$ for the least $j\in\mathcal J$.

We have $0\leq L_j\leq1$. In $L_j(y)-L_j(z)$ a positive term can occur only if $y\in W_i$. By \eqref{eq:scale-weights} and the definition of $\psi_i$,
\[
 L_j(y)-L_j(z)\leq\frac{|\pi_{l_j}(y-z)|}{d_j}
 \sum_{i\in I_j}w_i\ind_{W_i}(y)\leq\frac{|\pi_{l_j}(y-z)|}{d_j}.
\]
Interchanging $y,z$ gives the same bound for the absolute value. If $i\in I$, $j_i=j$ and $y\in W_i\cup D_i$, then $|\pi_{l_j}(y-x_i)|<2b_j$. By the definition of $\mathcal J$, if $k,j\in\mathcal J$ and $k<j$, then $k\leq j-2$ and $l_k\leq l_j$. Hence \eqref{eq:separation} gives
\begin{equation}\label{eq:weight-variation}
 |Z_j(y)-Z_j(x_i)|\leq2b_j\sum_{1\leq k\leq j-2}d_k^{-1}\leq\frac12 .
\end{equation}

Write $L=\sum_{j\in\mathcal J}L_j$. If $L(y)>0$, let $j$ be the largest index with $L_j(y)>0$. Then $y\in W_i$ for some $i\in I_j$, and \eqref{eq:weight-variation} gives
\[
 L(y)=Z_j(y)+L_j(y)\leq Z_j(x_i)+\frac12+1\leq\frac52 .
\]
Since $\ind_{\overline B_i}\leq\psi_i$, we have $\sum_j\sum_{i\in I_j}(2w_i/5)\ind_{\overline B_i}\leq1$. Thus $\sum_j\Lambda_j\leq\frac52\pc(\cB)$ by \eqref{eq:pack}.

If $i\in I$ and $i\notin I_{j_i}$, then $Z_{j_i}(x_i)>1$, so \eqref{eq:weight-variation} gives $L>1/2$ throughout $D_i$. Also $\int_{H} L_j\,\mathrm dP\leq\sum_{i\in I_j}w_iP(W_i)\leq4\Lambda_j$. It follows from \eqref{eq:scale-weights} and \eqref{eq:uniformK} that
\begin{equation}\label{eq:weighted-cover}
 \begin{aligned}
 \frac{P(E)}2&\leq\sum_{j\in\mathcal J}P(S_j)+P\{L>1/2\}
 \leq\sum_{j\in\mathcal J}P(S_j)+2\int_{H} L\,\mathrm dP\\
 &\leq (8+C_M\mathsf K_*)\sum_{j\in\mathcal J}\Lambda_j
 \leq\frac52(8+C_M\mathsf K_*)\pc(\cB).
 \end{aligned}
\end{equation}
This proves \eqref{eq:cover-lower}.
\end{proof}

\subsection{From finite families to the covering}\label{sub:covering}

To measure how much of a set of full measure can be covered by finite families, put
\[
 \kap=\lim\limits_{\rho\downarrow0}\inf\{\pc(\cB):
 \cB\succ_\rho E,\ E\in\mathcal B(H),\ P(E)=1\}.
\]
The infimum increases as $\rho$ decreases and is at most $1$ by \eqref{eq:pack}. If $M(Q)\leq M$, applying Lemma~\ref{lem:finite} to $E\cap X_J$ at $\rho=b_J$ gives a lower bound $c_MP(X_J)$ for this infimum. Letting $J\to\infty$ gives $\kap\geq c_M$. For the covering we apply the greedy algorithm to the remainder after each finite selection.

\begin{proof}[Proof of sufficiency in Theorem~\ref{intro:covering}]
Let $M(Q)\leq M$ and suppose that $\cV$ is fine on a Borel set $E_0$ of full measure. Put $R_0=1$. For $m\geq1$ consider the finite sums
\[
 F=\sum\limits_{i=1}^k w_i\ind_{\overline B_i},\qquad
 k\in\mathbb N_0,\quad B_i\in\cV,\quad w_i\geq0,\quad F\leq R_{m-1}\ \text{on }H.
\]
Choose $F_m$ among these sums so that $\int_{H} F_m\,\mathrm dP\geq\frac12\sup_F\int_{H} F\,\mathrm dP$, and set $R_m=R_{m-1}-F_m$. The zero sum is allowed. Then
\begin{equation}\label{eq:cover-residue}
 R_m=1-\sum\limits_{k=1}^m F_k\downarrow R_\infty\geq0,\qquad
 \sum\limits_{m\geq1}\int_{H} F_m\,\mathrm dP\leq1 .
\end{equation}
Suppose that $P\{R_\infty>0\}>0$. Since $P(X_J)\uparrow1$, choose $\delta>0$ and $J$ large enough for Lemma~\ref{lem:finite} such that
\[
 E=E_0\cap X_J\cap\{R_\infty>\delta\},\qquad P(E)>0 .
\]
For each $m$, the function $R_{m-1}$ is lower semicontinuous, being $1$ minus a finite nonnegative linear combination of indicators of closed balls. Thus $\{R_{m-1}>\delta\}$ is an open set containing $E$. By fineness,
\[
 \cB_m=\{B\in\cV:\overline B\subset\{R_{m-1}>\delta\}\}\succ_{b_J} E .
\]
If $B_i\in\cB_m$ and $0\leq\sum_i w_i\ind_{\overline B_i}\leq1$ with $w_i\geq0$, then $\delta\sum_i w_i\ind_{\overline B_i}\leq R_{m-1}$. Since $P(\partial B)=0$ by \eqref{eq:gauss-balls}, we obtain
\[
 \int_{H} F_m\,\mathrm dP\geq\frac{\delta}{2}\pc(\cB_m)\geq\frac{\delta c_M}{2}P(E)>0
 \qquad\text{for every }m .
\]
This contradicts \eqref{eq:cover-residue}. Hence $R_\infty=0$ almost everywhere. Keeping only positive weights and adding the weights of repeated balls, we obtain a family which is nonempty and at most countable. The sum over the closed balls is $1-R_\infty\leq1$ everywhere, and passing to the open balls changes it only on a countable union of null boundaries. This proves \eqref{eq:V}.
\end{proof}

\subsection{Necessity of the spectral condition}\label{sub:necessity}

When $M(Q)=\infty$, we shall find a Borel set of arbitrarily small measure whose relative measure in arbitrarily small balls is close to $1$ at almost every center. We first write a Gaussian average as an integral of ball averages. The following lemma holds for every $Q$ satisfying \eqref{r6:s01:gaussian-setting}.

\begin{lemma}\label{lem:mixture}
Recall \eqref{eq:coord-base} and \eqref{eq:Dr}. For $x\in H$, a bounded nonnegative Borel function $f:H\to[0,\infty)$, and $s>0$, set
\[
 T_s^P f(x)\triangleq\frac{\int_H e^{-\frac{\|x-y\|_H^2}{2s}}f(y)\,\mathrm dP(y)}
 {\int_H e^{-\frac{\|x-y\|_H^2}{2s}}\,\mathrm dP(y)} .
\]
For every $\rho>0$,
\begin{equation}\label{eq:mixture}
 T_s^P f(x)\leq\sup\limits_{0<r<\rho}A_r f(x)
 +\frac{\|f\|_\infty e^{-\frac{3\rho^2}{8s}}}{P(B(x,\frac{\rho}{2}))}.
\end{equation}
Write $T_s^P(x,E)\triangleq T_s^P\ind_E(x)$ for $E\in\mathcal B(H)$. For every $l\geq1$,
\begin{equation}\label{eq:projected-kernel}
 (\pi_l)_\# T_s^P(x,\cdot)=\bigotimes\limits_{i=1}^l N(c_i(s)x_i,s c_i(s)),\qquad c_i(s)\triangleq\frac{a_i^2}{a_i^2+s}.
\end{equation}
\end{lemma}

\begin{proof}
By the identity $e^{-\frac{u^2}{2s}}=\int_u^\infty\frac{r}{s} e^{-\frac{r^2}{2s}}\,\mathrm dr$ for $u\geq0$ and Tonelli's theorem,
\[
 \mathrm d\beta(r)\triangleq P(B(x,r))\frac{r}{s} e^{-\frac{r^2}{2s}}\,\mathrm dr,\qquad
 T_s^P f(x)=\frac{\int_0^\infty A_r f(x)\,\mathrm d\beta(r)}
 {\beta((0,\infty))}.
\]
Since $0\le A_r f(x)\le\|f\|_\infty$,
\[
 T_s^P f(x)\le\sup\limits_{0<r<\rho}A_r f(x)
       +\|f\|_\infty\frac{\beta([\rho,\infty))}{\beta((0,\infty))}.
\]
Moreover,
\[
 \frac{\beta([\rho,\infty))}{\beta((0,\infty))}
 \leq\frac{\int_\rho^\infty\frac{r}{s} e^{-\frac{r^2}{2s}}\,\mathrm dr}
 {P(B(x,\frac{\rho}{2}))\int_{\frac{\rho}{2}}^\infty\frac{r}{s} e^{-\frac{r^2}{2s}}\,\mathrm dr}
 =\frac{e^{-\frac{3\rho^2}{8s}}}{P(B(x,\frac{\rho}{2}))}.
\]
This proves \eqref{eq:mixture}. To compute $(\pi_l)_\#T_s^P(x,\cdot)$, integrate first in the coordinates with $i>l$. By \eqref{eq:coord-base}, this gives the same positive factor in the numerator and denominator. Using
\[
 \frac{(y_i-x_i)^2}{s}+\frac{y_i^2}{a_i^2}
 =\frac{(y_i-c_i(s) x_i)^2}{s c_i(s)}+\frac{x_i^2}{a_i^2+s}
\]
we have, for every $l\geq1$,
\[
 (\pi_l)_\#T_s^P(x,\cdot)
 =\bigotimes\limits_{i=1}^l
 \frac{e^{-\frac{(y_i-x_i)^2}{2s}}\,\mathrm dN(0,a_i^2)(y_i)}
 {\int_\R e^{-\frac{(u-x_i)^2}{2s}}\,\mathrm dN(0,a_i^2)(u)}
 =\bigotimes\limits_{i=1}^lN(c_i(s) x_i,s c_i(s)).
 \qedhere
\]
\end{proof}

\begin{lemma}\label{lem:necessity}
If $M(Q)=\infty$, then for each $0<\epsilon<1/2$ there exists a Borel set $E\subset H$ with $P(E)<\epsilon$ such that
\begin{equation}\label{eq:indicator-failure}
 \limsup\limits_{r\downarrow0}A_r\ind_E(x)=1
 \qquad\text{for }P\text{-almost every }x\in H.
\end{equation}
\end{lemma}

\begin{proof}
For $s>0$, set $I_s\triangleq\{i\in\mathbb N:s<a_i^2\leq2s\}$ and $d_s\triangleq\# I_s$. When $d_s>0$, set
\[
 Z_s(y)\triangleq\sum\limits_{i\in I_s}\frac{y_i^2}{a_i^2},\qquad
 B_s\triangleq\left\{Z_s\leq\frac{7d_s}{8}\right\},\qquad
 \nu_s(\mathrm dy)\triangleq\int_H T_s^P(x,\mathrm dy)\,\mathrm dP(x).
\]
Let $p_{I_s}y=(y_i/a_i)_{i\in I_s}$. By \eqref{eq:coord-base}, $(p_{I_s})_\#P=\gamma_{d_s}$. By \eqref{eq:projected-kernel} and Fubini's theorem,
\[
 (p_{I_s})_\#\nu_s
 =\bigotimes\limits_{i\in I_s}\left(N(0,c_i(s)^2)*N\left(0,\frac{s c_i(s)}{a_i^2}\right)\right)
 =\bigotimes\limits_{i\in I_s}N(0,v_i).
\]
Here $\frac12<c_i(s)\leq\frac23$ for $i\in I_s$, so that
\[
 v_i\triangleq c_i(s)^2+\frac{s c_i(s)}{a_i^2}=c_i(s)^2+1-c_i(s)\leq\frac79 .
\]
Consequently,
\[
 P(B_s)=\gamma_{d_s}\{|z|^2\leq 7d_s/8\},\qquad
 \nu_s(B_s^c)=\gamma_{d_s}\Big\{\sum_{i\in I_s}v_i z_i^2>7d_s/8\Big\}
 \leq\gamma_{d_s}\{|z|^2>9d_s/8\}.
\]
Here we index the coordinates of $z$ by $I_s$. Since $\int_{\mathbb R} z^2\,\mathrm d\gamma_1=1$ and $\int_{\mathbb R} z^4\,\mathrm d\gamma_1=3$, the mixed terms in the integral below vanish and
\[
 P(B_s)+\nu_s(B_s^c)
 \leq\frac{64}{d_s^2}\int_{\mathbb R^{d_s}}\Big(\sum_{i\in I_s}(z_i^2-1)\Big)^2\,\mathrm d\gamma_{d_s}(z)
 =\frac{64}{d_s^2}\cdot2d_s=\frac{128}{d_s}.
\]
Since $\sup\limits_{s\geq\delta}d_s\leq\frac{1}{\delta}\sum\limits_{i\ge1} a_i^2<\infty$ for every $\delta>0$, whereas $\sup\limits_{s>0}d_s=\infty$, we may choose $(s_k)_{k\ge1}$ such that $s_k\downarrow0$ and $d_{s_k}>2^{k+7}/\epsilon$. Set $E\triangleq\bigcup\limits_{k\geq1}B_{s_k}$. Then
\[
 P(E)\leq\sum\limits_{k\geq1}\frac{128}{d_{s_k}}<\epsilon,\qquad
 \int_H\sum\limits_{k\geq1}(1-T_{s_k}^P\ind_E)\,\mathrm dP
 \leq\sum\limits_{k\geq1}\nu_{s_k}(B_{s_k}^c)<\infty.
\]
Thus, by \eqref{eq:mixture}, for $P$-almost every $x$ and every $\rho>0$,
\[
 1=\lim\limits_{k\to\infty}T_{s_k}^P\ind_E(x)
 \leq\sup\limits_{0<r<\rho}A_r\ind_E(x)\leq1.
\]
Letting $\rho\downarrow0$ proves \eqref{eq:indicator-failure}.
\end{proof}

\needspace{4\baselineskip}

\begin{proof}[Proof of necessity in Theorem~\ref{intro:covering}]
Suppose that $M(Q)=\infty$. Given $0<\epsilon<1/2$, take $E$ as in Lemma~\ref{lem:necessity}. Set
\[
 \cV\triangleq\left\{B(x,r):x\in H,\ r>0,\ A_r\ind_E(x)>\frac{1}{2}\right\}.
\]
By \eqref{eq:indicator-failure}, $\cV$ is fine at $P$-almost every point of $H$. If the covering assertion holds, choose $(B_i,w_i)_{i\in I}$ as in \eqref{eq:V}. Integrating the first equality in \eqref{eq:V} over $E$ and over $H$, respectively, and using the monotone convergence theorem, we obtain
\[
 P(E)=\sum\limits_{i\in I}w_iP(E\cap B_i)
 \geq\frac{1}{2}\sum\limits_{i\in I}w_iP(B_i)=\frac{1}{2}.
\]
This contradicts $P(E)<\epsilon$. The same integration for a finite family as in \eqref{eq:pack} gives $\sum_i w_iP(B_i)\leq2P(E)$. Since $\cV$ is fine on the full measure Borel set in \eqref{eq:indicator-failure}, it follows that $\kap\leq2\epsilon$. Letting $\epsilon\downarrow0$ gives $\kap=0$.
\end{proof}

\subsection{Local weak-type estimates and differentiation}\label{sub:local-weak}

\begin{lemma}\label{lem:localweak}
Suppose that $M(Q)\leq M$ for some $M\in\mathbb N$. For all sufficiently large $J$, every $f\in L^1(P)$ and every $\lambda>0$, we have
\begin{equation}\label{eq:nearweak}
 \lambda P\left\{x\in X_J:\sup\limits_{0<r<b_J}A_r|f|(x)>\lambda\right\}
 \leq c_M^{-1}\|f\|_{L^1(P)} ,
\end{equation}
where $X_J$ is compact, $P(X_J)\uparrow1$ and $c_M$ is as in \eqref{eq:cover-lower}.
\end{lemma}

\begin{proof}
Denote the Borel set on the left by $E$ and take
$\cB=\{B(x,r):x\in E,\ 0<r<b_J,\ A_r|f|(x)>\lambda\}$.
Then $\cB\succ_{b_J} E$. For every finite family as in \eqref{eq:pack},
\[
 \lambda\sum\limits_i w_iP(B_i)\leq
 \int_H |f|\sum\limits_i w_i\ind_{B_i}\,\mathrm dP\leq\|f\|_{L^1(P)} .
\]
Taking the supremum and applying Lemma~\ref{lem:finite}, we obtain \eqref{eq:nearweak}.
\end{proof}

\begin{remark}
We can in fact prove the following global version of \eqref{eq:nearweak}. Suppose that $M(Q)\leq M$ for some $M\in\mathbb N$. Then for every $f\in L^1(P)$ and every $\lambda>0$, we have
\[
 \lambda P\left\{x\in H:\sup\limits_{r>0}A_r|f|(x)>\lambda\right\}
 \leq C_M\|f\|_{L^1(P)} .
\]
The same estimate holds when $H$ is finite-dimensional. In both cases $C_M$ depends only on $M$.
\end{remark}

\needspace{5\baselineskip}
\begin{proof}[Proof of Theorem~\ref{intro:ae-conditional}]
Suppose that \ref{main:a:spectral} holds and choose an integer $M\geq M(Q)$. For every $J$ as in Lemma~\ref{lem:localweak}, the limsup of the averages as $r\downarrow0$ is bounded above by their supremum over $0<r<b_J$. Applying \eqref{eq:nearweak} on $X_J$ and then letting $J\to\infty$ gives
\begin{equation}\label{eq:limsupweak}
 \lambda P\left\{x\in H:\limsup\limits_{r\downarrow0}A_r|f|(x)>\lambda\right\}
 \leq c_M^{-1}\|f\|_{L^1(P)} .
\end{equation}
Given $f\in L^1(P)$, choose a finite-valued Borel representative. For every $r>0$, $\Omega_r f$ is Borel. By \eqref{eq:gauss-balls} and the dominated convergence theorem, $r\mapsto\Omega_r f(x)$ is continuous on $(0,\infty)$ for every $x\in H$. Hence
\[
 \limsup\limits_{r\downarrow0}\Omega_r f
 =\inf\limits_{k\in\mathbb N}\sup\limits_{\substack{r\in\mathbb Q_+\\r<1/k}}\Omega_r f
\]
is a Borel function. For $g\in C_b(H)$,
\begin{align*}
 \Omega_r f(x)&\le A_r|f-g|(x)+|f(x)-g(x)|+\Omega_r g(x),\\
 \Omega_r g(x)&\le\sup\limits_{y\in B(x,r)}|g(y)-g(x)|\xrightarrow[r\downarrow0]{}0.
\end{align*}
By \eqref{eq:limsupweak}, the bound $\lambda\ind_{\{|f-g|>\lambda\}}\leq|f-g|$, and the density of $C_b(H)$ in $L^1(P)$ \cite[Theorem 4.2.4]{HKST}, for every $\lambda>0$,
\begin{align*}
 P\{\limsup\limits_{r\downarrow0}\Omega_r f>2\lambda\}
 &\le P\{\limsup\limits_{r\downarrow0}A_r|f-g|>\lambda\}
        +P\{|f-g|>\lambda\}\\
 &\le\frac{1+c_M^{-1}}{\lambda}\|f-g\|_{L^1(P)},\qquad
 \inf\limits_{g\in C_b(H)}\|f-g\|_{L^1(P)}=0 .
\end{align*}
Therefore,
\begin{align*}
 P\left\{\limsup\limits_{r\downarrow0}\Omega_r f>0\right\}
 &=\lim\limits_{m\to\infty}
 P\left\{\limsup\limits_{r\downarrow0}\Omega_r f>\frac{2}{m}\right\}\\
 &\le\lim\limits_{m\to\infty}m(1+c_M^{-1})
       \inf\limits_{g\in C_b(H)}\|f-g\|_{L^1(P)}=0.
\end{align*}
Thus \ref{main:a:osc} holds. For $E\in\mathcal B(H)$, the identity and inequality
\[
 |A_rf(x)-f(x)|\le\Omega_rf(x),\qquad
 A_r\ind_E(x)=\frac{P(E\cap B(x,r))}{P(B(x,r))}
\]
show that \ref{main:a:osc} implies \ref{main:a:mean}. Applying \ref{main:a:mean} to $\ind_E$ gives \ref{main:a:sets}. If $M(Q)=\infty$, Lemma~\ref{lem:necessity} gives a set $E$ such that
\[
 P\{x\notin E:\limsup\limits_{r\downarrow0} A_r\ind_E(x)=1\}
 =1-P(E)>\frac{1}{2} .
\]
Hence \ref{main:a:sets} implies \ref{main:a:spectral}. Fix $1<p\le\infty$. For $E\in\mathcal B(H)$ and $f\in L^p(P)$,
\[
 \ind_E\in L^p(P),\qquad
 \|f\|_{L^1(P)}\le\|f\|_{L^p(P)} .
\]
Thus, if $L^1(P)$ is replaced by $L^p(P)$ in \ref{main:a:osc} and \ref{main:a:mean}, the preceding inclusions and the same argument show that the four conditions remain equivalent.
\end{proof}

We also record what the local estimate gives for Euclidean heat averages. The proof of Theorem~\ref{intro:maximal-estimates} used only finite-dimensional estimates. Here we start with a local estimate for a single measure $P$.

\begin{proposition}\label{prop:local-heat}
Let $G\subset H$ be compact with $P(G)>0$. Suppose that for some $\rho,L>0$, all $f\in L^1(P)$ and all $\lambda>0$,
\begin{equation}\label{eq:fixedlocal}
 \lambda P\{x\in G:\mathcal D_\rho f(x)>\lambda\}\leq L\|f\|_{L^1(P)},\qquad
 \mathcal D_\rho f(x)=\sup\limits_{0<r<\rho}A_r|f|(x).
\end{equation}
Then $\sup_{n\geq1}\mathsf H_n\leq L$. In particular, \eqref{eq:nearweak} gives this bound with $L=c_M^{-1}$.
\end{proposition}

\begin{proof}
Fix $n\geq1$ and a bounded nonnegative Borel function $F\in L^1(\mathbb R^n)$. For $0<\eta<\rho$, $\varepsilon>0$ and $b\in\mathbb R^n$, put
\[
 G^\eta=\{y:\dist(y,G)<\eta\},\qquad
 f_{\varepsilon,b}(y)=\ind_{G^\eta}(y)F\left(\frac{\pi_n y-b}{\varepsilon}\right).
\]
Fix $x\in G$, $z\in\mathbb R^n$ and $t>0$. Set $S_{\varepsilon,x}(y)=\pi_n(y-x)/\varepsilon$. By \eqref{eq:projected-kernel},
\[
 (S_{\varepsilon,x})_\# T_{\varepsilon^2t}^P(x,\cdot)=\bigotimes\limits_{i=1}^n
 N\left(-\frac{\varepsilon t x_i}{a_i^2+\varepsilon^2t},
 \frac{ta_i^2}{a_i^2+\varepsilon^2t}\right).
\]
These densities converge pointwise to $h_t$ and are uniformly bounded for small $\varepsilon$, since $ta_i^2/(a_i^2+\varepsilon^2t)\to t>0$ for each $i$. As $F$ is integrable, dominated convergence gives
\[
 H_tF(z)=\lim\limits_{\varepsilon\downarrow0}\int_H
 F\left(z+\frac{\pi_n(y-x)}{\varepsilon}\right)T_{\varepsilon^2t}^P(x,\mathrm dy).
\]
On $B(x,\eta)$ the integrand equals $f_{\varepsilon,\pi_n x-\varepsilon z}(y)$. Apply \eqref{eq:mixture} to the integrand with radius bound $\eta$. The error is at most $\|F\|_\infty e^{-3\eta^2/(8\varepsilon^2t)}/P(B(x,\eta/2))$, which tends to zero. The resulting upper bound for $H_tF(z)$ does not depend on $t$, so
\[
 \mathcal H_n F(z)\leq\liminf\limits_{\varepsilon\downarrow0}
 \mathcal D_\rho f_{\varepsilon,\pi_n x-\varepsilon z}(x).
\]
By \eqref{eq:cont-ball} the supremum defining $\mathcal D_\rho$ can be taken over rational radii. Each average is jointly Borel in $(x,b)$ by Tonelli's theorem. Changing variables $b=\pi_n x-\varepsilon z$ for fixed $x$, we get
\begin{align*}
 \lambda\int_G\int_{\mathbb R^n}
 \ind_{\{\mathcal D_\rho f_{\varepsilon,\pi_n x-\varepsilon z}(x)>\lambda\}}\,\mathrm dz\,\mathrm dP(x)
 &=\frac{\lambda}{\varepsilon^n}\int_{\mathbb R^n}
 P\{x\in G:\mathcal D_\rho f_{\varepsilon,b}(x)>\lambda\}\,\mathrm db\\
 &\leq\frac{L}{\varepsilon^n}\int_{\mathbb R^n}\|f_{\varepsilon,b}\|_{L^1(P)}\,\mathrm db
 =LP(G^\eta)\|F\|_1 .
\end{align*}
The last equality follows by integrating first in $b$. By Fatou's lemma along $\varepsilon=1/k$, we obtain
$\lambda P(G)|\{\mathcal H_n F>\lambda\}|\leq LP(G^\eta)\|F\|_1$.
Let $\eta\downarrow0$ and use $G^\eta\downarrow G$ and $P(G)>0$. Finally, for an arbitrary nonnegative integrable $F$, apply the estimate to $F\wedge k$ and use monotone convergence.
\end{proof}

In fact, if $\kap>0$, then $\sup_{n\geq1}\mathsf H_n\leq1/\kap$. To see this, fix $0<c<\kap$ and choose $\rho>0$ so that $\pc(\cB)>c$ whenever $\cB\succ_\rho E$ and $P(E)=1$. Consider the Borel sets $A$ for which there exists $0\leq f_A\in L^1(P)$ with
\[
 A\subset\{\mathcal D_\rho f_A>1\},\qquad \|f_A\|_1<cP(A).
\]
Let $\mathcal A$ be the family of these sets. We use the greedy algorithm to obtain a maximal disjoint subfamily $(A_j)$. Whenever $\mathcal A_j=\{A\in\mathcal A:A\cap\bigcup_{i<j}A_i=\varnothing\}$ is nonempty, take $A_j\in\mathcal A_j$ with $2P(A_j)\geq\sup_{A\in\mathcal A_j}P(A)$. If the family is infinite, any $A\in\mathcal A$ disjoint from its union would satisfy $0<P(A)\leq2P(A_j)$ for every $j$, contrary to $\sum_j P(A_j)\leq1$.

If the union had full measure, then $f=\sum_j f_{A_j}$, set equal to zero on the null set where the sum is infinite, would have $\|f\|_1\leq c$ and $\mathcal D_\rho f>1$ almost everywhere. The balls of radii less than $\rho$ on which the average of $f$ exceeds $1$ would give a family $\cB$ with $\pc(\cB)\leq\|f\|_1$ by the integration in Lemma~\ref{lem:localweak}, a contradiction. Thus the complement contains a compact set $G$ of positive measure by inner regularity. Applying the defining condition to $A=G\cap\{\mathcal D_\rho f>\lambda\}$ and $|f|/\lambda$ shows that \eqref{eq:fixedlocal} holds with $L=1/c$. Proposition~\ref{prop:local-heat} and $c\uparrow\kap$ give the assertion.

\section{The Ornstein--Uhlenbeck maximal operator}\label{sec:heat-ou}\markboth{\thesection\quad Ornstein--Uhlenbeck maximal operator}{}

Now we return to Theorem~\ref{intro:maximal-equivalence}. We first use rotations on finite products of $(H,P)$ to pass from the Euclidean heat maximal inequality to the Ornstein--Uhlenbeck maximal inequality. For the reverse inequality, we use finite-dimensional projections and Lemma~\ref{lem:mehler-heat} with $I=(0,\infty)$.

Recall \eqref{intro:mehler}, \eqref{r6:s01:ou-maximal}, and \eqref{r6:s01:heat-operators}. For $n\in\mathbb N$, write
\begin{equation}\label{eq:ou-def-constants}
 \mathsf U_Q\triangleq\|\mathcal U_*^Q\|_{L^1(H,P)\to L^{1,\infty}(H,P)},\qquad
 \mathsf U_n\triangleq\|\mathcal U_*^{I_n}\|_{L^1(\gamma_n)\to L^{1,\infty}(\gamma_n)},\qquad
 \mathsf H_\infty\triangleq\sup\limits_{m\ge1}\mathsf H_m .
\end{equation}
\needspace{4\baselineskip}

\begin{proof}[Proof of Theorem~\ref{intro:maximal-equivalence}]

\proofstep
We prove that $\mathsf U_Q\leq\mathsf H_\infty$.
By Theorem~\ref{intro:maximal-estimates}, $\mathsf H_\infty<\infty$. For $k\geq2$, each orthogonal $k\times k$ matrix $(o_{ij})$ acts on $H^k$ by
\[
 X=(X_1,\ldots,X_k)\longmapsto\Big(\sum_{j=1}^k o_{ij}X_j\Big)_{i=1}^k .
\]
This map preserves $P^{\otimes k}$. Indeed, project each $X_j$ onto its first $l$ coordinates. The change of variables preserves Lebesgue measure and the sum of the squares in each coordinate, hence also the product density in \eqref{eq:coord-base}. As $l$ varies, these projections generate the Borel $\sigma$-algebra of $H^k$.

For a unit vector $a\in\mathbb R^k$, let $L_a(X)=\sum_{j=1}^k a_j X_j$. Choosing $a$ as the first row of the matrix gives $(L_a)_\#P^{\otimes k}=P$. Taking $a=(e^{-t},\varsigma_t)$ in \eqref{intro:mehler} gives, for $t>0$ and $f\in L^1(P)$,
\begin{equation}\label{eq:ou-invariant}
 \int_H\mathcal U_t^Q|f|\,\mathrm dP=\|f\|_{L^1(P)},\qquad
 \|\mathcal U_t^Q f\|_{L^1(P)}\le\|f\|_{L^1(P)}.
\end{equation}
Applying \eqref{eq:ou-invariant} to the standard Gaussian space $(\mathbb R^n,\gamma_n)$ gives the corresponding conclusion. If $f=f'$ holds $P$-almost everywhere, then
\[
 P\{\mathcal U_*^Q f\ne\mathcal U_*^Q f'\}
 \le\sum\limits_{q\in\mathbb Q_+}P\{\mathcal U_q^Q|f-f'|>0\}=0 .
\]

Fix a nonempty finite set $T\subset\mathbb Q_+$ and $0\le f\in C_b(H)$. For $|r|\leq1$, put
\[
 \Phi(r)\triangleq\int_{H\times H}f(x)f(rx+\sqrt{1-r^2}\,y)\,\mathrm dP(x)\,\mathrm dP(y).
\]
By dominated convergence, $\Phi\in C([-1,1])$. If $a,b\in\mathbb R^k$ are unit vectors and $r=a\cdot b$, an orthogonal change of variables takes $L_a$ and $L_b$ to $X_1$ and $rX_1+\sqrt{1-r^2}\,X_2$, respectively. Thus
\[
 \int_{H^k} f(L_a(X))f(L_b(X))\,\mathrm dP^{\otimes k}(X)=\Phi(a\cdot b).
\]

For $m\in\mathbb N$, write $\mu_m=P^{\otimes 2m}$ and denote a point of $H^{2m}$ by $(X_1,Y_1,\ldots,X_m,Y_m)$. For $u\in\mathbb R^m$, set
\begin{gather*}
 Z_m(u)\triangleq\frac{1}{\sqrt m}\sum\limits_{j=1}^m(X_j\cos u_j+Y_j\sin u_j),\\
 F_m(u)\triangleq f(Z_m(u)),\qquad R_m(u)\triangleq\frac{1}{m}\sum\limits_{j=1}^m\cos u_j.
\end{gather*}
For each point of $H^{2m}$, $F_m$ is bounded and continuous on $\mathbb R^m$. The coefficient vectors of $Z_m(u)$ and $Z_m(v)$ have norm $1$ and inner product $R_m(u-v)$. Hence
\[
 (Z_m(u))_\#\mu_m=P,\qquad
 \int_{H^{2m}} F_m(u)F_m(v)\,\mathrm d\mu_m=\Phi(R_m(u-v)).
\]

Fix $t\in T$. We compare $H_{2t}F_m(0)$ with $V_{m,t}\triangleq(\mathcal U_t^Q f)(Z_m(0))$ in $L^2(\mu_m)$. Write $\mathrm d\eta_s(u)=h_{2s}(u)\,\mathrm du$, so $H_{2t}F_m(0)=\int_{\mathbb R^m} F_m(u)\,\mathrm d\eta_t(u)$. In \eqref{intro:mehler} the argument of $f$ is $e^{-t}Z_m(0)+\varsigma_t y$. Its coefficient vector has inner product $e^{-t}R_m(u)$ with that of $Z_m(u)$. In the two factors of $V_{m,t}^2$ we integrate in distinct variables $y,y'$, so the inner product is $e^{-2t}$. The formula for $\Phi$ and Fubini's theorem give
\begin{align*}
 \int_{H^{2m}} |H_{2t}F_m(0)|^2\,\mathrm d\mu_m
 &=\iint_{(\mathbb R^m)^2}\Phi(R_m(u-v))\,\mathrm d\eta_t(u)\,\mathrm d\eta_t(v)
 =\int_{\mathbb R^m}\Phi(R_m(u))\,\mathrm d\eta_{2t}(u),\\
 \int_{H^{2m}} H_{2t}F_m(0)V_{m,t}\,\mathrm d\mu_m&=\int_{\mathbb R^m}\Phi(e^{-t}R_m(u))\,\mathrm d\eta_t(u),\\
 \int_{H^{2m}} V_{m,t}^2\,\mathrm d\mu_m&=\Phi(e^{-2t}).
\end{align*}
In the first line we used the symmetry of $\eta_t$ and $\eta_t*\eta_t=\eta_{2t}$. For $s=t,2t$, the one-dimensional Gaussian integral gives $\int_{\mathbb R^m}\cos u_j\,\mathrm d\eta_s(u)=e^{-s}$. By the product formula for $h_{2s}$, the mixed terms vanish and
\[
 \int_{\mathbb R^m} |R_m(u)-e^{-s}|^2\,\mathrm d\eta_s(u)
 =\frac{1}{m^2}\sum_{j=1}^m\left(\int_{\mathbb R^m}\cos^2u_j\,\mathrm d\eta_s(u)-e^{-2s}\right)\leq\frac1m.
\]
Thus the first two integrals on the left tend to $\Phi(e^{-2t})$. Indeed, given $\epsilon>0$, choose $\delta>0$ by continuity so that for $|r|\leq1$,
\[
 |\Phi(r)-\Phi(e^{-2t})|\leq\epsilon+2\|\Phi\|_\infty\delta^{-2}|r-e^{-2t}|^2.
\]
Expanding $\|H_{2t}F_m(0)-V_{m,t}\|_{L^2(\mu_m)}^2$ and using the three identities above, we see that this norm tends to zero. Since $T$ is finite,
\begin{equation}\label{eq:ou-rot-approx}
 \left\|\max\limits_{t\in T}H_{2t}F_m(0)-\max\limits_{t\in T}V_{m,t}\right\|_{L^2(\mu_m)}^2
 \le\sum\limits_{t\in T}\|H_{2t}F_m(0)-V_{m,t}\|_{L^2(\mu_m)}^2\longrightarrow0 .
\end{equation}

We use Calder\'on's transference method \cite{Calderon1968Transference}, \cite[Theorem 2.14]{ABG1991}, \cite[pp.~242--243]{ABG1995}. For $u\in\mathbb R^m$ the change of variables
\[
 (X_j,Y_j)\longmapsto(X_j\cos u_j+Y_j\sin u_j,-X_j\sin u_j+Y_j\cos u_j),\qquad j\in[m]
\]
preserves $\mu_m$ and takes $F_m(v)$ to $F_m(v+u)$. Since convolution commutes with translations, $M_m(u)\triangleq\max_{t\in T}H_{2t}F_m(u)$ satisfies
\[
 \mu_m\{M_m(u)>\lambda\}=\mu_m\{M_m(0)>\lambda\}.
\]

Fix $m$. If $u\in C_R^m$ and $v\in C_{\sqrt R}^m$, then $u-v\in C_{R+\sqrt R}^m$. Splitting the heat integral at this cube gives
\[
 M_m(u)\leq\mathcal H_m(F_m\ind_{C_{R+\sqrt R}^m})(u)+\delta_R,\qquad
 \delta_R=\|f\|_\infty\max\limits_{t\in T}
 \int_{\mathbb R^m\setminus C_{\sqrt R}^m}h_{2t}(v)\,\mathrm dv\longrightarrow0 .
\]
For $\lambda>\delta_R$, Tonelli's theorem and \eqref{r6:s01:heat-operators} yield
\begin{align*}
 &(\lambda-\delta_R)|C_R^m|\mu_m\{M_m(0)>\lambda\}\\
 &\quad=(\lambda-\delta_R)\int_{H^{2m}}\int_{C_R^m}\ind_{\{M_m(u)>\lambda\}}\,\mathrm du\,\mathrm d\mu_m\\
 &\quad\leq\mathsf H_m\int_{C_{R+\sqrt R}^m}\int_{H^{2m}} F_m(u)\,\mathrm d\mu_m\,\mathrm du
 =\mathsf H_m |C_{R+\sqrt R}^m|\|f\|_{L^1(P)}.
\end{align*}
Here we used $(Z_m(u))_\#\mu_m=P$. Dividing by $|C_R^m|$ and letting $R\to\infty$, we get
\[
 \lambda\mu_m\{M_m(0)>\lambda\}\leq\mathsf H_\infty\|f\|_{L^1(P)} .
\]
Since $(Z_m(0))_\#\mu_m=P$, for $0<\eta<\lambda$ we have
\begin{align*}
 P\{\max\limits_{t\in T}\mathcal U_t^Q f>\lambda\}
 &=\mu_m\{\max\limits_{t\in T}V_{m,t}>\lambda\}\\
 &\leq\mu_m\{M_m(0)>\lambda-\eta\}\\
 &\quad+\eta^{-2}\left\|M_m(0)-\max\limits_{t\in T}V_{m,t}\right\|_{L^2(\mu_m)}^2 .
\end{align*}
Letting $m\to\infty$ and using \eqref{eq:ou-rot-approx}, we obtain
\[
 P\{\max\limits_{t\in T}\mathcal U_t^Q f>\lambda\}
 \le\frac{\mathsf H_\infty}{\lambda-\eta}\|f\|_{L^1(P)}.
\]
Let $\eta\downarrow0$. For a general $f\in L^1(P)$, choose nonnegative $f_j\in C_b(H)$ converging to $|f|$ in $L^1(P)$ as in the proof of Theorem~\ref{intro:ae-conditional}. By \eqref{eq:ou-invariant},
\[
 \left\|\max_{t\in T}\mathcal U_t^Q f_j-\max_{t\in T}\mathcal U_t^Q|f|\right\|_1
 \leq\sum_{t\in T}\left\|\mathcal U_t^Q(f_j-|f|)\right\|_1
 \leq \#T\,\|f_j-|f|\|_1\longrightarrow0 .
\]
Taking a subsequence converging almost everywhere and applying Fatou's lemma to the indicators of the level sets gives the same bound for $|f|$. Letting $T$ increase to $\mathbb Q_+$, we obtain
\begin{equation}\label{eq:ou-approx-weak}
 \lambda P\{\mathcal U_*^Q f>\lambda\}\leq\mathsf H_\infty\|f\|_1 .
\end{equation}
This proves $\mathsf U_Q\leq\mathsf H_\infty$.
\proofstep
We prove that $\mathsf H_n\leq\mathsf U_n\leq\mathsf U_Q$. Let $p_nx=(x_i/a_i)_{i=1}^n$. By \eqref{eq:coord-base} and \eqref{intro:mehler}, for $0\leq F\in L^1(\gamma_n)$,
\[
 (p_n)_\#P=\gamma_n,\qquad
 \mathcal U_t^Q(F\circ p_n)=(\mathcal U_t^{I_n}F)\circ p_n.
\]
Taking the supremum over $t\in\mathbb Q_+$ and using $\|F\circ p_n\|_{L^1(P)}=\|F\|_{L^1(\gamma_n)}$ gives $\mathsf U_n\leq\mathsf U_Q$. Taking $F=\mathbf1$ and letting $\lambda\uparrow1$ gives $\mathsf U_n\geq1$. Every $0\leq g\in L^1(\mathbb R^n,\mathrm dx)$ belongs to $L^1(\gamma_n)$, and all the times $as$ in \eqref{eq:mehler-test} are rational. Thus \eqref{eq:mehler-test} holds with $L=\mathsf U_n$. Lemma~\ref{lem:mehler-heat} with $I=(0,\infty)$ gives $\mathsf H_n\leq\mathsf U_n$. It follows that
\[
 \mathsf H_\infty\leq\sup\limits_{n\geq1}\mathsf U_n\leq\mathsf U_Q\leq\mathsf H_\infty.
\]

\proofstep
Fix a finite-valued Borel representative of $f\in L^1(P)$. Choose $g_j\in C_b(H)$ with $\|f-g_j\|_1\leq 2^{-2j}$. To estimate all the errors on the same set, note that
\[
 \int_H\sum_{j\geq1}2^j|f-g_j|\,\mathrm dP\leq\sum_{j\geq1}2^{-j}=1 .
\]
By the Vitali--Carath\'eodory theorem \cite[Section 4.2]{HKST} there is an integrable lower semicontinuous function $G:H\to[0,\infty]$ with $G\geq\sum_{j\geq1}2^j|f-g_j|$ everywhere. For nonnegative Borel functions with values in $[0,\infty]$, we use the extended integral in \eqref{intro:mehler} and the same definition of the maximal operator as in \eqref{r6:s01:ou-maximal}. Set $\mathcal U_0^Q G=G$. If $t_k\to t$ in $[0,\infty)$, lower semicontinuity and Fatou's lemma give
\[
 \mathcal U_t^Q G(x)\leq
 \int_H\liminf_{k\to\infty}G(e^{-t_k}x+\varsigma_{t_k}y)\,\mathrm dP(y)
 \leq\liminf_{k\to\infty}\mathcal U_{t_k}^Q G(x).
\]
Since $\mathbb Q_+$ is dense in $[0,\infty)$, it follows that
\begin{equation}\label{eq:ou-real-majorant}
 \sup_{t\geq0}\mathcal U_t^Q G(x)=\mathcal U_*^Q G(x).
\end{equation}
For $k\in\mathbb N$, put $G_k=G\wedge k$. By the monotone convergence theorem, for every $x\in H$,
\[
 \lim_{k\to\infty}\mathcal U_*^Q G_k(x)
 =\sup_{k\geq1}\sup_{t\in\mathbb Q_+}\mathcal U_t^Q G_k(x)
 =\sup_{t\in\mathbb Q_+}\sup_{k\geq1}\mathcal U_t^Q G_k(x)
 =\mathcal U_*^Q G(x).
\]
Applying \eqref{eq:ou-approx-weak} to $G_k$ and letting $k\to\infty$, we obtain, for every $\lambda>0$,
\[
 \lambda P\{\mathcal U_*^Q G>\lambda\}\leq\mathsf H_\infty\|G\|_1.
\]
Letting $\lambda\to\infty$, we see that $E_f\triangleq\{x:\mathcal U_*^Q G(x)<\infty\}$ has full measure. For $x\in E_f$, put $C(x)=\mathcal U_*^Q G(x)$. Taking $\mathcal U_0^Q$ to be the identity, we obtain from \eqref{eq:ou-real-majorant}
\begin{equation}\label{eq:ou-uniform-error}
 \sup_{t\geq0}\mathcal U_t^Q|f-g_j|(x)\leq 2^{-j}C(x).
\end{equation}
In particular, $\mathcal U_t^Q|f|(x)\leq\|g_j\|_\infty+2^{-j}C(x)$ for all $t\geq0$. By dominated convergence, $t\mapsto\mathcal U_t^Q|g_j|(x)$ is continuous on $[0,\infty)$. By \eqref{eq:ou-uniform-error} these functions converge uniformly to $\mathcal U_t^Q|f|(x)$, so $\sup_{t>0}\mathcal U_t^Q|f|(x)=\mathcal U_*^Q f(x)<\infty$.

Finally, using \eqref{eq:ou-uniform-error} at $t$ and at $0$ and applying dominated convergence to $|g_j-g_j(x)|$, we obtain
\begin{align*}
 \limsup_{t\downarrow0}|\mathcal U_t^Qf(x)-f(x)|
 &\leq\limsup_{t\downarrow0}\mathcal U_t^Q\bigl(|f-f(x)|\bigr)(x)\\
 &\leq 2^{1-j}C(x)+\lim_{t\downarrow0}\mathcal U_t^Q\bigl(|g_j-g_j(x)|\bigr)(x)\\
 &=2^{1-j}C(x)\xrightarrow[j\to\infty]{}0.\qedhere
\end{align*}
\end{proof}

\section*{AI use declaration}\markboth{AI use declaration}{}
\addcontentsline{toc}{section}{AI use declaration}

This paper grew out of years of research by the authors in infinite-dimensional analysis. The authors used AI
tools to discuss some proof ideas, verify derivations, search the literature,
and polish the manuscript. The authors independently developed the
overall research strategies and take responsibility for the mathematical
arguments, conclusions, and references.

\end{document}